\documentclass{article}
\usepackage{graphicx} 
\usepackage{subcaption}
\usepackage{xcolor}

\usepackage{tikz}
\usetikzlibrary{decorations.pathreplacing}

\usepackage{amsmath,amsthm}
\usepackage{amsfonts}
\usepackage{pgf} 
\usepackage{enumerate}
\newtheorem{definition}{Definition}[section]
\newtheorem{theorem}[definition]{\textbf{Theorem}}
\newtheorem{lemma}[definition]{\textbf{Lemma}}
\newtheorem{proposition}[definition]{\textbf{Proposition}}
\newtheorem{corollary}[definition]{\textbf{Corollary}}
\newtheorem{remark}[definition]{\textbf{Remark}}

\newcommand{\dd}{\mathrm d}

\title{Thick points of planar Brownian motion via excursion counts}
\author{Elie A\"id\'ekon\thanks{SCMS, Fudan University. Email: \texttt{aidekon@fudan.edu.cn}}, Dongjian Qian\thanks{SCMS, Fudan University. Email: \texttt{djqian22@m.fudan.edu.cn}}, Ofer Zeitouni\thanks{Courant Institute, NYU \& Weizmann Institute. Email: \texttt{ofer.zeitouni@weizmann.ac.il}}}

\begin{document}

\maketitle

\begin{abstract}
A point in $\mathbb{R}^2$ is called $\alpha$-thick (for
a planar Brownian motion)
if the number of excursions of the Brownian path from this point reaching distance $\varrho$, before exiting the unit disc, is asymptotic to $\alpha\log(1/\varrho)$, as $\varrho\to 0$. We show that, for a constant $c^*\in(0.61,0.76)$, the set of $\alpha$-thick points has, almost surely, Hausdorff dimension $2-c^*\alpha$,
for  $\alpha\le {2}/{c^*}$, 
and is empty otherwise. 
This answers a question of Bass, Burdzy and Khoshnevisan, and shows in particular that this notion of thickness differs from the one based on the occupation measure, for which the dimension is $2-\alpha$. The proof relies on a multi-type branching structure of the excursions. We show that the same results hold for $\alpha$-thick points for random walk on the infinite rooted binary tree reflected at infinity.
\end{abstract}

\section{Introduction}

We consider a planar Brownian motion $W$ starting at the origin stopped  upon leaving the unit ball $\mathcal D(0,1)$ at time $T_{\partial \mathcal D(0,1)}$. For a point $x\in \mathcal D(0,1)$ and $\varrho>0$, we let $N(x,\varrho)$ be the number of excursions at $x$ which hit $ \partial \mathcal D(x,\varrho)$. For $\alpha>0$, we say that $x$ is an $\alpha$-thick point if 
\begin{equation}\label{def:alpha-thick}
    \lim_{\varrho\to 0^+} \frac{1}{\log \frac1\varrho} {N}(x,\varrho)= \alpha.
\end{equation}

 We let $\text{Thick}_\alpha$ be the collection of $\alpha$-thick points. It is proved by Bass, Burdzy and Khoshnevisan \cite{BBK} that for any $\alpha\in (0,\frac12)$, the dimension of  $\text{Thick}_\alpha$ is no less than $2-\alpha$. This result was extended to any $\alpha \in (0,2)$ in \cite{AHS,jego}. To the best of our knowledge, the only upper bound for the Hausdorff dimension available in the literature is $2-\frac{\alpha}{e}$ in \cite{BBK}, even though it was not expected to be sharp. 

\medskip

 In \cite{DPRZ01}, Dembo, Peres, Rosen and Zeitouni considered the set of $x\in \mathbb R^2$ such that
 \begin{equation}\label{def:alpha-thick dprz}
 \lim_{\varrho\to 0^+} \frac{1}{\varrho^2\log^2(\varrho)}\int_0^{T_{\partial\mathcal D(0,1)}} {\bf 1}_{\{W_s \in \mathcal D(x,\varrho)\}} \mathrm{d} s =\alpha
 \end{equation}
and showed that its Hausdorff dimension is $2-\alpha$ for any $\alpha\in [0,2]$, while it is empty if $\alpha>2$. The fact that $2-\alpha$ is also the lower bound for the dimension of $\text{Thick}_\alpha$ is not coincidental. The paper \cite{BBK} actually constructed a (random) measure on the plane supported by points satisfying both \eqref{def:alpha-thick} and \eqref{def:alpha-thick dprz}. The question open since is therefore to know whether the two Hausdorff dimensions coincide. We will prove it is not the case. 

\medskip

We let    $\underline{\text{Thick}}_\alpha$ be the set of points $x$ such that
\begin{equation}\label{def:thick_lower}
\liminf_{\varrho\to 0^+} \frac{1}{\log \frac1\varrho} {N}(x,\varrho)= \alpha.
\end{equation}

The Hausdorff dimensions of $\text{Thick}_\alpha$ and $\underline{\text{Thick}}_\alpha$ are non-random, see Lemma \ref{l:01}. We use the convention $\dim_{\text{H}}\emptyset=0$. 
\begin{theorem}\label{t:main}
    There exists a constant $c^*>0$ such that for each fixed $\alpha$, almost surely, both sets $\text{Thick}_\alpha$ and  $\underline{\text{Thick}}_\alpha$  have  Hausdorff dimension $2-c^*\alpha$ if $\alpha\in [0, \frac{2}{c^*}]$ and are empty if $\alpha > \frac{2}{c^*}$. 
\end{theorem}

  \begin{remark}\label{r:main}
  \begin{itemize}
      \item The question of finding the Hausdorff dimension of $\text{Thick}_\alpha$ is Problem 6 in the list of the {\it selected open problems} of M\"orters and Peres \cite{morters_peres}. It was defined there for a Brownian motion indexed by $[0,\infty)$. It does not change the Hausdorff dimension, see Lemma \ref{l:01 comparison1} .
\item  We believe, but have not proved,
that the Hausdorff dimension of the  set
 \begin{equation}\label{limsup}
      \Big\{x\in \mathcal D(0,1)\colon  \limsup_{\varrho\to 0^+} \frac{1}{\log \frac1\varrho} { N}(x,\varrho)= \alpha\Big\}
      \end{equation}
is $\max(2-c'\alpha,0)$ for some constant $c' \in (0,c^*)$. This would be in contrast with the setting of \cite{DPRZ01} in which the dimension of thick points in the sense of \eqref{def:alpha-thick dprz} remains the same when replacing $\lim$ with either $\liminf$ or $\limsup$.
    \item We give in Theorem \ref{t:c*} an implicit representation of the constant $c^*$.
      \end{itemize}
  \end{remark}

The following theorem gives explicit upper and lower bounds on the constant $c^*$. It shows in particular that the Hausdorff dimension of  $\text{Thick}_\alpha$ is strictly greater than $2-\alpha$ for $\alpha\in (0,2)$, so that the two notions of thickness differ indeed. 
\begin{theorem}\label{t:explicit}
    We  have $  \underline{c} \le c^*\le \overline{c}$ where 
    $
    \underline{c}:=2\log\frac{e}{2} = 0.61\ldots$ and  $\overline{c}:=\sqrt{5}-1+\log \frac{\sqrt{5}-1}{2}=0.754\ldots
    $
\end{theorem}

\bigskip

A key insight of \cite{DPRZ01} is that the planar Brownian motion admits an approximate branching structure. This structure arises from considering the successive crossings of concentric annuli of geometrically decreasing radii around a point. For a fixed point, the  crossing sequence mimics a simple random walk. For two distinct points $x\neq x'$, the sequences  are strongly correlated at large scales (radii $\gg |x-x'|$), and nearly decorrelated at small scales (radii $\ll |x-x'|$). It motivates the following toy model which enjoys an exact branching structure. 

\medskip

Let $\mathbb T$ denote a rooted binary tree in which we add a parent  to the root. For a vertex $v\in \mathbb T$ other than the parent of the root, we let $|v|$ denote the distance from the root. The space of infinite rays $\partial \mathbb T$ is a metric space with distance $d(\xi,\xi')=e^{-|\xi\land \xi'|}$ where $\xi\land \xi'$ is the last 
vertex common to the rays $\xi$ and $\xi'$.  We recall that $\partial \mathbb T$ has Hausdorff dimension $\log(2)$.

For $n\ge 0$, let $\mathbb T_n$ be the tree $\mathbb T$ cut at generation $n$.
Fixing a depth $n$, we run a simple random walk $\mathbf{S}^n$ on $\mathbb T_n$ starting from the root and stopped when hitting the parent of the root. By the Kolmogorov extension theorem, it is possible to define on the same probability space the family $(\mathbf{S}^n,\,n\ge 0)$ so that for any $0\le k\le n$, the trace of $\mathbf{S}^n$ on $\mathbb T_k$ is $\mathbf{S}^k$. There is a positive probability that $\mathbf{S}^n$ hits level $n$ for all $n\ge 0$, and we call $\mathcal A$ this event. For a vertex $u$ at generation $n$ and $j\le n$, we let ${N}(u,j)$ be the number of excursions of $\mathbf{S}^n$ away from $u$, which hit level $j$.  To an infinite ray $\xi \in \partial \mathbb T$, we associate the number ${N}(\xi,j):= \lim_{n\to\infty}  {N}(\xi_n,j)$ where $\xi_n$ is the vertex of $\xi$ at height $n$. We say that $\xi$ is $\alpha$-thick if 
\[
\lim_{j\to \infty} \frac{1}{j} {N}(\xi,j)= \alpha.
\]
It is the analog of \eqref{def:alpha-thick}. We can therefore define 
$\text{Thick}_\alpha$ as the collection of such rays and $\underline{\text{Thick}}_\alpha$ as the set of rays $\xi$ such that $\liminf_{j\to \infty} \frac{1}{j} { N}(\xi,j)= \alpha$.  The Hausdorff dimensions of these sets  are non-random on $\mathcal A$, see Lemma \ref{l:01 tree}. 
\begin{theorem}\label{t:main2}
    Conditionally on $\mathcal A$, for each fixed $\alpha$, the sets $\text{Thick}_\alpha$ and  $\underline{\text{Thick}}_\alpha$  both have almost surely Hausdorff dimension $\log(2)-c^*\alpha$ if $\alpha\in [0, {\log(2)}/{c^*}]$ and are empty when $\alpha > {\log(2)}/{c^*}$, where $c^*$ is the same constant as in Theorem \ref{t:main}.
\end{theorem}

\bigskip

Once Theorem \ref{t:main2} is established, we will be able to use the toy model to deduce bounds on $c^*$. This will be particularly useful for the proof of Theorem \ref{t:explicit}, which is simplified by the exact branching structure. 

\bigskip

\paragraph{Overview of the proof}

 As a first step  to  prove Theorem \ref{t:main}, we study the set of points $x$ such that
 \begin{equation}\label{Ualpha}
      \liminf_{\varrho\to 0^+} \frac{1}{\log \frac1\varrho} {N}(x,\varrho)> \alpha.
 \end{equation}  
The Hausdorff dimension  of this set is non-random, see Lemma \ref{l:01}. It is enough, see Lemma \ref{l:01 comparison2}, to consider the points   $x\in (-1,1)^2$ for a Brownian motion $W$ starting from $\partial \mathcal D(0,4)$ and stopped at $\partial \mathcal D(0,16)$, conditionally on the event $\mathcal A$ that $W$ hits $(-1,1)^2$ before leaving $\mathcal D(0,16)$. 
We denote this setting by (BM). The setting of the toy model will be denoted by (T).  We let $\gamma$ be $2$ in (BM) and $\log(2)$ in (T), so that the Hausdorff dimension in the theorems can be written as $\gamma -c^*\alpha$. The event $\mathcal{A}$ is always understood in the context of the model ((T) or (BM)) it refers to.

\begin{definition}\label{def:strong alpha thick}
 Let  $\alpha \ge 0$.   We let $\underline{\text{Thick}}_\alpha^*$ be 
 \begin{itemize}
     \item (T): the set of  rays $\xi\in \partial\mathbb T$ such that $\liminf_{j\to\infty}\frac{1}{j}{N(\xi,j)}> \alpha $.
     \item (BM): the set of points $x\in (-1,1)^2$ such that $\liminf_{\varrho\to 0^+}\frac{1}{\log \frac{1}{\varrho}}{N}(x,\varrho) > \alpha $. 
 \end{itemize}
\end{definition}

\begin{theorem}\label{t:strong}
    For each fixed $\alpha$, almost surely conditionally on $\mathcal A$, the set $\underline{\text{Thick}}_\alpha^*$  has Hausdorff dimension $\gamma-c^*\alpha$ if $\alpha\in [0, \frac{\gamma}{c^*}]$ and is empty if $\alpha > \frac{\gamma}{c^*}$.
\end{theorem}

Theorem \ref{t:strong} gives the upper bound in Theorems \ref{t:main} and \ref{t:main2}. Getting the lower bound will require some further work. We will prove the lower bound for the set $\text{Thick}_\alpha$, hence also for the set $\underline{\text{Thick}}_\alpha$, in Section \ref{s:true}.

\bigskip

The proof of Theorem \ref{t:strong} will be carried out simultaneously for (T) and (BM). We generalize the strategy of Dembo, Peres, Rosen, Zeitouni \cite{DPRZ01} and compare the successive crossings between radii in (BM), and levels in (T), with a multi-type branching process. Let us first present a simplified version of the strategy for the toy model (T). See Section \ref{s:block} for a more detailed explanation.

For a ray  $\xi\in \partial \mathbb T$, the trajectory along $\xi$ is by construction a simple random walk. Fix $\varepsilon>0$ a small constant. At generation $n$, consider the excursions of this random walk away from $\xi_{n}$, which hit level $\lfloor\varepsilon n\rfloor $. We call them \emph{big} excursions. For convenience, we also regard the initial and final pieces of the trajectory from the root to $\xi_n$ and back as big excursions. Between levels $n$ and $n+1$, two adjacent big excursions may merge, meaning that the walker along the ray $\xi$ may not visit level $n+1$ between them. Our first observation is that, if big excursions never merge along $\xi$, then the number of complete big excursions at level $n$ is exactly $N(\xi,\lfloor\varepsilon n\rfloor)$. 

Our second ingredient is 
the description of the evolution of the number of big excursions along $\xi$. At level $n$, we divide the trajectory into \emph{blocks}, defined as the portions lying strictly  between consecutive big excursions. From level $n$ to $n+1$, a block may disappear if the big excursions at its boundaries merge, or it may split if one of its excursions becomes a big excursion at level $n+1$. This  block dynamics therefore evolves as some kind of multi-type tree $T$, where the type records the successive excursion heights within the block.  It follows that the number of big excursions at level $n$ is one less than the size of $T$ at generation $n$ when both exterior excursions are included. The condition that big excursions do not merge translates into the requirement that each individual of the  multi-type process always produces at least one child.

Therefore, a strategy to construct a ray in   $\underline{\text{Thick}}_\alpha^*$ is to require that the tree $T$ has no leaves and has a population at least $\alpha' \varepsilon n$ at level $n$ with $\alpha'>\alpha$, for all sufficiently large $n$. The cost of having no leaf  turns out to be  negligible, since the number of big excursions is small compared to the total number of excursions when $\varepsilon$ is small. It implies that one can as well argue on the tree $\widehat{T}$ obtained from $T$ by conditioning the offspring distribution on having at least one child. We are then reduced to a large deviation question on the  population at level $n$ of $\widehat{T}$. A standard truncated second moment argument then  yields the lower bound on the Hausdorff dimension. For the upper bound, we simply observe that if $\xi\in \underline{\text{Thick}}_\alpha^*$, then $N(\xi_n,\varepsilon n)\ge \alpha \varepsilon n$ and since $\widehat{T}$ is stochastically larger than $T$,  the population of $\widehat{T}$ must also exceed $\alpha \varepsilon n$. We refer to Section \ref{s:c*} for more details.

This  proves Theorem \ref{t:strong}, where the constant $c^*$ is determined implicitly by the large deviation analysis, see Section \ref{s:c*}. To simplify this analysis, we will introduce two modifications to the above picture. First we consider  only generations of the form roughly $r^n$ for some $r>1$, rather than all generations $n$. Second, we further subdivide blocks when their length becomes too large. This will have the advantage of working with a branching process with  finitely many types. 

The proof for planar Brownian motion follows the same lines, a step from $r^n$ to $r^{n+1}$ in $\mathbb T$ corresponding to a crossing between circles of radii roughly $e^{-r^{n}}$ and $e^{-r^{n+1}}$. To obtain a genuine tree structure, we use a finite cover of $[-1,1]^2$ by balls of radius $e^{-r^n}$. This has the effect that the circles are no longer concentric, so we must first couple the sequence of crossings with a birth-death Markov chain, see Section \ref{s:setting}.

\bigskip

After proving Theorem \ref{t:strong}, we only need to prove the lower bound on the Hausdorff dimensions of $\text{Thick}_\alpha$. This will require a refinement of the above strategy, see Section \ref{s:Pz} for details.

\bigskip

Once  Theorems \ref{t:main} and \ref{t:main2} are established, one can use the toy model (T) to get bounds on the constant $c^*$.  To find a lower bound on the Hausdorff dimension of $\text{Thick}_\alpha$, we follow the strategy of Bass, Burdzy and Koshnevisan \cite{BBK} and  construct a new probability measure $\mathbf Q_{\alpha,\beta}$, under which the process can be described as follows. A ray $\xi$ is chosen uniformly. Along this ray, the random walk starting from the root is conditioned on going to infinity before hitting the parent of the root. We then run a Poisson point process of excursions from infinity with suitably chosen intensity so that the number of excursions from infinity reaching level $n$ is roughly $\alpha n$ while the number of crossings from $n+1$ to $n$ is of order $\frac{\alpha}{1+\beta} n^2$ for some parameter $\beta$. Conditionally on the trajectory along $\xi$, the pieces of trajectories along the other rays are distributed as under the original probability measure. This measure is the analog of the measure $\mathbf{\bf Q}_\alpha$ in \cite[Section 5]{BBK}. We then show that the projection of  $\mathbf Q_{\alpha,\beta}$ on the space of random walk trajectories on $\mathbb T$,  i.e averaging over the special ray $\xi$, is absolutely continuous with respect to the original probability measure for $(\alpha,\beta)$ such that, see Proposition \ref{p:explicit lower}, 
\[
    \alpha \Big(1+\frac{\beta^2}{1+\beta} + \log \frac{1}{1+\beta}\Big)< \gamma. 
    \]
The proof is  reminiscent of the construction of  $\mathbf Q_\alpha$ in \cite{AHS}, and is an adaptation of spine techniques appearing in Lyons, Pemantle, Peres \cite{LPP} in the context of branching processes. Optimizing over $\beta$, it yields that $\mathbb P(\mathrm{Thick}_\alpha\neq \emptyset)>0$  for each $\alpha$ such that
    \[
    \alpha\Big[
        \sqrt5-1+\log\Big(\frac{\sqrt5-1}{2}\Big)
        \Big]<\gamma.
    \]
By Theorem \ref{t:main2}, the set $\text{Thick}_\alpha$ is empty when $\alpha> \frac{\gamma}{c^*}$. It yields the desired upper bound on $c^*$. The lower bound on $c^*$ follows from a short argument involving Bessel processes, see Section \ref{s:explicit upper}.

\bigskip

{\bf Organization of the paper}. 
Section \ref{s:block} introduces the block process and gives a more detailed overview of the proofs of Theorems \ref{t:main}, \ref{t:main2}, \ref{t:strong}.  We give the representation of the constant $c^*$ of Theorem \ref{t:main} in Section \ref{s:c*} and  collect some open questions in Section \ref{s:open}.

In Section \ref{s:upper}, we show that the Hausdorff dimension of $\underline{\text{Thick}}_\alpha^*$ is at most $(\gamma-d(\alpha))_+ $, where $d(\alpha)$ solves a minimization problem depending on a set of parameters. Section \ref{s:setting} first gives the setting. Section \ref{s:That} introduces the block process without leaves. Section \ref{s:d alpha} gives the definition of $d(\alpha)$ and proves the upper bound.

Section \ref{s: second moment} contains the correlation computation which is central to the second moment argument. Section \ref{s:profile} constructs a good profile from a so-called compatible vector $z$ while Section \ref{s:perfect} computes the correlation of good profiles along different rays in terms of a certain function $I(z)$ appearing in the large deviation problem. 

Section \ref{s:lower} establishes a lower bound for the Hausdorff dimension of  $\underline{\text{Thick}}_\alpha^*$.  We show in Section \ref{s:optimal} that one can find $z$ such that $\alpha I(z)\le d(\alpha)$ and establish in Section \ref{s:frostman} a lower bound on the Hausdorff dimension in terms of $I(z)$. Section \ref{s:linear} closes the gap between the lower and upper bounds and completes the proof of Theorem \ref{t:strong}. 

Section \ref{s:true} proves the lower bound on the Hausdorff dimension in Theorems \ref{t:main} and \ref{t:main2}. With Theorem \ref{t:strong}, it completes the proof of these theorems.

Finally, Section \ref{s:explicit} gives bounds on $c^*$. Section \ref{s:explicit lower} and  \ref{s:explicit upper} give the upper and lower bounds on $c^*$, respectively, proving Theorem \ref{t:explicit}.

\bigskip

{\bf Acknowledgments}. We thank insightful discussions with William Da Silva, Yueyun Hu, Zhan Shi. The research of E.A. and D.Q. was supported by NSFC grant QXH1411004. The work of O. Z. was supported by Israel Science Foundation grant \#621/24.

\bigskip

{\bf Use of AI}. 
An AI assistant was used to proofread a first version of the paper, and the revision was made with its help. The AI revealed a gap in Section \ref{s:true}, in the step turning perfect(2) points into points of $\mathrm{Thick}_\alpha$. The strategy of the section, namely counting the excursions which reach intermediate circles through the labeled block process, was already present in the first version. The AI made it more precise to close the gap: it sharpened Lemma \ref{l:construction_y bis} with a spectral gap argument, so that the error in the number of blocks, previously of order $\varepsilon$, tends to $0$; Lemma \ref{control minima} and the definition of perfect(2) points were updated accordingly, with essentially unchanged proofs. The AI then introduced the functions $\Phi$ and $G$ in Section \ref{s:exact thickness} and wrote the proof of Proposition \ref{p:exact thickness}. It also pointed out other minor issues, which did not affect the results, and was used to correct or clarify them.   Finally, we used AI to generate  the figures of the paper.

\section{The block process}
\label{s:block}

In Section \ref{s:setting}, we consider the trace of the Brownian motion, i.e. the random walk induced by  the planar Brownian motion on the radii of near-concentric circles of radii  $e^{-r_k}$, $k\ge -1$ where $r_k\sim r^k$ as $k\to\infty$ for some  constant $r>1$ close to $1$. In this setting, the Brownian motion starts at radius $e^{-r_0}$ and stops when leaving the ball of radius $e^{-r_{-1}}$. For each such family of circles, the trace can then be seen as a trajectory on $\{-1,0,\ldots\}$ and Brownian excursions from a point of the plane  can be seen as excursions coming from infinity of the trajectory associated to the circles surrounding it. Section \ref{s:construction} shows how to construct a branching process,
which we call the block process, out of such a trajectory. Section \ref{s: red and blue}  relates the number of  excursions coming from infinity and the size of the block process. Section \ref{s:c*} gives the heuristics of the proof of Theorem \ref{t:strong} and expresses $c^*$ as a variational problem related to the block process. Section \ref{s:Pz} gives the heuristics of the proof of Theorems \ref{t:main} and \ref{t:main2}.

\subsection{Construction} 
\label{s:construction}

 Suppose we are given a family of trajectories $Z=(Z_n,\,n\ge 0)$ which satisfies the following.
 \begin{itemize}
     \item For each $n\ge 0$, $Z_n$ is a finite nearest-neighbor path  on $\{-1,0,1,\ldots, n\}$ starting at $-1$, stopped at the return time of $-1$.
     \item  The trace of $Z_n$ on $\{-1,0,\ldots,\ell\}$ is $Z_\ell$ for any $\ell\le n$.
 \end{itemize}
 Above, the trace of $Z_n$ on $\{-1,0,\ldots,\ell\}$ is the path obtained by ignoring the steps from $i$ to $j$ of $Z_n$ when $\max(i,j)\ge \ell+1$. In this section, we show how to construct some multi-type tree which we will refer to as the \emph{block process} of $Z$. Throughout, we think of $n$ as counting generations in the tree, but when no confusion occurs we also call it time.

\bigskip

Fix  $M,L\ge 2$ two integers.  Consider $Z_n$. It makes excursions below $n$.  We say that an excursion has height $m$ if its minimum is  $n-m$.  The {\it blocks}, constructed below, are sequences of excursions $b=(e_1,\dots, e_j)$ of height strictly smaller than $M$, where $j$ is called the length of the block. 
The excursion immediately at the left and right of a block are called {\it boundary excursions}, and are denoted respectively by $e_l(b)$ and $e_r(b)$. We allow $j=0$, the block being then empty. We will consider the first piece from $-1$ up to the first visit to $n$ and the last piece from the last visit to $n$ up to $-1$ as boundary excursions, if they exist. 

\bigskip

We construct the block process of $Z$ as follows.  We start with the empty block at 
generation $0$, with left, resp. right, boundary excursion the step from $-1$ to $0$, resp. from $0$ to $-1$. Suppose that the blocks are constructed at generation
$n$. If $Z_{n+1}$ does not hit $n+1$, the process is terminated. Otherwise,
consider a block $b$ at generation $n$, and let $e'_l(b)$ and $e'_r(b)$ be the excursions of $Z_{n+1}$ below $n+1$ which contain respectively $e_l(b)$ and $e_r(b)$. We consider them as boundary excursions at time $n+1$.  
The case $e'_l(b)=e'_r(b)$ corresponds to when  the walker in $Z_{n+1}$ does not hit $n+1$ between $e_l(b)$ and $e_r(b)$, in which case $b$ has no progeny. Otherwise, $e'_l(b)\neq e'_r(b)$. We then consider excursions  of $Z_{n+1}$ below $n+1$ between $e'_l(b)$ and $e'_r(b)$. We first turn all excursions of height at least $M$ (hence equal to $M$) into boundary excursions. Thus the block splits into several sub-blocks. If a sub-block has length $j\ge L$, we turn the $L, 2L, \ldots, L \lfloor {j}/{L}\rfloor$ excursions into boundary excursions. This defines the blocks at generation $n+1$. Note that each block  has length bounded by $L-1$.
 If we just record the heights of the excursions inside a block, 
 and call it the type of the block, then the set of different types  is finite.

\bigskip

\begin{figure}[!htbp]
\centering
\begin{tikzpicture}[scale=0.8]
\begin{scope}[xshift=0.00cm]
\draw[gray!30,line width=0.4pt] (-0.15,1.74) -- (6.55,1.74);
\node[font=\tiny,anchor=east,gray!60!black] at (-0.18,1.74) {$n-3$};
\draw[gray!30,line width=0.4pt] (-0.15,2.16) -- (6.55,2.16);
\node[font=\tiny,anchor=east,gray!60!black] at (-0.18,2.16) {$n-2$};
\draw[gray!30,line width=0.4pt] (-0.15,2.58) -- (6.55,2.58);
\node[font=\tiny,anchor=east,gray!60!black] at (-0.18,2.58) {$n-1$};
\draw[gray!30,line width=0.4pt] (-0.15,3.00) -- (6.55,3.00);
\node[font=\tiny,anchor=east,gray!60!black] at (-0.18,3.00) {$n$};
\draw[gray!30,line width=0.4pt] (-0.15,3.42) -- (6.55,3.42);
\node[font=\tiny,anchor=east,gray!60!black] at (-0.18,3.42) {$n+1$};
\fill[gray!25] (0.20,3.00) -- (0.40,2.58) -- (0.60,2.16) -- (0.80,1.74) -- (1.00,2.16) -- (1.20,2.58) -- (1.40,3.00) -- cycle;
\fill[gray!25] (5.00,3.00) -- (5.20,2.58) -- (5.40,2.16) -- (5.60,1.74) -- (5.80,2.16) -- (6.00,2.58) -- (6.20,3.00) -- cycle;
\draw[gray!35,densely dotted,line width=0.6pt,line cap=round] (0.00,3.42) -- (0.20,3.00);
\draw[line width=0.9pt,line cap=round] (0.20,3.00) -- (0.40,2.58);
\draw[line width=0.9pt,line cap=round] (0.40,2.58) -- (0.60,2.16);
\draw[line width=0.9pt,line cap=round] (0.60,2.16) -- (0.80,1.74);
\draw[line width=0.9pt,line cap=round] (0.80,1.74) -- (1.00,2.16);
\draw[line width=0.9pt,line cap=round] (1.00,2.16) -- (1.20,2.58);
\draw[line width=0.9pt,line cap=round] (1.20,2.58) -- (1.40,3.00);
\draw[gray!35,densely dotted,line width=0.6pt,line cap=round] (1.40,3.00) -- (1.60,3.42);
\draw[gray!35,densely dotted,line width=0.6pt,line cap=round] (1.60,3.42) -- (1.80,3.00);
\draw[line width=1.1pt,blue!70!black,line cap=round] (1.80,3.00) -- (2.00,2.58);
\draw[line width=1.1pt,blue!70!black,line cap=round] (2.00,2.58) -- (2.20,3.00);
\draw[gray!35,densely dotted,line width=0.6pt,line cap=round] (2.20,3.00) -- (2.40,3.42);
\draw[gray!35,densely dotted,line width=0.6pt,line cap=round] (2.40,3.42) -- (2.60,3.00);
\draw[gray!35,densely dotted,line width=0.6pt,line cap=round] (2.60,3.00) -- (2.80,3.42);
\draw[gray!35,densely dotted,line width=0.6pt,line cap=round] (2.80,3.42) -- (3.00,3.00);
\draw[line width=1.1pt,blue!70!black,line cap=round] (3.00,3.00) -- (3.20,2.58);
\draw[line width=1.1pt,blue!70!black,line cap=round] (3.20,2.58) -- (3.40,2.16);
\draw[line width=1.1pt,blue!70!black,line cap=round] (3.40,2.16) -- (3.60,2.58);
\draw[line width=1.1pt,blue!70!black,line cap=round] (3.60,2.58) -- (3.80,3.00);
\draw[gray!35,densely dotted,line width=0.6pt,line cap=round] (3.80,3.00) -- (4.00,3.42);
\draw[gray!35,densely dotted,line width=0.6pt,line cap=round] (4.00,3.42) -- (4.20,3.00);
\draw[line width=1.1pt,blue!70!black,line cap=round] (4.20,3.00) -- (4.40,2.58);
\draw[line width=1.1pt,blue!70!black,line cap=round] (4.40,2.58) -- (4.60,3.00);
\draw[gray!35,densely dotted,line width=0.6pt,line cap=round] (4.60,3.00) -- (4.80,3.42);
\draw[gray!35,densely dotted,line width=0.6pt,line cap=round] (4.80,3.42) -- (5.00,3.00);
\draw[line width=0.9pt,line cap=round] (5.00,3.00) -- (5.20,2.58);
\draw[line width=0.9pt,line cap=round] (5.20,2.58) -- (5.40,2.16);
\draw[line width=0.9pt,line cap=round] (5.40,2.16) -- (5.60,1.74);
\draw[line width=0.9pt,line cap=round] (5.60,1.74) -- (5.80,2.16);
\draw[line width=0.9pt,line cap=round] (5.80,2.16) -- (6.00,2.58);
\draw[line width=0.9pt,line cap=round] (6.00,2.58) -- (6.20,3.00);
\draw[gray!35,densely dotted,line width=0.6pt,line cap=round] (6.20,3.00) -- (6.40,3.42);
\fill (0.20,3.00) circle (0.8pt);
\fill (1.40,3.00) circle (0.8pt);
\fill (1.80,3.00) circle (0.8pt);
\fill (2.20,3.00) circle (0.8pt);
\fill (2.60,3.00) circle (0.8pt);
\fill (3.00,3.00) circle (0.8pt);
\fill (3.80,3.00) circle (0.8pt);
\fill (4.20,3.00) circle (0.8pt);
\fill (4.60,3.00) circle (0.8pt);
\fill (5.00,3.00) circle (0.8pt);
\fill (6.20,3.00) circle (0.8pt);
\draw[decorate,decoration={brace,amplitude=2.5pt,mirror},black,line width=0.5pt] (0.20,1.62) -- (1.40,1.62) node[midway,below=2pt,font=\scriptsize,black] {$e_l(b)$};
\draw[decorate,decoration={brace,amplitude=2.5pt,mirror},blue!70!black,line width=0.5pt] (1.80,1.62) -- (4.60,1.62) node[midway,below=2pt,font=\scriptsize,blue!70!black] {$b$};
\draw[decorate,decoration={brace,amplitude=2.5pt,mirror},black,line width=0.5pt] (5.00,1.62) -- (6.20,1.62) node[midway,below=2pt,font=\scriptsize,black] {$e_r(b)$};
\node[font=\scriptsize,anchor=east] at (-1.05,2.58) {$Z_n$};
\draw[gray!30,line width=0.4pt] (-0.15,-1.86) -- (6.55,-1.86);
\node[font=\tiny,anchor=east,gray!60!black] at (-0.18,-1.86) {$n-3$};
\draw[gray!30,line width=0.4pt] (-0.15,-1.44) -- (6.55,-1.44);
\node[font=\tiny,anchor=east,gray!60!black] at (-0.18,-1.44) {$n-2$};
\draw[gray!30,line width=0.4pt] (-0.15,-1.02) -- (6.55,-1.02);
\node[font=\tiny,anchor=east,gray!60!black] at (-0.18,-1.02) {$n-1$};
\draw[gray!30,line width=0.4pt] (-0.15,-0.60) -- (6.55,-0.60);
\node[font=\tiny,anchor=east,gray!60!black] at (-0.18,-0.60) {$n$};
\draw[gray!30,line width=0.4pt] (-0.15,-0.18) -- (6.55,-0.18);
\node[font=\tiny,anchor=east,gray!60!black] at (-0.18,-0.18) {$n+1$};
\fill[gray!25] (0.00,-0.18) -- (0.20,-0.60) -- (0.40,-1.02) -- (0.60,-1.44) -- (0.80,-1.86) -- (1.00,-1.44) -- (1.20,-1.02) -- (1.40,-0.60) -- (1.60,-0.18) -- cycle;
\fill[gray!25] (2.80,-0.18) -- (3.00,-0.60) -- (3.20,-1.02) -- (3.40,-1.44) -- (3.60,-1.02) -- (3.80,-0.60) -- (4.00,-0.18) -- cycle;
\fill[gray!25] (4.80,-0.18) -- (5.00,-0.60) -- (5.20,-1.02) -- (5.40,-1.44) -- (5.60,-1.86) -- (5.80,-1.44) -- (6.00,-1.02) -- (6.20,-0.60) -- (6.40,-0.18) -- cycle;
\draw[line width=0.9pt,line cap=round] (0.00,-0.18) -- (0.20,-0.60);
\draw[line width=0.9pt,line cap=round] (0.20,-0.60) -- (0.40,-1.02);
\draw[line width=0.9pt,line cap=round] (0.40,-1.02) -- (0.60,-1.44);
\draw[line width=0.9pt,line cap=round] (0.60,-1.44) -- (0.80,-1.86);
\draw[line width=0.9pt,line cap=round] (0.80,-1.86) -- (1.00,-1.44);
\draw[line width=0.9pt,line cap=round] (1.00,-1.44) -- (1.20,-1.02);
\draw[line width=0.9pt,line cap=round] (1.20,-1.02) -- (1.40,-0.60);
\draw[line width=0.9pt,line cap=round] (1.40,-0.60) -- (1.60,-0.18);
\draw[line width=1.1pt,red!75!black,line cap=round] (1.60,-0.18) -- (1.80,-0.60);
\draw[line width=1.1pt,red!75!black,line cap=round] (1.80,-0.60) -- (2.00,-1.02);
\draw[line width=1.1pt,red!75!black,line cap=round] (2.00,-1.02) -- (2.20,-0.60);
\draw[line width=1.1pt,red!75!black,line cap=round] (2.20,-0.60) -- (2.40,-0.18);
\draw[line width=1.1pt,red!75!black,line cap=round] (2.40,-0.18) -- (2.60,-0.60);
\draw[line width=1.1pt,red!75!black,line cap=round] (2.60,-0.60) -- (2.80,-0.18);
\draw[line width=0.9pt,line cap=round] (2.80,-0.18) -- (3.00,-0.60);
\draw[line width=0.9pt,line cap=round] (3.00,-0.60) -- (3.20,-1.02);
\draw[line width=0.9pt,line cap=round] (3.20,-1.02) -- (3.40,-1.44);
\draw[line width=0.9pt,line cap=round] (3.40,-1.44) -- (3.60,-1.02);
\draw[line width=0.9pt,line cap=round] (3.60,-1.02) -- (3.80,-0.60);
\draw[line width=0.9pt,line cap=round] (3.80,-0.60) -- (4.00,-0.18);
\draw[line width=1.1pt,green!50!black,line cap=round] (4.00,-0.18) -- (4.20,-0.60);
\draw[line width=1.1pt,green!50!black,line cap=round] (4.20,-0.60) -- (4.40,-1.02);
\draw[line width=1.1pt,green!50!black,line cap=round] (4.40,-1.02) -- (4.60,-0.60);
\draw[line width=1.1pt,green!50!black,line cap=round] (4.60,-0.60) -- (4.80,-0.18);
\draw[line width=0.9pt,line cap=round] (4.80,-0.18) -- (5.00,-0.60);
\draw[line width=0.9pt,line cap=round] (5.00,-0.60) -- (5.20,-1.02);
\draw[line width=0.9pt,line cap=round] (5.20,-1.02) -- (5.40,-1.44);
\draw[line width=0.9pt,line cap=round] (5.40,-1.44) -- (5.60,-1.86);
\draw[line width=0.9pt,line cap=round] (5.60,-1.86) -- (5.80,-1.44);
\draw[line width=0.9pt,line cap=round] (5.80,-1.44) -- (6.00,-1.02);
\draw[line width=0.9pt,line cap=round] (6.00,-1.02) -- (6.20,-0.60);
\draw[line width=0.9pt,line cap=round] (6.20,-0.60) -- (6.40,-0.18);
\fill (0.00,-0.18) circle (0.8pt);
\fill (1.60,-0.18) circle (0.8pt);
\fill (2.40,-0.18) circle (0.8pt);
\fill (2.80,-0.18) circle (0.8pt);
\fill (4.00,-0.18) circle (0.8pt);
\fill (4.80,-0.18) circle (0.8pt);
\fill (6.40,-0.18) circle (0.8pt);
\draw[decorate,decoration={brace,amplitude=2.5pt},black,line width=0.5pt] (0.00,-0.06) -- (1.60,-0.06) node[midway,above=2pt,font=\scriptsize,black] {$e'_l(b)$};
\draw[decorate,decoration={brace,amplitude=2.5pt},red!75!black,line width=0.5pt] (1.60,-0.06) -- (2.80,-0.06) node[midway,above=2pt,font=\scriptsize,red!75!black] {$b_1$};
\draw[decorate,decoration={brace,amplitude=2.5pt},green!50!black,line width=0.5pt] (4.00,-0.06) -- (4.80,-0.06) node[midway,above=2pt,font=\scriptsize,green!50!black] {$b_2$};
\draw[decorate,decoration={brace,amplitude=2.5pt},black,line width=0.5pt] (4.80,-0.06) -- (6.40,-0.06) node[midway,above=2pt,font=\scriptsize,black] {$e'_r(b)$};
\node[font=\tiny,anchor=north,align=center,inner sep=1pt] at (3.40,-1.48) {height $3=M$};
\node[font=\scriptsize,anchor=east] at (-1.05,-1.02) {$Z_{n+1}$};
\node[font=\small,anchor=north] at (3.20,-2.16) {(a) split due to height};
\end{scope}
\begin{scope}[xshift=8.40cm]
\draw[gray!30,line width=0.4pt] (-0.15,1.74) -- (6.95,1.74);
\node[font=\tiny,anchor=east,gray!60!black] at (-0.18,1.74) {$n-3$};
\draw[gray!30,line width=0.4pt] (-0.15,2.16) -- (6.95,2.16);
\node[font=\tiny,anchor=east,gray!60!black] at (-0.18,2.16) {$n-2$};
\draw[gray!30,line width=0.4pt] (-0.15,2.58) -- (6.95,2.58);
\node[font=\tiny,anchor=east,gray!60!black] at (-0.18,2.58) {$n-1$};
\draw[gray!30,line width=0.4pt] (-0.15,3.00) -- (6.95,3.00);
\node[font=\tiny,anchor=east,gray!60!black] at (-0.18,3.00) {$n$};
\draw[gray!30,line width=0.4pt] (-0.15,3.42) -- (6.95,3.42);
\node[font=\tiny,anchor=east,gray!60!black] at (-0.18,3.42) {$n+1$};
\fill[gray!25] (0.20,3.00) -- (0.40,2.58) -- (0.60,2.16) -- (0.80,1.74) -- (1.00,2.16) -- (1.20,2.58) -- (1.40,3.00) -- cycle;
\fill[gray!25] (5.40,3.00) -- (5.60,2.58) -- (5.80,2.16) -- (6.00,1.74) -- (6.20,2.16) -- (6.40,2.58) -- (6.60,3.00) -- cycle;
\draw[gray!35,densely dotted,line width=0.6pt,line cap=round] (0.00,3.42) -- (0.20,3.00);
\draw[line width=0.9pt,line cap=round] (0.20,3.00) -- (0.40,2.58);
\draw[line width=0.9pt,line cap=round] (0.40,2.58) -- (0.60,2.16);
\draw[line width=0.9pt,line cap=round] (0.60,2.16) -- (0.80,1.74);
\draw[line width=0.9pt,line cap=round] (0.80,1.74) -- (1.00,2.16);
\draw[line width=0.9pt,line cap=round] (1.00,2.16) -- (1.20,2.58);
\draw[line width=0.9pt,line cap=round] (1.20,2.58) -- (1.40,3.00);
\draw[gray!35,densely dotted,line width=0.6pt,line cap=round] (1.40,3.00) -- (1.60,3.42);
\draw[gray!35,densely dotted,line width=0.6pt,line cap=round] (1.60,3.42) -- (1.80,3.00);
\draw[line width=1.1pt,blue!70!black,line cap=round] (1.80,3.00) -- (2.00,2.58);
\draw[line width=1.1pt,blue!70!black,line cap=round] (2.00,2.58) -- (2.20,3.00);
\draw[gray!35,densely dotted,line width=0.6pt,line cap=round] (2.20,3.00) -- (2.40,3.42);
\draw[gray!35,densely dotted,line width=0.6pt,line cap=round] (2.40,3.42) -- (2.60,3.00);
\draw[gray!35,densely dotted,line width=0.6pt,line cap=round] (2.60,3.00) -- (2.80,3.42);
\draw[gray!35,densely dotted,line width=0.6pt,line cap=round] (2.80,3.42) -- (3.00,3.00);
\draw[gray!35,densely dotted,line width=0.6pt,line cap=round] (3.00,3.00) -- (3.20,3.42);
\draw[gray!35,densely dotted,line width=0.6pt,line cap=round] (3.20,3.42) -- (3.40,3.00);
\draw[gray!35,densely dotted,line width=0.6pt,line cap=round] (3.40,3.00) -- (3.60,3.42);
\draw[gray!35,densely dotted,line width=0.6pt,line cap=round] (3.60,3.42) -- (3.80,3.00);
\draw[gray!35,densely dotted,line width=0.6pt,line cap=round] (3.80,3.00) -- (4.00,3.42);
\draw[gray!35,densely dotted,line width=0.6pt,line cap=round] (4.00,3.42) -- (4.20,3.00);
\draw[gray!35,densely dotted,line width=0.6pt,line cap=round] (4.20,3.00) -- (4.40,3.42);
\draw[gray!35,densely dotted,line width=0.6pt,line cap=round] (4.40,3.42) -- (4.60,3.00);
\draw[line width=1.1pt,blue!70!black,line cap=round] (4.60,3.00) -- (4.80,2.58);
\draw[line width=1.1pt,blue!70!black,line cap=round] (4.80,2.58) -- (5.00,3.00);
\draw[gray!35,densely dotted,line width=0.6pt,line cap=round] (5.00,3.00) -- (5.20,3.42);
\draw[gray!35,densely dotted,line width=0.6pt,line cap=round] (5.20,3.42) -- (5.40,3.00);
\draw[line width=0.9pt,line cap=round] (5.40,3.00) -- (5.60,2.58);
\draw[line width=0.9pt,line cap=round] (5.60,2.58) -- (5.80,2.16);
\draw[line width=0.9pt,line cap=round] (5.80,2.16) -- (6.00,1.74);
\draw[line width=0.9pt,line cap=round] (6.00,1.74) -- (6.20,2.16);
\draw[line width=0.9pt,line cap=round] (6.20,2.16) -- (6.40,2.58);
\draw[line width=0.9pt,line cap=round] (6.40,2.58) -- (6.60,3.00);
\draw[gray!35,densely dotted,line width=0.6pt,line cap=round] (6.60,3.00) -- (6.80,3.42);
\fill (0.20,3.00) circle (0.8pt);
\fill (1.40,3.00) circle (0.8pt);
\fill (1.80,3.00) circle (0.8pt);
\fill (2.20,3.00) circle (0.8pt);
\fill (2.60,3.00) circle (0.8pt);
\fill (3.00,3.00) circle (0.8pt);
\fill (3.40,3.00) circle (0.8pt);
\fill (3.80,3.00) circle (0.8pt);
\fill (4.20,3.00) circle (0.8pt);
\fill (4.60,3.00) circle (0.8pt);
\fill (5.00,3.00) circle (0.8pt);
\fill (5.40,3.00) circle (0.8pt);
\fill (6.60,3.00) circle (0.8pt);
\draw[decorate,decoration={brace,amplitude=2.5pt,mirror},black,line width=0.5pt] (0.20,1.62) -- (1.40,1.62) node[midway,below=2pt,font=\scriptsize,black] {$e_l(b)$};
\draw[decorate,decoration={brace,amplitude=2.5pt,mirror},blue!70!black,line width=0.5pt] (1.80,1.62) -- (5.00,1.62) node[midway,below=2pt,font=\scriptsize,blue!70!black] {$b$};
\draw[decorate,decoration={brace,amplitude=2.5pt,mirror},black,line width=0.5pt] (5.40,1.62) -- (6.60,1.62) node[midway,below=2pt,font=\scriptsize,black] {$e_r(b)$};
\node[font=\scriptsize,anchor=east] at (-1.05,2.58) {$Z_n$};
\draw[gray!30,line width=0.4pt] (-0.15,-1.86) -- (6.95,-1.86);
\node[font=\tiny,anchor=east,gray!60!black] at (-0.18,-1.86) {$n-3$};
\draw[gray!30,line width=0.4pt] (-0.15,-1.44) -- (6.95,-1.44);
\node[font=\tiny,anchor=east,gray!60!black] at (-0.18,-1.44) {$n-2$};
\draw[gray!30,line width=0.4pt] (-0.15,-1.02) -- (6.95,-1.02);
\node[font=\tiny,anchor=east,gray!60!black] at (-0.18,-1.02) {$n-1$};
\draw[gray!30,line width=0.4pt] (-0.15,-0.60) -- (6.95,-0.60);
\node[font=\tiny,anchor=east,gray!60!black] at (-0.18,-0.60) {$n$};
\draw[gray!30,line width=0.4pt] (-0.15,-0.18) -- (6.95,-0.18);
\node[font=\tiny,anchor=east,gray!60!black] at (-0.18,-0.18) {$n+1$};
\fill[gray!25] (0.00,-0.18) -- (0.20,-0.60) -- (0.40,-1.02) -- (0.60,-1.44) -- (0.80,-1.86) -- (1.00,-1.44) -- (1.20,-1.02) -- (1.40,-0.60) -- (1.60,-0.18) -- cycle;
\fill[gray!25] (2.80,-0.18) -- (3.00,-0.60) -- (3.20,-0.18) -- cycle;
\fill[gray!25] (4.00,-0.18) -- (4.20,-0.60) -- (4.40,-0.18) -- cycle;
\fill[gray!25] (5.20,-0.18) -- (5.40,-0.60) -- (5.60,-1.02) -- (5.80,-1.44) -- (6.00,-1.86) -- (6.20,-1.44) -- (6.40,-1.02) -- (6.60,-0.60) -- (6.80,-0.18) -- cycle;
\draw[line width=0.9pt,line cap=round] (0.00,-0.18) -- (0.20,-0.60);
\draw[line width=0.9pt,line cap=round] (0.20,-0.60) -- (0.40,-1.02);
\draw[line width=0.9pt,line cap=round] (0.40,-1.02) -- (0.60,-1.44);
\draw[line width=0.9pt,line cap=round] (0.60,-1.44) -- (0.80,-1.86);
\draw[line width=0.9pt,line cap=round] (0.80,-1.86) -- (1.00,-1.44);
\draw[line width=0.9pt,line cap=round] (1.00,-1.44) -- (1.20,-1.02);
\draw[line width=0.9pt,line cap=round] (1.20,-1.02) -- (1.40,-0.60);
\draw[line width=0.9pt,line cap=round] (1.40,-0.60) -- (1.60,-0.18);
\draw[line width=1.1pt,red!75!black,line cap=round] (1.60,-0.18) -- (1.80,-0.60);
\draw[line width=1.1pt,red!75!black,line cap=round] (1.80,-0.60) -- (2.00,-1.02);
\draw[line width=1.1pt,red!75!black,line cap=round] (2.00,-1.02) -- (2.20,-0.60);
\draw[line width=1.1pt,red!75!black,line cap=round] (2.20,-0.60) -- (2.40,-0.18);
\draw[line width=1.1pt,red!75!black,line cap=round] (2.40,-0.18) -- (2.60,-0.60);
\draw[line width=1.1pt,red!75!black,line cap=round] (2.60,-0.60) -- (2.80,-0.18);
\draw[line width=0.9pt,line cap=round] (2.80,-0.18) -- (3.00,-0.60);
\draw[line width=0.9pt,line cap=round] (3.00,-0.60) -- (3.20,-0.18);
\draw[line width=1.1pt,green!50!black,line cap=round] (3.20,-0.18) -- (3.40,-0.60);
\draw[line width=1.1pt,green!50!black,line cap=round] (3.40,-0.60) -- (3.60,-0.18);
\draw[line width=1.1pt,green!50!black,line cap=round] (3.60,-0.18) -- (3.80,-0.60);
\draw[line width=1.1pt,green!50!black,line cap=round] (3.80,-0.60) -- (4.00,-0.18);
\draw[line width=0.9pt,line cap=round] (4.00,-0.18) -- (4.20,-0.60);
\draw[line width=0.9pt,line cap=round] (4.20,-0.60) -- (4.40,-0.18);
\draw[line width=1.1pt,violet!80!black,line cap=round] (4.40,-0.18) -- (4.60,-0.60);
\draw[line width=1.1pt,violet!80!black,line cap=round] (4.60,-0.60) -- (4.80,-1.02);
\draw[line width=1.1pt,violet!80!black,line cap=round] (4.80,-1.02) -- (5.00,-0.60);
\draw[line width=1.1pt,violet!80!black,line cap=round] (5.00,-0.60) -- (5.20,-0.18);
\draw[line width=0.9pt,line cap=round] (5.20,-0.18) -- (5.40,-0.60);
\draw[line width=0.9pt,line cap=round] (5.40,-0.60) -- (5.60,-1.02);
\draw[line width=0.9pt,line cap=round] (5.60,-1.02) -- (5.80,-1.44);
\draw[line width=0.9pt,line cap=round] (5.80,-1.44) -- (6.00,-1.86);
\draw[line width=0.9pt,line cap=round] (6.00,-1.86) -- (6.20,-1.44);
\draw[line width=0.9pt,line cap=round] (6.20,-1.44) -- (6.40,-1.02);
\draw[line width=0.9pt,line cap=round] (6.40,-1.02) -- (6.60,-0.60);
\draw[line width=0.9pt,line cap=round] (6.60,-0.60) -- (6.80,-0.18);
\fill (0.00,-0.18) circle (0.8pt);
\fill (1.60,-0.18) circle (0.8pt);
\fill (2.40,-0.18) circle (0.8pt);
\fill (2.80,-0.18) circle (0.8pt);
\fill (3.20,-0.18) circle (0.8pt);
\fill (3.60,-0.18) circle (0.8pt);
\fill (4.00,-0.18) circle (0.8pt);
\fill (4.40,-0.18) circle (0.8pt);
\fill (5.20,-0.18) circle (0.8pt);
\fill (6.80,-0.18) circle (0.8pt);
\draw[decorate,decoration={brace,amplitude=2.5pt},black,line width=0.5pt] (0.00,-0.06) -- (1.60,-0.06) node[midway,above=2pt,font=\scriptsize,black] {$e'_l(b)$};
\draw[decorate,decoration={brace,amplitude=2.5pt},red!75!black,line width=0.5pt] (1.60,-0.06) -- (2.80,-0.06) node[midway,above=2pt,font=\scriptsize,red!75!black] {$b_1$};
\draw[decorate,decoration={brace,amplitude=2.5pt},green!50!black,line width=0.5pt] (3.20,-0.06) -- (4.00,-0.06) node[midway,above=2pt,font=\scriptsize,green!50!black] {$b_2$};
\draw[decorate,decoration={brace,amplitude=2.5pt},violet!80!black,line width=0.5pt] (4.40,-0.06) -- (5.20,-0.06) node[midway,above=2pt,font=\scriptsize,violet!80!black] {$b_3$};
\draw[decorate,decoration={brace,amplitude=2.5pt},black,line width=0.5pt] (5.20,-0.06) -- (6.80,-0.06) node[midway,above=2pt,font=\scriptsize,black] {$e'_r(b)$};
\node[font=\tiny,anchor=north,align=center,inner sep=1pt] at (3.00,-0.64) {3rd};
\node[font=\tiny,anchor=north,align=center,inner sep=1pt] at (4.20,-0.64) {6th};
\node[font=\scriptsize,anchor=east] at (-1.05,-1.02) {$Z_{n+1}$};
\node[font=\small,anchor=north] at (3.40,-2.16) {(b) split due to length};
\end{scope}
\end{tikzpicture}
\caption{How a block $b$ at generation $n$ splits, for $M=L=3$. In each example, the same piece of trajectory is drawn twice: on top as part of $Z_n$, where the dotted parts above $n$ are ignored, and below as part of $Z_{n+1}$. The regions below the boundary excursions are shaded in gray. Top: the block $b$, with its boundary excursions $e_l(b)$ and $e_r(b)$. Bottom: the excursions $e'_l(b)$ and $e'_r(b)$ of $Z_{n+1}$ below $n+1$ containing $e_l(b)$ and $e_r(b)$, and the blocks at generation $n+1$ between them. (a) The block $b$ has type $(1,2,1)$. At generation $n+1$, the excursion containing the excursion of height $2$ of $b$ has height $3=M$, hence becomes a boundary excursion, and $b$ splits into $b_1$ of type $(2,1)$ and $b_2$ of type $(2)$. (b) The block $b$ has type $(1,1)$. At generation $n+1$, there are $7\ge L$ excursions between $e'_l(b)$ and $e'_r(b)$, all of height smaller than $M$, and the third and sixth ones become boundary excursions. The block $b$ splits into $b_1$ of type $(2,1)$, $b_2$ of type $(1,1)$ and $b_3$ of type $(2)$. The block $b_2$ only contains excursions of height $1$ and its right boundary excursion has height $1$, so it is of type $0$, hence an immigrant.}
\label{f:split}
\end{figure}
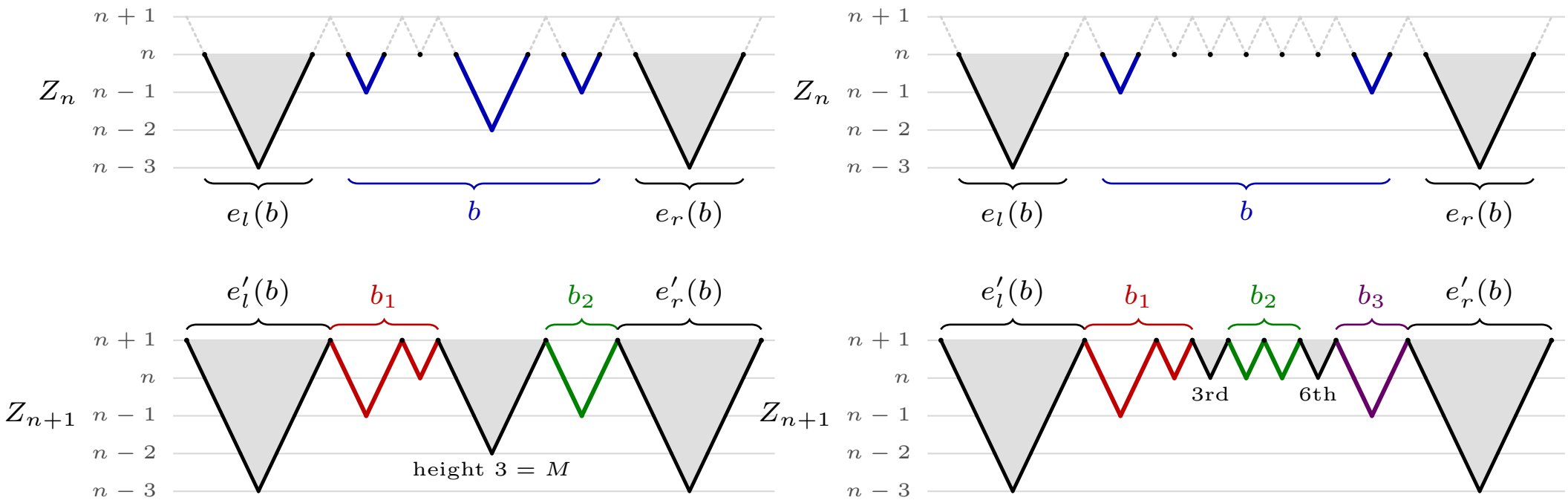

We say that, except the root block, a block is of type $0$ if it neither contains  nor has for right boundary excursion an excursion of height strictly greater than $1$. 
In the description above, blocks at generation $n+1$ which come from the block $b$ and are not of type $0$ are considered as the children of $b$. Blocks of type $0$ are here not considered as child blocks of $b$ but as immigrants (this won't be the case in Section \ref{s:true}, see Section \ref{s:Pz}). We emphasize that the construction of blocks depends on the parameters $M,L$. See Figure \ref{f:split} for an illustration.

\begin{figure}[!htbp]
\centering
\begin{tikzpicture}[scale=0.85]
\draw[gray!35,line width=0.4pt] (-0.20,-0.85) -- (8.48,-0.85);
\node[font=\scriptsize,anchor=east] at (-0.25,-0.85) {$-1$};
\draw[gray!35,line width=0.4pt] (-0.20,0.00) -- (8.48,0.00);
\node[font=\scriptsize,anchor=east] at (-0.25,0.00) {$0$};
\draw[gray!35,line width=0.4pt] (-0.20,0.85) -- (8.48,0.85);
\node[font=\scriptsize,anchor=east] at (-0.25,0.85) {$1$};
\draw[gray!35,line width=0.4pt] (-0.20,1.70) -- (8.48,1.70);
\node[font=\scriptsize,anchor=east] at (-0.25,1.70) {$2$};
\draw[gray!35,line width=0.4pt] (-0.20,2.55) -- (8.48,2.55);
\node[font=\scriptsize,anchor=east] at (-0.25,2.55) {$3$};
\draw[gray!35,line width=0.4pt] (-0.20,3.40) -- (8.48,3.40);
\node[font=\scriptsize,anchor=east] at (-0.25,3.40) {$4$};
\draw[gray!35,line width=0.4pt] (-0.20,4.25) -- (8.48,4.25);
\node[font=\scriptsize,anchor=east] at (-0.25,4.25) {$5$};
\draw[line width=0.7pt,line join=round] (0.00,-0.85) -- (0.18,0.00) -- (0.36,0.85) -- (0.54,1.70) -- (0.72,2.55) -- (0.90,1.70) -- (1.08,0.85) -- (1.26,1.70) -- (1.44,2.55) -- (1.62,3.40) -- (1.80,4.25);
\draw[line width=1.1pt,blue!70!black,line join=round] (1.80,4.25) -- (1.98,3.40) -- (2.16,4.25);
\draw[line width=1.1pt,blue!70!black,line join=round] (2.16,4.25) -- (2.34,3.40) -- (2.52,4.25);
\draw[line width=0.7pt,line join=round] (2.52,4.25) -- (2.70,3.40) -- (2.88,4.25);
\draw[line width=1.1pt,red!75!black,line join=round] (2.88,4.25) -- (3.06,3.40) -- (3.24,4.25);
\draw[line width=1.1pt,red!75!black,line join=round] (3.24,4.25) -- (3.42,3.40) -- (3.60,2.55) -- (3.78,3.40) -- (3.96,4.25);
\draw[line width=0.7pt,line join=round] (3.96,4.25) -- (4.14,3.40) -- (4.32,2.55) -- (4.50,3.40) -- (4.68,2.55) -- (4.86,1.70) -- (5.04,0.85) -- (5.22,0.00) -- (5.40,0.85) -- (5.58,1.70) -- (5.76,2.55) -- (5.94,3.40) -- (6.12,2.55) -- (6.30,3.40) -- (6.48,2.55) -- (6.66,3.40) -- (6.84,4.25);
\draw[line width=0.7pt,line join=round] (6.84,4.25) -- (7.02,3.40) -- (7.20,2.55) -- (7.38,3.40) -- (7.56,2.55) -- (7.74,1.70) -- (7.92,0.85) -- (8.10,0.00) -- (8.28,-0.85);
\fill (1.80,4.25) circle (0.9pt);
\fill (2.16,4.25) circle (0.9pt);
\fill (2.52,4.25) circle (0.9pt);
\fill (2.88,4.25) circle (0.9pt);
\fill (3.24,4.25) circle (0.9pt);
\fill (3.96,4.25) circle (0.9pt);
\fill (6.84,4.25) circle (0.9pt);
\draw[decorate,decoration={brace,amplitude=3pt},blue!70!black,line width=0.5pt] (1.80,4.43) -- (2.52,4.43) node[midway,above=3pt,font=\scriptsize,blue!70!black] {$(1,1)$};
\draw[decorate,decoration={brace,amplitude=3pt},red!75!black,line width=0.5pt] (2.88,4.43) -- (3.96,4.43) node[midway,above=3pt,font=\scriptsize,red!75!black] {$(1,2)$};
\draw[green!50!black,fill=white,line width=0.8pt] (6.84,4.25) circle (1.8pt);
\node[font=\scriptsize,green!50!black,above=4pt] at (6.84,4.43) {$\emptyset$};
\node[font=\scriptsize] at (4.14,-1.30) {$Z_5$};
\node[font=\scriptsize] at (13.30,3.76) {$\mathfrak d$};
\node[font=\scriptsize,anchor=west,gray] at (13.90,0.00) {$0$};
\node[font=\scriptsize,anchor=west,gray] at (13.90,0.85) {$1$};
\node[font=\scriptsize,anchor=west,gray] at (13.90,1.70) {$2$};
\node[font=\scriptsize,anchor=west,gray] at (13.90,2.55) {$3$};
\node[font=\scriptsize,anchor=west,gray] at (13.90,3.40) {$4$};
\node[font=\scriptsize,anchor=west,gray] at (13.90,4.25) {$5$};
\node[font=\scriptsize] at (11.65,-1.30) {block process};
\node[draw=black,text=black,fill=white,rounded corners=2pt,inner sep=1.5pt,minimum height=11pt,minimum width=13pt,font=\scriptsize,line width=0.6pt] (n0) at (11.65,0.00) {$\emptyset$};
\node[draw=black,text=black,fill=white,rounded corners=2pt,inner sep=1.5pt,minimum height=11pt,minimum width=13pt,font=\scriptsize,line width=0.6pt] (n1) at (11.65,0.85) {$(1)$};
\node[draw=black,text=black,fill=white,rounded corners=2pt,inner sep=1.5pt,minimum height=11pt,minimum width=13pt,font=\scriptsize,line width=0.6pt] (n2) at (11.65,1.70) {$(1,2)$};
\node[draw=black,text=black,fill=white,rounded corners=2pt,inner sep=1.5pt,minimum height=11pt,minimum width=13pt,font=\scriptsize,line width=0.6pt] (n3) at (10.55,2.55) {$(2)$};
\node[draw=black,text=black,fill=white,rounded corners=2pt,inner sep=1.5pt,minimum height=11pt,minimum width=13pt,font=\scriptsize,line width=0.6pt] (n4) at (12.75,2.55) {$\emptyset$};
\node[draw=black,text=black,fill=white,rounded corners=2pt,inner sep=1.5pt,minimum height=11pt,minimum width=13pt,font=\scriptsize,line width=0.6pt] (n5) at (10.55,3.40) {$(1,1)$};
\node[draw=black,text=black,fill=gray!20,rounded corners=2pt,inner sep=1.5pt,minimum height=11pt,minimum width=13pt,font=\scriptsize,line width=0.6pt] (n6) at (12.20,3.40) {$(1,1)$};
\node[draw=black,text=black,fill=white,rounded corners=2pt,inner sep=1.5pt,minimum height=11pt,minimum width=13pt,font=\scriptsize,line width=0.6pt] (n7) at (13.30,3.40) {$\emptyset$};
\node[draw=blue!70!black,text=blue!70!black,fill=gray!20,rounded corners=2pt,inner sep=1.5pt,minimum height=11pt,minimum width=13pt,font=\scriptsize,line width=0.6pt] (n8) at (10.00,4.25) {$(1,1)$};
\node[draw=red!75!black,text=red!75!black,fill=white,rounded corners=2pt,inner sep=1.5pt,minimum height=11pt,minimum width=13pt,font=\scriptsize,line width=0.6pt] (n9) at (11.10,4.25) {$(1,2)$};
\node[draw=green!50!black,text=green!50!black,fill=white,rounded corners=2pt,inner sep=1.5pt,minimum height=11pt,minimum width=13pt,font=\scriptsize,line width=0.6pt] (n10) at (12.20,4.25) {$\emptyset$};
\draw[line width=0.6pt] (n0) -- (n1);
\draw[line width=0.6pt] (n1) -- (n2);
\draw[line width=0.6pt] (n2) -- (n3);
\draw[line width=0.6pt] (n2) -- (n4);
\draw[line width=0.6pt] (n3) -- (n5);
\draw[gray!70!black,densely dashed,->,>=stealth] (n4) -- (n6);
\draw[line width=0.6pt] (n4) -- (n7);
\draw[gray!70!black,densely dashed,->,>=stealth] (n5) -- (n8);
\draw[line width=0.6pt] (n5) -- (n9);
\draw[line width=0.6pt] (n6) -- (n10);
\end{tikzpicture}
\caption{A walk $Z_5$ and its block process, for $M=L=3$. Left: the walk $Z_5$, with level $5$ at the top. The colored excursions below $5$ form the three blocks at generation $5$, of types $(1,1)$, $(1,2)$ and $\emptyset$; the black pieces are the boundary excursions, including the first and last pieces. The black excursion of height $1$ is a boundary excursion because the excursions between the boundary excursions of the parent block, of heights $1,1,1,1,2$, form a sequence of length $5\ge L$; the excursion of height $5$ contains the right boundary excursion of the parent block. Right: the block process, generation $n$ being drawn at the height of level $n$, and each block being labeled by its type. It starts from the empty root block. The gray blocks are of type $0$, hence are immigrants; a dashed arrow points from the block between whose boundary excursions an immigrant appears. The block marked $\mathfrak d$ has no progeny.}
\label{f:block process}
\end{figure}
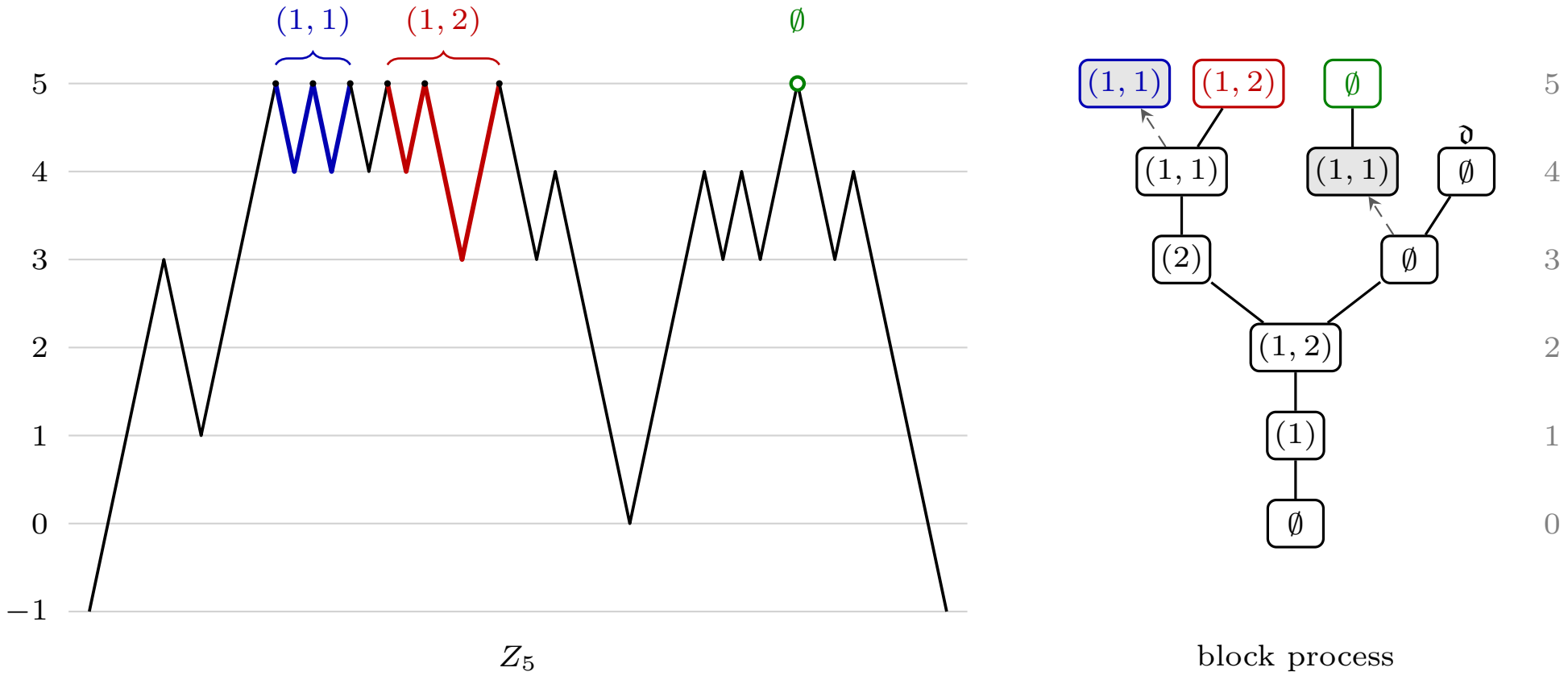

 Our construction leads to a tree $T=T(Z)$. Each block $b$ is identified with a vertex $b\in T$, which gives birth to a progeny $\sigma_b$. We write $\sigma_b=\mathfrak d$ if $b$ does not give any progeny. The type of a block is denoted by $i$, $0\le i\le i_0$. The number of children of type $i\in\{1,2,\ldots,i_0\}$ of $b$ is denoted by $m_i(\sigma_b)$, while the total number is $m(\sigma_b):=\sum_{i=1}^{i_0} m_i(\sigma_b)$. We stress that blocks of type $0$ are here considered as immigrants.  We observe that  $m(\sigma_b)\le L$ since  any child block of  $b$ contains either as one of its elements or as a right boundary excursion  an excursion of height strictly greater than $1$, and each such excursion  corresponds to at least one excursion in $b\cup\{e_r(b)\}$. Consequently, $\sigma_b$ belongs to a finite set $\Sigma\cup\{\mathfrak{d}\}$. We let $\mathcal N_n(T)$ be the number of blocks at time $n$, which is also the number of vertices at generation $n$ of $T$. See Figure \ref{f:block process} for an example.

We want to encode the reproduction  of the block process at a generation by a vector which counts the number of blocks of type $i$ which generate offspring $\sigma$, and the number of blocks of type $0$.
To this end, we introduce   the set $\mathbb V$ of vectors  of the form $\Big((x(i))_{0\le i\le i_0},x(*,0)\Big)$ where for $0\le i\le i_0$, $x(i)=(x(i,\sigma))_{\sigma\in \Sigma\cup\{\mathfrak d\}}$  and $x(i,\sigma)$ as well as  $x(*,0)$ are non-negative real numbers. We say that $x$ is {\it leafless} if $x(i,\mathfrak d)=0$ for all $0\le i\le i_0$, which will encode the fact that all blocks have progeny. For $x\in \mathbb V$ and $1\le j\le i_0$, we set
    \begin{equation}\label{not:V}
        x(*,j):=\sum_{i=0}^{i_0} \sum_{\sigma\in \Sigma} x(i,\sigma)m_j(\sigma).
    \end{equation}

Write $\mathbf{x}$ for a sequence $(x_1,x_2,\ldots)\in \mathbb V^{\mathbb N}$. Let $\mathbf{X}=\mathbf{X}(Z)$ be the sequence $\mathbf{x}$ such that, when looking at the tree $T$, for $n\ge 1$, $x_n(i,\sigma)$ represents the total number of times a parent of type $i$ at generation $n-1$ gives progeny $\sigma$, while $x_n(*,0)$ is the number of immigrants, i.e. individuals of type $0$,  appearing at generation $n$.  Notice that $x_n(*,j)$ in the notation \eqref{not:V} is the number of individuals of type $j$ at generation $n$  and for all $0\le i\le i_0$,
\begin{equation}\label{equality x(*,i) sum}
x_{n-1}(*,i)= \sum_{\sigma\in \Sigma\cup\{\mathfrak d\}} x_{n}(i,\sigma)
\end{equation}
with the convention that $x_0(*,i):=1$ if $i$ is the empty block and $0$ otherwise. Then $\sum_{i=0}^{i_0} x_n(*,i)$ is the number of blocks at time $n$, i.e. $\mathcal N_n(T)$. We let ${\mathbf X}_n$ be $(x_1,\ldots,x_n)$ and note that it is a functional of $Z_n$. By a slight abuse of notation, we write it $\mathbf{X}(Z_n)$.

\bigskip

For a block of type $i$ at generation $n$, let $\mathcal C(i)$ represent the number of excursions from $n$ of the trajectory associated with the block. 
For $x\in \mathbb V$, we  let
\begin{equation}\label{def:crossing}
\mathcal C(x):= \sum_{i=0}^{i_0} (\mathcal C(i)+1)x(*,i)
\end{equation}
where  we added $1$ to take into account the right boundary excursions. Observe that the total number of crossings (i.e steps) $\mathcal C_n(T)$ from $n$ to $n-1$ in $Z_n$ satisfies
\begin{equation}\label{eq:Cn}
\mathcal C_n(T)=\sum_{|b|=n} (\mathcal C(i(b))+1) = \mathcal C(x_n)
\end{equation}
in the notation above, where the sum runs over all blocks $b$ at time $n$ and $i(b)$ is the type of $b$.

\subsection{Blue and red blocks}
\label{s: red and blue}

The evolution of the heights of the boundary excursions can be described as follows. At each step, if consecutive blocks disappear, all their boundary excursions merge into a single boundary excursion with height given by the maximum of their heights plus $1$. Boundary excursions that do not merge with another one increase their heights by $1$.  Newly created boundary excursions are born with heights at most $M$. The block process terminates when the leftmost and rightmost boundary excursions merge. Let $N_Z(n,k)$, $k<n$, be the number of  excursions of $Z_n$ away from $n$ which hit level $k$, and 
let $N_Z(k):=\lim_{n\to\infty} N_Z(n,k)$ stand for the number of excursions coming from infinity which hit $k$. We have $N_Z(k)\le N_Z(k+M,k)$. A key observation is that, if we suppose that $T$ does not have any leaf, it is in fact an equality.
\begin{lemma}\label{l:explanation no leaf}
    If $T$ does not have any leaf, then $N_Z(k)=N_Z(k+M,k)$.
\end{lemma}
\begin{proof}
It is enough to prove that $N_Z(k)\ge N_Z(k+M,k)$. Consider two excursions of $Z_{k+M}$ of height no less than $M$. They are necessarily boundary excursions. If they merge at a later time $n>k+M$, it would mean that blocks between them disappear, hence $T$ would have a leaf. Our assumption prevents this from happening. It implies the statement.
\end{proof}
We color blue a block such that its right boundary excursion is of height no less than $M$  and color it red otherwise. The rightmost block is colored red by convention. For example, in Figure \ref{f:split} (b), the block $b_3$ is blue, while the blocks $b_1$ and $b_2$ are red. Recall that $\mathcal N_n(T)$ is the number of blocks at time $n$. We let $\mathcal N^{\text{blue}}_n(T)$ be the number of blue blocks, which by definition is also the number of excursions of height no less than $M$, i.e. $N_Z(n,n-M)$, and let $\mathcal N^{\text{red}}_n(T)$ be the number of red blocks. Notice that $\mathcal N^{\text{blue}}_n(T) \le  \mathcal C_{n-M+1}(T)$ with the convention that $\mathcal C_k(T)=0$ if $k\le -1$. The next lemma shows that the number of red blocks can be made small by choosing $L$ large.
\begin{lemma} \label{l:bound_tree}
We have 
    \[
    \mathcal N^{\text{red}}_n \le 1+\frac{1}{L}\sum_{j=0}^{M-2} \mathcal C_{n-j}.
    \]
\end{lemma}
\begin{proof} The rightmost block is red by convention. The other red blocks are associated to a right boundary excursion $e$ of height smaller than $M$.  The excursion $e$ became a boundary excursion at generation  $n-j$ with $j\le M-2$, when a block was split because it was too long. The number of boundary excursions at time $n-j$ associated to blocks of length $L-1$ is smaller than $\mathcal C_{n-j}/L$. 
\end{proof}

\subsection{Heuristics of the proof of Theorem \ref{t:strong} and representation of the constant $c^*$}
\label{s:c*}

Let $r>1$. We introduce a  probability measure $\mathbb P^{\text{H}}$, the superscript H standing for homogeneous, as follows. Consider a family $Z$  such that for any $n\ge 0$, $Z_n$ is a Markov chain on $\{-1,0,1,\ldots,n\}$ with transition probability
\[
  1-\mathbb P^{\text{H}}(Z_n(i+1)=k-1| Z_n(i)=k)=
    \mathbb P^{\text{H}}(Z_n(i+1)=k+1| Z_n(i)=k)=
    \left\{
    \begin{array}{ll} \frac{1}{1+r},& k\in \{0,\ldots, n-1\}\\
    0,& k=n,
    \\
    1, & k=-1,
    \end{array}
    \right.
\]
and in addition the family $\{Z_n\}$ is consistent in the sense that the trace of $Z_n$ on $\{-1,0,\ldots,\ell\}$, $\ell\leq n$, equals $Z_\ell$. The existence of $Z$ is guaranteed by the Kolmogorov extension theorem. In the setting (BM), we can think of $Z_n$ as approximating the random walk induced by  a planar Brownian motion on the radii of near-concentric circles of radius $e^{-r^k}$, $k\le n$.  In the setting (T), $Z_n$ approximates the trace of the random walk $\mathbf{S}^n$ along a ray at generations $\lfloor r^k\rfloor$. A point/ray in $\underline{\text{Thick}}_\alpha^*$  roughly translates into $N_Z(k)\ge \alpha r^k$ for the associated block process. 

\bigskip

We observe that $T(Z)$ has the law of a multi-type Galton--Watson tree with immigration. Each block $b$ at time $n$ gives independently birth to its progeny $\sigma_b$. In the notation of Section \ref{s:construction}, between each pair of successive child blocks of $b$,  and between the first child block of $b$ and $e'_l(b)$, there is a geometric number of type $0$ blocks with parameter $p_{\mathbf{G}}:=(1+r)^{-L}$, i.e. $\mathbb P(\mathbf G\ge j)=(1+r)^{-Lj}$, $j\ge 0$. Conditionally on $\sigma_b$, the number of blocks of type $0$ generated by $b$ is then distributed as $\sum_{i=1}^{m(\sigma_b)} \mathbf G_i$ where $\mathbf G_i$ are i.i.d.  copies of $\mathbf G$. The total number of immigrants at time $n+1$ is  distributed as $\sum_{i=1}^{Q_n} \mathbf G_i$ where 
\begin{equation}\label{def:Q}
    Q_n:=\sum_{|b|=n} m(\sigma_b)
\end{equation}
is the sum of $m(\sigma_b)$ over all blocks $b$ at generation $n$, i.e. it is the total number of offspring
at that generation.

\bigskip

\paragraph{Heuristics of the upper bound in Theorem \ref{t:strong}}

We consider a point/ray in $\underline{\text{Thick}}_\alpha^*$. It is (roughly) associated with a block process such that $N_Z(k)\ge \alpha r^k$ for $k$ large enough. Let $\widehat{T}$ be the block process with offspring distribution of type $i$ the one of $T$ conditioned on having at least one child. We denote by $\widehat{Z}$ the process $Z$ under this conditioning, i.e. $\widehat{T}=T(\widehat{Z})$ in the notation of Section \ref{s:construction}. Since $\widehat{T}$ is stochastically bigger than $T$, $N_{\widehat{Z}}(k)$ is stochastically greater than $N_Z(k)$, see Section \ref{s:That}. We couple $T$ and $\widehat{T}$ so that $T\subset \widehat{T}$. Hence $N_{Z}(k)\ge \alpha r^{k}$ implies $N_{\widehat{Z}}(k)\ge \alpha r^{k}$. We show in Lemma \ref{l:conditioned_no_leaf} that we can assume that the number of crossings $\mathcal C_n(\widehat T)$ is smaller than $Ar^n$ for some big constant $A$, when $M$ and $L$ are themselves chosen big enough. Recall that $N_{\widehat{Z}}(k)=N_{\widehat{Z}}(k+M,k)$ by Lemma \ref{l:explanation no leaf}, hence $N_{\widehat{Z}}(k+M,k) \ge \alpha r^k$, i.e. $N_{\widehat{Z}}(n,n-M) \ge \alpha r^{n-M}$. In other words, the number of excursions of height no less than $M$ at generation $n$ must be bigger than $\alpha r^{n-M}$. In the terminology of
 Section \ref{s: red and blue}, it is also the number of blue blocks at generation $n$, i.e.  $N_{\widehat{Z}}(n,n-M)=\mathcal N^{\textrm{blue}}_n(\widehat T)=\mathcal N_n(\widehat T)-\mathcal N^{\textrm{red}}_n(\widehat T)$.  Choosing $L$ big enough, Lemma \ref{l:bound_tree} entails that we roughly want $\mathcal N_n(\widehat T)\ge \alpha r^{n-M}$. To sum up, around points of the plane in the setting (BM), or along rays in the setting (T), we construct some leafless block processes  and we are interested in those which verify $\mathcal N_n(\widehat T)\ge \alpha r^{n-M}$. We then find an upper bound for the Hausdorff dimension of this set. It turns out that the standard first moment argument, which computes the expected cardinality of a cover with balls of equal size, does not yield a tight upper bound. Instead one needs to use a cover where sizes are appropriately chosen.  To do this, we consider all possible values that $\mathbf{\widehat{X}}:=\mathbf{X}(\widehat Z)$ can take, in the notation of Section \ref{s:construction}. Write $\mathbf{\widehat{X}}=(\widehat {X}_1, \widehat {X}_2,\ldots)$. Note that $\mathcal N_n(\widehat T)=\sum_{i=0}^{i_0}\widehat {X}_n(*,i)$ and $\mathcal C_n(\widehat{T}) = \mathcal C(\widehat{X}_n)$ by \eqref{eq:Cn}.  A possible value of $\mathbf{\widehat{X}}$
is called a {\it profile}. We will restrict to {\it good profiles} $\mathbf{x}=(x_1,x_2,\ldots)$, i.e. profiles which satisfy $\sum_{i=0}^{i_0} x_n(*,i)\ge \alpha r^{n-M}$, $\mathcal C(x_n)\le Ar^n$ and $x_n$ is {\it leafless} in the terminology of Section \ref{s:construction}. We then define 
\[
d(\alpha):= \inf_{\mathbf{x}} J(\mathbf{x})
\]
where the infimum runs over all {\it good} profiles $\mathbf{x}$  and
\[
    J(\mathbf{x}):= \limsup_{n\to\infty} J_n(\mathbf{x}_n),\qquad J_n(\mathbf{x}_n):=\frac{-1}{r^n} \ln \mathbb P^{\text{H}}({\mathbf{\widehat{X}}}_n=\mathbf{x}_n).
\]
We refer to Section \ref{s:d alpha} for all proper definitions. In other words, we cover each possible profile with a ball of size giving a near-maximal cost, thereby decreasing the first moment upper bound. Then we show that the Hausdorff dimension of $\underline{\text{Thick}}_\alpha^*$ is no larger than $(\gamma -d(\alpha))_+$, see Proposition \ref{p:hausdorff}. Note the order of our parameters: we will first fix $r$ close to $1$, then choose $A$, then $M$, then $L$ big enough. We sketch below why $d(\alpha)$ converges  to $c^*\alpha$ for some constant $c^*$ when taking the limit in the parameters $r,A,M,L$ (Lemma \ref{l:c*}).

\paragraph{Variational problem}

The block process $\widehat{T}$ is under $\mathbb P^{\text{H}}$ a multi-type branching process. We can therefore  compute $\mathbb P^{\text{H}}({\mathbf{\widehat{X}}}_n=\mathbf{x}_n)$.

For $0\le i\le  i_0$, we let $H_i$ be the relative entropy with respect to the law $(p(i,\sigma))_{\sigma\in \Sigma}$ of the progeny $\sigma_b$ conditioned on $\sigma_b\neq \mathfrak d$ when $b$ has type $i$, i.e.
\begin{equation}\label{def:Hi}
H_i(\mu)= \sum_{\sigma\in\Sigma}  \mu(\sigma) \log \frac{\mu(\sigma)}{p(i,\sigma)}.
\end{equation}
 We also let $H_{\mathbf G}$ be the rate function associated to the geometric r.v. $\mathbf{G}$, i.e.
 \begin{equation}\label{def:HG}
     H_{\mathbf G}(a)= a\log a -(1+a)\log (1+a)-a\log p_{\mathbf{G}} -\log(1-p_{\mathbf{G}}),\, a\ge 0. 
 \end{equation} 
  Recall the notation $\mathbb V$ in Section \ref{s:construction}. For $z,z'\in \mathbb V$, we define
 \begin{equation}\label{def:H}
H(z'\mid z):= \sum_{i=0}^{i_0} z(*,i)H_i\Big(\frac{z'(i,\cdot)}{z(*,i)}\Big) +q(*)H_{\mathbf G}\Big(\frac{z'(*,0)}{q(*)}\Big)
\end{equation}
with the notation 
\begin{equation}\label{def:q*}
    q(*):=\sum_{i=0}^{i_0}\sum_{\sigma\in \Sigma} z'(i,\sigma)m(\sigma).
\end{equation}
In \eqref{def:H}, we set $H(z'|z)=\infty$  unless $z,z'$ are leafless and $\sum_{\sigma\in\Sigma}z'(i,\sigma)=z(*,i)$ for each $i$.  If $z(*,i)=0$, the corresponding term in the sum is
defined to be zero.  If $q(*)=0$, we use
the continuous extension, namely $q(*)H_{\mathbf G}(\frac{z'(*,0)}{q(*)}) |_{q(*)=0}:=z'(*,0)\log\frac1{p_{\mathbf G}}$. Recall that a good profile satisfies  $\sum_{i=0}^{i_0} x_k(*,i)\ge \alpha r^{k-M}$, where $x_k(*,i)$ is the number of blocks of type $i$ at generation $k$. Suppose for simplicity that $\sum_{i=0}^{i_0} x_k(*,i)$ is of order $\alpha r^{k-M}$ and that $\frac{x_{k}}{\sum_{i=0}^{i_0} x_k(*,i)}$ converges as $k\to\infty$ to some $z\in \mathbb V$. In particular, $z(*,\cdot)=\lim_{k\to\infty}\frac{x_{k}(*,\cdot)}{\sum_{i=0}^{i_0} x_k(*,i)}$ is the asymptotic empirical measure of the types. Then  one can show that 
\begin{equation}\label{heuristic J}
\mathbb P^{\text{H}}({\mathbf{\widehat{X}}}_n=\mathbf{x}_n)\approx e^{-\alpha I(z) r^{n}}
\end{equation}
where 
 \begin{equation}\label{def:I}
       I(z):=H(rz\mid z)\sum_{k=1}^\infty r^{-M-k}=\frac{1}{r-1}\frac{H(rz\mid z)}{r^{M}}.
 \end{equation}
This formula can be understood as a change of measure, see Section \ref{s:Pz}. Counting type-$i$ blocks according to their
progeny gives $x_k(*,i)=\sum_{\sigma\in\Sigma}x_{k+1}(i,\sigma)$ as in \eqref{equality x(*,i) sum}. Under our assumptions that $\sum_{i=0}^{i_0} x_k(*,i)\approx \alpha r^{k-M}$ and that $\frac{x_{k}}{\sum_{i=0}^{i_0} x_k(*,i)}$ converges to $z$, it implies that $z(*,i)=r\sum_{\sigma\in\Sigma}z(i,\sigma)$. Together with the assumption that $x_n$ is leafless, $z$ necessarily satisfies the following.

\begin{definition}\label{definition:compatible}
    We call a vector $z\in \mathbb V$ compatible if  it is leafless, $\sum_{i=0}^{i_0}z(*,i)=1$ and for any $0\le i\le i_0$
    \begin{equation}\label{def:compatibility}
         z(*,i)=r \sum_{\sigma\in \Sigma}z(i,\sigma).
    \end{equation}
    We let $\mathbb V^*$ be the set of compatible vectors.
\end{definition}
Recall that $\mathcal C(x_n)\le Ar^n$, hence, by linearity of \eqref{def:crossing}, $\mathcal C(\frac{x_n}{\alpha r^{n-M}})\le \frac{Ar^M}{\alpha}$ and,
passing to the limit, $ \mathcal C(z)\le \frac{A}{\alpha}r^M$. Equation \eqref{heuristic J} also implies that $J(\mathbf{x})=\alpha I(z)$  by definition of $J(\mathbf{x})$. It is therefore natural to expect that $d(\alpha)$ is equal to $\alpha \inf_{z\in \mathbb V^*, \mathcal C(z)\le \frac{A}{\alpha}r^M}  I(z)$. We will actually use only a lower bound on $d(\alpha)$, see Lemma \ref{l:construction z}.

\paragraph{Lower bound in Theorem \ref{t:strong}}

We explain the idea behind the proof of the lower bound on the Hausdorff dimension.  Starting from some compatible vector $z$ such that $\alpha I(z)\le d(\alpha)$, one can construct a corresponding good profile $\mathbf{x}$, see Section \ref{s:profile}, such that $\mathbb P^{\text{H}}({\mathbf{\widehat{X}}}_n=\mathbf{x}_n)$ is roughly $e^{-\alpha I(z) r^n}$. We would like to show that  the same holds for the original tree $T$ instead of $\widehat{T}$, i.e. for the probability $\mathbb P^{\text{H}}({\mathbf{X}}_n=\mathbf{x}_n)$ where we wrote $\mathbf{X}=\mathbf{X}(Z)$. The argument goes as follows. A block $b$ at time $n$ has a child if the walk $Z_{n+1}$ makes a step up to level $n+1$ before completing the block $b$, which happens with probability at least $(1+r)^{-1}$. Since there are roughly $\alpha r^{n-M}$ blocks at time $n$, the probability for all blocks to have a child is at least $(1+r)^{-\alpha r^{n-M}}$ at each generation, hence at least $(1+r)^{-\alpha r^{n-M}/(r-1)}$ for all generations up to $n$. In view of \eqref{heuristic J},  taking $M$  large enough given $r$, the cost of passing from $Z$ to $\widehat{Z}$ is negligible. Hence with probability also roughly $e^{-\alpha I(z) r^n}$, the block process $T$ does not have any leaf and satisfies $\mathbf{X}_n=\mathbf{x}_n$. Since $\mathbf{x}$ is a good profile, we have, roughly, $N_Z(k)\ge \alpha r^k$ by the same argument as for $\widehat{Z}$.  The rest of the proof is a standard truncated second moment argument, together with Frostman's lemma, see Section \ref{s:frostman}. It shows that the Hausdorff dimension is greater than $\gamma-\alpha I(z)$.

\bigskip

The above discussion gives the heuristics for the following theorem.

 \begin{theorem}\label{t:c*}
     Theorem \ref{t:strong} holds with the constant $c^*$ being the limit  as $L$, $M$, $A$ go to infinity in that order then $r\downarrow 1$ of $\inf_{z\in \mathbb V^*\colon \mathcal C(z)\le Ar^M} I(z)$.
 \end{theorem}

The statement of the theorem is a short way to say the following. For $r>1$ and $A,M,L$, let
\[
\iota(r,A,M,L):=\inf_{z\in \mathbb V^*\colon \mathcal C(z)\le Ar^M} I(z).
\]
Then Theorem \ref{t:strong} holds with the constant
\[
c^*=\lim_{r\downarrow 1}\ \limsup_{A\to\infty}\ \limsup_{M\to\infty}\ \limsup_{L\to\infty}\ \iota(r,A,M,L)=\lim_{r\downarrow 1}\ \liminf_{A\to\infty}\ \liminf_{M\to\infty}\ \liminf_{L\to\infty}\ \iota(r,A,M,L).
\]

\subsection{Heuristics for Theorems \ref{t:main} and \ref{t:main2}}
\label{s:Pz}

\paragraph{A tilted branching process}

Let $z$ be a compatible vector in the sense of Definition \ref{definition:compatible}.  Let $\mathbb P^z$ be the distribution under which blocks of type $i$ independently produce progeny $\sigma\in \Sigma$ with probability $\pi_i(\sigma):=\frac{r z(i,\sigma)}{z(*,i)}$, while the geometric random variables $\mathbf{G}_i$ have now parameter $p_z$ where
\begin{equation}\label{def:pz}
    p_z:=\frac{rz(*,0)}{rz(*,0)+q(*)}, \qquad 
    q(*)=r \sum_{i=0}^{i_0} \sum_{\sigma\in \Sigma} z(i,\sigma)m(\sigma).
\end{equation}
Note that $\mathbb E^z[\mathbf{G}]=\frac{rz(*,0)}{q(*)}$. In the following discussion, and contrary to Section \ref{s:construction}, we do not see type $0$ blocks under $\mathbb P^z$ as immigrants, but as having for parents the blocks from which they were created. In particular, the mean number $m_0(\sigma)$ of type $0$ children associated to the progeny $\sigma$ is $m_0(\sigma)=m(\sigma)\mathbb E^z[\mathbf{G}]$. The following lemma shows that we can suppose, at the cost of possibly slightly increasing $I$, that the block process under $\mathbb P^z$ is positive regular i.e. its mean matrix $\Pi=(\sum_{\sigma} \pi_i(\sigma)m_j(\sigma))_{0\le i,j\le i_0}$ satisfies $\Pi^{k}(i,j)>0,0\le i,j\le i_0$ for a certain $k\in \mathbb N$ (equivalently irreducible and aperiodic) and for all $0\le i \le i_0$, $z(*,i)$ is positive.
\begin{lemma}\label{l:positive}
Every compatible vector $z$ with $I(z)<\infty$ can be approximated by compatible vectors $z_\varepsilon$ such that:
$z_\varepsilon(*,i)>0$ for every type $i$, the block process under
$\mathbb P^{z_\varepsilon}$ is positive regular, $  \mathcal C(z_\varepsilon)\to  \mathcal C(z)$, and
\begin{align}
    \limsup_{\varepsilon\downarrow0} I(z_\varepsilon)\le I(z).
\end{align}
\end{lemma}

\begin{proof}
For each type $i$, define
\begin{align*}
\widetilde \pi_i(\sigma):=\frac{p(i,\sigma)\mathbf 1_{\{m(\sigma)=1\}}}{\sum_{\sigma:\,m(\sigma)=1}p(i,\sigma)}.
\end{align*}
Here the denominator is positive: each type can produce a single empty block (with no excursion between the boundaries) by
making exactly one visit to the new level.

Consider the process with progeny law $\widetilde \pi_i$
and an independent geometric number of type-$0$ children with mean $r-1$.
Let $\widetilde \Pi$ be its mean matrix, counting type-$0$ blocks as children. Block of each type has positive probability to have only one empty block as its child. Starting from the empty type, any non-type-$0$ type with heights
$(h_1,\ldots,h_q)$ can be reached in $M-1$ generations by
creating the $a$-th excursion at step $M-h_a$ and keeping these excursions
separate. Throughout this construction,
the length remains below $L$ and the heights below $M$, so each
transition has $m(\sigma)=1$ and positive probability. This shows that $\widetilde \Pi$ is positive regular since $\widetilde \Pi^{M}(i,j)>0, 0\le i,j\le i_0$.

Every row of $\widetilde \Pi$ sums to $r$. Let $v$ be the row vector with positive components which satisfies
$v\widetilde \Pi=rv$ and $\sum_i v_i=1$, and define
\begin{align*}
    \widetilde z(i,\sigma):=\frac{v_i}{r}\widetilde \pi_i(\sigma),
    \qquad
    \widetilde z(i,\mathfrak d):=0,
    \qquad
    \widetilde z(*,0):=v_0.
\end{align*}
For $j\ge1$, we have
$\widetilde z(*,j)=r^{-1}(v\widetilde \Pi)_j=v_j$,
so $\widetilde z$ is compatible.
Moreover, $\widetilde q(*)=1$ in the notation \eqref{def:pz} and $rv_0=(v\widetilde \Pi)_0=r-1$. Thus, by definition of $I(\widetilde{z})$,
\begin{align}
    (r-1)r^M I(\widetilde z)
    =\sum_i v_i\log\Big(\frac{1}{\sum_{\sigma:\,m(\sigma)=1}p(i,\sigma)}\Big)+H_{\mathbf G}(r-1)<\infty.
\end{align}

Set $z_\varepsilon=(1-\varepsilon)z+\varepsilon\widetilde z$
for $\varepsilon\in(0,1)$.
Then $z_\varepsilon$ is compatible,
$z_\varepsilon(*,i)\ge\varepsilon v_i>0$. We then consider the block process under $\mathbb P^{z_{\varepsilon}}$. Its mean matrix $\widetilde \Pi_\varepsilon$ satisfies
$(\widetilde \Pi_\varepsilon)_{ij}>0$ whenever $\widetilde \Pi_{ij}>0$, so
$\widetilde \Pi^M(i,j)>0$ implies that the entries  of $\widetilde \Pi_\varepsilon^M$ are all positive, and hence
$\widetilde \Pi_\varepsilon$ is positive regular.
Finally, the convexity of $I$, see Lemma \ref{l:rate function}, gives
\begin{align*}
    I(z_\varepsilon)
    \le (1-\varepsilon)I(z)+\varepsilon I(\widetilde z),
\end{align*}
which proves the claim.
\end{proof}

The block process under $\mathbb P^z$ then behaves as a time-homogeneous multi-type branching process.  
 We observe that $(z(*,i))_{0\le i\le i_0}$ is a left eigenvector for the mean matrix $\Pi$ with eigenvalue $r>1$.  By \cite[Chapter V.6, Theorem 1]{Athreya-Ney}, $\mathbb P^z$-a.s.
\[
\lim_{n\to\infty} r^{-n} \mathcal N_n(T) = \mathcal W
\]
for some positive random variable $\mathcal W$, where we recall that $\mathcal N_n(T)$ denotes the number of blocks at time $n$, and the empirical measure of the types converges a.s. to $z(*,\cdot)$. In particular, by \eqref{eq:Cn}, $\mathbb P^z$-a.s.,  
\begin{equation}\label{asymp Cn}
\mathcal C_n(T) \sim \mathcal W r^n \mathcal C(z).
\end{equation}
We deduce that the $\mathbb P^z$-probability  for $\mathcal N_n$ to be of order $\alpha r^{n-M}$ is roughly $\mathbb P^z(\mathcal W \approx \alpha r^{-M})$, which  does not depend on $n$. Recall the tree $\widehat{T}$ of the last section, in which a block of type $i$ gives progeny $\sigma \in \Sigma$ according to $p(i,\sigma)$.  The Radon--Nikodym derivative between the distribution of the block process under ${\mathbb P}_z$ and that of $\widehat{T}$ under $\mathbb{P}^{\text{H}}$ up to generation $n$, on the event  $\{\widehat{\mathbf{X}}_{n} =\mathbf{x}_{n}\}$, is
\begin{equation}\label{eq:radon 3}
 \prod_{k=1}^{n} 
\left[
\prod_{i=0}^{i_0}\prod_{\sigma\in\Sigma}
\left(\frac{\pi_i(\sigma)}{ p(i,\sigma)}\right)^{x_k(i,\sigma)}\times
\left(\frac{1-p_z}{1-p_{\mathbf{G}}}\right)^{q_k(*)}
\left(\frac{p_z}{p_{\mathbf{G}}}\right)^{x_k(*,0)}\right]
\end{equation}
where 
\[
q_k(*):= \sum_{i=0}^{i_0} \sum_{\sigma\in\Sigma}x_{k}(i,\sigma)m(\sigma).
\]
Taking $x_n$ being roughly $\alpha r^{n-M} z$, the logarithm of the Radon--Nikodym derivative is roughly $\alpha I(z)r^n$, where $I(z)$ is defined in \eqref{def:I}. It  recovers \eqref{heuristic J} since $\mathbb P^{\text{H}}(\widehat{\mathbf{X}}_{n} =\mathbf{x}_{n}) \approx e^{-\alpha I(z)r^n} \mathbb P^z(\widehat{\mathbf{X}}_{n} =\mathbf{x}_{n})$ and $\mathbb P^z(\widehat{\mathbf{X}}_{n} =\mathbf{x}_{n})$ does not decay exponentially in $r^n$, see Lemma \ref{l:construction_y}.

\paragraph{Lower bound in Theorems \ref{t:main} and \ref{t:main2}}

As mentioned in the introduction, Theorem \ref{t:strong} already implies the upper bound on the Hausdorff dimension in Theorems \ref{t:main} and \ref{t:main2}. We then need to prove the lower bound. Let us discuss the setting (T) for simplicity.  We focus on rays of $\mathbb T$ along which the block process is leafless and has the profile $\mathbf{x}$ above, i.e. behaves as under $\mathbb P^z$. We can show by the usual second moment method that the Hausdorff dimension of such rays is $\gamma-\alpha I(z)$, which is arbitrarily close to $\gamma-\alpha c^*$ for the constant $c^*$ of Theorem \ref{t:c*}.  Therefore it remains to show that these rays are thick. The last section was controlling $N_Z(k)$, which in the tree $\mathbb{T}$, roughly corresponds to the excursions from infinity which hit generation $\lfloor r^k\rfloor $.  On the selected rays, we have $N_Z(k)\approx \alpha r^k$, which is not enough to conclude that the corresponding ray is a thick ray: one also needs to check the intermediate generations lying between $\lfloor r^{k-1}\rfloor $ and $\lfloor r^k \rfloor$ in the tree $\mathbb T$. Let us first consider $N_Z(k)-N_Z(k-1)$, which is the number of excursions of $Z$ coming from infinity with minimum $k$. Recall that the population at time $k$ is roughly $\mathcal W r^k\approx \alpha r^{k-M}$ and the empirical measure of the types is $z(*,\cdot)$. Let  $\mathbb P^z_{z(*,\cdot)}$ be the distribution of the block process with initial type chosen with respect to $z(*,\cdot)$. The branching property and law of large numbers show that $\mathbb P^z$-a.s. 
\begin{equation}\label{eq: asymp Delta N}
N_Z(k)-N_Z(k-1) \sim \mathcal W \, r^k \, \mathbb E^z_{z(*,\cdot)}[N_Z(0)-N_Z(-1)]
\end{equation}
where  $N_Z(0)-N_Z(-1)$ denotes the number of excursions coming from infinity with minimum $0$. The next lemma shows that its expectation is roughly $(r-1)r^{M-1}$ if $L$ is large.

\begin{lemma}\label{l:bound nz}
We have
    \begin{equation}\label{bound:nz}
    (r-1)r^{M-1} \Big(1- \frac{\mathcal C(z)}{L}\sum_{j=0}^{M-2} r^{-j}\Big) \le  \mathbb E^z_{z(*,\cdot)}[N_Z(0)-N_Z(-1)] \le (r-1)r^{M-1}.
\end{equation}
\end{lemma}
\begin{proof}
    By \eqref{eq: asymp Delta N}, summing over the minima $j\le k$,
\[
\lim_{k\to\infty} \frac{r-1}{\mathcal W r^{k+1}} N_Z(k)= \mathbb E^z_{z(*,\cdot)}[N_Z(0)-N_Z(-1)].
\]
Recall that  $N_Z(n-M)=\mathcal N_n^{\text{blue}}(T)= \mathcal N_n(T)- \mathcal N_n^{\text{red}}(T)$ in the notation of Section \ref{s: red and blue}.  Noticing that $N_Z(n-M)\le \mathcal N_n(T)$ and $\mathcal N_n(T)\sim \mathcal W r^n$, we get the upper bound.  Applying  Lemma \ref{l:bound_tree} and \eqref{asymp Cn} gives the lower bound. 
\end{proof}

Recall that we require $\mathcal W$ to be around $\alpha r^{-M}$. Therefore, there are  $N_Z(k)-N_Z(k-1)\approx \alpha (r-1) r^{k-1}$ excursions coming from infinity that land between the $\mathbb T$-generations $\lfloor r^{k-1}\rfloor $ and $\lfloor r^k\rfloor$. However, this estimate controls only the total number of excursions
whose minima lie in
$(\lfloor r^{k-1}\rfloor,\lfloor r^k\rfloor]$. It does not describe how these minima are distributed within that
interval. This  distribution basically depends on the number of
steps $k\to k+1$  completed by the corresponding $Z$-excursions. We use the following approach to remedy.

\paragraph{The labeled block process}

We have so far a good control on the number of $\mathbb T$-excursions hitting generation $\lfloor r^k\rfloor$ via our block process. Note that we could also see our block process as corresponding to the shifted generations $\lfloor r^k + u (r^{k+1}-r^k)\rfloor$ instead of $\lfloor r^k \rfloor $, where $u\in (0,1)$ is fixed. If we let half of the blocks correspond to generations $\lfloor r^k\rfloor$ and the other half correspond to the shifted generations, we would get a control on both the original and shifted generations. If we do that with more and more $u$'s, we will have a sufficient control on the intermediate generations to declare the ray thick. 

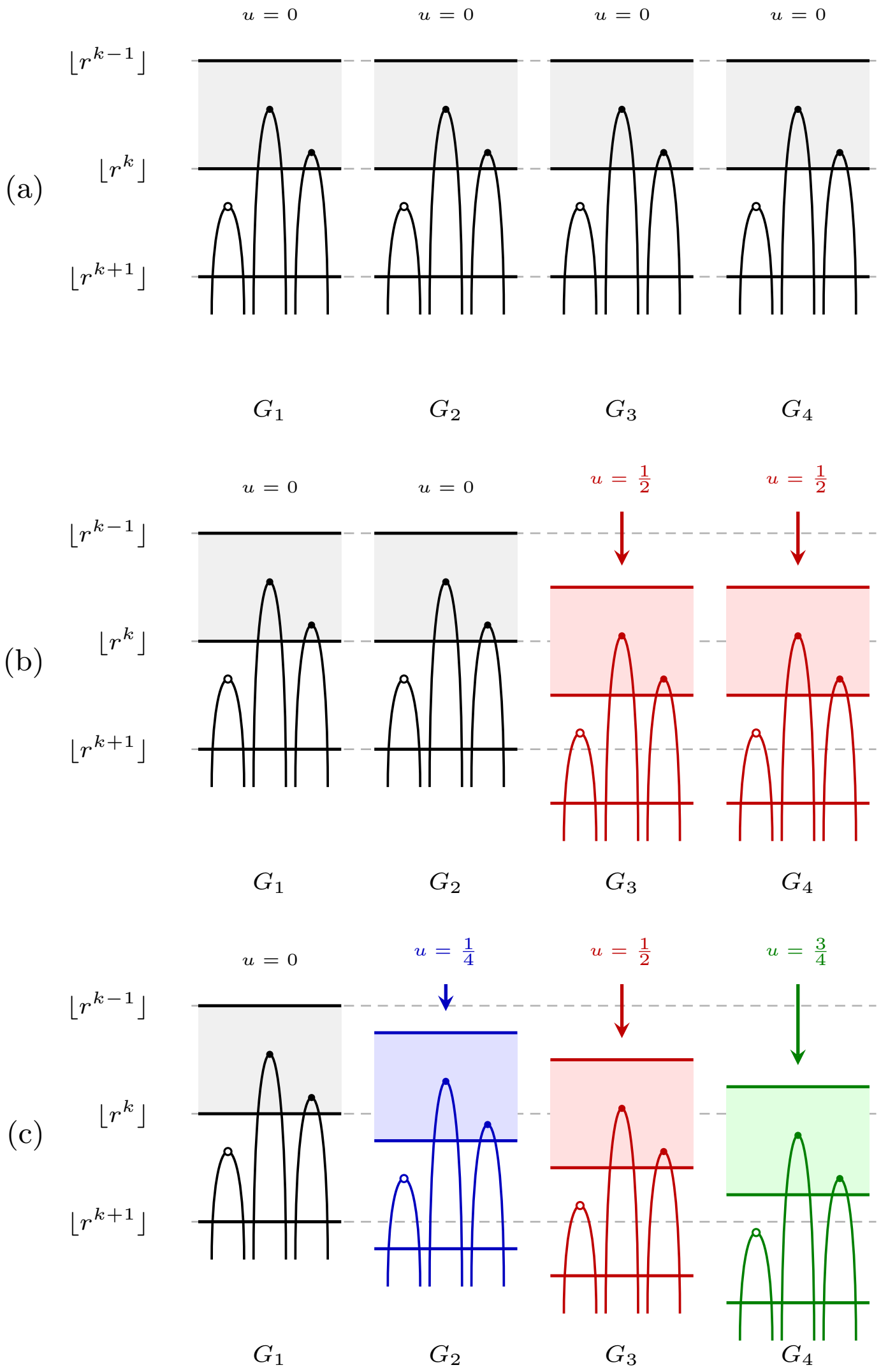
\begin{figure}[!htbp]
\centering
\begin{tikzpicture}[scale=0.7]
\begin{scope}[yshift=0.00cm]
\draw[gray!60,densely dashed,line width=0.5pt] (0.210,0.000) -- (10.360,0.000);
\draw[gray!60,densely dashed,line width=0.5pt] (0.210,-1.600) -- (10.360,-1.600);
\draw[gray!60,densely dashed,line width=0.5pt] (0.210,-3.200) -- (10.360,-3.200);
\node[font=\scriptsize,anchor=east] at (-0.240,0.000) {$\lfloor r^{k-1}\rfloor$};
\node[font=\scriptsize,anchor=east] at (-0.240,-1.600) {$\lfloor r^{k}\rfloor$};
\node[font=\scriptsize,anchor=east] at (-0.240,-3.200) {$\lfloor r^{k+1}\rfloor$};
\begin{scope}[yshift=0.000cm]
\fill[gray!12] (0.310,0.000) rectangle (2.430,-1.600);
\draw[black,line width=0.9pt] (0.310,0.000) -- (2.430,0.000);
\draw[black,line width=0.9pt] (0.310,-1.600) -- (2.430,-1.600);
\draw[black,line width=0.9pt] (0.310,-3.200) -- (2.430,-3.200);
\draw[line width=0.7pt,black] (0.510,-3.760) .. controls (0.510,-1.627) and (0.990,-1.627) .. (0.990,-3.760);
\filldraw[black,fill=white,line width=0.6pt] (0.750,-2.160) circle (1.5pt);
\draw[line width=0.7pt,black] (1.130,-3.760) .. controls (1.130,0.293) and (1.610,0.293) .. (1.610,-3.760);
\fill[black] (1.370,-0.720) circle (1.5pt);
\draw[line width=0.7pt,black] (1.750,-3.760) .. controls (1.750,-0.560) and (2.230,-0.560) .. (2.230,-3.760);
\fill[black] (1.990,-1.360) circle (1.5pt);
\end{scope}
\node[font=\tiny,black,anchor=south] at (1.370,0.430) {$u=0$};
\node[font=\scriptsize] at (1.370,-5.180) {$G_1$};
\begin{scope}[yshift=0.000cm]
\fill[gray!12] (2.920,0.000) rectangle (5.040,-1.600);
\draw[black,line width=0.9pt] (2.920,0.000) -- (5.040,0.000);
\draw[black,line width=0.9pt] (2.920,-1.600) -- (5.040,-1.600);
\draw[black,line width=0.9pt] (2.920,-3.200) -- (5.040,-3.200);
\draw[line width=0.7pt,black] (3.120,-3.760) .. controls (3.120,-1.627) and (3.600,-1.627) .. (3.600,-3.760);
\filldraw[black,fill=white,line width=0.6pt] (3.360,-2.160) circle (1.5pt);
\draw[line width=0.7pt,black] (3.740,-3.760) .. controls (3.740,0.293) and (4.220,0.293) .. (4.220,-3.760);
\fill[black] (3.980,-0.720) circle (1.5pt);
\draw[line width=0.7pt,black] (4.360,-3.760) .. controls (4.360,-0.560) and (4.840,-0.560) .. (4.840,-3.760);
\fill[black] (4.600,-1.360) circle (1.5pt);
\end{scope}
\node[font=\tiny,black,anchor=south] at (3.980,0.430) {$u=0$};
\node[font=\scriptsize] at (3.980,-5.180) {$G_2$};
\begin{scope}[yshift=0.000cm]
\fill[gray!12] (5.530,0.000) rectangle (7.650,-1.600);
\draw[black,line width=0.9pt] (5.530,0.000) -- (7.650,0.000);
\draw[black,line width=0.9pt] (5.530,-1.600) -- (7.650,-1.600);
\draw[black,line width=0.9pt] (5.530,-3.200) -- (7.650,-3.200);
\draw[line width=0.7pt,black] (5.730,-3.760) .. controls (5.730,-1.627) and (6.210,-1.627) .. (6.210,-3.760);
\filldraw[black,fill=white,line width=0.6pt] (5.970,-2.160) circle (1.5pt);
\draw[line width=0.7pt,black] (6.350,-3.760) .. controls (6.350,0.293) and (6.830,0.293) .. (6.830,-3.760);
\fill[black] (6.590,-0.720) circle (1.5pt);
\draw[line width=0.7pt,black] (6.970,-3.760) .. controls (6.970,-0.560) and (7.450,-0.560) .. (7.450,-3.760);
\fill[black] (7.210,-1.360) circle (1.5pt);
\end{scope}
\node[font=\tiny,black,anchor=south] at (6.590,0.430) {$u=0$};
\node[font=\scriptsize] at (6.590,-5.180) {$G_3$};
\begin{scope}[yshift=0.000cm]
\fill[gray!12] (8.140,0.000) rectangle (10.260,-1.600);
\draw[black,line width=0.9pt] (8.140,0.000) -- (10.260,0.000);
\draw[black,line width=0.9pt] (8.140,-1.600) -- (10.260,-1.600);
\draw[black,line width=0.9pt] (8.140,-3.200) -- (10.260,-3.200);
\draw[line width=0.7pt,black] (8.340,-3.760) .. controls (8.340,-1.627) and (8.820,-1.627) .. (8.820,-3.760);
\filldraw[black,fill=white,line width=0.6pt] (8.580,-2.160) circle (1.5pt);
\draw[line width=0.7pt,black] (8.960,-3.760) .. controls (8.960,0.293) and (9.440,0.293) .. (9.440,-3.760);
\fill[black] (9.200,-0.720) circle (1.5pt);
\draw[line width=0.7pt,black] (9.580,-3.760) .. controls (9.580,-0.560) and (10.060,-0.560) .. (10.060,-3.760);
\fill[black] (9.820,-1.360) circle (1.5pt);
\end{scope}
\node[font=\tiny,black,anchor=south] at (9.200,0.430) {$u=0$};
\node[font=\scriptsize] at (9.200,-5.180) {$G_4$};
\node[font=\small,anchor=east] at (-1.790,-1.920) {(a)};
\end{scope}
\begin{scope}[yshift=-7.00cm]
\draw[gray!60,densely dashed,line width=0.5pt] (0.210,0.000) -- (10.360,0.000);
\draw[gray!60,densely dashed,line width=0.5pt] (0.210,-1.600) -- (10.360,-1.600);
\draw[gray!60,densely dashed,line width=0.5pt] (0.210,-3.200) -- (10.360,-3.200);
\node[font=\scriptsize,anchor=east] at (-0.240,0.000) {$\lfloor r^{k-1}\rfloor$};
\node[font=\scriptsize,anchor=east] at (-0.240,-1.600) {$\lfloor r^{k}\rfloor$};
\node[font=\scriptsize,anchor=east] at (-0.240,-3.200) {$\lfloor r^{k+1}\rfloor$};
\begin{scope}[yshift=0.000cm]
\fill[gray!12] (0.310,0.000) rectangle (2.430,-1.600);
\draw[black,line width=0.9pt] (0.310,0.000) -- (2.430,0.000);
\draw[black,line width=0.9pt] (0.310,-1.600) -- (2.430,-1.600);
\draw[black,line width=0.9pt] (0.310,-3.200) -- (2.430,-3.200);
\draw[line width=0.7pt,black] (0.510,-3.760) .. controls (0.510,-1.627) and (0.990,-1.627) .. (0.990,-3.760);
\filldraw[black,fill=white,line width=0.6pt] (0.750,-2.160) circle (1.5pt);
\draw[line width=0.7pt,black] (1.130,-3.760) .. controls (1.130,0.293) and (1.610,0.293) .. (1.610,-3.760);
\fill[black] (1.370,-0.720) circle (1.5pt);
\draw[line width=0.7pt,black] (1.750,-3.760) .. controls (1.750,-0.560) and (2.230,-0.560) .. (2.230,-3.760);
\fill[black] (1.990,-1.360) circle (1.5pt);
\end{scope}
\node[font=\tiny,black,anchor=south] at (1.370,0.430) {$u=0$};
\node[font=\scriptsize] at (1.370,-5.180) {$G_1$};
\begin{scope}[yshift=0.000cm]
\fill[gray!12] (2.920,0.000) rectangle (5.040,-1.600);
\draw[black,line width=0.9pt] (2.920,0.000) -- (5.040,0.000);
\draw[black,line width=0.9pt] (2.920,-1.600) -- (5.040,-1.600);
\draw[black,line width=0.9pt] (2.920,-3.200) -- (5.040,-3.200);
\draw[line width=0.7pt,black] (3.120,-3.760) .. controls (3.120,-1.627) and (3.600,-1.627) .. (3.600,-3.760);
\filldraw[black,fill=white,line width=0.6pt] (3.360,-2.160) circle (1.5pt);
\draw[line width=0.7pt,black] (3.740,-3.760) .. controls (3.740,0.293) and (4.220,0.293) .. (4.220,-3.760);
\fill[black] (3.980,-0.720) circle (1.5pt);
\draw[line width=0.7pt,black] (4.360,-3.760) .. controls (4.360,-0.560) and (4.840,-0.560) .. (4.840,-3.760);
\fill[black] (4.600,-1.360) circle (1.5pt);
\end{scope}
\node[font=\tiny,black,anchor=south] at (3.980,0.430) {$u=0$};
\node[font=\scriptsize] at (3.980,-5.180) {$G_2$};
\begin{scope}[yshift=-0.800cm]
\fill[red!12] (5.530,0.000) rectangle (7.650,-1.600);
\draw[red!75!black,line width=0.9pt] (5.530,0.000) -- (7.650,0.000);
\draw[red!75!black,line width=0.9pt] (5.530,-1.600) -- (7.650,-1.600);
\draw[red!75!black,line width=0.9pt] (5.530,-3.200) -- (7.650,-3.200);
\draw[line width=0.7pt,red!75!black] (5.730,-3.760) .. controls (5.730,-1.627) and (6.210,-1.627) .. (6.210,-3.760);
\filldraw[red!75!black,fill=white,line width=0.6pt] (5.970,-2.160) circle (1.5pt);
\draw[line width=0.7pt,red!75!black] (6.350,-3.760) .. controls (6.350,0.293) and (6.830,0.293) .. (6.830,-3.760);
\fill[red!75!black] (6.590,-0.720) circle (1.5pt);
\draw[line width=0.7pt,red!75!black] (6.970,-3.760) .. controls (6.970,-0.560) and (7.450,-0.560) .. (7.450,-3.760);
\fill[red!75!black] (7.210,-1.360) circle (1.5pt);
\end{scope}
\draw[->,>=stealth,red!75!black,line width=1pt] (6.590,0.320) -- (6.590,-0.480);
\node[font=\tiny,red!75!black,anchor=south] at (6.590,0.430) {$u=\frac12$};
\node[font=\scriptsize] at (6.590,-5.180) {$G_3$};
\begin{scope}[yshift=-0.800cm]
\fill[red!12] (8.140,0.000) rectangle (10.260,-1.600);
\draw[red!75!black,line width=0.9pt] (8.140,0.000) -- (10.260,0.000);
\draw[red!75!black,line width=0.9pt] (8.140,-1.600) -- (10.260,-1.600);
\draw[red!75!black,line width=0.9pt] (8.140,-3.200) -- (10.260,-3.200);
\draw[line width=0.7pt,red!75!black] (8.340,-3.760) .. controls (8.340,-1.627) and (8.820,-1.627) .. (8.820,-3.760);
\filldraw[red!75!black,fill=white,line width=0.6pt] (8.580,-2.160) circle (1.5pt);
\draw[line width=0.7pt,red!75!black] (8.960,-3.760) .. controls (8.960,0.293) and (9.440,0.293) .. (9.440,-3.760);
\fill[red!75!black] (9.200,-0.720) circle (1.5pt);
\draw[line width=0.7pt,red!75!black] (9.580,-3.760) .. controls (9.580,-0.560) and (10.060,-0.560) .. (10.060,-3.760);
\fill[red!75!black] (9.820,-1.360) circle (1.5pt);
\end{scope}
\draw[->,>=stealth,red!75!black,line width=1pt] (9.200,0.320) -- (9.200,-0.480);
\node[font=\tiny,red!75!black,anchor=south] at (9.200,0.430) {$u=\frac12$};
\node[font=\scriptsize] at (9.200,-5.180) {$G_4$};
\node[font=\small,anchor=east] at (-1.790,-1.920) {(b)};
\end{scope}
\begin{scope}[yshift=-14.00cm]
\draw[gray!60,densely dashed,line width=0.5pt] (0.210,0.000) -- (10.360,0.000);
\draw[gray!60,densely dashed,line width=0.5pt] (0.210,-1.600) -- (10.360,-1.600);
\draw[gray!60,densely dashed,line width=0.5pt] (0.210,-3.200) -- (10.360,-3.200);
\node[font=\scriptsize,anchor=east] at (-0.240,0.000) {$\lfloor r^{k-1}\rfloor$};
\node[font=\scriptsize,anchor=east] at (-0.240,-1.600) {$\lfloor r^{k}\rfloor$};
\node[font=\scriptsize,anchor=east] at (-0.240,-3.200) {$\lfloor r^{k+1}\rfloor$};
\begin{scope}[yshift=0.000cm]
\fill[gray!12] (0.310,0.000) rectangle (2.430,-1.600);
\draw[black,line width=0.9pt] (0.310,0.000) -- (2.430,0.000);
\draw[black,line width=0.9pt] (0.310,-1.600) -- (2.430,-1.600);
\draw[black,line width=0.9pt] (0.310,-3.200) -- (2.430,-3.200);
\draw[line width=0.7pt,black] (0.510,-3.760) .. controls (0.510,-1.627) and (0.990,-1.627) .. (0.990,-3.760);
\filldraw[black,fill=white,line width=0.6pt] (0.750,-2.160) circle (1.5pt);
\draw[line width=0.7pt,black] (1.130,-3.760) .. controls (1.130,0.293) and (1.610,0.293) .. (1.610,-3.760);
\fill[black] (1.370,-0.720) circle (1.5pt);
\draw[line width=0.7pt,black] (1.750,-3.760) .. controls (1.750,-0.560) and (2.230,-0.560) .. (2.230,-3.760);
\fill[black] (1.990,-1.360) circle (1.5pt);
\end{scope}
\node[font=\tiny,black,anchor=south] at (1.370,0.430) {$u=0$};
\node[font=\scriptsize] at (1.370,-5.180) {$G_1$};
\begin{scope}[yshift=-0.400cm]
\fill[blue!12] (2.920,0.000) rectangle (5.040,-1.600);
\draw[blue!75!black,line width=0.9pt] (2.920,0.000) -- (5.040,0.000);
\draw[blue!75!black,line width=0.9pt] (2.920,-1.600) -- (5.040,-1.600);
\draw[blue!75!black,line width=0.9pt] (2.920,-3.200) -- (5.040,-3.200);
\draw[line width=0.7pt,blue!75!black] (3.120,-3.760) .. controls (3.120,-1.627) and (3.600,-1.627) .. (3.600,-3.760);
\filldraw[blue!75!black,fill=white,line width=0.6pt] (3.360,-2.160) circle (1.5pt);
\draw[line width=0.7pt,blue!75!black] (3.740,-3.760) .. controls (3.740,0.293) and (4.220,0.293) .. (4.220,-3.760);
\fill[blue!75!black] (3.980,-0.720) circle (1.5pt);
\draw[line width=0.7pt,blue!75!black] (4.360,-3.760) .. controls (4.360,-0.560) and (4.840,-0.560) .. (4.840,-3.760);
\fill[blue!75!black] (4.600,-1.360) circle (1.5pt);
\end{scope}
\draw[->,>=stealth,blue!75!black,line width=1pt] (3.980,0.320) -- (3.980,-0.080);
\node[font=\tiny,blue!75!black,anchor=south] at (3.980,0.430) {$u=\frac14$};
\node[font=\scriptsize] at (3.980,-5.180) {$G_2$};
\begin{scope}[yshift=-0.800cm]
\fill[red!12] (5.530,0.000) rectangle (7.650,-1.600);
\draw[red!75!black,line width=0.9pt] (5.530,0.000) -- (7.650,0.000);
\draw[red!75!black,line width=0.9pt] (5.530,-1.600) -- (7.650,-1.600);
\draw[red!75!black,line width=0.9pt] (5.530,-3.200) -- (7.650,-3.200);
\draw[line width=0.7pt,red!75!black] (5.730,-3.760) .. controls (5.730,-1.627) and (6.210,-1.627) .. (6.210,-3.760);
\filldraw[red!75!black,fill=white,line width=0.6pt] (5.970,-2.160) circle (1.5pt);
\draw[line width=0.7pt,red!75!black] (6.350,-3.760) .. controls (6.350,0.293) and (6.830,0.293) .. (6.830,-3.760);
\fill[red!75!black] (6.590,-0.720) circle (1.5pt);
\draw[line width=0.7pt,red!75!black] (6.970,-3.760) .. controls (6.970,-0.560) and (7.450,-0.560) .. (7.450,-3.760);
\fill[red!75!black] (7.210,-1.360) circle (1.5pt);
\end{scope}
\draw[->,>=stealth,red!75!black,line width=1pt] (6.590,0.320) -- (6.590,-0.480);
\node[font=\tiny,red!75!black,anchor=south] at (6.590,0.430) {$u=\frac12$};
\node[font=\scriptsize] at (6.590,-5.180) {$G_3$};
\begin{scope}[yshift=-1.200cm]
\fill[green!12] (8.140,0.000) rectangle (10.260,-1.600);
\draw[green!50!black,line width=0.9pt] (8.140,0.000) -- (10.260,0.000);
\draw[green!50!black,line width=0.9pt] (8.140,-1.600) -- (10.260,-1.600);
\draw[green!50!black,line width=0.9pt] (8.140,-3.200) -- (10.260,-3.200);
\draw[line width=0.7pt,green!50!black] (8.340,-3.760) .. controls (8.340,-1.627) and (8.820,-1.627) .. (8.820,-3.760);
\filldraw[green!50!black,fill=white,line width=0.6pt] (8.580,-2.160) circle (1.5pt);
\draw[line width=0.7pt,green!50!black] (8.960,-3.760) .. controls (8.960,0.293) and (9.440,0.293) .. (9.440,-3.760);
\fill[green!50!black] (9.200,-0.720) circle (1.5pt);
\draw[line width=0.7pt,green!50!black] (9.580,-3.760) .. controls (9.580,-0.560) and (10.060,-0.560) .. (10.060,-3.760);
\fill[green!50!black] (9.820,-1.360) circle (1.5pt);
\end{scope}
\draw[->,>=stealth,green!50!black,line width=1pt] (9.200,0.320) -- (9.200,-0.880);
\node[font=\tiny,green!50!black,anchor=south] at (9.200,0.430) {$u=\frac34$};
\node[font=\scriptsize] at (9.200,-5.180) {$G_4$};
\node[font=\small,anchor=east] at (-1.790,-1.920) {(c)};
\end{scope}
\end{tikzpicture}
\caption{A schematic sequence of excursions coming from infinity, in the setting (T): generations increase downwards, each arch is an excursion which comes from deep generations, reaches its minimal generation (dot) and goes back. The excursions are divided into four groups $G_1,\ldots,G_4$.  (a) The groups without shift. There is only one label for all groups. (b) The groups after one shift. There are two labels dividing the groups into $\{G_1,G_2\}$ and $\{G_3,G_4\}$. (c) The groups after two shifts. Each group has its label. They are shifted on four levels $u\in\{0,\frac14,\frac12,\frac34\}$, a group with shift $u$ corresponding to the generations $\lfloor r^j+u(r^{j+1}-r^j)\rfloor$.}
\label{f:intermediate}
\end{figure}

To be more precise, we start with the generations $\lfloor r^k\rfloor$ and run our block process. At some $k=k_1$, we take $u=2^{-1}$ and "shift" half of the blocks to the shifted generation $\lfloor r^k + u (r^{k+1}-r^k)\rfloor$. This divides the blocks into two groups, one corresponding to $u=0$ and the other corresponding to $u=\frac{1}{2}$. At a later time $k=k_2>k_1$, we shift half of the blocks of each group to the next shifted generation: half of the $u=0$ blocks shift to $u=\frac{1}{4}$, while half of the $u=\frac{1}{2}$ blocks shift to $u=\frac{3}{4}$. We proceed in a similar fashion, shifting at  time $k_m$ half of the blocks of the group $u$ to the generation corresponding to $u+2^{-m}$. The result of this procedure is that it will mix the  distribution of the minima of the $\mathbb T$-excursions, hence showing the thickness of the ray. We will call a block process divided in such groups a labeled block process, constructed in Section \ref{s:label}, each label corresponding to a shift $u$. The mixing argument for the  distribution of the minima is carried in Section \ref{s:exact thickness}. See Figure \ref{f:intermediate} for an illustration.

\subsection{Open questions}
\label{s:open}

Recall that the constant $c^*$ appearing in the Hausdorff dimension of $\text{Thick}_\alpha$ is expressed in Theorem \ref{t:c*} as a limit of the solution of a variational problem. \\ 

{\bf Question 1}. Can we have an expression for $c^*$?

\bigskip

\noindent A less ambitious but still challenging question would be to remove the passage to the limit.  \\

{\bf Question 2}. Can we express $c^*$ as the solution of a variational problem? 

\bigskip

\noindent Bass, Burdzy and Khoshnevisan \cite{BBK} constructed a (random) measure $\mathcal M$ on the DPRZ thick points in the sense of \eqref{def:alpha-thick dprz} when $\alpha < \frac{1}{2}$. See  \cite{AHS} and \cite{jego} for the construction for all $\alpha \in (0,2)$, \cite{jego2} in the critical case $\alpha=2$ and \cite{ABJL} for the Brownian loop soup setting. This measure was deemed to be an analog of the usual intersection local time for points of finite multiplicity, see e.g. \cite{BassKhoshnevisan1993, Dynkin1988, LeGall1992}. The measure $\mathcal M$ is a natural measure on the DPRZ thick points \eqref{def:alpha-thick dprz},  the carrying dimension of $\mathcal M$ matching  the Hausdorff dimension of the DPRZ thick points, $2-\alpha$. It is therefore not a good measure for $\text{Thick}_\alpha$. \\

{\bf Question 3}. Can we construct the analog of $\mathcal M$ for $\text{Thick}_\alpha$?

\bigskip

\noindent As mentioned in the introduction, we do not believe that the thick points in the sense of \eqref{limsup} have the same dimension. \\

{\bf Question 4}. What is the Hausdorff dimension of the thick points in the sense of \eqref{limsup}?

\section{Upper bound on the Hausdorff dimension}
\label{s:upper}

 The goal of this section is to prove  Proposition \ref{p:hausdorff} below which provides an upper bound for the Hausdorff dimension of $\underline{\text{Thick}}_\alpha^*$. We fix $r>1$ in the whole section.

\subsection{Definition of the walks $(\Xi_u)$}
\label{s:setting}
\paragraph{In the setting (T)}

Let  $r_{-1}=-1$,  and $(r_n)_{n\ge 0}$ be a strictly increasing sequence in $\mathbb N$ such that $r_0=0$ and $r_n = \lfloor r^n\rfloor $ for $n$ large enough. 

For $n\ge -1$, let $V_n$ denote the set of vertices of $\mathbb T$ at generation $r_n$, where $V_0$ and $V_{-1}$ only contain the root and the parent of the root respectively. Naturally $V_n$ inherits the genealogical structure of $\mathbb T$. We identify a ray $\xi\in \partial \mathbb T$ and a line of descent $(u_0,u_1,u_2,u_3,\ldots)$ in $V_0\times V_1\times V_2\times V_3\ldots$. 

For $u\in V_n$ and $k\le n$, we let $u_k$ be the ancestor of $u$ in $V_k$. The trace of the walk $\mathbf{S}^{r_n}$ on $\{u_{-1},u_{0},\ldots,u_{n-1},u\}$ is naturally associated with a nearest-neighbor walk on $\{-1,0,\ldots,n\}$ denoted by $\Xi_u$. Specifically, $\Xi_u(i)=\ell$ if $\mathbf S^{r_n}_{\tau_u(i)}=u_\ell$ where $\tau_u(0)=0$ and  if $\Xi_u(i)=\ell\in \{0,1,\ldots,n\}$  then 
\[
\tau_u(i+1)=
\begin{cases}
\min\bigl\{j>\tau_u(i):
\mathbf S^{r_n}_j\in\{u_{\ell-1},u_{\ell+1}\}\bigr\},
& 0\le\ell<n,\\
\min\bigl\{j>\tau_u(i):
\mathbf S^{r_n}_j=u_{n-1}\bigr\},
& \ell=n.\end{cases}.
\]
Observe that $\Xi_u$  is reflected at $n$ and stopped when hitting $-1$.  Note that  if $k\le n$, $\Xi_{u_k}$ is the trace of $\Xi_u$ on $\{-1,0,\ldots, k\}$. The walk $\Xi_u$ is a birth-death chain on $\{-1,0,\ldots,n\}$ with transition probabilities
\begin{equation}\label{transition probab tree}
  1-P(\Xi_u(i+1)=k-1| \Xi_u(i)=k)=
    P(\Xi_u(i+1)=k+1| \Xi_u(i)=k)=
    \left\{
    \begin{array}{ll} p_k,& k\in \{0,\ldots, n-1\}\\
    0,& k=n
    \end{array}
    \right.
\end{equation}
where 
\begin{equation}\label{def:pn T}
p_n:=\frac{r_n-r_{n-1}}{r_{n+1}-r_{n-1}}.
\end{equation}
For $\xi=(u_0,u_1,\ldots)$, we let $\Xi_\xi:=(\Xi_{u_n})_{n\ge 0}$ and $C_n=C_n(\xi)$  be the number of steps  $n\to n-1$ of $\Xi_{u_n}$.

\begin{remark}\label{r:alphathick}
Recall the notation $N_Z(k)$ in Section \ref{s: red and blue}. If $\xi\in \underline{\text{Thick}}_\alpha^*$, then by definition ${N}_{\Xi_\xi}(k)\ge \alpha r_k$ for all $k$ large enough. Conversely, if $\xi$ is such that ${ N}_{\Xi_\xi}(k) \ge \alpha r_k$ for $k\ge k_0$, then the number of excursions up to level $\ell$ in $\mathbb T$ is greater than  $\alpha r_k$ where $ r_{k} \le \ell < r_{k+1}$, so that $\xi \in \underline{\text{Thick}}_{\alpha'}^*$  for any $\alpha'\in (0,\frac{\alpha}{r})$.
\end{remark}

\bigskip

\paragraph{ In the setting (BM)}

As said in the introduction, we look at the planar Brownian motion $W$ starting from a point of $\partial \mathcal D(0,4)$ until it exits $\mathcal D(0,16)$ and study the set $\underline{\text{Thick}}_{\alpha}^*$ in $(-1,1)^2$.

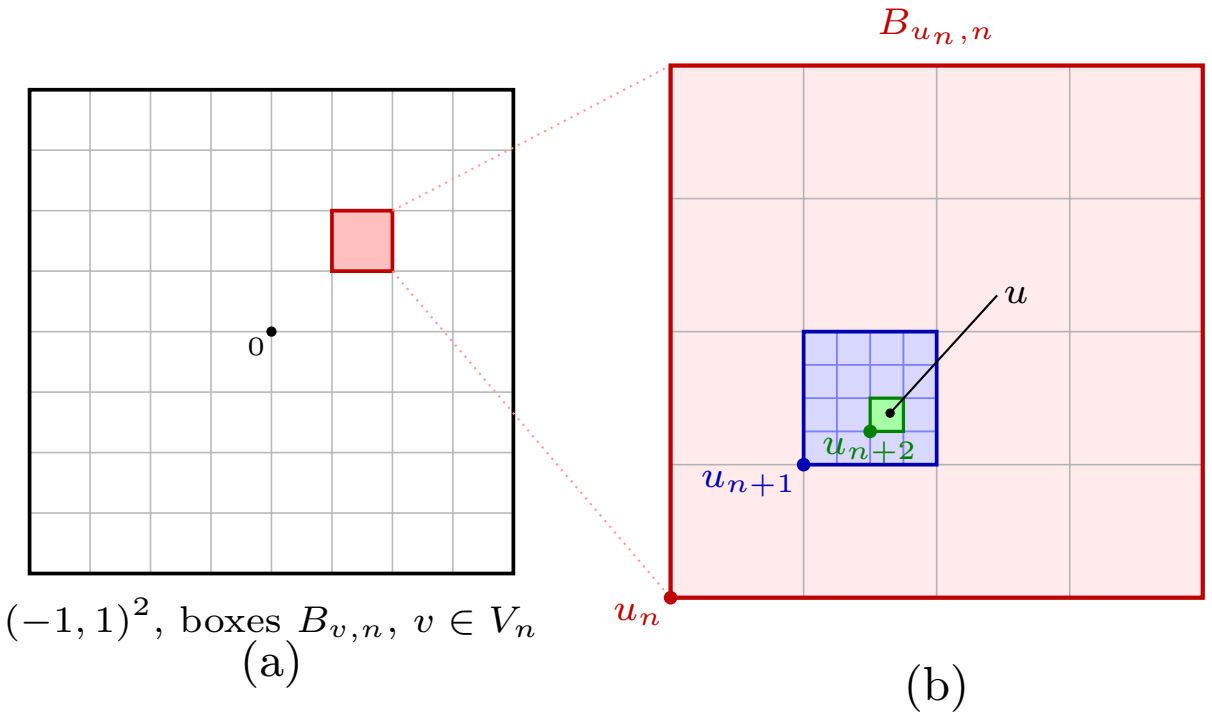
\begin{figure}[!htbp]
\centering
\begin{tikzpicture}[scale=0.8]
\draw[gray!55,line width=0.3pt,step=0.5000,shift={(3.600,-2.000)}] (0,0) grid (4.000,4.000);
\draw[line width=0.7pt] (3.600,-2.000) rectangle ++(4.000,4.000);
\fill[red!25] (6.100,0.500) rectangle ++(0.500,0.500); \draw[red!75!black,line width=0.7pt] (6.100,0.500) rectangle ++(0.500,0.500);
\fill (5.600,0.000) circle (1.2pt);
\node[font=\tiny,anchor=north east,inner sep=1pt] at (5.600,0.000) {$0$};
\node[font=\scriptsize,anchor=north] at (5.600,-2.050) {$(-1,1)^2$, boxes $B_{v,n}$, $v\in V_n$};
\node[font=\small] at (5.600,-2.750) {(a)};
\draw[red!40,densely dotted] (6.600,1.000) -- (8.900,2.200) (6.600,0.500) -- (8.900,-2.200);
\fill[red!8] (8.900,-2.200) rectangle ++(4.400,4.400);
\draw[gray!60,line width=0.3pt,step=1.1000,shift={(8.900,-2.200)}] (0,0) grid (4.400,4.400);
\fill[blue!15] (10.000,-1.100) rectangle ++(1.100,1.100);
\draw[blue!50,line width=0.35pt,step=0.2750,shift={(10.000,-1.100)}] (0,0) grid (1.100,1.100);
\draw[blue!70!black,line width=0.7pt] (10.000,-1.100) rectangle ++(1.100,1.100);
\draw[red!75!black,line width=0.8pt] (8.900,-2.200) rectangle ++(4.400,4.400);
\fill[green!35] (10.550,-0.825) rectangle ++(0.275,0.275); \draw[green!50!black,line width=0.6pt] (10.550,-0.825) rectangle ++(0.275,0.275);
\fill (10.715,-0.674) circle (1.1pt);
\draw[line width=0.4pt] (10.715,-0.674) -- (11.600,0.300) node[anchor=west,font=\scriptsize,inner sep=1pt] {$u$};
\fill[red!75!black] (8.900,-2.200) circle (1.6pt) node[anchor=north east,font=\scriptsize,inner sep=1pt] {$u_n$};
\fill[blue!70!black] (10.000,-1.100) circle (1.6pt) node[anchor=north east,font=\scriptsize,inner sep=1pt] {$u_{n+1}$};
\fill[green!50!black] (10.550,-0.825) circle (1.6pt) node[anchor=north,font=\scriptsize,inner sep=1pt] {$u_{n+2}$};
\node[font=\scriptsize,anchor=south,red!75!black] at (11.100,2.220) {$B_{u_n,n}$};
\node[font=\small] at (11.100,-2.950) {(b)};
\end{tikzpicture}
\caption{The tiling in the setting (BM). (a) The square $(-1,1)^2$ is tiled by the boxes $B_{v,n}=[v_1,v_1+2^{-a_n})\times[v_2,v_2+2^{-a_n})$, $v\in V_n$. (b) Zoom on the box $B_{u_n,n}$ containing $u$: it is tiled by the boxes of level $n+1$, which are themselves tiled by the boxes of level $n+2$. The ancestors $u_n,u_{n+1},u_{n+2}$ of $u$ are the lower-left corners of the boxes containing $u$.}
\label{f:tiling}
\end{figure}

\bigskip
Define $V_{-1}=V_0$ as the singleton consisting of the origin. We let $s_{-1}=\frac12e^{-r_{-1}}= 16$. For $n\ge 0$, let $s_n= \frac12 e^{-r_n}$ be a sequence of positive numbers such that $s_0=4$, $s_{n+1}<\frac{s_n}{2}$ and $r_n=r^n$ for $n$ large.  Let  $a_n$ be the integer such that $\frac{s_n}{100} \le   2^{-a_n}<\frac{s_n}{50}$. Since $s_{n+1}<\frac{s_n}{2}$, this sequence is increasing. We define  $V_n=2^{-a_n}\mathbb{Z}^2\cap [-1,1]^2$ for $n\ge 1$. We associate to  each $u\in (-1,1)^2$ a unique 
 ancestor at level $n\ge 1$, defined as follows: tile $[-1,1]^2$
 with the boxes $B_{v,n}=[v_1,v_1+2^{-a_n})\times [v_2,v_2+2^{-a_n})$,
 $v=(v_1,v_2)\in V_n$, noting that this forms a partition of $(-1,1)^2$. Then, the ancestor of $u\in (-1,1)^2$ is the point $u_n\in V_n$ such that $u\in B_{u_n,n}$. We let $u_0=u_{-1}$ be the origin. Note that if $u_k=v_k$, then by construction $u_\ell=v_\ell$ for any $\ell\le k$. In this way, we can identify the set $V_n$ with the set of vertices of an infinite  tree at depth $n$. See Figure \ref{f:tiling}.

By construction, for any $n\ge -1$, $s_{n+1}< \frac{s_n}{2}$ and $|u-u_n|<\frac{s_n}{2}$.  We deduce that for any $\ell< k$,
 \begin{equation}\label{inclusion}
 \mathcal D(u_k,s_k) \subset \mathcal D(u_k,\frac{s_{\ell}}{2})\subset \mathcal D(u_\ell,s_\ell) \subset \mathcal D(u_k,2s_{\ell}).
 \end{equation}
 Note that with this construction, any point $u$ 
in $(-1,1)^2$ is identified with a ray $\xi$ of the tree. Moreover \eqref{inclusion} holds for $u$ in place of $u_k$. 

\bigskip

\begin{figure}[!htbp]
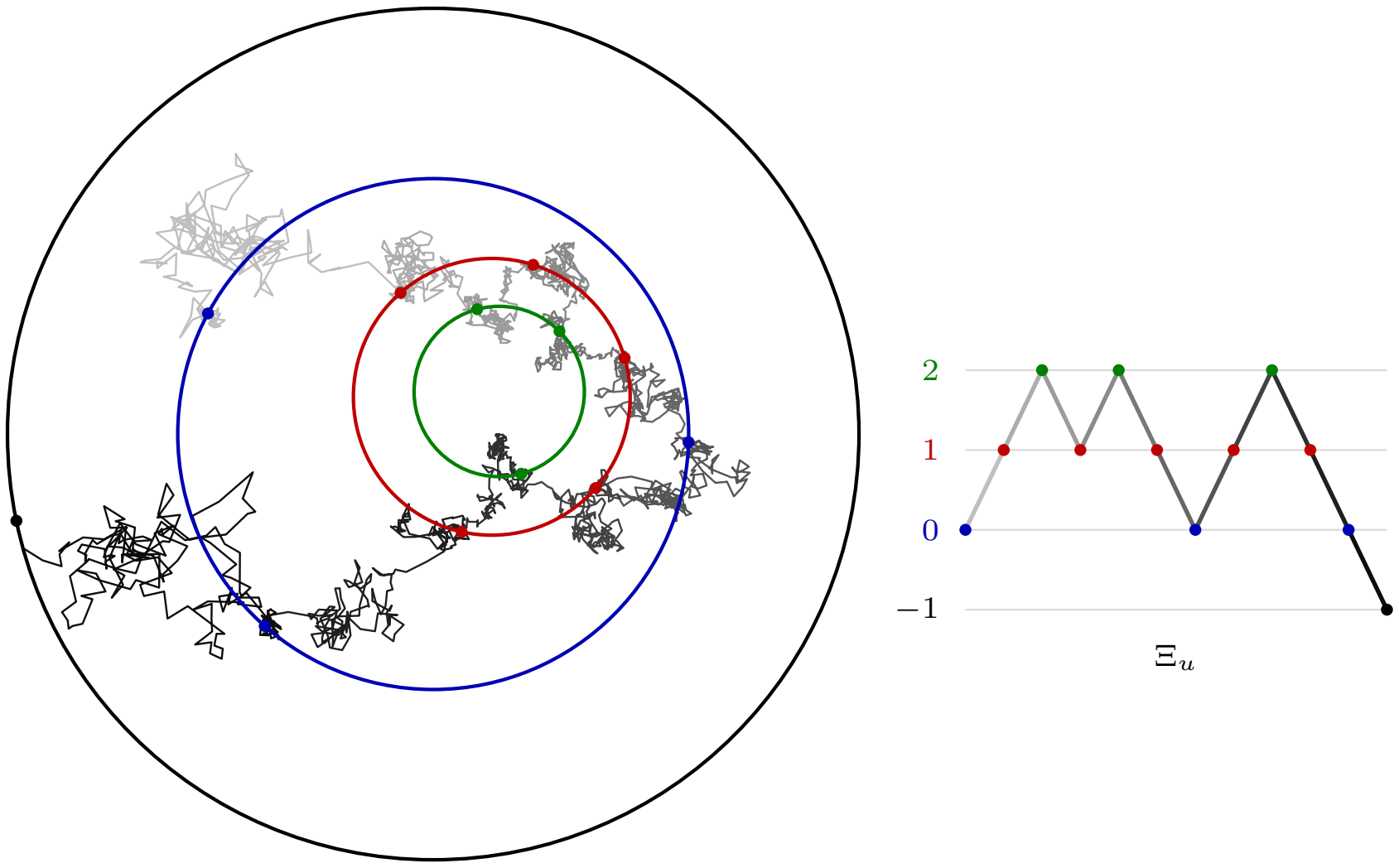

\centering

\caption{The walk $\Xi_u$ in the setting (BM), for $n=2$ (schematic). Left: the Brownian motion starts on $\partial\mathcal D(u_0,s_0)=\partial\mathcal D(0,4)$ (blue) and is stopped on $\partial\mathcal D(u_{-1},s_{-1})=\partial\mathcal D(0,16)$ (black); the red and green circles are $\partial\mathcal D(u_1,s_1)$ and $\partial\mathcal D(u_2,s_2)$. The dots are the positions $W_{\tau_u(i)}$, colored according to the circle which is hit. For readability, the pieces of the path between successive times $\tau_u(i)$ are drawn in successive angular sectors, turning clockwise, and get darker as time increases. Right after each hitting time, the path crosses the circle which has just been hit back and forth. Right: the walk $\Xi_u$, where $\Xi_u(i)=\ell$ if $W_{\tau_u(i)}\in\partial\mathcal D(u_\ell,s_\ell)$.}
\label{f:crossings0}
\end{figure}

For $u\in V_n$, we look at the crossings of the annuli $\mathcal D(u_{k-1},s_{k-1})\setminus \mathcal D(u_{k},s_{k})$, $0\le k\le n$.  We see such a crossing as a step from $k-1$ to $k$ or a step from $k$ to $k-1$. Call $\Xi_u$ this trajectory, see Figure \ref{f:crossings0}. Note that for $u\in V_n$ we may again introduce a sequence of stopping times $\tau_u(i)$ so that if $\Xi_u(i)=\ell\in \{0,1,\ldots,n-1\}$ and the ancestors of $u$ at levels $\ell-1,\ell+1$ are $v,w$ then 
\begin{equation}
    \label{eq-270526a}
\tau_u(i+1)=\min\{t>\tau_u(i): W_t\in \partial\mathcal{D}(v,s_{\ell-1})\cup \partial\mathcal{D}(w,s_{\ell+1})\},
\end{equation}
and the law of the increment
$\Xi_u(i+1)-\Xi_u(i)$ given $\mathcal{F}_{\tau_u(i)}$ depends only on $W_{\tau_u(i)}$. As before, when the trajectory reaches height $n$, at the next step it is always at height $n-1$. The trajectory has a finite length corresponding to  when the Brownian trajectory reaches $\partial \mathcal{D}(0,16)$. Finally, for $u,u'\in V_n$ having for most recent common ancestor the vertex $v\in V_k$, $k<n$, 
the pieces of the trajectories $\Xi_u$ and $\Xi_{u'}$ corresponding to steps between $j$ and $j\pm 1$ with $j<k$ are identical, and the only differences are the excursions above $k$.

\begin{figure}[!htbp]
\centering
\begin{tikzpicture}[scale=0.76]
\draw[gray!30] (0.00,-0.50) -- (5.67,-0.50);
\node[font=\tiny,anchor=east,gray!60!black] at (-0.05,-0.50) {$-1$};
\draw[gray!30] (0.00,0.00) -- (5.67,0.00);
\node[font=\tiny,anchor=east,gray!60!black] at (-0.05,0.00) {$0$};
\draw[gray!30] (0.00,0.50) -- (5.67,0.50);
\node[font=\tiny,anchor=east,gray!60!black] at (-0.05,0.50) {$1$};
\draw[gray!30] (0.00,1.00) -- (5.67,1.00);
\node[font=\tiny,anchor=east,gray!60!black] at (-0.05,1.00) {$2$};
\draw[gray!30] (0.00,1.50) -- (5.67,1.50);
\node[font=\tiny,anchor=east,gray!60!black] at (-0.05,1.50) {$3$};
\draw[gray!30] (0.00,2.00) -- (5.67,2.00);
\node[font=\tiny,anchor=east,gray!60!black] at (-0.05,2.00) {$4$};
\node[font=\small,anchor=east] at (-0.35,0.75) {$\Xi_u$};
\draw[blue!60!black,densely dashed,line width=0.6pt] (0.00,1.00) -- (5.67,1.00) node[right,font=\tiny,blue!60!black]{$k$};
\draw[gray!30] (0.00,-3.90) -- (5.67,-3.90);
\node[font=\tiny,anchor=east,gray!60!black] at (-0.05,-3.90) {$-1$};
\draw[gray!30] (0.00,-3.40) -- (5.67,-3.40);
\node[font=\tiny,anchor=east,gray!60!black] at (-0.05,-3.40) {$0$};
\draw[gray!30] (0.00,-2.90) -- (5.67,-2.90);
\node[font=\tiny,anchor=east,gray!60!black] at (-0.05,-2.90) {$1$};
\draw[gray!30] (0.00,-2.40) -- (5.67,-2.40);
\node[font=\tiny,anchor=east,gray!60!black] at (-0.05,-2.40) {$2$};
\draw[gray!30] (0.00,-1.90) -- (5.67,-1.90);
\node[font=\tiny,anchor=east,gray!60!black] at (-0.05,-1.90) {$3$};
\draw[gray!30] (0.00,-1.40) -- (5.67,-1.40);
\node[font=\tiny,anchor=east,gray!60!black] at (-0.05,-1.40) {$4$};
\node[font=\small,anchor=east] at (-0.35,-2.65) {$\widetilde\Xi_u$};
\draw[blue!60!black,densely dashed,line width=0.6pt] (0.00,-2.40) -- (5.67,-2.40) node[right,font=\tiny,blue!60!black]{$k$};
\draw[line width=0.8pt] (0.00,0.00) -- (0.27,0.50);
\draw[line width=0.8pt] (0.27,0.50) -- (0.54,1.00);
\draw[line width=0.8pt] (0.54,1.00) -- (0.81,1.50);
\draw[red!75!black,line width=1pt] (0.81,1.50) -- (1.08,1.00);
\draw[line width=0.8pt] (1.08,1.00) -- (1.35,1.50);
\draw[line width=0.8pt] (1.35,1.50) -- (1.62,2.00);
\draw[line width=0.8pt] (1.62,2.00) -- (1.89,1.50);
\draw[line width=0.8pt] (1.89,1.50) -- (2.16,1.00);
\draw[line width=0.8pt] (2.16,1.00) -- (2.43,0.50);
\draw[line width=0.8pt] (2.43,0.50) -- (2.70,1.00);
\draw[line width=0.8pt] (2.70,1.00) -- (2.97,0.50);
\draw[red!75!black,line width=1pt] (2.97,0.50) -- (3.24,0.00);
\draw[line width=0.8pt] (3.24,0.00) -- (3.51,-0.50);
\fill (0.00,0.00) circle (1.1pt);
\node[font=\tiny,anchor=south,inner sep=1.5pt,gray!50!black] at (0.00,0.00) {$0$};
\fill (0.27,0.50) circle (1.1pt);
\node[font=\tiny,anchor=south,inner sep=1.5pt,gray!50!black] at (0.27,0.50) {$1$};
\fill (0.54,1.00) circle (1.1pt);
\node[font=\tiny,anchor=south,inner sep=1.5pt,gray!50!black] at (0.54,1.00) {$2$};
\fill (0.81,1.50) circle (1.1pt);
\node[font=\tiny,anchor=south,inner sep=1.5pt,gray!50!black] at (0.81,1.50) {$3$};
\fill (1.08,1.00) circle (1.1pt);
\node[font=\tiny,anchor=south,inner sep=1.5pt,gray!50!black] at (1.08,1.00) {$4$};
\fill (1.35,1.50) circle (1.1pt);
\node[font=\tiny,anchor=south,inner sep=1.5pt,gray!50!black] at (1.35,1.50) {$5$};
\fill (1.62,2.00) circle (1.1pt);
\node[font=\tiny,anchor=south,inner sep=1.5pt,gray!50!black] at (1.62,2.00) {$6$};
\fill (1.89,1.50) circle (1.1pt);
\node[font=\tiny,anchor=south,inner sep=1.5pt,gray!50!black] at (1.89,1.50) {$7$};
\fill (2.16,1.00) circle (1.1pt);
\node[font=\tiny,anchor=south,inner sep=1.5pt,gray!50!black] at (2.16,1.00) {$8$};
\fill (2.43,0.50) circle (1.1pt);
\node[font=\tiny,anchor=south,inner sep=1.5pt,gray!50!black] at (2.43,0.50) {$9$};
\fill (2.70,1.00) circle (1.1pt);
\node[font=\tiny,anchor=south,inner sep=1.5pt,gray!50!black] at (2.70,1.00) {$10$};
\fill (2.97,0.50) circle (1.1pt);
\node[font=\tiny,anchor=south,inner sep=1.5pt,gray!50!black] at (2.97,0.50) {$11$};
\fill (3.24,0.00) circle (1.1pt);
\node[font=\tiny,anchor=south,inner sep=1.5pt,gray!50!black] at (3.24,0.00) {$12$};
\fill (3.51,-0.50) circle (1.1pt);
\node[font=\tiny,anchor=south,inner sep=1.5pt,gray!50!black] at (3.51,-0.50) {$13$};
\draw[line width=0.8pt] (0.00,-3.40) -- (0.27,-2.90);
\draw[line width=0.8pt] (0.27,-2.90) -- (0.54,-2.40);
\draw[line width=0.8pt] (0.54,-2.40) -- (0.81,-1.90);
\draw[red!75!black,densely dashed,line width=0.9pt] (0.81,-1.90) -- (1.08,-1.40);
\draw[red!75!black,densely dashed,line width=0.9pt] (1.08,-1.40) -- (1.35,-1.90);
\draw[red!75!black,densely dashed,line width=0.9pt] (1.35,-1.90) -- (1.62,-2.40);
\draw[line width=0.8pt] (1.62,-2.40) -- (1.89,-1.90);
\draw[line width=0.8pt] (1.89,-1.90) -- (2.16,-1.40);
\draw[line width=0.8pt] (2.16,-1.40) -- (2.43,-1.90);
\draw[line width=0.8pt] (2.43,-1.90) -- (2.70,-2.40);
\draw[line width=0.8pt] (2.70,-2.40) -- (2.97,-2.90);
\draw[line width=0.8pt] (2.97,-2.90) -- (3.24,-2.40);
\draw[line width=0.8pt] (3.24,-2.40) -- (3.51,-2.90);
\draw[red!75!black,densely dashed,line width=0.9pt] (3.51,-2.90) -- (3.78,-2.40);
\draw[red!75!black,densely dashed,line width=0.9pt] (3.78,-2.40) -- (4.05,-1.90);
\draw[red!75!black,densely dashed,line width=0.9pt] (4.05,-1.90) -- (4.32,-2.40);
\draw[red!75!black,densely dashed,line width=0.9pt] (4.32,-2.40) -- (4.59,-2.90);
\draw[red!75!black,densely dashed,line width=0.9pt] (4.59,-2.90) -- (4.86,-2.40);
\draw[red!75!black,densely dashed,line width=0.9pt] (4.86,-2.40) -- (5.13,-2.90);
\draw[red!75!black,densely dashed,line width=0.9pt] (5.13,-2.90) -- (5.40,-3.40);
\draw[line width=0.8pt] (5.40,-3.40) -- (5.67,-3.90);
\fill (0.00,-3.40) circle (1.1pt);
\node[font=\tiny,anchor=south,inner sep=1.5pt,gray!50!black] at (0.00,-3.40) {$t_{0}$};
\fill (0.27,-2.90) circle (1.1pt);
\node[font=\tiny,anchor=south,inner sep=1.5pt,gray!50!black] at (0.27,-2.90) {$t_{1}$};
\fill (0.54,-2.40) circle (1.1pt);
\node[font=\tiny,anchor=south,inner sep=1.5pt,gray!50!black] at (0.54,-2.40) {$t_{2}$};
\fill (0.81,-1.90) circle (1.1pt);
\node[font=\tiny,anchor=south,inner sep=1.5pt,gray!50!black] at (0.81,-1.90) {$t_{3}$};
\fill (1.62,-2.40) circle (1.1pt);
\node[font=\tiny,anchor=south,inner sep=1.5pt,gray!50!black] at (1.62,-2.40) {$t_{4}$};
\fill (1.89,-1.90) circle (1.1pt);
\node[font=\tiny,anchor=south,inner sep=1.5pt,gray!50!black] at (1.89,-1.90) {$t_{5}$};
\fill (2.16,-1.40) circle (1.1pt);
\node[font=\tiny,anchor=south,inner sep=1.5pt,gray!50!black] at (2.16,-1.40) {$t_{6}$};
\fill (2.43,-1.90) circle (1.1pt);
\node[font=\tiny,anchor=south,inner sep=1.5pt,gray!50!black] at (2.43,-1.90) {$t_{7}$};
\fill (2.70,-2.40) circle (1.1pt);
\node[font=\tiny,anchor=south,inner sep=1.5pt,gray!50!black] at (2.70,-2.40) {$t_{8}$};
\fill (2.97,-2.90) circle (1.1pt);
\node[font=\tiny,anchor=south,inner sep=1.5pt,gray!50!black] at (2.97,-2.90) {$t_{9}$};
\fill (3.24,-2.40) circle (1.1pt);
\node[font=\tiny,anchor=south,inner sep=1.5pt,gray!50!black] at (3.24,-2.40) {$t_{10}$};
\fill (3.51,-2.90) circle (1.1pt);
\node[font=\tiny,anchor=south,inner sep=1.5pt,gray!50!black] at (3.51,-2.90) {$t_{11}$};
\fill (5.40,-3.40) circle (1.1pt);
\node[font=\tiny,anchor=south,inner sep=1.5pt,gray!50!black] at (5.40,-3.40) {$t_{12}$};
\fill (5.67,-3.90) circle (1.1pt);
\node[font=\tiny,anchor=south,inner sep=1.5pt,gray!50!black] at (5.67,-3.90) {$t_{13}$};
\draw[gray!30] (8.00,-0.50) -- (14.21,-0.50);
\node[font=\tiny,anchor=east,gray!60!black] at (7.95,-0.50) {$-1$};
\draw[gray!30] (8.00,0.00) -- (14.21,0.00);
\node[font=\tiny,anchor=east,gray!60!black] at (7.95,0.00) {$0$};
\draw[gray!30] (8.00,0.50) -- (14.21,0.50);
\node[font=\tiny,anchor=east,gray!60!black] at (7.95,0.50) {$1$};
\draw[gray!30] (8.00,1.00) -- (14.21,1.00);
\node[font=\tiny,anchor=east,gray!60!black] at (7.95,1.00) {$2$};
\draw[gray!30] (8.00,1.50) -- (14.21,1.50);
\node[font=\tiny,anchor=east,gray!60!black] at (7.95,1.50) {$3$};
\draw[gray!30] (8.00,2.00) -- (14.21,2.00);
\node[font=\tiny,anchor=east,gray!60!black] at (7.95,2.00) {$4$};
\node[font=\small,anchor=east] at (7.65,0.75) {$\Xi_{u'}$};
\draw[blue!60!black,densely dashed,line width=0.6pt] (8.00,1.00) -- (14.21,1.00) node[right,font=\tiny,blue!60!black]{$k$};
\draw[gray!30] (8.00,-3.90) -- (14.21,-3.90);
\node[font=\tiny,anchor=east,gray!60!black] at (7.95,-3.90) {$-1$};
\draw[gray!30] (8.00,-3.40) -- (14.21,-3.40);
\node[font=\tiny,anchor=east,gray!60!black] at (7.95,-3.40) {$0$};
\draw[gray!30] (8.00,-2.90) -- (14.21,-2.90);
\node[font=\tiny,anchor=east,gray!60!black] at (7.95,-2.90) {$1$};
\draw[gray!30] (8.00,-2.40) -- (14.21,-2.40);
\node[font=\tiny,anchor=east,gray!60!black] at (7.95,-2.40) {$2$};
\draw[gray!30] (8.00,-1.90) -- (14.21,-1.90);
\node[font=\tiny,anchor=east,gray!60!black] at (7.95,-1.90) {$3$};
\draw[gray!30] (8.00,-1.40) -- (14.21,-1.40);
\node[font=\tiny,anchor=east,gray!60!black] at (7.95,-1.40) {$4$};
\node[font=\small,anchor=east] at (7.65,-2.65) {$\widetilde\Xi_{u'}$};
\draw[blue!60!black,densely dashed,line width=0.6pt] (8.00,-2.40) -- (14.21,-2.40) node[right,font=\tiny,blue!60!black]{$k$};
\draw[line width=0.8pt] (8.00,0.00) -- (8.27,0.50);
\draw[line width=0.8pt] (8.27,0.50) -- (8.54,1.00);
\draw[line width=0.8pt] (8.54,1.00) -- (8.81,1.50);
\draw[line width=0.8pt] (8.81,1.50) -- (9.08,1.00);
\draw[line width=0.8pt] (9.08,1.00) -- (9.35,1.50);
\draw[red!75!black,line width=1pt] (9.35,1.50) -- (9.62,1.00);
\draw[line width=0.8pt] (9.62,1.00) -- (9.89,0.50);
\draw[line width=0.8pt] (9.89,0.50) -- (10.16,1.00);
\draw[line width=0.8pt] (10.16,1.00) -- (10.43,1.50);
\draw[line width=0.8pt] (10.43,1.50) -- (10.70,1.00);
\draw[line width=0.8pt] (10.70,1.00) -- (10.97,0.50);
\draw[red!75!black,line width=1pt] (10.97,0.50) -- (11.24,0.00);
\draw[line width=0.8pt] (11.24,0.00) -- (11.51,-0.50);
\fill (8.00,0.00) circle (1.1pt);
\node[font=\tiny,anchor=south,inner sep=1.5pt,gray!50!black] at (8.00,0.00) {$0$};
\fill (8.27,0.50) circle (1.1pt);
\node[font=\tiny,anchor=south,inner sep=1.5pt,gray!50!black] at (8.27,0.50) {$1$};
\fill (8.54,1.00) circle (1.1pt);
\node[font=\tiny,anchor=south,inner sep=1.5pt,gray!50!black] at (8.54,1.00) {$2$};
\fill (8.81,1.50) circle (1.1pt);
\node[font=\tiny,anchor=south,inner sep=1.5pt,gray!50!black] at (8.81,1.50) {$3$};
\fill (9.08,1.00) circle (1.1pt);
\node[font=\tiny,anchor=south,inner sep=1.5pt,gray!50!black] at (9.08,1.00) {$4$};
\fill (9.35,1.50) circle (1.1pt);
\node[font=\tiny,anchor=south,inner sep=1.5pt,gray!50!black] at (9.35,1.50) {$5$};
\fill (9.62,1.00) circle (1.1pt);
\node[font=\tiny,anchor=south,inner sep=1.5pt,gray!50!black] at (9.62,1.00) {$6$};
\fill (9.89,0.50) circle (1.1pt);
\node[font=\tiny,anchor=south,inner sep=1.5pt,gray!50!black] at (9.89,0.50) {$7$};
\fill (10.16,1.00) circle (1.1pt);
\node[font=\tiny,anchor=south,inner sep=1.5pt,gray!50!black] at (10.16,1.00) {$8$};
\fill (10.43,1.50) circle (1.1pt);
\node[font=\tiny,anchor=south,inner sep=1.5pt,gray!50!black] at (10.43,1.50) {$9$};
\fill (10.70,1.00) circle (1.1pt);
\node[font=\tiny,anchor=south,inner sep=1.5pt,gray!50!black] at (10.70,1.00) {$10$};
\fill (10.97,0.50) circle (1.1pt);
\node[font=\tiny,anchor=south,inner sep=1.5pt,gray!50!black] at (10.97,0.50) {$11$};
\fill (11.24,0.00) circle (1.1pt);
\node[font=\tiny,anchor=south,inner sep=1.5pt,gray!50!black] at (11.24,0.00) {$12$};
\fill (11.51,-0.50) circle (1.1pt);
\node[font=\tiny,anchor=south,inner sep=1.5pt,gray!50!black] at (11.51,-0.50) {$13$};
\draw[line width=0.8pt] (8.00,-3.40) -- (8.27,-2.90);
\draw[line width=0.8pt] (8.27,-2.90) -- (8.54,-2.40);
\draw[line width=0.8pt] (8.54,-2.40) -- (8.81,-1.90);
\draw[line width=0.8pt] (8.81,-1.90) -- (9.08,-2.40);
\draw[line width=0.8pt] (9.08,-2.40) -- (9.35,-1.90);
\draw[red!75!black,densely dashed,line width=0.9pt] (9.35,-1.90) -- (9.62,-1.40);
\draw[red!75!black,densely dashed,line width=0.9pt] (9.62,-1.40) -- (9.89,-1.90);
\draw[red!75!black,densely dashed,line width=0.9pt] (9.89,-1.90) -- (10.16,-2.40);
\draw[line width=0.8pt] (10.16,-2.40) -- (10.43,-2.90);
\draw[line width=0.8pt] (10.43,-2.90) -- (10.70,-2.40);
\draw[line width=0.8pt] (10.70,-2.40) -- (10.97,-1.90);
\draw[line width=0.8pt] (10.97,-1.90) -- (11.24,-2.40);
\draw[line width=0.8pt] (11.24,-2.40) -- (11.51,-2.90);
\draw[red!75!black,densely dashed,line width=0.9pt] (11.51,-2.90) -- (11.78,-2.40);
\draw[red!75!black,densely dashed,line width=0.9pt] (11.78,-2.40) -- (12.05,-1.90);
\draw[red!75!black,densely dashed,line width=0.9pt] (12.05,-1.90) -- (12.32,-1.40);
\draw[red!75!black,densely dashed,line width=0.9pt] (12.32,-1.40) -- (12.59,-1.90);
\draw[red!75!black,densely dashed,line width=0.9pt] (12.59,-1.90) -- (12.86,-2.40);
\draw[red!75!black,densely dashed,line width=0.9pt] (12.86,-2.40) -- (13.13,-2.90);
\draw[red!75!black,densely dashed,line width=0.9pt] (13.13,-2.90) -- (13.40,-2.40);
\draw[red!75!black,densely dashed,line width=0.9pt] (13.40,-2.40) -- (13.67,-2.90);
\draw[red!75!black,densely dashed,line width=0.9pt] (13.67,-2.90) -- (13.94,-3.40);
\draw[line width=0.8pt] (13.94,-3.40) -- (14.21,-3.90);
\fill (8.00,-3.40) circle (1.1pt);
\node[font=\tiny,anchor=south,inner sep=1.5pt,gray!50!black] at (8.00,-3.40) {$t_{0}$};
\fill (8.27,-2.90) circle (1.1pt);
\node[font=\tiny,anchor=south,inner sep=1.5pt,gray!50!black] at (8.27,-2.90) {$t_{1}$};
\fill (8.54,-2.40) circle (1.1pt);
\node[font=\tiny,anchor=south,inner sep=1.5pt,gray!50!black] at (8.54,-2.40) {$t_{2}$};
\fill (8.81,-1.90) circle (1.1pt);
\node[font=\tiny,anchor=south,inner sep=1.5pt,gray!50!black] at (8.81,-1.90) {$t_{3}$};
\fill (9.08,-2.40) circle (1.1pt);
\node[font=\tiny,anchor=south,inner sep=1.5pt,gray!50!black] at (9.08,-2.40) {$t_{4}$};
\fill (9.35,-1.90) circle (1.1pt);
\node[font=\tiny,anchor=south,inner sep=1.5pt,gray!50!black] at (9.35,-1.90) {$t_{5}$};
\fill (10.16,-2.40) circle (1.1pt);
\node[font=\tiny,anchor=south,inner sep=1.5pt,gray!50!black] at (10.16,-2.40) {$t_{6}$};
\fill (10.43,-2.90) circle (1.1pt);
\node[font=\tiny,anchor=south,inner sep=1.5pt,gray!50!black] at (10.43,-2.90) {$t_{7}$};
\fill (10.70,-2.40) circle (1.1pt);
\node[font=\tiny,anchor=south,inner sep=1.5pt,gray!50!black] at (10.70,-2.40) {$t_{8}$};
\fill (10.97,-1.90) circle (1.1pt);
\node[font=\tiny,anchor=south,inner sep=1.5pt,gray!50!black] at (10.97,-1.90) {$t_{9}$};
\fill (11.24,-2.40) circle (1.1pt);
\node[font=\tiny,anchor=south,inner sep=1.5pt,gray!50!black] at (11.24,-2.40) {$t_{10}$};
\fill (11.51,-2.90) circle (1.1pt);
\node[font=\tiny,anchor=south,inner sep=1.5pt,gray!50!black] at (11.51,-2.90) {$t_{11}$};
\fill (13.94,-3.40) circle (1.1pt);
\node[font=\tiny,anchor=south,inner sep=1.5pt,gray!50!black] at (13.94,-3.40) {$t_{12}$};
\fill (14.21,-3.90) circle (1.1pt);
\node[font=\tiny,anchor=south,inner sep=1.5pt,gray!50!black] at (14.21,-3.90) {$t_{13}$};
\draw[decorate,decoration={brace,amplitude=2.5pt,mirror},red!75!black,line width=0.5pt] (0.81,-3.97) -- (1.62,-3.97) node[midway,below=2pt,font=\tiny,red!75!black] {$E_{u,3}$};
\draw[decorate,decoration={brace,amplitude=2.5pt,mirror},red!75!black,line width=0.5pt] (3.51,-3.97) -- (5.40,-3.97) node[midway,below=2pt,font=\tiny,red!75!black] {$E_{u,11}$};
\draw[decorate,decoration={brace,amplitude=2.5pt,mirror},red!75!black,line width=0.5pt] (9.35,-3.97) -- (10.16,-3.97) node[midway,below=2pt,font=\tiny,red!75!black] {$E_{u',5}$};
\draw[decorate,decoration={brace,amplitude=2.5pt,mirror},red!75!black,line width=0.5pt] (11.51,-3.97) -- (13.94,-3.97) node[midway,below=2pt,font=\tiny,red!75!black] {$E_{u',11}$};
\end{tikzpicture}
\caption{Construction of $\widetilde\Xi_u$ and $\widetilde\Xi_{u'}$, for $n=4$, where the most recent common ancestor of $u$ and $u'$ is at level $k=2$. Top: the walks $\Xi_u$ and $\Xi_{u'}$, which have the same trace below $k$; the red steps are the downward steps for which $\widetilde R(i)=1$ and $R(i)=-1$. Bottom: the walks $\widetilde\Xi_u$ and $\widetilde\Xi_{u'}$, in which each red step from $\ell$ to $\ell-1$ is replaced by an upward excursion $E$ (dashed), which starts at $\ell$, goes up to $\ell+1$ and runs as a birth-death chain until it hits $\ell-1$. The other steps are kept, and $\widetilde\Xi(t_i)=\Xi(i)$. The excursions $E_{u,11}$ and $E_{u',11}$ have the same steps from the levels $\le k$, so that $\widetilde\Xi_u$ and $\widetilde\Xi_{u'}$ also have the same trace below $k$.}
\label{f:xitilde}
\end{figure}
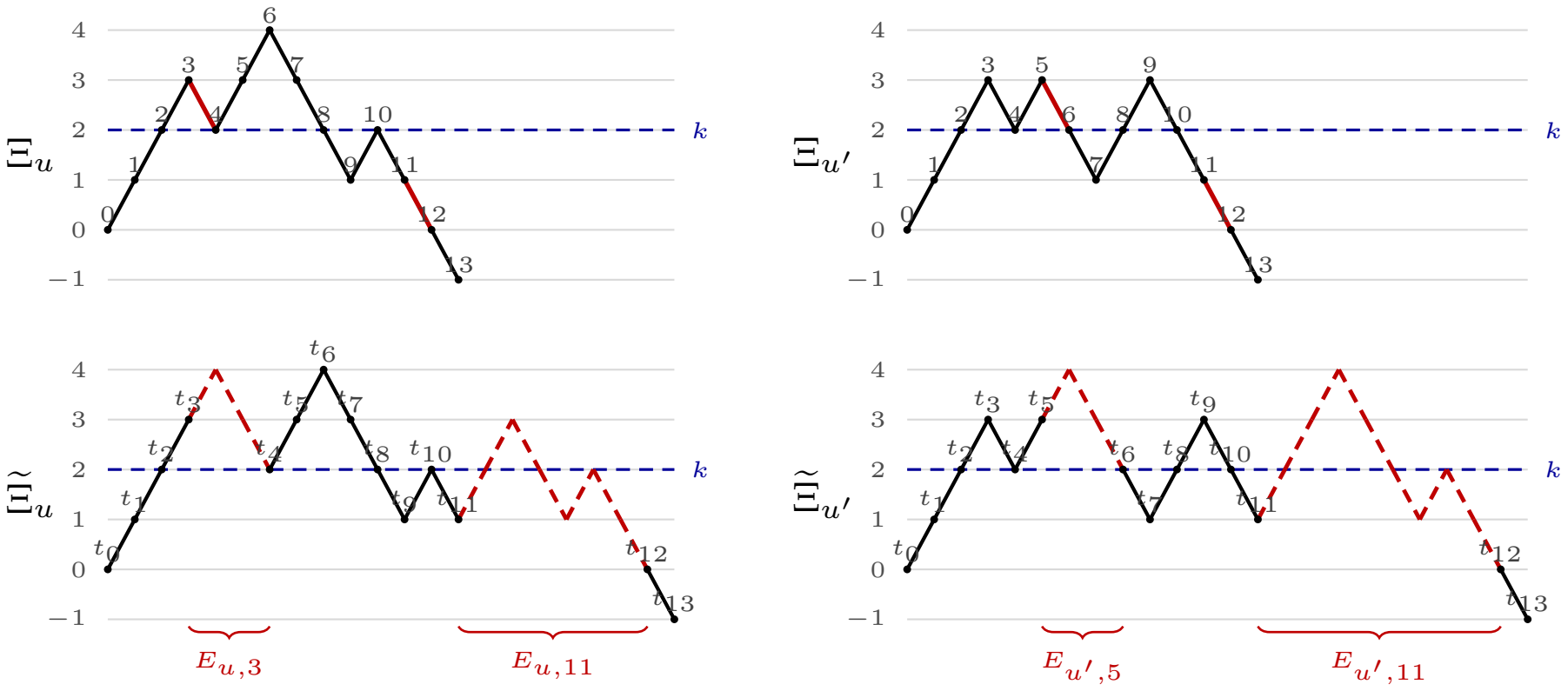

The trajectory $\Xi_u$ is not far from being a random walk. Indeed, in view of \eqref{inclusion}, the probability  for the Brownian motion starting from a point $x\in \partial \mathcal D(u_{\ell},s_{\ell})$ to hit $\partial \mathcal D(u_k,s_{k})$ before  $\partial \mathcal D(u_{m},s_{m})$ satisfies
\begin{equation}\label{eq:approx_rw}
\frac{\log (s_{m}/2)-\log( 2s_{\ell})}{\log (s_{m}/2)-\log (s_{k})}\le \mathbb P_x(T_{\partial \mathcal D(u_k,s_{k})} \le T_{\partial \mathcal D(u_{m},s_{m})} ) \le \frac{\log (2s_{m})-\log( s_{\ell}/2)}{\log( 2s_{m})-\log(s_{k})}
\end{equation}
for $m<\ell<k$. We next construct a collection of Markov chains $\widetilde \Xi_u(\cdot)$, indexed by $u\in V_n$ satisfying the following properties. 
Set for $i\ge 0$,
\begin{equation}
    \label{eq-280526a}
    p_i= \frac{\log(4)+r_i-r_{i-1}}{\log(2)+r_{i+1}-r_{i-1}}.
    \end{equation}
\begin{itemize}
    \item For each $u$, the trajectory $\widetilde \Xi_u$ is obtained from the trajectory $\Xi_u$  by  the following procedure: each upward step in $\Xi_u$ is also an upward step in $\widetilde \Xi_u$. A downward step 
    in $\Xi_u$, say from $k$ to $k-1$, is replaced by either a downward step 
    from $k$ to $k-1$ \textit{or} by an \textit{upward} excursion starting at $k$ and terminating at $k-1$.
    \item For $u, u'\in V_n$ with common ancestor $v\in V_k$, the pieces of the trajectory $\Xi_u$ below $k$ (which are identical to those of $\Xi_{u'}$) are replaced  by pieces in $\widetilde \Xi_u$ and $\widetilde \Xi_{u'}$ which have the same trace below $k$.
    \item For each fixed $u\in V_n$, the process $\widetilde \Xi_u(i)$
    is a birth-death chain on $\{-1,0,\ldots,n\}$ with transition probabilities 
    $$
    1-P(\widetilde \Xi_u(i+1)=k-1|\widetilde \Xi_u(i)=k)=
    P(\widetilde \Xi_u(i+1)=k+1| \widetilde \Xi_u(i)=k)=
    \left\{
    \begin{array}{ll}p_k,& k\in \{0,\ldots, n-1\}\\
    0,& k=n
    \end{array}
    \right.
    $$
\end{itemize}
See Figure \ref{f:xitilde} for an illustration.

\bigskip

To construct the system $\{\widetilde \Xi_u\}_{u\in V_n}$, we note that by the remark below \eqref{eq-270526a}, the increment $R_u(i):=\Xi_u(i+1)-\Xi_u(i)$, given $\mathcal{F}_{\tau_u(i)}$
and in particular $\Xi_u(i)=\ell\in \{0,1,\ldots,n-1\}$ and 
$W_{\tau_u(i)}$,
can be coupled to a Bernoulli random variable $\widetilde R_u(i)$ of parameter $p_\ell$, so that $\widetilde R_u(i)\geq R_u(i)$, and the 
variables $\widetilde R_u(i)$ coincide for different $u$'s having the same ancestor at level $\ell+1$. 

If $\widetilde R_u(i)=R_u(i)$ we set $L_u(i)=1$. Otherwise, if
$\widetilde R_u(i)\neq R_u(i)$ (which necessarily implies that
$\widetilde R_u(i)=1,R_u(i)=-1$), and assuming $\Xi_u(i)=k$,
we construct an upward excursion $E_{u,i}(\cdot)$ of length $L_u(i)>0$ with $E_{u,i}(1)=k+1$, $|E_{u,i}(j+1)-E_{u,i}(j)|=1$ and so that
$\min\{j:E_{u,i}(j)=k-1\}=L_u(i)$ as a birth-death chain with probabilities $p_\ell$ when at $\ell$, as in \eqref{eq-280526a}. 
We do so such that when $u,u'$ have a common ancestor at level $\ell$ or higher, the steps at $\ell$ of the excursions $E_{u,i}(\cdot)$ and
$E_{u',i'}(\cdot)$ when at height $\ell$ are identical where $ i'$ is the index in $\Xi_{u'}$ corresponding to the $i$-th step of $\Xi_u$ in their common trace, otherwise they are independent. We then set $t_i=\sum_{j=0}^{i-1} L_u(j)$
and set $\widetilde \Xi_u(\cdot)$ as the concatenation of these segments, so that $\widetilde \Xi_u(t_i)= \Xi_u(i)$. It is easy to see that this construction satisfies all the requirements above.

For any point $\xi \in (-1,1)^2$ with ancestors $(u_0,u_1,\ldots)$, we let $\Xi_\xi:=(\Xi_{u_k},\,k\ge 0)$ and $\widetilde{\Xi}_\xi:=(\widetilde{\Xi}_{u_k},\,k\ge 0)$.
 Recall the notation $N_Z(k)$ from Section \ref{s: red and blue}. Applying \eqref{inclusion} with $\xi$ in place of $u_k$, we get $\mathcal D(u_\ell,s_\ell) \subset \mathcal D(\xi,e^{-r_\ell})$. We deduce that if $\xi\in \underline{\text{Thick}}_\alpha^*$, then ${N}_{\Xi_\xi}(\ell)\ge \alpha r_\ell$ for all $\ell$ large enough. Similarly, since $ \mathcal D(\xi,\varrho) \subset \mathcal D(u_\ell,s_\ell)$ for any $\varrho \in [\frac14 e^{-r_{\ell+1}},\frac14 e^{-r_\ell}]$,  if $\xi$ is such that ${ N}_{\Xi_\xi}(\ell) \ge \alpha r_\ell$ for $\ell$ large enough, then  $\xi \in \underline{\text{Thick}}_{\alpha'}^*$  for any $\alpha'\in (0,\frac{\alpha}{r})$. In a nutshell,  Remark \ref{r:alphathick} still holds. Notice that $N_{\widetilde{\Xi}_\xi}(k)\ge N_{\Xi_\xi}(k)$ since the upward excursions added cannot merge excursions below level $n$ for each $n>k$.

\subsection{Definition of the walks $(\widehat{\Xi}_u)$}

 \label{s:That}

We have constructed in both settings (T) and (BM) a tree with vertex set $V_{-1}, V_0,V_1,\ldots$ in which rays are decorated with a family of trajectories $\Xi_{\xi}$, $\widetilde{\Xi}_\xi$.  Along any ray $\xi$, we have therefore a family of trajectories as in Section \ref{s:construction} from which we can define a block process (we can artificially add a first step from $-1$ to $0$ to make the trajectories start and end at $-1$).

\begin{definition}\label{def:block process}
\begin{itemize}
    \item In  setting (T), for any ray $\xi$, we let $T_\xi=\widetilde{T}_\xi$ be the tree $T(Z)$ with $Z=\Xi_\xi$.
    \item In setting (BM), for any point $\xi\in (-1,1)^2$, we let $T_\xi$, resp. $\widetilde{T}_\xi$, be the tree $T(Z)$ with $Z=\Xi_\xi$, resp. $Z=\widetilde{\Xi}_\xi$. 
\end{itemize}
In both settings, we let $\widetilde T$ be a generic tree with the common distribution of $\widetilde T_\xi$.
\end{definition}

\medskip

Recall the notation of Section \ref{s: red and blue}. Observe that $N_{\widetilde \Xi_\xi}(n,k)\ge N_{\Xi_\xi}(n,k)$ by construction. Moreover $\mathcal N_n^{\text{blue}}(T)=N_Z(n,n-M)\ge N_Z(n-M)$.  We deduce that $\mathcal N_n^{\text{blue}}(\widetilde T_\xi)\ge \mathcal N_n^{\text{blue}}(T_\xi)\ge N_{\Xi_\xi}(n-M)$. Therefore, by Remark \ref{r:alphathick},  if $\xi\in \underline{\text{Thick}}^*_\alpha$,  we have  for all $n$ large enough 
 \begin{equation}\label{thick_blue}
      \mathcal N_n^{\text{blue}}(\widetilde T_\xi) \ge \mathcal N_n^{\text{blue}}(T_\xi) \ge \alpha r_{n-M}.
 \end{equation}
Conversely, by Lemma \ref{l:explanation no leaf}, if $T_\xi$ has no leaf and $\mathcal N_n^{\text{blue}}(T_\xi)\ge \alpha r_{n-M}$ for all $n$ large enough, then for any $\alpha' \in (0,\frac{\alpha}{r})$, by Remark \ref{r:alphathick}, $\xi \in \underline{\text{Thick}}_{\alpha'}^*$.

\medskip

Observe that the tree $\widetilde{T}$ is a time-inhomogeneous multi-type Galton--Watson tree with immigration. We let $(\nu_{n,i})_{0\le i\le i_0}$ be the offspring laws at time $n$. The total number of immigrants at generation $n+1$ is distributed as a sum of $Q_n$ i.i.d. geometric random variables with parameters $p_n^L$, where $Q_n$ is given by \eqref{def:Q},  i.e. it is the total number of offspring at generation $n$ and $p_n$ is the probability of a step $n\to n+1$ as defined in \eqref{def:pn T} in the setting (T) and in \eqref{eq-280526a} in the setting (BM). 

\medskip

The strategy of the proof of Theorem \ref{t:strong} will be to look at rays which satisfy equation \eqref{thick_blue} for $n$ large enough. In view of Lemma \ref{l:explanation no leaf}, to ensure that these are thick indeed, it is enough to impose that blocks never die.  For this reason, we introduce  $\widehat{T}$, a multi-type Galton--Watson tree with immigration in which a vertex of type $0 \le i \le i_0$ at time $n$ gives offspring according to the distribution $\nu_{n,i}(\cdot \mid m(\sigma) \ge 1)$. The number of immigrants at time $n+1$ is, as before, the sum of $Q_n$ i.i.d. geometric of parameter  $p_n^L$. We observe that the tree $\widehat{T}$ can be seen as the block process of some consistent family of walks $(\widehat{\Xi}_0,\widehat{\Xi}_1,\ldots)$: we start with $\widehat{\Xi}_0=(-1,0,-1)$. If $\widehat{\Xi}_n$ is defined, we independently inspect blocks $b=(e_1,\ldots,e_j)$ at time $n$. In the original walk $\widetilde \Xi_{n+1}$, between each two adjacent excursions in $(e_l(b),e_1,\ldots,e_j,e_r(b))$, the walker was making a geometric number (it can be $0$) of ascending steps to $n+1$ of parameter $p_n$. In the walk $\widehat{\Xi}_{n+1}$, we further condition on the event that the walker hits $n+1$ between $e_l(b)$ and $e_r(b)$.

\bigskip

Recall that for each $u\in V_n$, we defined a walk $\widetilde{\Xi}_u$ (where $\widetilde \Xi_u=\Xi_u$ in the setting (T)), from which we can construct a block process  and a tree $\widetilde{T}_u$ of depth $n$. We next define a collection of walks $\widehat{\Xi}_u$ indexed by $u\in V_n$. Each $\widehat{\Xi}_u$ is, as $\widetilde{\Xi}_u$, a nearest-neighbor walk on $\{-1,0,\ldots,n\}$, reflecting at $n$, starting at $0$ and ending at $-1$. We call $\widehat{T}_u$ the associated block process.  We construct $\widehat{\Xi}_u$ such that for each $u\in V_n$,
\begin{itemize}
    \item  $\widehat T_u$ is distributed as the tree $\widehat{T}$ until time $n$,
    \item For any $ 0\le k\le n$,  the trace of $\widehat{\Xi}_u$ below $k$ is $\widehat{\Xi}_{u_k}$,
    \item $\widetilde{T}_u \subset \widehat T_u $.
\end{itemize}

\noindent To construct it,  we start at $n=0$ and set $\widehat{\Xi}_u=\widetilde{\Xi}_u$. 
Suppose all walks $(\widehat{\Xi}_u)_{u\in V_n}$  have been defined. Consider a vertex $v\in V_{n+1}$ with parent $u\in V_n$ and a block $b$ at time $n$ in $\widehat{T}_u$. Suppose first that $b\in \widetilde{T}_u$ and that $b$ has a progeny in $\widetilde{T}_v$. In this case, we let the walker in $\widehat{\Xi}_v$ between $e_l(b)$ and $e_r(b)$ follow the steps of the walker in $\widetilde{\Xi}_v$. If $b$ does not have any progeny or if $b\notin \widetilde{T}_u$, we let the walker in $\widehat{\Xi}_v$ perform steps between $n$ and $n+1$ as in $\widetilde{\Xi}$, but conditioned on hitting $n+1$ between $e_l(b)$ and $e_r(b)$, as explained above. We do it for each $b$ and $v$ independently.

\bigskip

We can therefore define  $\widehat{\Xi}_\xi=(\widehat{\Xi}_{u_k}, \, k\ge 0)$ and its block process $\widehat{T}_\xi$ along any ray $\xi=(u_0,u_1,\ldots)$. Let ${\mathcal T}_n$ be the set of trees (with immigration) of height $n$ which do not have any leaf at generation $0, \ldots ,\,n-1$. We have $(\widehat{T}_\xi)_{|n}\in \mathcal T_n$ by construction, where  for a tree $\mathfrak{t}$, we wrote ${\mathfrak t}_{|n}$ for its restriction to generations up to $n$. Recall that the number of steps $n\to n-1$, denoted by $\mathcal C_n$, is given by \eqref{eq:Cn}. Then
 $\mathcal C_n(\widehat{T}_\xi)$ is the number of steps $n\to n-1$ of $\widehat \Xi_{u_n}$, where $u_n$ is the vertex of $\xi$ in $V_n$. Recall also that $\mathcal N_n(\widehat{T}_\xi)$ is the number of blocks at generation $n$.

\begin{lemma}\label{l:conditioned_no_leaf}
Fix $\varepsilon>0$.  For any $A$, then $M$ then $L$ large enough (in that order),
    \[
\mathbb P\Big(\sup_{n\ge 0, \textrm{ ray }\xi} r^{-n} \mathcal C_n(\widehat{T}_\xi) \ge A  \Big) \le \varepsilon.
\]
\end{lemma}
{\it Proof}.
Consider the multi-type Galton--Watson tree $\widetilde{T}$. For $A>1$, let $\tau_A$ denote the first $n\ge 0$ such that $\mathcal C_n(\widetilde{T})\ge Ar^{n}$. We write $\widehat{\tau}_A$ for the analog for $\widehat{T}$, and $\widehat{\tau}_A(\xi)$ when considering $\widehat{T}_\xi$.  We want to show that for $A$, $M$, $L$ large enough in that order,
\begin{equation}\label{eq:prob_tauhat}
\mathbb{P}(\exists\,\text{ ray }\xi \colon  \widehat{\tau}_A(\xi)<\infty)\le \varepsilon.
\end{equation}
  Recall that $\mathcal C_0(\widetilde T)=1$. Let $n\ge 1$. Consider the  event $\{\tau_A=n\}$ and let $\ell\le n-1$.  Recall from Section \ref{s: red and blue} that $\mathcal N^{\text{blue}}_\ell(\widetilde T)\le \mathcal C_{\ell-M+1}(\widetilde T)$ which is smaller than $Ar^{\ell-M+1}$.  By Lemma \ref{l:bound_tree}, if $L> r^M\frac{1}{r-1}$,
 \[
 \mathcal N_\ell^{\text{red}}(\widetilde T) \le  1+\frac{1}{L}\sum_{j=0}^{M-2} Ar^{\ell-j}\le 1 + A r^{\ell-M+1}.
 \]
 Since $\mathcal N_\ell=\mathcal N_\ell^{\text{blue}}+\mathcal N_\ell^{\text{red}}$, it shows that
 $\mathcal N_\ell \le 1+2 A r^{\ell-M+1}$. We deduce that the total number of vertices of $\widetilde{T}$ at generations up to $n-1$ is smaller than 
 \begin{equation}\label{total_offspring}
 \sum_{\ell=0}^{n-1} \mathcal N_{\ell} \le n+\frac{2r}{r-1}A r^{n-M}.
 \end{equation}
For $\mathfrak{t}\in \mathcal T_n$, 
\begin{equation}\label{Prob_T}
   \mathbb P(\widetilde{T}_{|n}={\mathfrak t}) = \prod_{b\in {\mathfrak t},\,|b|\le n-1} \nu_{|b|,i(b)}(\sigma_b) \prod_{k=1}^n \mathbb P\Big(\sum_{i=1}^{Q_{k-1}({\mathfrak t})} \mathbf G_i^k = q_k(\mathfrak t)\Big) 
\end{equation}
where $i(b)$ denotes the type of the block $b$, $|b|$ its generation, $Q_k(\mathfrak t)$ is as in \eqref{def:Q}, $\mathbf G_i^k$ are  i.i.d. geometric r.v.  of parameter $p_{k-1}^L$, and $q_k(\mathfrak t)$ is the number of immigrants at time $k$ in $\mathfrak t$. With $c_1:= \inf_{0\le i\le i_0,\, k\ge 0} \nu_{k,i}(m(\sigma) \ge 1)$,
\begin{equation}\label{lower_prob_T}
    \mathbb P(\widetilde{T}_{|n}={\mathfrak t})\ge c_1^{\#{\mathfrak t}_{|n-1}} \prod_{b\in {\mathfrak t},\,|b|\le n-1} \frac{\nu_{|b|,i(b)}(\sigma_b)}{\nu_{|b|,i(b)}(m(\sigma) \ge 1)} \prod_{k=1}^n \mathbb P\Big(\sum_{i=1}^{Q_{k-1}({\mathfrak t})} \mathbf G_i^k = q_k(\mathfrak t)\Big)
=
c_1^{\#{\mathfrak t}_{|n-1}} \mathbb P(\widehat{T}_{|n}={\mathfrak t}).
\end{equation}
Note that $\nu_{k,i}(m(\sigma) \ge 1)\ge p_k$ since  for a block at time $k$ to have a child, it suffices that the walker makes an upward first step, to level $k+1$. Hence  $c_1\ge  \inf_{k\ge 0} p_k$  which is a positive constant which only depends on $r$. Recall \eqref{total_offspring}. Summing over all choices of ${\mathfrak t}$,  for some $c_2=c_2(r) \in (0,1)$,
\[
   \mathbb P(\widetilde{T}_{|n}\in {\mathcal T}_n, \tau_A=n) \ge c_2^{n+A r^{n-M}}  \mathbb P(\widehat{\tau}_A=n).
\]
    On the other hand, 
\begin{equation}\label{bound Cn}
\mathbb{P}(\mathcal C_n(\widetilde T) \ge  Ar^{n}) \le c_3^{Ar^n}
\end{equation}
    where $c_3:=\sup_{n\ge 1} \widetilde p_n \in (0,1)$  and $\widetilde p_n$ is the probability that the walker $\widetilde \Xi$ starting from $n-1$ hits $n$ before $-1$. Therefore $ \mathbb P(\widetilde{T}_{|n}\in {\mathcal T}_n, \tau_A=n) \le \mathbb P(\tau_A=n)\le  c_3^{Ar^n}$ then
\[
\mathbb P(\widehat{\tau}_A=n) \le c_3^{A r^n}c_2^{-n-A r^{n-M}}.
\]
It remains to multiply by $|V_n|\le e^{c_4 r^n}$  and sum over $n\ge 1$ to get \eqref{eq:prob_tauhat} and the lemma.
$\Box$

\bigskip

\begin{corollary}\label{c:bound_Nhat}
    Fix $\varepsilon>0$. For any $A$, then $M$, then $L$ large enough (in that order), with probability greater than $1-\varepsilon$, for all $n\ge 0$ and all rays $\xi$, $\mathcal N_n(\widehat{T}_\xi)\le 1+A r^{n-M}$.
\end{corollary}
{\it Proof}.  Recall Lemma \ref{l:bound_tree} and that
$\mathcal N_n^{\text{blue}}\le \mathcal C_{n-M+1}$. On a ray such that $\sup_{n\ge 0} r^{-n}\mathcal{C}_n(\widehat T_\xi)<\frac{A}{2r}$, we have $\mathcal N_n^{\text{blue}}(\widehat T_\xi)\le \mathcal{C}_{n-M+1}(\widehat T_\xi) \le \frac{A}{2} r^{n-M}$ while $\mathcal{N}_n^{\text{red}}(\widehat T_\xi)\le 1+\frac{1}{L}\sum_{j=0}^{M-2}\frac{A}{2r} r^{n-j} \le 1+\frac{A}{2} r^{n-M}$ for $L$ large. 
$\Box$

\subsection{Definition of $d(\alpha)$}

\label{s:d alpha}

 Recall the definition of $\mathbb V$ and $\mathbf{X}$ in Section \ref{s:construction}. Let $\mathbf{\widehat{X}}=\mathbf{\widehat{X}}(\xi)$ be $\mathbf{X}(Z)$ where $Z=\widehat{\Xi}_\xi$. Writing $\mathbf{\widehat{X}}=(\widehat{X}_1,\widehat{X}_2,\ldots)$, we recall that $\sum_{i=0}^{i_0} \widehat{X}_n(*,i)$ is the number of blocks $\mathcal N_n(\widehat{T}_\xi)$.  Recall \eqref{thick_blue},  which implies that $\mathcal N_n(\widehat{T}_\xi)\ge \alpha r_{n-M}$ on $\underline{\text{Thick}}_\alpha^*$.  In view of \eqref{eq:Cn} and \eqref{def:crossing}, the number $\mathcal C_n(\widehat{T}_\xi)$ of steps $n\to n-1$  is given by $\mathcal C(\widehat{X}_n)$. Recall \eqref{equality x(*,i) sum},  Lemma \ref{l:conditioned_no_leaf} and Corollary \ref{c:bound_Nhat}. In Section \ref{s:construction}, we called a vector $x\in \mathbb V$ leafless if $x(i,\mathfrak d)=0$ for all $0\le i\le i_0$. From this discussion, the following definition is natural.
\begin{definition}\label{def:good}
    We say that a sequence $\mathbf{x}=(x_1,x_2,\ldots)$ in $\mathbb V^{\mathbb N}$ is $\alpha$-good if the following conditions hold.
\begin{enumerate}[(i)]
    \item For all  $n\ge 1$ $x_n$ is leafless and for all $0\le i\le i_0$, $x_{n-1}(*,i)= \sum_{\sigma\in \Sigma} x_{n}(i,\sigma)$, with the convention that $x_0(*,i)=1$ if $i$ is the type of the empty block  and is $0$ otherwise. 
       \item For all $n\ge 1$, $\mathcal C(x_n)\le A r^{n}$ .
    \item  For all $n\ge 1$, 
\[
\sum_{i=0}^{i_0} x_n(*,i) \le 1+A r^{n-M}. 
\]
    \item For all $n$ large enough
\[
\sum_{i=0}^{i_0} x_n(*,i) \ge \alpha r^{n-M}. 
\]
\end{enumerate}
We write $G(\alpha)$ for the set of $\alpha$-good sequences $\mathbf{x}$.
\end{definition}

\bigskip

Note that $G(\alpha)$ depends on our set of parameters $r,A,M,L$.  We denote by $\mathbf{x}_n$ the vector $(x_1,\ldots,x_n)$. Notice that $x_n(i,\sigma)\le x_{n-1}(*,i)\le 1+A r^{n-M-1}$ for $n\ge 1$, and $x_n(*,0)\le 1+A r^{n-M}$. Hence each $x_k$, $k\le n$, takes at most $(2+Ar^{k-M})^{1+|\Sigma|(i_0+1)}$ values and 
\begin{equation}\label{bound: cardinality xn}
    \#\{ \mathbf{x}_n \mid \mathbf{x}\in G(\alpha)\}\le \prod_{k=1}^n (2+Ar^{k-M})^{1+|\Sigma|(i_0+1)} \le (2+Ar^{n-M})^{n(1+|\Sigma|(i_0+1))}.
\end{equation}
We let 
\begin{equation}\label{def:J}
    J(\mathbf{x}):= \limsup_{n\to\infty} J_n(\mathbf{x}_n),\qquad J_n(\mathbf{x}_n):=\frac{-1}{r^n} \ln \mathbb P({\mathbf{\widehat{X}}}_n=\mathbf{x}_n).
\end{equation}
Finally we let 
\begin{equation}\label{def:d}
d(\alpha):= \inf_{\mathbf{x}\in G(\alpha)} J(\mathbf{x}).
\end{equation}
It also depends on our set of parameters. If we start with the family $Z=(Z_n)_{n\ge 0}$ of Section \ref{s:c*} instead of $\Xi_\xi$, one could define similarly a family $\widehat{Z}=(\widehat{Z}_n)_{n\ge 0}$ as explained in Section \ref{s:That}. We could then define $\mathbf{\widehat{X}}$ which is associated to the leafless block process $T(\widehat{Z})$, and $d(\alpha)$ as in \eqref{def:d}. We call this setting (H) for homogeneous, since the transition probability $p_n$ of Section \ref{s:setting} is now $p_n=p=\frac{1}{1+r}$. We claim that $d(\alpha)$ is the same for these three settings. The argument reads as follows.

Recall that the transition probability $p_n$ in Section \ref{s:setting} is  $\frac{r_n-r_{n-1} }{r_{n+1}-r_{n-1}}$ in the setting (T) and $\frac{r_n-r_{n-1}+\log 4 }{r_{n+1}-r_{n-1}+\log 2}$ in the setting (BM). Since $r_n\sim r^n$, $p_n$ goes to $p$ as $n\to\infty$.  
Let $\mathbb P^{\text{H}}$ be a probability measure associated to the setting (H). Then
\begin{equation}\label{radon nikodym}
    \frac{\mathbb P(\mathbf{\widehat{X}}_n=\mathbf{x}_n)}{ \mathbb P^{\text{H}}(\mathbf{\widehat{X}}_n=\mathbf{x}_n)}=\prod_{k=0}^{n-1}\Big[\Big(\frac{p_k}{p}\Big)^{\mathcal C(x_{k+1})} \Big(\frac{1-p_k}{1-p}\Big)^{\mathcal C(x_k)} \prod_{i=0}^{i_0} \Big( \frac{\nu_i^{\text{H}}(m(\sigma)\ge 1)}{\nu_{k,i}(m(\sigma)\ge 1) } \Big)^{x_k(*,i)}\Big],
\end{equation}
where $\nu_i^{\text{H}}$ denotes the offspring law of type $i$ in the setting (H); the last product comes from the conditioning on having at least one child in the definition of $\widehat{T}$. For $\mathbf{x}\in G(\alpha)$, $\mathcal C(x_k)\le A r^{k}$ and $\sum_{i=0}^{i_0} x_k(*,i)\le 1+Ar^{k-M}\le 2Ar^k$. It follows that 
 \begin{align*}
     \Bigg|\ln     \frac{ \mathbb P(\mathbf{\widehat{X}}_n=\mathbf{x}_n)}{ \mathbb P^{\text{H}}(\mathbf{\widehat{X}}_n=\mathbf{x}_n)}\Bigg|\le A(3+r)\sum_{k=0}^{n-1}r^k \varepsilon_k,
 \end{align*}
 where the error term $ \varepsilon_k:= \max\Big\{|\log (\frac{p_k}{p})|,|\log(\frac{1-p_k}{1-p})|, \max_i \Big|\log \frac{\nu_i^{\text{H}}(m(\sigma)\ge 1)}{\nu_{k,i}(m(\sigma)\ge 1) } \Big|\Big\}$ goes to $0$ as $k\to \infty$, since $\nu_{k,i}$ depends continuously on $p_k$. Therefore 
 \begin{align*}
\limsup_{n\to\infty}  \Big|  \frac{-1}{r^n} \ln \mathbb P^{\text{H}}(\mathbf{\widehat{X}}_n=\mathbf{x}_n)-\frac{-1}{r^n} \ln \mathbb P(\mathbf{\widehat{X}}_n=\mathbf{x}_n)\Big|\le \limsup_{n\to\infty} A(3+r)\frac{1}{r^n}\sum_{k=0}^{n-1}r^k \varepsilon_k=0.
 \end{align*}
 The conclusion follows.

 \bigskip

Recall the definition of $\underline{\text{Thick}}_\alpha^*$ in Definition \ref{def:strong alpha thick}.

\begin{proposition}\label{p:hausdorff}
     Let $\alpha> 0$. For any $A$, then $M$, then $L$ large enough in that order, a.s. conditionally on $\mathcal A$,  $\underline{\text{Thick}}_\alpha^*$ has  Hausdorff dimension at most $\gamma -d(\alpha)$ if $d(\alpha)\le \gamma$ and is empty if $d(\alpha)>\gamma$.  
\end{proposition}
{\it Proof}. The Hausdorff dimension being non-random conditionally on $\mathcal A$ by Lemma \ref{l:01 tree} and Lemma \ref{l:01 comparison2} , it is enough to prove that the statement of the proposition holds with positive $\mathbb P(\cdot \mid \mathcal A)$-probability.

We first treat setting (T). We can place ourselves on the event that $\mathcal C_n(\widehat{T}_\xi) \le Ar^n$ and $\mathcal N_n(\widehat{T}_\xi)\le 1+ Ar^{n-M}$ for all rays $\xi$ by Lemma \ref{l:conditioned_no_leaf} and Corollary \ref{c:bound_Nhat}. If $\xi \in \underline{\text{Thick}}_\alpha^*$, then $\mathbf{\widehat{X}}(\xi) \in G(\alpha)$ since $\liminf \frac{1}{j}N(\xi,j)> \alpha $ implies the last condition. Hence $\mathbf{\widehat{X}}(\xi) \in \{J \ge d(\alpha)\}$ by definition of $d(\alpha)$. Therefore we only have to find an upper bound for the Hausdorff dimension of the set $\{\xi\colon \mathbf{\widehat{X}}(\xi)\in G(\alpha), J(\mathbf{\widehat{X}}(\xi))\ge d(\alpha)\}$.  Let  $\beta\ge 0$ with $\beta>\gamma-d(\alpha)$.
Let $\delta=\frac{\beta-\gamma+d(\alpha)}{4}>0$ and $k_0\ge 1$. For $u\in V_n$, let $\mathbf{\widehat{X}}(u)$ be $\mathbf{X}(\widehat{\Xi}_u)$ in the notation of Section \ref{s:construction}. In other words, it is  the vector $(x_1,\ldots,x_n)\in \mathbb{V}^{n}$ associated to the block process of $\widehat{\Xi}_u$.  Let
\[
 \Upsilon_n:=\bigcup_{\mathbf{x}_n}\{u\in V_n \colon \mathbf{\widehat{X}}(u)=\mathbf{x}_n\}
\]
where the union is taken over $\{\mathbf{x}_n \mid \mathbf{x} \in G(\alpha), J_n(\mathbf{x}_n)\ge d(\alpha)-\delta\}$. By definition of $J$, if $J(\mathbf{x})\ge d(\alpha)$, then there exists  $n\ge k_0$ such that $J_n(\mathbf{x}_n)\ge d(\alpha)-\delta$. Thus $\bigcup_{n\ge k_0} \Upsilon_n$ is a cover of  $\{\xi\colon \mathbf{\widehat{X}}(\xi)\in G(\alpha), J(\mathbf{\widehat{X}}(\xi))\ge d(\alpha)\}$. It suffices to show that 
\[
\mathbb E\Big[\sum_{n\ge k_0} \sum_{u\in \Upsilon_n} e^{-\beta r_n}\Big]<\infty.
\]
For $u\in V_n$,
\[
\mathbb P(u\in \Upsilon_n) = \sum_{\mathbf{x}_n} e^{-r^nJ_n(\mathbf{x_n})} \le e^{-r^n (d(\alpha)-\delta)} \# \{\mathbf{x}_n \mid \mathbf{x} \in G(\alpha)\} \le c^{n^2} e^{-r^n (d(\alpha)-\delta)}
\]
for some $c=c(r,A,M,L)$ by \eqref{bound: cardinality xn}. Moreover $\beta r_n \ge  (\beta-\delta)r^n$ and $\# V_n \le e^{(\gamma+\delta)r^n} $ for $n$ large enough. It yields that 
\[
\mathbb E\Big[\sum_{u\in \Upsilon_n} e^{-\beta r_n}\Big] \le c^{n^2}e^{-(\beta-3\delta+d(\alpha)-\gamma)r^n}= c^{n^2}e^{-\delta r^n}.
\]
Note that if $d(\alpha)>\gamma$, one can take $\beta=0$ hence $\Upsilon_n=\emptyset$ for $n$ large enough. The conclusion follows. The case (BM) follows the same route, by taking $\bigcup_{n\ge k_0} \bigcup_{u\in \Upsilon_n}  \mathcal D(u,s_n)$
for a cover set.  $\Box$

\section{Second moment argument}
\label{s: second moment}

In the whole section, we fix  $\alpha\in (0,100)$, $r,A>1$, $M,L\ge 2$ and $z\in \mathbb V$ a compatible vector in the sense of Definition \ref{definition:compatible} such that $\mathcal C(z)\le Ar^M$ in the notation \eqref{def:crossing} and  $I(z)<\infty$. We also fix $a\in (0,1)$ and suppose that $M$ is large enough to have
\begin{equation}\label{bound a}
200\ln(1+r)r^{-M}<\frac{a}{8}(r-1).
\end{equation}
 In Section \ref{s:frostman}, we will take  $M,L$ large, and $a$ small depending on $r$. In Section \ref{s:linear}, we will then let $A$ go to infinity and $r$ tend to $1$.

\subsection{Construction of a profile in the homogeneous case}
\label{s:profile}

To give a lower bound on the Hausdorff dimension of $\underline{\text{Thick}}_\alpha^*$, we will need to construct a particular profile $\mathbf{x}$.  Recall from Section \ref{s:d alpha} that in the setting (H), we consider the family $Z=(Z_n)_{n\ge 0}$ of Section \ref{s:c*}, i.e. the transition probability $p_n$ of Section \ref{s:setting} is $p_n=p=\frac{1}{1+r}$. 
It is associated to a family $\widehat{Z}=(\widehat{Z}_n)_{n\ge 0}$ as  in Section \ref{s:That}. Observe that the block processes $T=T(Z)$ and $\widehat{T}=T(\widehat{Z})$  are time-homogeneous multi-type Galton Watson trees with immigration. We let, in the notation of Section \ref{s:construction}, $\mathbf{X}=\mathbf{X}(Z)=(X_1,X_2,\ldots)$ and $\mathbf{\widehat{X}}=\mathbf{X}(\widehat{Z})=(\widehat{X}_1,\widehat{X}_2,\ldots)$. The next lemma gives  the profile we are looking for.  

In agreement with Section \ref{s:construction}, we call a sequence $\mathbf{x} \in \mathbb V^{\mathbb N}$ leafless if for all $0\le i\le i_0$ and $n$, $x_n(i,\mathfrak d)=0$. In other words, the block process associated to $\mathbf{x}$ has no leaves. 

\begin{lemma}\label{l:construction_y}
 There exists a leafless sequence $\mathbf{x}\in \mathbb V^{\mathbb N}$ such that for any $n$ large enough
\begin{align}\label{eq: x alpha thick}
     (1-a) \alpha r^{n-M}\le \sum_{i=0}^{i_0}x_n(*,i)\le (1+a) \alpha r^{n-M}, \qquad \mathcal C(x_n)\le (1+a)\alpha \mathcal C(z) r^{n-M}
\end{align}
and for any $n\ge 1$,  
\begin{align}\label{bound construction x}
 c_1e^{-r^{n}(\alpha I(z) + a) } \le     \mathbb P^{\text{H}}( \mathbf{X}_n= \mathbf{x}_n)\le    c_2 e^{-r^{n}(\alpha I(z)-a)}
\end{align}
where $0<c_1<c_2$  may depend on all our parameters but not on $n$.
\end{lemma}
\begin{proof}[Sketch of proof]
The construction is similar to the one of Lemma \ref{l:construction_y bis}, without labels, so we feel free to only sketch it. We refer to Lemma \ref{l:construction_y bis} for details. Let $S:=\{i:\, z(*,i)>0\}$, $\pi_i(\sigma):=\frac{rz(i,\sigma)}{z(*,i)}$ for $i\in S$ and $b_z:=\frac{rz(*,0)}{q(*)}$. Recall the definition of $\mathbb P^z$ in Section \ref{s:Pz}, under which the block process has offspring distribution $(\pi_i(\sigma))_{i,\sigma}$ and geometric random variables have mean $b_z$. By \eqref{equality x(*,i) sum}, blocks of type $i\in S$ only produce, under $\mathbb P^z$, children with types in $S$, and $(z(*,i))_{i\in S}$ is a positive left eigenvector with eigenvalue $r$ of the mean matrix $\Pi$ of $\mathbb P^z$ restricted to $S$. In particular, $\Pi^j(i,i')\le r^j\frac{z(*,i')}{z(*,i)}$ for $i,i'\in S$ and $j\ge 0$. 

Let $\varepsilon\in(0,a)$ and $k_1$ be large. We choose a leafless sequence $(x_k)_{k\le k_1}$ which is the profile so that $\mathbb P^{\rm H}(\widehat{\mathbf X}_{k_1}=\mathbf x_{k_1})>0$, and such that $x_{k_1}(*,i)=\lceil\alpha r^{k_1-M}z(*,i)\rceil$ for $i\in S$ and $x_{k_1}(*,i)=0$ for $i\notin S$. We will only use $\mathbb P^z$ for the transitions after time $k_1$. Then, for $k\ge k_1$, we let $x_{k+1}(i,\cdot):=x_k(*,i)\mu[x_k(*,i),i]$ in the notation \eqref{def: muN}, and we take for $x_{k+1}(*,0)$ the integer closest to $b_z\sum_{i,\sigma}x_{k+1}(i,\sigma)m(\sigma)$. These choices ensure that $x_{k+1}$ is close to its conditional mean under $\mathbb P^z$, when the block process has $x_k(*,i)$ blocks of type $i$ at generation $k$. By \eqref{eq:approx mu bis}, $x_{k+1}(*,\cdot)=x_k(*,\cdot)\Pi+e_{k+1}$ with $e_{k+1}$ bounded, hence
\[
x_n(*,i')=\big(x_{k_1}(*,\cdot)\Pi^{n-k_1}\big)_{i'} +\sum_{k=k_1}^{n-1} (e_{k+1}\Pi^{n-k-1})_{i'}= \alpha r^{n-M} z(*,i') + \sum_{k=k_1-1}^{n-1} (e_{k+1}\Pi^{n-1-k})_{i'}
\]
where $e_{k_1}:=x_{k_1}(*,\cdot)-\alpha r^{k_1-M}z(*,\cdot)$. The bound on $\Pi^j$ shows that $|x_n(*,i')-\alpha r^{n-M}z(*,i')|\le C r^{n-k_1}$, hence $x_n(*,i)=(1\pm\varepsilon)\alpha r^{n-M}z(*,i)$ for all $i\in S$ and $n\ge k_1$ if $k_1$ is large enough. It gives \eqref{eq: x alpha thick} by linearity of $\mathcal C$.

We turn to \eqref{bound construction x}. By the Markov property at time $k_1$, $\mathbb P^{\rm H}(\widehat{\mathbf X}_n=\mathbf x_n)=\mathbb P^{\rm H}(\widehat{\mathbf X}_{k_1}=\mathbf x_{k_1})\,\mathbb P^{\rm H}(\widehat{\mathbf X}_n=\mathbf x_n\mid \widehat{\mathbf X}_{k_1}=\mathbf x_{k_1})$, where the first factor is a positive constant. Following the lines in the proof of Lemma \ref{l:construction_y bis} (d), each transition after time $k_1$ has $\mathbb P^z$-probability at least $e^{-Ck}$, so that $\mathbb P^z(\mathbf X_n=\mathbf x_n\mid \mathbf X_{k_1}=\mathbf x_{k_1})\ge c\,e^{-Cn^2}$, where $\mathbb P^z(\cdot\mid \mathbf X_{k_1}=\mathbf x_{k_1})$ denotes the law of the block process started at time $k_1$ from the blocks of $\mathbf x_{k_1}$. By \eqref{eq:radon 3}, the Radon--Nikodym derivative $R_n$ between $\mathbb P^z(\cdot\mid \mathbf X_{k_1}=\mathbf x_{k_1})$ and $\mathbb P^{\rm H}(\cdot\mid \widehat{\mathbf X}_{k_1}=\mathbf x_{k_1})$ is given by the product in \eqref{eq:radon 3} over the generations $j>k_1$. It is constant on $\{\widehat{\mathbf X}_n=\mathbf x_n\}$ and the computation of the proof of Lemma \ref{l:construction_y bis} (e) gives $|\log R_n-\alpha I(z)r^n|\le \frac a4 r^n$ for $n$ large if $\varepsilon$ is small enough. Finally, we pass from $\widehat{\mathbf X}$ to $\mathbf X$ as in \eqref{lower_prob_T}: each block at time $k$ has at least one child with probability at least $\frac1{1+r}$. Since $\sum_i x_k(*,i)\le (1+\varepsilon)\alpha r^{k-M}\le 200\, r^{k-M}$ for $k\ge k_1$, the generations before $k_1$ only cost a constant factor, while the generations $k_1\le k\le n-1$ cost a factor at least
\[
\prod_{k=k_1}^{n-1}(1+r)^{-200\,r^{k-M}}\ge \exp\Big(-\frac{200\ln(1+r)r^{-M}}{r-1}\,r^n\Big)\ge e^{-\frac{a}{8}r^n}
\]
by \eqref{bound a}. Putting everything together yields \eqref{bound construction x}.
\end{proof}

\subsection{Perfect vertices}
\label{s:perfect}

 We go back to the settings (T) and (BM) with $r_n$, $s_n$ defined in Section \ref{s:setting}.  In the planar Brownian motion case, we take  $U_n\subset V_n$ a smaller subset so that the balls $\mathcal D(u,s_n)$, $u\in U_n$ are now disjoint. We  make the following choice in the notation of Section \ref{s:setting}. We start with $U_{-1}=U_0=U_1$ consisting of the origin. At each step $n\ge 2$, we  let $U_n$ be the points $u\in 2^{-a_{n}+100}\mathbb Z^2$ such that
 the  rectangles $B_{u,n}$ are included in $\bigcup_{v\in U_{n-1}} B_{v,n-1}$. We observe that for $u\neq v$ in $U_n$, $|u-v| \ge 100 s_n$ while we recall that $|u-u_k|<\frac{s_k}{2}$.  In setting (T), we simply let $U_n=V_n$.

\medskip

In both settings, we have a tree decorated with the random walks $\Xi_u$ defined in Section \ref{s:setting}. From each $\Xi_u$, we can construct a block process $T_u$, as explained in Section \ref{s:construction}. For $u\in U_n$, let $\mathbf{X}_n(u)=(X_1(u),X_2(u),\ldots,X_n(u))$ be $\mathbf{X}(\Xi_u)$ in the notation of that section. Let $\mathbf{x}$ be the profile constructed in Lemma \ref{l:construction_y}. We say that a vertex $u\in U_n$ is perfect if $\mathbf{X}_n(u)=\mathbf{x}_n$.  We are going to bound the second moment of the number of perfect vertices in $U_n$.

Equation \eqref{bound construction x} implies that for any  $u\in U_n$, and any $n\ge 0$, 
\begin{equation}\label{prob perfect}
    c_1 \, e^{-(\alpha I(z)+2a)r^n}\le \mathbb P(u \text{ perfect}) \le c_2\, e^{-(\alpha I(z)-2a)r^n}.
\end{equation}
The constants $0<c_1<c_2$ may depend on all parameters but not on $n$ nor on $u$. Let us justify it in the setting (BM) by computing the Radon--Nikodym derivative between $\Xi_u$ and the homogeneous random walk  of Section \ref{s:c*}. Recall the description of $\Xi_u$ in Section \ref{s:setting}. By \eqref{eq:approx_rw} and our choice of $s_n$, uniformly in $u$ and $n$,
\[
\mathbb P(\Xi_u(i+1)-\Xi_u(i)=1\,|\, (W_t,t\le \tau_u(i))) = \frac{1}{1+r}(1 + O(r^{-k}))
\]
where $k=\Xi_u(i)<n$. In a computation similar to \eqref{radon nikodym}, we notice that
\[
\frac{\mathbb P(\mathbf{X}_n(u)=\mathbf{x}_n)}{\mathbb P^H(\mathbf{X}_n=\mathbf{x}_n)} = \prod_{k=0}^{n-1}  \Big(1+O(r^{-k})\Big)^{\mathcal C(x_{k+1})} \Big(1+O(r^{-k})\Big)^{\mathcal C(x_k)}. 
\]
It remains to use that  $\mathcal C(x_k)\le (1+a)\alpha \mathcal C(z) r^{k-M}$ for all large $k$ by \eqref{eq: x alpha thick}. A similar reasoning holds in the setting (T).  We need the following result before giving the bound on the probability that two points are perfect in Lemma \ref{l:second moment}.

\begin{lemma}\label{l:uniform kernel}
    Let $\xi\in B_{0,1}$ be a point with ancestor $u_k$ in $U_k$. Write $D_k:= \mathcal D(u_k,s_k)$. For any $x\in \mathbb{R}^2$, let $\mathbb P_{x}$ be the law of the Brownian motion starting at $x$. We have as $\ell\to\infty$
\begin{align}\label{uniform kernel}
\mathbb P_x(T_{\partial D_{\ell-1}}>T_{\partial D_{\ell+1}},\, W_{T_{\partial D_{\ell+1}}} \in \mathrm{d} z) & = \frac{1}{r+1}(1+O(r^{-\ell}))\mu_{\ell+1}(\mathrm{d} z), \\\label{uniform kernel 2}
\mathbb P_x(T_{\partial D_{\ell-1}}<T_{\partial D_{\ell+1}},\, W_{T_{\partial D_{\ell-1}}} \in \mathrm{d} y) & = \frac{r}{r+1}(1+O(r^{-\ell}))\mathcal H_{D_{\ell-1}}(x,\mathrm{d}y),
\end{align}
uniformly in $\xi\in B_{0,1}$, $x\in \partial D_\ell$,  $z\in \partial D_{\ell+1}$, $y\in \partial D_{\ell-1}$, where $\mu_{\ell+1}$ is the uniform probability measure on $\partial D_{\ell+1}$, and $\mathcal H_{D_{\ell-1}}(x,\cdot)$ is the harmonic measure on $\partial D_{\ell-1}$ from $x$.
\end{lemma}
\begin{proof}
  From the choice of the sequence $s_n$, $\frac{s_{\ell} }{2}\le |x-u_{\ell+1}|\le 2s_{\ell}$ and $\mathcal D(u_{\ell+1},s_{\ell-1}/2) \subset \mathcal D(u_{\ell-1},s_{\ell-1})\subset \mathcal D(u_{\ell+1},2s_{\ell-1})$, see equation \eqref{inclusion}. We can compare the non-concentric domain $D_{\ell-1}\setminus \overline{D_{\ell+1}}$ with concentric annuli centered at $u_{\ell+1}$. The standard Poisson kernel estimate, see \cite[Section 2, pp. 92–94]{Wang1983}, in a concentric annulus then implies that, uniformly in $x\in \partial D_\ell$ and $z\in \partial D_{\ell+1}$,   
\[
   \frac{\mathbb P_x(T_{\partial D_{\ell+1}}<T_{\partial D_{\ell-1}}, W_{T_{\partial D_{\ell+1}}}\in \dd z)}{\mu_{\ell+1}(\dd z)}=   \frac{\log(4s_{\ell-1}/s_{\ell}) }{\log(2s_{\ell-1}/s_{\ell+1})}+O\Big(r^{-\ell}\Big).
\]

Recall that $s_\ell=\frac12e^{-r_{\ell}}$ and $r_\ell= r^\ell$ for $\ell$ large. It follows that
\begin{align*}
    \frac{\mathbb P_x(T_{\partial D_{\ell+1}}<T_{\partial D_{\ell-1}}, W_{T_{\partial D_{\ell+1}}}\in \dd z)}{\mu_{\ell+1}(\dd z)}=\frac{\log(s_{\ell-1}/s_{\ell})}{\log(s_{\ell-1}/s_{\ell+1})}+O\left(r^{-\ell}\right)=\frac1{r+1}\left(1+O\left(r^{-\ell}\right)\right).
\end{align*}
We get \eqref{uniform kernel}. We turn to the proof of \eqref{uniform kernel 2}. 
\[
\mathbb P_x(T_{\partial D_{\ell-1}}<T_{\partial D_{\ell+1}},\, W_{T_{\partial D_{\ell-1}}} \in \mathrm{d} y) = \mathcal H_{D_{\ell-1}}(x, \mathrm{d} y) - \mathbb P_x(T_{\partial D_{\ell-1}}>T_{\partial D_{\ell+1}},\, W_{T_{\partial D_{\ell-1}}} \in \mathrm{d} y).
\]
The strong Markov property shows that 
\[
\mathbb P_x(T_{\partial D_{\ell-1}}>T_{\partial D_{\ell+1}},\, W_{T_{\partial D_{\ell-1}}} \in \mathrm{d} y)
=
\int_{z\in \partial D_{\ell+1}} \mathbb P_x(T_{\partial D_{\ell-1}}>T_{\partial D_{\ell+1}},\, W_{T_{\partial D_{\ell+1}}} \in \mathrm{d} z)\mathcal H_{D_{\ell-1}}(z,\mathrm{d} y).
\]
The Poisson kernel density $\mathcal H_{D_{\ell-1}}(z,y)$ is $\frac{s_{\ell-1}^2-|z-u_{\ell-1}|^2 }{|z-y|^2} $. Notice that  $|x-u_{\ell-1}|\le \frac{s_{\ell-1}}{2}+s_\ell$ and $|z-x|\le s_{\ell+1}+2s_\ell$. We have
\begin{equation}\label{uniform harmonic}
 \frac{\mathcal H_{D_{\ell-1}}(z,y)}{\mathcal H_{D_{\ell-1}}(x,y)}   =\frac{s_{\ell-1}^2-|z-u_{\ell-1}|^2}{|y-z|^2}\bigg/\frac{s_{\ell-1}^2-|x-u_{\ell-1}|^2}{|y-x|^2}=1+O\left(\frac{s_{\ell}}{s_{\ell-1}}\right)
\end{equation}
uniformly in $x\in \partial D_\ell,y\in \partial D_{\ell-1},z\in \partial D_{\ell+1}$. Together with \eqref{uniform kernel}, we obtain
\[
\mathbb P_x(T_{\partial D_{\ell-1}}>T_{\partial D_{\ell+1}},\, W_{T_{\partial D_{\ell-1}}} \in \mathrm{d} y)
=
\frac{1}{r+1} (1+O(r^{-\ell}))\mathcal H_{D_{\ell-1}}(x,\mathrm{d} y).
\]
It completes the proof of \eqref{uniform kernel 2}.
\end{proof}

\medskip

\begin{lemma}\label{l:second moment}
      For both settings (T) and (BM), there exists a constant $c>0$ such that for all $n\ge 0$ and  $u,v \in U_n$ with most recent common ancestor in $U_k$, 
        \[
         \mathbb P(u,v \text{ are perfect}) \le c \, e^{\alpha I(z)r^{k+2}+ 2 a r^{k+2}}  \mathbb P(u\text{ is perfect}) \mathbb P(v\text{ is perfect}).
        \]
        The constant may depend on all parameters but not on $(n,u,v)$.
\end{lemma}
\begin{proof}
Let $u,v\in U_n$ with most recent common ancestor at generation $k$. We can suppose that $n\ge k+3$ by \eqref{prob perfect}. Consider (BM).  Write $D_\ell$ for $\mathcal D(u_\ell,s_\ell)$.  Let  $g_1$ be the hitting time by $W$ of $\partial D_{k+2}$ and for any $i\ge 1$, $d_i:=\inf\{t\ge g_i\colon W_t\in \partial D_{k+1}\}$ and $g_{i+1}:=\inf\{t\ge d_i \colon W_t \in \partial D_{k+2}\}$. It defines a sequence of stopping times until $g_{p+1}>T_{\partial \mathcal D(0,16)}$ for some $p$.   
We call configuration a realization  of the Brownian motion on $[0,g_1],[d_1,g_2], [d_2,g_3],\ldots,[d_p,T_{\partial \mathcal D(0,16)}]$. Note that the events \{$v$ is perfect\} and \{$u_{k+2}$ is perfect\} are measurable with respect to the configuration. The restriction of $\Xi_u$ on $\{k+1,k+2,\ldots,n\}$ is denoted by $\Xi_{[k+1,n]}$, and we let $\Xi_{[k+1,n]}(i)$ be the part of $\Xi_{[k+1,n]}$ corresponding to the time interval $[g_i,d_i]$. It corresponds to the piece of trajectory after the $i$-th crossing of the walk $\Xi_{[k+1,n]}$ from $k+1$ to $k+2$. Hence  $\Xi_{[k+1,n]}(i)$ starts at $k+2$ and ends at $k+1$. The Markov property implies that $\Xi_{[k+1,n]}(i),\,1\le i\le p$ conditionally on a configuration are independent, and that each conditional law  is $\mathbb{P}_{W_{g_i},W_{d_i}}$,  where for $x\in \mathbb R^2$ and $y\in \partial D_{\ell}$,  $\mathbb P_{x,y}$ denotes the law of the Brownian motion starting at $x$ conditioned on hitting $\partial D_{\ell}$ at $y$.
  Write  $\Xi$ for the walk on $\{k+1,\ldots,n\}$ associated to  $W$ under $\mathbb P_{x,y}$. Let $U$ denote a deterministic 
trajectory of the form $k+2\to k+3 \overset{U'}{\to} k+2\to k+1$ with  first step $k+2\to k+3$,  last step $k+2\to k+1$, and a trajectory $U'$ on $\{k+2,\ldots,n\}$ between them. Let $W_S$  denote the hitting point of $\partial D_{k+2}$ by $W$ when doing the last step $k+3\to k+2$ corresponding to $U'$. The extra step $k+2\to k+1$ is then a Brownian crossing from $W_S$ to $y$. By the Markov property at time $T_{\partial D_{k+3}}$ and $S$ and  Lemma \ref{l:uniform kernel} for the first equality, then \eqref{uniform harmonic} for the second equality, it yields that 
 \begin{align*}
 & \mathbb P_x(\Xi_{[k+1,n]} =U,\, W_{T_{\partial D_{k+1}}} \in \mathrm{d} y) \\
 &= \frac{r}{(r+1)^2} (1+O(r^{-k}))\int_{z \in \partial D_{k+3}, z'\in \partial D_{k+2}} \mu_{k+3}(\dd z) \mathbb P_z((\Xi_{[k+1,n]}(i),i\le |U'|)= U', W_S\in \mathrm{d} z') \mathcal H_{D_{k+1}}(z',\mathrm{d} y) \\
 &= \frac{r}{(r+1)^2} (1+O(r^{-k}))\mathcal H_{D_{k+1}}(x,\mathrm{d} y) \int_{z \in \partial D_{k+3}, z'\in \partial D_{k+2}} \mu_{k+3}(\dd z) \mathbb P_z((\Xi_{[k+1,n]}(i),i\le |U'|)= U', W_S\in \mathrm{d} z') 
 \end{align*}
 uniformly in $U$, $x\in \partial D_{k+2}$, $y\in \partial D_{k+1}$. Note that $\mathbb P_{x,y}(\Xi_{[k+1,n]} =U)= \frac{1}{\mathcal H_{D_{k+1}}(x,\mathrm{d} y)} \mathbb P_x(\Xi_{[k+1,n]} =U,\, W_{T_{\partial D_{k+1}}} \in \mathrm{d} y)$. Equation \eqref{uniform kernel 2} also shows that if $U$ is the trajectory consisting of a single step $k+2\to k+1$, then  uniformly in $x\in \partial D_{k+2}$ and $y\in \partial D_{k+1}$,
 
 \[
 \mathbb P_{x,y}(\Xi_{[k+1,n]} =U)=\mathbb P_{x,y}(T_{\partial D_{k+1}}<T_{\partial D_{k+3}}) = \frac{r}{r+1}(1+O(r^{-k})).
 \]
 We have then proved that uniformly in any trajectory $U$ from $k+2$ to $k+1$, and any  $x,x'\in \partial D_{k+2}$, $y,y'\in \partial D_{k+1}$,
\begin{equation}\label{eq_compare_different_points}
      \mathbb P_{x,y}(\Xi_{[k+1,n]}=U) = (1+O(r^{-k}))\mathbb P_{x',y'}(\Xi_{[k+1,n]}=U).
 \end{equation}
 Let $\Gamma$ and $\Gamma'$ denote two deterministic configurations, under which $u_{k+2}$ is perfect. We still write $(g_i,d_i)$ for the $(g_i,d_i)$ corresponding to $\Gamma$, and write $(g'_i,d'_i)$ for those corresponding to $\Gamma'$. Since $X_{k+2}(u)=x_{k+2}$, we know the number of blocks at time $k+2$ of each type  in $\{0,1,\ldots,i_0\}$. It implies that there is a bijection between the blocks at time $k+2$ of $\Gamma$ and those of $\Gamma'$ which preserves the types. Recall that the time intervals $[g_i,d_i]$ correspond to the visits of $k+2$, which lie between consecutive excursions below $k+2$. Hence we get a bijection $\psi$ of the indices $\{1,\ldots,p\}$ which maps the $j$-th interval $[g_i,d_i]$ of a block of $\Gamma$ to the $j$-th interval of the corresponding block of $\Gamma'$. The probability $\mathbb P( u \text{ perfect} \mid \Gamma)$ conditionally on the configuration to be $\Gamma$ is given by 
\[
\sum_{U_1,\ldots,U_p} \prod_{i=1}^p \mathbb P_{W_{g_i},W_{d_i}}(\Xi_{[k+1,n]}= U_i)
\]
where the sum runs over all family of trajectories which make $u$ perfect. From what we have proved above, it is also
\[
(1+O(r^{-k}))^p \sum_{U_1,\ldots,U_p} \prod_{i=1}^p \mathbb P_{W_{g'_{\psi(i)}},W_{d'_{\psi(i)}}}(\Xi_{[k+1,n]} =  U_i).
\]
Note that trajectories that make $u$ perfect under $\Gamma$, are the ones that will make $u$ perfect under $\Gamma'$ when applied to their image by $\psi$. It yields that the above sum is exactly $\mathbb P(u \text{ perfect }\mid \Gamma')$. So we proved that 
\[
\mathbb P(u \text{ perfect }\mid \Gamma) = (1+O(r^{-k}))^p \mathbb P(u \text{ perfect }\mid \Gamma')
\]
uniformly in $\Gamma,\Gamma'$ configurations that make $u_{k+2}$ perfect. We deduce that
\begin{align*}
\mathbb P(u,v \text{ perfect}) &= \int_{\Gamma:v,u_{k+2} \text{ perfect}} \mathbb P(u \text{ perfect} \mid \Gamma)\mathbb P(\mathrm{d}\Gamma) \\
& \le (1+O(r^{-k}))^p \Big(\inf_{\Gamma:u_{k+2} \text{ perfect}} \mathbb P(u \text{ perfect}\mid \Gamma)\Big) \mathbb P(v \text{ perfect}).
\end{align*}
On the other hand,
\[
\mathbb P(u \text{ perfect})\ge \Big(\inf_{\Gamma:u_{k+2} \text{ perfect}} \mathbb P(u \text{ perfect}\mid \Gamma)\Big) \mathbb P(u_{k+2} \text{ perfect}).
\]
We end up with 
\[
\mathbb P(u,v \text{ perfect}) \le (1+O(r^{-k}))^p \frac{\mathbb P(u \text{ perfect})\mathbb P(v \text{ perfect})}{\mathbb P(u_{k+2} \text{ perfect})}.
\]
Observe that $p$ is of order $r^k$ by \eqref{eq: x alpha thick}.  We conclude with \eqref{prob perfect}.

In setting (T), the branching property directly yields
\[
\mathbb P(u \text{ perfect} \mid v \text{ perfect})\le \mathbb P(u \text{ perfect} \mid u_{k+1} \text{ perfect})
\]
and we conclude similarly. 
\end{proof}

\section{Proof of Theorems \ref{t:strong} and \ref{t:c*}}

\label{s:lower}

In Section \ref{s:upper}, we showed that the Hausdorff dimension of $\underline{\text{Thick}}_\alpha^*$ was no larger than $(\gamma-d(\alpha))_+$. In Section \ref{s:optimal}, we  will show that when $d(\alpha)<\infty$ one can find a compatible vector $z\in \mathbb V^*$ such that $\alpha I(z)\le d(\alpha)$, hence that the Hausdorff dimension is smaller than $\gamma - \alpha \inf_{z\in \mathbb V^*} I(z)$.   In Section \ref{s:frostman}, we will show that the Hausdorff dimension  of $\underline{\text{Thick}}_{\alpha'}^*$ for $\alpha' \in (0,\frac{\alpha}{r})$ is greater than $\frac{1}{r^2}\gamma - r \alpha  \inf_{z\in \mathbb V^*}  I(z)$. We will then make the upper and lower bounds coincide in Section \ref{s:linear} by letting $A,M,L$ go to infinity  and $r\downarrow 1$ and deduce Theorems \ref{t:strong} and \ref{t:c*}.

\subsection{Construction of a good compatible vector}
\label{s:optimal}

Recall that $d(\alpha)$ defined in \eqref{def:d} is the same in  settings (T), (BM) and (H). Recall the definition of $H$ in \eqref{def:H},  of $I$ in \eqref{def:I} and of $\mathcal C(z)$ in \eqref{def:crossing}. We fix $r>1$, and $A$, $M$ and $L$ as in Proposition \ref{p:hausdorff}.

 \begin{lemma}\label{l:construction z}
       Let $\alpha>0$ with $d(\alpha)<\infty$. There exists  a compatible vector $z\in \mathbb V^*$  such that $\mathcal C(z)\le \frac{A}{\alpha}r^M$ and $I(z) \le \frac{d(\alpha)}{\alpha}$.
 \end{lemma}

  We will use the following observations in the proof.
\begin{lemma}\label{l:rate function}
    \begin{enumerate}[(i)]
        \item (Convexity) For any $z_1,z'_1,z_2,z'_2 \in \mathbb V$, and $t\in [0,1]$, 
      \begin{equation}\label{eq: convexity of H}
             H(tz_1'+(1-t)z_2' \mid tz_1+(1-t)z_2)\le t H(z'_1\mid z_1) + (1-t) H(z_2'\mid z_2).
      \end{equation}
        \item (Lower semi-continuity) The function $(z',z)\mapsto H(z'\mid z)$ is non-negative and lower semi-continuous on $\mathbb V\times \mathbb V$, and continuous on the set where it is finite.
    \end{enumerate}
\end{lemma}
\begin{proof}
     Since the relative entropy functions $H_i$ are convex, we have 
\begin{align*}
    H_i\Big(\frac{tz_1'(i,\cdot)+(1-t)z_2'(i,\cdot)}{tz_1(*,i)+(1-t)z_2(*,i)}\Big)\le \frac{tz_1(*,i)H_i\Big(\frac{z_1'(i,\cdot)}{z_1(*,i)}\Big) }{tz_1(*,i)+(1-t)z_2(*,i)}+\frac{(1-t)z_2(*,i)H_i\Big(\frac{z_2'(i,\cdot)}{z_2(*,i)}\Big) }{tz_1(*,i)+(1-t)z_2(*,i)}.
\end{align*}
The analogous inequality holds for $H_{\mathbf G}$. We deduce   \eqref{eq: convexity of H} by definition of $H(z'|z)$. To prove the second statement, let $K$ be the set of $(z',z)$ such that $z,z'$ are leafless, $\sum_{\sigma\in\Sigma}z'(i,\sigma)=z(*,i)$ for all $i$, and $z'(i,\sigma)=0$ whenever $p(i,\sigma)=0$. It is a closed set, and $H=\infty$ outside $K$. On $K$, $\frac{z'(i,\cdot)}{z(*,i)}$ is a probability measure on $\Sigma$, hence $H_i\ge 0$, and $H_{\mathbf G}\ge 0$, so that $H\ge 0$. Moreover, following \eqref{def:Hi}, we write on $K$
\begin{align*}
    z(*,i)H_i\Big(\frac{z'(i,\cdot)}{z(*,i)}\Big)=\sum_{\sigma\in \Sigma}z'(i,\sigma)\log (z'(i,\sigma))- z(*,i)\log (z(*,i))- \sum_{\sigma\in \Sigma} z'(i,\sigma) \log (p(i,\sigma)),
\end{align*}
and, with $x=z'(*,0)$ and $q=q(*)$,
\begin{align*}
    q H_{\mathbf G}\Big(\frac{x}{q}\Big)= x\log x-(x+q)\log(x+q)+q\log q-x\log p_{\mathbf G}-q\log(1-p_{\mathbf G}),
\end{align*}
which coincides with $x\log \frac1{p_{\mathbf G}}$ when $q=0$. Since $t\mapsto t\log t$ is continuous on $[0,\infty)$ and $q(*)$, $z(*,i)$ are linear in $(z',z)$, $H$ is continuous on $K$. Since $K$ is closed and $H=\infty$ outside $K$, $H$ is lower semi-continuous.
\end{proof}

 \begin{proof}[Proof of Lemma \ref{l:construction z}]
      We consider setting (H). Let $\delta>0$. By the definition of $d(\alpha)$, one can find $\mathbf{x}\in G(\alpha)$ such that $J(\mathbf{x})\le d(\alpha)+\delta$. By the branching property of $\widehat{T}$, for all $n\ge 2$,
\begin{align*}
& \mathbb P( \mathbf{\widehat{X}}_n= \mathbf{x}_n \mid \mathbf{\widehat{X}}_{n-1}
 = \mathbf{x}_{n-1})
 \\
 &= \mathbb {P}\Big(\sum_{i=1}^{q_n} \mathbf{G}_i=x_n(*,0)\Big)\prod_{i=0}^{i_0} \mathbb P(\widehat{X}_{n}(i,\cdot)=x_n(i,\cdot) \mid \widehat{X}_{n-1}(*,i)=x_{n-1}(*,i))
\end{align*}
where $\mathbf{G}_i$ are the geometric r.v.  of Section \ref{s:c*} and   $q_n=\sum_{0\le i\le i_0} \sum_{\sigma\in \Sigma} x_n(i,\sigma)m(\sigma)$. By the Chernoff bound,
\[
\mathbb {P}\Big(\sum_{i=1}^{q_n} \mathbf{G}_i=x_n(*,0)\Big) \le e^{-q_n H_{\mathbf G}(x_n(*,0)/q_n)}
\]
while by \cite[Lemma 2.1.9]{dembo2009large},
\[
\mathbb P(\widehat{X}_{n}(i,\cdot)=x_n(i,\cdot) \mid \widehat{X}_{n-1}(*,i)=x_{n-1}(*,i))  \le e^{-x_{n-1}(*,i) H_i(x_n(i,\cdot)/x_{n-1}(*,i))}.
\]
In view of \eqref{def:H}, it proves that
\[
\mathbb P( \mathbf{\widehat{X}}_n= \mathbf{x} _n\mid \mathbf{\widehat{X}}_{n-1}
 = \mathbf{x}_{n-1}) \le e^{- H(x_{n}\mid x_{n-1})}.
\]
With the notation \eqref{def:J}, we arrive at
\[
J_n(\mathbf{x}_n) \ge \frac{1}{r^n}\sum_{k=2}^{n} H(x_k\mid x_{k-1}).
\]
 Write $z_{k}=\frac{x_k}{r^{k-M}}$, $k\ge 1$. Definition \ref{def:good} then implies that for all $0\le i\le i_0$ and all $n\ge 1$, 
    \begin{align}\label{compatibility z}
        z_{n}(*,i) &= r \sum_{\sigma\in \Sigma} z_{n+1}(i,\sigma),\\
   \label{bound z A}
    \sum_{i=0}^{i_0} z_n(*,i) & \le A+\frac{1}{r^{n-M}}, \qquad  \mathcal C(z_n) \le Ar^M, 
\end{align}
and for all $n$ large enough,
   \begin{equation}\label{bound zk*}
\sum_{i=0}^{i_0} z_n(*,i) \ge \alpha. 
\end{equation}
Notice that for all $0\le i\le i_0$, $\sigma\in \Sigma$ and $k\ge 2$,
 \begin{equation}\label{bound zk j sigma}
     z_k(i,\sigma)\le \frac{1}{r}z_{k-1}(*,i) \le \frac{A}{r}+\frac{1}{r^{k-M}}
 \end{equation}
 by \eqref{compatibility z} and \eqref{bound z A}.  Together with the fact that 
 \begin{equation}\label{bound zk(*,0)}
 z_k(*,0)\le A+\frac{1}{r^{k-M}}
 \end{equation}
  by \eqref{bound z A}, it implies that the sequence $(z_k,\,k\ge 1)$ is bounded.  
We  observe that
\[
H(x_k\mid x_{k-1}) = H(r^{k-M}z_{k}\mid r^{k-1-M}z_{k-1})=r^{k-1-M}H(rz_k \mid z_{k-1}).
\]
Therefore
\[
J_n(\mathbf{x}_n) \ge \sum_{k=0}^{n-2}\frac{1}{r^{k+1+M}} H(rz_{n-k} \mid z_{n-k-1}).
\]
 
 Let $\mathbf{z}^n=(z_n,z_{n-1},\ldots,z_1)$. By compactness, one can find a convergent subsequence $\mathbf{z}^{\varphi(n)}$ towards a limit $\mathbf{z}'$.  By Fatou's lemma and Lemma \ref{l:rate function} (ii), we get
\[
J(\mathbf{x}) \ge \sum_{k=1}^\infty \frac{1}{r^{k+M}} H(rz'_{k}\mid z'_{k+1}).
\]
We have proved that 
\[
    I^0(\mathbf{z'}):=\sum_{k=1}^\infty \frac{1}{r^{k+M}} H(rz'_{k}\mid z'_{k+1}) \le J(\mathbf{x})\le d(\alpha)+\delta.
\]
Note that $I^0$ is convex by Lemma \ref{l:rate function} (i). Let $\Theta_\ell$ be the shift operator $\Theta_\ell\, \mathbf{x}=(x_{\ell+1},x_{\ell+2},\ldots)$ for any sequence $\mathbf{x}=(x_1,x_2,\ldots)\in \mathbb V^{\mathbb  N}$. Using the convergent subsequence $\Theta_\ell \,\mathbf{z}^{\varphi(n)}$ instead of $\mathbf{z}^{\varphi(n)}$, we see that for any $\ell\ge 0$
\begin{equation}\label{I0 Theta}
    I^0(\Theta_\ell \,\mathbf{z'} )\le d(\alpha)+\delta.
\end{equation}
For each $\delta>0$, we have thus constructed a sequence $\mathbf{z}'_\delta$ which verifies \eqref{I0 Theta}. By compactness, we can find a convergent subsequence $\mathbf{z}'_{\delta_k}$ where $\delta_k\to 0$. We let $\mathbf{y}$ be the limit. By lower-semi continuity of $I^0$, we can therefore get rid of $\delta$ in \eqref{I0 Theta} and assume that $I^0(\Theta_\ell \, \mathbf{y})\le d(\alpha)$. 

The sequence $\mathbf{y}^m:= \frac{1}{m}\sum_{\ell=0}^{m-1} \Theta_\ell \mathbf{y}$ has a limit $\mathbf{\tilde y}$ along a subsequence by compactness. By the convexity  and lower semi-continuity of the function $I^0$, we have $I^0( \mathbf{\tilde y})\le d(\alpha)$. For any $0\le i\le i_0$ and $\sigma\in \Sigma$, 
\[
     | y^m_{1}(i,\sigma)-y^m_{2}(i,\sigma)|=     \frac{1}{m} | y_{1}(i,\sigma)- y_{m+1}(i,\sigma)|\le   \frac{2A }{mr}
\]
by \eqref{bound zk j sigma}, which goes to $0$ as $m$ goes to $\infty$. Hence $\tilde y_1(i,\sigma)=\tilde y_2(i,\sigma)$. Similarly, $\tilde y_1(*,0)=\tilde y_2(*,0)$ using \eqref{bound z A}. It proves that $\tilde y_1=\tilde y_2$ and an analogous proof shows that $\tilde y_\ell$ is actually constant. By \eqref{bound zk*}, $\beta:=\sum_{j=0}^{i_0} \tilde y_1(*,j) \ge \alpha$. We then define $z:=\frac{1}{\beta}\tilde y_1 \in \mathbb V$.  
Equation \eqref{compatibility z} shows that 
\[
 r \sum_{\sigma\in \Sigma} \tilde y_{1}(j,\sigma) = \tilde y_{2}(*,j)=  \tilde y_{1}(*,j).
\]
Hence $z$ is a  compatible vector. It also satisfies $\mathcal C(z)\le Ar^M/\beta\le Ar^M/\alpha$ by \eqref{bound z A}. Finally we compute that
\[
I^0(\mathbf{\tilde y})=\sum_{k=1}^\infty \frac{1}{r^{k+M}} H(r \tilde y_{k}\mid \tilde y_{k+1})=I( \tilde y_1)
\]
in the notation \eqref{def:I}, where we used that $\tilde y_k$ is constant. We conclude by observing from the expression of $H$ in \eqref{def:H} that $I(z)=\frac{1}{\beta}I(\tilde y_1)\le \frac{d(\alpha)}{\alpha}$.
\end{proof}

\subsection{Frostman measure}
\label{s:frostman}
We  give a lower bound on the Hausdorff dimension of $\underline{\text{Thick}}_\alpha^*$ using the results of Section \ref{s: second moment}.  We use the convention that the Hausdorff dimension of the empty set is $0$.

\begin{proposition}\label{prop_haus_lower}
    Let $\alpha\in (0,100)$, $r,A>1$ and  $\alpha'\in (0,\frac{\alpha}{r})$.  For any $M$ then $L$ large enough in that order,  the Hausdorff dimension of $\underline{\text{Thick}}_{\alpha'}^*$ is conditionally on $\mathcal A$ greater than $\frac{1}{r^2}\gamma - r \alpha I(z)$ where $z$ is any compatible vector in the sense of Definition \ref{definition:compatible} such that $\mathcal C(z)\le Ar^M$. 
\end{proposition}
\begin{proof} 
We first consider setting (BM). We fix $\alpha\in (0,100)$, $r,A>1$,  $\alpha'\in (0,\frac{\alpha}{r})$.  Recall that the Hausdorff dimension is constant conditionally on $\mathcal A$ by Lemma \ref{l:01 tree} and \ref{l:01 comparison2} , so we only have to prove the lower bound on an event with positive $\mathbb P(\cdot | \mathcal A)$-probability.  We keep the setting of Section \ref{s:perfect}. Let $\partial U$ be the points $\xi \in B_{0,1}$ whose ancestor  $u_n$ at generation $n$ is in $U_n$ for any $n$.  We defined a consistent family of walks $\Xi_{\xi}$ in Section \ref{s:setting}, from which we can define a block process $T_\xi=T(\Xi_\xi)$ in the notation of Section \ref{s:construction}.   Let $a\in (0,\frac{1}{2}(1-r\frac{\alpha'}{\alpha}))$ such that  $\frac{\gamma}{r}-2ar>\frac{\gamma}{r^2}$. Choose $M$ which satisfies \eqref{bound a}. By Lemma \ref{l:bound_tree}, let $L$ be large enough so that 
\[
 \frac{1}{L}\sum_{j=0}^{M-2} (1+a) A r^{-j}<a. 
\]
 Our parameters $(\alpha,a,r,A,M,L)$ are now chosen and we can apply the results of Section \ref{s: second moment}. Let $z$ be a compatible vector such that $\mathcal C(z)\le Ar^M$. Assume without loss of generality that $\frac{1}{r}\gamma> r\alpha I(z)+2ar$. The constants $c>0$ below may depend on all these parameters and vary from line to line.

 Let  $\mathbf{x}$ be the leafless sequence constructed in Lemma \ref{l:construction_y}.  Recall the definition of perfect vertices in Section \ref{s:perfect}.  We call a point $\xi\in \partial U$ perfect if for any $n\ge 1$, its ancestor $u_n\in U_n$ at level $n$ is perfect. From the discussion in Section \ref{s:construction}, we see that $\sum_{i=0}^{i_0} x_n(*,i)=\mathcal{N}_n(T_\xi)$ if $\xi$ is perfect. Since $\mathcal N_n=\mathcal N^{\text{blue}}_n+\mathcal N^{\text{red}}_n$,  \eqref{eq: x alpha thick} and Lemma \ref{l:bound_tree} imply that for $n$ large enough 
\[
\mathcal N^{\text{blue}}_n(T_\xi) = \sum_{i=0}^{i_0} x_n(*,i) - \mathcal N_{n}^{\text{red}}(T_\xi)\ge \alpha(1-2a) r^{n-M}.
\]
Notice that $\alpha'<\frac{\alpha(1-2a)}{r}$. We deduce from Lemma \ref{l:explanation no leaf}, see the remark after \eqref{thick_blue}, that $\xi\in \underline{\text{Thick}}_{\alpha'}^*$. In other words, the set $\bigcap_{n=0}^\infty \bigcup_{u \in U_n \text{ perfect} } B_{u,n}$ is a subset of $\underline{\text{Thick}}_{\alpha'}^*$. It is also the case when the rectangles $B_{u,n}$ are closed. 
We then let $F=F(\omega)=\bigcap_{n=1}^\infty F_n$ with $F_n:=\bigcup_{u \in U_n \text{ perfect} } \overline{B}_{u,n}$.
Therefore it suffices to give a lower bound on the dimension of $F$. We mimic the arguments of \cite[Section 3]{DPRZ01}. We define  the measure $\nu_n$ on $F_n$ as, for any Borel set $D\subset \mathbb R^2$, 
    \begin{align*}
   \nu_n(D)=  \frac{1}{d_n|U_n|}\sum_{u\in U_n} \text{Leb}(D\cap B_{u,n}) \frac{\textbf{1}_{\{u \text{ is perfect}\}}}{\mathbb P(u \text{ is perfect})}
    \end{align*}
 where $d_n=\text{Leb}(B_{u,n})$. The expected mass of $\nu_n$, $\mathbb E[\nu_n(\mathbb R^2)]$, equals $1$. Its second moment is given by 
    \begin{align*}
        \mathbb E[\nu_n(\mathbb R^2)^2] &  = \frac{1}{|U_n|^2} \sum_{u\neq v\in U_n}  \frac{\mathbb P(u,v \text{ perfect})}{\mathbb P(u \text{ perfect})\mathbb P(v \text{ perfect})} + \frac{1}{|U_n|^2}\sum_{u\in U_n} \frac{1}{\mathbb P(u \text{ perfect})}\\
        & \le \frac{c}{|U_n|^2} \sum_{k=1}^{n-1}\#\{u,v \in U_n :u\land v \in U_k\}  e^{\alpha I(z) r^{k+2} +2a r^{k+2} } + \frac{c}{|U_n|}e^{(\alpha I(z)+2 a)r^n}
        \end{align*}
       where we used Lemma \ref{l:second moment} and Equation \eqref{prob perfect}, while $u\land v$ denotes the most recent common ancestor of $u$ and $v$. Let $\gamma'<\gamma$ and recall that $\gamma=2$ in setting (BM). We observe that $|U_n|\ge c e^{\gamma' r^n}$ and
       \[
       \#\{u,v \in U_n :u\land v \in U_k\} \le c |U_n|^2 e^{-\gamma' r^k}.
       \]
We get that  $\mathbb E[\nu_n(\mathbb R^2)^2]$  is bounded in $n$ as long as $ \gamma' > (\alpha I(z) + 2 a)r^2$. Note that  on $\mathcal A^c$, the Brownian motion does not hit $\partial U$, hence $\nu_n(\mathbb{R}^2)=0$ for $n$ large enough. Since $\nu_n(\mathbb R^2)$ is bounded in $L^2$, we deduce that $\mathbb E[\nu_n(\mathbb R^2) {\bf 1}_{\mathcal A}]\to 1$. By the Paley--Zygmund inequality, there exist $b,c>0$ such that for any $n$ large enough,  $\mathbb P(b^{-1}\ge \nu_n(\mathbb R^2)\ge b \mid \mathcal A )>c$. We then take $0<h< \frac1{r}(\gamma' -(\alpha I(z)+2a)r^2)<\gamma$. The $h$-energy of $\nu_n$ is 
\[
    \mathcal{G}_h(\nu_n) = \int_{\xi,\xi'\in \mathbb{R}^2} |\xi-\xi'|^{-h} \nu_n(\textrm{d} \xi)\nu_n(\mathrm{d}\xi') .
\]
Observe that for $u\neq v$, $n\ge 2$ and $\xi\in B_{u,n}$, $\xi' \in B_{v,n}$, we have that $|\xi-\xi'| \ge |u-v| - |u-\xi|-|v-\xi'| \ge \frac{1}{2}|u-v|$. Indeed $|u-v|\ge 4 s_n$ while $|u-\xi|,|v-\xi'|\le s_n$. Moreover, $\frac{1}{d_n^2}\int_{B_{u,n}\times B_{u,n} }{|\xi-\xi'|^{-h} \textrm{d} \xi \textrm{d} \xi'}=c s_n^{-h}$.  Therefore the expectation of $\mathcal{G}_h(\nu_n)$ is smaller than
\[
\frac{c}{|U_n|^2}\sum_{u\neq v\in U_n} |u-v|^{-h}\frac{\mathbb P(u,v \text{ perfect})}{\mathbb P(u \text{ perfect})\mathbb P(v \text{ perfect})}+\frac{c}{|U_n|^2} \sum_{u\in U_n} \frac{e^{h r_n}}{\mathbb P(u \text{ perfect})}.
\]
If $u,v\in U_n$ and $u\land v \in U_k$, then $|u-v|\ge |u_{k+1}-v_{k+1}|- |u-u_{k+1}|-|v-v_{k+1}| \ge 2 s_{k+1}$.
We obtain
\[
\mathbb E[\mathcal{G}_h(\nu_n)]
\le 
c\sum_{k=1}^{n-1}  e^{h r_{k+1}-\gamma'r^k+\alpha I(z) r^{k+2} + 2a r^{k+2} } + c e^{hr_n-\gamma' r^n+(\alpha I(z)+2a)r^n}
\]
which is bounded in $n$ indeed.  Thus $ \inf_n \mathbb P(\mathcal{G}_h(\nu_n)\le d \mid \mathcal A)$ can be made arbitrarily close to $1$ by taking $d<\infty$ large. Let 
\begin{align*}
    \mathcal{E}_n:=\{\omega: b^{-1}\ge \nu_n(\mathbb R^2)\ge b,\mathcal{G}_h(\nu_n)\le d\}
\end{align*}
and $\mathcal{E}:=\limsup_n \mathcal{E}_n$. We have $\mathbb P(\mathcal{E}\mid \mathcal A)>0 $ for $d$ sufficiently large. For $\omega\in \mathcal{E}$, a subsequence of $\nu_{n}$ has a limit $\rho_{\omega}$ which is a finite measure with positive mass and finite $h$-energy. Since $\nu_n$ is supported on the closed set $\bigcap_{p=1}^k F_p$ for $k\le n$, $\rho_{\omega}$ is supported on $\bigcap_{p=1}^k F_p$, hence also on $F$.  Thus, with positive $\mathbb P(\cdot\mid \mathcal A)$-probability, the Hausdorff dimension of $\underline{\text{Thick}}_{\alpha'}^*$  is at least $\frac{1}{r}(\gamma' - (\alpha I(z) +2a)r^2) $. Since $\gamma'$ can be taken arbitrarily close to $\gamma$ respectively, it settles the case (BM). The (T) setting is dealt with similarly, by looking at rays $\xi$ instead of points, and using the metric $d(\xi,\xi')=e^{-|\xi\land \xi'|}$. 
\end{proof}

\subsection{Linearity of the Hausdorff dimension}
\label{s:linear}

Write the Hausdorff dimension, conditionally on $\mathcal A$, of $\underline{\text{Thick}}_\alpha^*$ as $\gamma-c(\alpha)$. Recall that by convention the Hausdorff dimension of the empty set is $0$. Note that by \cite[Section 6]{BBK}, (the argument works for both settings)
the set is empty when $\alpha>e\gamma$, hence one can suppose that $\alpha \in (0,100)$ without loss of generality.

\medskip

For $r>1$ and  $A,M,L$ large enough, we defined a constant $d(\alpha)$ in \eqref{def:d}, a profile $z=z(\alpha)$ in Lemma \ref{l:construction z} with $I(z)\le \frac{d(\alpha)}{\alpha}$, showed in Proposition \ref{p:hausdorff} that $\underline{\text{Thick}}_\alpha^*$ had Hausdorff dimension at most $(\gamma-d(\alpha))_+$, and in Proposition \ref{prop_haus_lower} that for $\alpha'\in (0,\frac{\alpha}{r})$, $\underline{\text{Thick}}^*_{\alpha'}$ had dimension greater than $\frac{1}{r^2}\gamma- r\alpha I(z)$. In particular, if $d(\alpha)\le \gamma$,
\begin{equation}\label{comparison d I}
  \alpha I(z) \le d(\alpha)\le c(\alpha), \qquad c(\alpha')\le \frac{r^2-1}{r^2}\gamma+ r \alpha I(z) \le \frac{r^2-1}{r^2}\gamma+r d(\alpha).
\end{equation}

As in Theorem  \ref{t:c*}, the second statement of the next lemma is a short way to say that 
\[\lim_{r\downarrow 1}\limsup_{A\to\infty}\limsup_{M\to\infty}\limsup_{L\to\infty}, \qquad \lim_{r\downarrow 1}\liminf_{A\to\infty}\liminf_{M\to\infty}\liminf_{L\to\infty}\] of both $d(\alpha)$ and $\alpha I(z(\alpha))$ are equal to $c(\alpha)$.
\begin{lemma}\label{l:c*}
    There exists a constant $c^*>0$ such that $c(\alpha)=\min(c^*\alpha,\gamma)$ for all $\alpha >0$. Moreover, for any $\alpha \in (0,\frac{\gamma}{c^*})$, $c(\alpha)$ is the limit  as $L$, $M$, $A$ go to infinity in that order then $r\downarrow 1$  of both $d(\alpha)$ and $\alpha I(z(\alpha))$.  
\end{lemma}
\begin{proof}
   The set $\underline{\text{Thick}}_{\alpha}^*$ is non-increasing in $\alpha$ hence $c(\alpha)$ is non-decreasing.  
   Let $\alpha_1>0$ be a continuity point of $c(\alpha)$ with $c(\alpha_1)<\gamma$. It exists since $c(\cdot)$ has at most countably many discontinuity points, and since, by Proposition \ref{prop_haus_lower} applied to some compatible vector $z$ with $I(z)<\infty$, $c(\alpha')\le \frac{r^2-1}{r^2}\gamma+r\alpha I(z)<\gamma$ for  $\alpha$ small enough and $\alpha'\in(0,\frac{\alpha}{r})$.  Proposition \ref{p:hausdorff} implies that $d(\alpha_1)\le \gamma$. Equation \eqref{comparison d I} shows that $d(\alpha_1)$ has limit $c(\alpha_1)$. Let $\alpha_2 \in (0,100)$. Suppose $r,A,M,L$ are as in Proposition \ref{p:hausdorff}  for $\alpha_i$, $i=1,2$. We also suppose that $M,L$ are large so that Proposition \ref{prop_haus_lower} holds for $A/\alpha_1$ instead of $A$ for both $\alpha_i$, $i=1,2$. Let $z=z(\alpha_1)$ be the compatible vector $z\in \mathbb V$ associated to $\alpha_1$ by Lemma \ref{l:construction z}. It satisfies $\mathcal C(z)\le \frac{A}{\alpha_1}r^M$. Apply  Proposition \ref{prop_haus_lower}  with $A$ replaced by $A/\alpha_1$. Passing to the limit, $\alpha_1 I(z)\to c(\alpha_1)$ by another use of \eqref{comparison d I}. By Proposition  \ref{prop_haus_lower}, for any $\alpha'\in (0,\frac{\alpha_2}{r})$, $c(\alpha')\le \frac{r^2-1}{r^2}\gamma+ r \alpha_2  I(z)$.  We deduce that for any $\alpha'\in (0,\alpha_2)$,
    \begin{equation}\label{c(alpha-)}
           c(\alpha')\le \frac{\alpha_2}{\alpha_1}c(\alpha_1).
    \end{equation}
     Suppose that $\alpha_2$ is another continuity point of $c(\alpha)$ with $c(\alpha_2)<\gamma$. We then send $\alpha'\uparrow \alpha_2$ to get $c(\alpha_2) \le \frac{\alpha_2}{\alpha_1}c(\alpha_1)$.  By symmetry $\frac{c(\alpha_1)}{\alpha_1}=\frac{c(\alpha_2)}{\alpha_2}$. We proved that $\frac{c(\alpha)}{\alpha}$ is constant over all continuity points $\alpha>0$ such that $c(\alpha)<\gamma$. Since $c(\alpha)$ is non-decreasing, it implies that $c(\alpha)$ is continuous and linear as long as $c(\alpha)<\gamma$.  
    Write $c(\alpha)=c^*\alpha$ when $c(\alpha)<\gamma$. At a point $\alpha<\frac{\gamma}{c^*}$, \eqref{c(alpha-)} implies that $c(\alpha-)\le \frac{\alpha}{\alpha_1}c(\alpha_1)= \alpha c^*<\gamma$. It shows that $c(\alpha)=c^*\alpha$ for all $\alpha <  \frac{\gamma}{c^*}$ and is equal to $\gamma$ afterwards. 
    The rest of the statement is a consequence of the continuity of $c(\alpha)$ and \eqref{comparison d I}. Note that the set is empty when $\alpha>\frac{\gamma}{c^*}$ by Proposition \ref{p:hausdorff}.
\end{proof}

\medskip

We deduce Theorem \ref{t:c*}, hence also Theorem \ref{t:strong}.

\begin{proof}[Proof of Theorem  \ref{t:c*}]
We first give the representation of $c^*$ in Theorem \ref{t:c*}. Fix $\alpha_0\in (0,\frac{\gamma}{c^*})$, so that $c(\alpha_0)=c^*\alpha_0<\gamma$ by Lemma \ref{l:c*}, and let $\iota:=\inf_{\{z\in \mathbb V^*\colon \mathcal C(z)\le Ar^M\}} I(z)$. On the one hand, Proposition \ref{prop_haus_lower} applied to compatible vectors $z$ such that $\mathcal C(z)\le Ar^M$ gives $c(\alpha')\le \frac{r^2-1}{r^2}\gamma+r\alpha_0\iota$ for any $\alpha'\in(0,\frac{\alpha_0}{r})$. On the other hand, Lemma \ref{l:construction z} applied with $\alpha_0A$ in place of $A$  gives a compatible vector $z$ such that $\mathcal C(z)\le Ar^M$ and $\alpha_0 I(z)\le d(\alpha_0)\le c(\alpha_0)$ by \eqref{comparison d I}, where $d(\alpha_0)$ is computed with $\alpha_0 A$ in place of $A$. Hence $\alpha_0\iota\le c^*\alpha_0$.
Letting $L,M,A$ go to infinity in that order then $r\downarrow 1$, and using the continuity of $c$ at $\alpha_0$, we get that $\iota$ converges to $c^*$, which is the claim.

 In view of Lemma \ref{l:c*}, we only need to show that $\underline{\text{Thick}}_{\alpha}^*$ is empty when $\alpha>\frac{\gamma}{c^*}$ to complete the proof of the theorem. By the representation of $c^*$, if $\alpha>\frac{\gamma}{c^*}$, one can find $r>1$ such that  $\inf_{\{z\in \mathbb V^*\colon \mathcal C(z)\le Ar^M\}} \alpha I(z)> \gamma$ for $A,M,L$ large (in the usual order). By Lemma \ref{l:construction z}, it implies that $d(\alpha)> \gamma $, hence $\underline{\text{Thick}}_{\alpha}^*$ is empty by Proposition \ref{p:hausdorff}.
\end{proof}

\section{Lower bound on the dimension of $\text{Thick}_\alpha$ }
\label{s:true}

We give the lower bound of Theorem \ref{t:main} on the set $\text{Thick}_\alpha$. The proof for  Theorem \ref{t:main2} is similar  so we omit it.

The strategy is the following. We construct a labeled block process whose population grows at the correct rate (Section \ref{s:label}). Labels correspond to circles whose radii are shifted between $s_k$ and $s_{k+1}$. We control the position of the tops of the excursions in Section \ref{s:intermediate levels}. In Section \ref{s:exact thickness}, we show that the shifts make the number of excursions hitting $\partial \mathcal D(x,e^{-t})$ asymptotically linear in $t$. Perfect points therefore have an exact thickness.

In the whole section, we fix a small real number $a\in (0,\frac16)$. In view of Lemma \ref{l:c*} and Section \ref{s:Pz}, we can choose, in this order,  $r\in(1,1+a)$, $A>1$, $M\ge 2$, $L\ge 2$ and $z\in \mathbb V$ a compatible vector in the sense of Definition \ref{definition:compatible} such that $\mathcal C(z)\le Ar^M$, $I(z)\le c^*+a$, and such that the parameters satisfy
\begin{align}
\ln(1+r)\,r^{-M}  &\le \frac{a}{2}(r-1), \label{bound a'} \\
    \frac{Ar^M}{L}\sum_{j=0}^{M-2} r^{-j} &\le \frac{a}{4}.\label{bound L}
\end{align}
Equation \eqref{bound a'} only requires $M$ to be large given $r$, and \eqref{bound L} only requires $L$ to be large given $(r,A,M)$. Recall from Lemma \ref{l:positive} that we can suppose that the mean matrix $\Pi$ of  the block process under $\mathbb P^z$ is positive regular. We recall that $r_n=r^n$ for $n$ large enough. Finally, we fix $\alpha>0$. We stress that the parameters $(a,r,A,M,L,z)$ do not depend on $\alpha$.

\subsection{Labeled block process}
\label{s:label}

 The goal of this section is to produce a block process as in Section \ref{s:profile} in which we add some labels which will be roughly evenly distributed in the population (Lemma \ref{l:construction_y bis}). In the next section we will associate each label to an intermediate radius between $s_n$ and $s_{n+1}$. A block of a given label will be associated to excursions rooted at the related radius. An excursion of the block process records the trace of a Brownian excursion on nested circles. We will also need some extra information. Whether an excursion hits some intermediate circle will be recorded in a Bernoulli random variable in the next section. Lemma \ref{control minima} shows that the number of such excursions is controlled by its mean.

\medskip

First, we give labels to the blocks of $T$.  A label will be of the form $\ell=(\ell_1,\ell_2,\ldots,\ell_m)$ where $\ell_i\in \{0,1\}$. We will update labels at times $k_1<k_2<\ldots$  Blocks before time $k_1$ have  label $\emptyset$.  Suppose that labels at time $k_m-1$ are defined. At time $n=k_m$, for each  label $\ell$, we look at the $X_n(\ell,*,i)$ blocks $b_1,\ldots,b_{X_n(\ell,*,i)}$ of type $i$ whose parents have label $\ell$, chronologically ordered. Let $\tau^{\ell,i}_m$ be a uniform permutation of $\{1,\ldots,X_n(\ell,*,i)\}$, where the permutations $\tau_m^{\ell,i}$ are independent and independent of $T$. We assign label $(\ell,0)$ to the blocks $b_{\tau(1)},\ldots,b_{\tau(\lfloor X_n(\ell,*,i)/2\rfloor)}$, with $\tau=\tau^{\ell,i}_m$, and label $(\ell,1)$ to the remaining blocks.
It defines the labels at time $k_m$.
Between the shifting times, blocks inherit the labels of their parents. We set $k_0=-1$ for convenience.

 \medskip
We then define the analog of $\mathbf{X}$ of Section \ref{s:profile} in our case.  For each type $0\le i\le i_0$ and label $\ell$, we let $X_n(\ell,i,\sigma)$ be the number of blocks at time $n-1$ of type $i$ and label $\ell$ which give progeny $\sigma$, and $X_n(\ell,*,0)$ be the number of type $0$ immigrants at time $n$ which were born from a block with label $\ell$. This defines a sequence $\mathbf{X}^{\mathfrak l}$ with $n$-th element being a collection of vectors $X_n(\ell,\cdot)\in \mathbb V$ indexed by the labels $\ell$ present at time $n$. 

For such a sequence $x^{\mathfrak {l}}$, we have that $x_n(\ell) \in \mathbb V$ hence one can still define $x_n(\ell,*,j)$ as in \eqref{not:V}. In words, $X_n(\ell,*,j)$ is the number of blocks of type $j$  at time $n$ whose parent has label $\ell$. We let $\mathcal L_n$ be the labels at time $n$, and $\mathfrak{l}_n:=\#\mathcal L_{n-1}$ be the number of labels at time $n-1$, which is $2^{m}$ if $k_m<n\le k_{m+1}$. Thus $X_n(\ell,i,\sigma)$ and $X_n(\ell,*,j)$ are indexed by $\ell\in \mathcal{L}_{n-1}$.  For $\ell\in\mathcal L_n$, we also write $X_n(\ell,*,j)$ for the number of blocks of type $j$ at time $n$ with label $\ell$. Both notations coincide if $n$ is not a shifting time, and there is no ambiguity at shifting times since the labels in $\mathcal L_{n-1}$ and $\mathcal L_n$ have different lengths.

We say that $\mathbf{x}^{\mathfrak l}$ is a leafless sequence if $x_n(\ell,i,\mathfrak d)=0$, i.e. $x_n(\ell,\cdot)$ is leafless in the terminology of Section \ref{s:construction}. Recall the definition of $\mathcal C$ in \eqref{def:crossing} and of  $\mathbb P^z$ in Section \ref{s:Pz}.  Recall that the setting (H) of Section \ref{s:c*} is associated to the probability measure $\mathbb P^{\text{H}}$. The following lemma is the analog of Lemma \ref{l:construction_y}, which loosely says the following. Statement (a): the number of blocks of type $i$ is roughly proportional to $z(*,i)$, hence $z(*,\cdot)$ is the asymptotic empirical measure of the blocks types. Statement (b) :  the number of blocks  at generation $n+1$ is roughly what you would expect from a law of large numbers if blocks at generation $n$ were branching as under $\mathbb P^z$. Statement (c) is the usual control on the total number of crossings at a generation. Statement (d) says that the probability to see the profile $\mathbf{x}^{\mathfrak l}$ under the probability measure $\mathbb P^z$ is reasonably big, since the profile $\mathbf{x}^{\mathfrak l}$ is chosen to mimic $\mathbb P^z$. Statement (e) is the large deviation estimate for the block process under $\mathbb P^{\text{H}}$ to give rise to $\mathbf{x}^{\mathfrak l}$, hence roughly speaking, the cost to behave as under $\mathbb P^z$.

\begin{lemma}\label{l:construction_y bis}
 Let $\pi_i(\sigma):=\frac{rz(i,\sigma)}{z(*,i)}$, $\sigma\in\Sigma$, be the progeny distribution of a block of type $i$ under $\mathbb P^z$, and $b_z:=\frac{rz(*,0)}{q(*)}$ be the mean of $\mathbf G$ under $\mathbb P^z$. There exists $K\ge 1$  such that the following holds. For any sequence $K\le k_1<k_2<\ldots$ such that $\mathfrak l_{n}\le n$ for all $n$, we can find a deterministic leafless sequence $\mathbf x^{\mathfrak l}$ and a sequence $\theta_n\to 0$ such that the following holds for all $n\ge k_1$, all $\ell\in\mathcal L_n$ and all $0\le i\le i_0$.
\begin{enumerate}[(a)]
\item  We have
\[
\Big|\,x_n(\ell,*,i)-\frac{\alpha}{\mathfrak l_{n+1}}r^{n-M}z(*,i)\Big|\le\theta_n\frac{\alpha}{\mathfrak l_{n+1}}r^{n-M}z(*,i).
\]
\item For all $\sigma\in\Sigma$,
\[
\big|x_{n+1}(\ell,i,\sigma)-x_n(\ell,*,i)\pi_i(\sigma)\big|\le|\Sigma|,\qquad
\big|x_{n+1}(\ell,*,0)-b_z\,q_{n+1}(\ell,*)\big|\le C_1,
\]
where $q_{n+1}(\ell,*):=\sum_{i,\sigma}x_{n+1}(\ell,i,\sigma)m(\sigma)$ and $C_1$ does not depend on $n$.
\item For all $\ell\in\mathcal L_{n-1}$, $\mathcal C(x_n(\ell,\cdot))\le(1+\theta_n)\,\alpha A\,\frac{r^n}{\mathfrak l_n}$.
\item We have $\mathbb P^z(\mathbf X_{k_1}^{\mathfrak l}=\mathbf x_{k_1}^{\mathfrak l})>0$ and there exists $c>0$ such that, for all $n\ge k_1$,
\begin{equation}\label{eq:lower Pz bis}
\mathbb P^z(\mathbf X_{n}^{\mathfrak l}=\mathbf x_{n}^{\mathfrak l})\ge \mathbb P^z(\mathbf X_{k_1}^{\mathfrak l}=\mathbf x_{k_1}^{\mathfrak l})\, e^{-cn^3}.
\end{equation}
\item There exist constants $0<c_1<c_2$ which do not depend on $n$ such that, for all $n\ge0$,
\begin{equation}\label{bound construction x bis}
c_1e^{-\alpha r^n(I(z)+a)}\le\mathbb P^{\rm H}(\mathbf X_n^{\mathfrak l}=\mathbf x_n^{\mathfrak l})\le c_2e^{-\alpha r^n(I(z)-a)}.
\end{equation}
\end{enumerate}
\end{lemma}
\begin{proof}
 Let $\Pi:=(\sum_{\sigma\in \Sigma} \pi_i(\sigma)m_j(\sigma))_{0\le i,j\le i_0}$ be as before the mean matrix of the block process under $\mathbb P^z$, where we recall from Section \ref{s:Pz} that $m_0(\sigma)=m(\sigma)b_z$. Recall that $z(*,\cdot)$ is a left eigenvector for the eigenvalue $r$. We let $h$ denote the right eigenvector normalized so that $z(*,\cdot)\cdot h=1$. Recall that $\Pi$ is positive regular, hence the Perron--Frobenius theorem implies that $h$ has positive components.

    We will use deterministic progenies whose empirical measure is close to $\pi_i$. For an integer $N\ge 1$ and $0\le i\le i_0$, fix $\sigma_i\in\Sigma$ such that $z(i,\sigma_i)>0$ and let
    \begin{equation}\label{def: muN}
    \mu[N,i]:=\sum_{\sigma\in \Sigma}\frac{\lfloor N\pi_i(\sigma)\rfloor}{N}\,\delta_{\{\sigma\}}+\tilde\varepsilon_N\, \delta_{\{\sigma_i\}},\qquad \tilde\varepsilon_N:=1-\sum_{\sigma\in \Sigma}\frac{\lfloor N\pi_i(\sigma)\rfloor}{N}.
    \end{equation}
    Since $z$ is compatible, $\sum_{\sigma\in\Sigma}\pi_i(\sigma)=1$ by \eqref{def:compatibility}, hence $0\le N\tilde\varepsilon_N=\sum_{\sigma\in\Sigma}\big(N\pi_i(\sigma)-\lfloor N\pi_i(\sigma)\rfloor\big)< |\Sigma|$. Therefore $\mu[N,i]$ is a probability measure on $\Sigma$, supported by the support of $\pi_i$, such that $N\mu[N,i]$ has integer entries and, for all $\sigma\in\Sigma$,
     \begin{equation}\label{eq:approx mu bis}
     \big|N\mu[N,i](\sigma)-N\pi_i(\sigma)\big|\le |\Sigma|.
     \end{equation}
\medskip
\noindent{\it Construction of $\mathbf x^{\mathfrak l}$.}
    Let $K$ be large and $K\le k_1<k_2<\ldots$ be a sequence such that $\mathfrak{l}_n\le n$ for all $n$. We first construct $x_k$ for $k\le k_1$. For $0\le i\le i_0$, fix $\sigma_i^*\in\Sigma$ with $z(i,\sigma_i^*)>0$ which minimizes $\sum_{j=1}^{i_0}m_j(\sigma)h(j)$ among such $\sigma$. For $k<k_1$, we let every block of type $i$ at time $k$ have progeny $\sigma_i^*$, i.e. $x_{k+1}(i,\sigma_i^*):=x_k(*,i)$ and $x_{k+1}(i,\sigma):=0$ for $\sigma\neq\sigma_i^*$, and we let $x_{k+1}(*,0):=0$ for $k<k_1-1$. Observe that $\Pi_{i0}=b_z\sum_{\sigma\in\Sigma}\pi_i(\sigma)m(\sigma)\ge b_z$ since $m(\sigma)\ge 1$ for $\sigma\in\Sigma$. Since $\Pi h=rh$, we have
    \[
    \sum_{j=1}^{i_0}m_j(\sigma_i^*)h(j)\le\sum_{\sigma\in\Sigma}\pi_i(\sigma)\sum_{j=1}^{i_0}m_j(\sigma)h(j)=rh(i)-\Pi_{i0}h(0)\le \rho' h(i),\qquad \rho':=r-\frac{b_zh(0)}{\max_j h(j)}<r.
    \]
    Hence $\sum_{j=1}^{i_0}x_{k_1}(*,j)h(j)\le \rho'^{k_1}\max_jh(j)<\alpha r^{k_1-M}$ if $K$ is large enough. We let $x_{k_1}(*,0)$ be the non-negative integer closest to the real number $y$ such that $\sum_{j=1}^{i_0}x_{k_1}(*,j)h(j)+y\,h(0)=\alpha r^{k_1-M}$, so that
    \[
    \big|x_{k_1}(*,\cdot)\cdot h-\alpha r^{k_1-M}\big|\le \frac{h(0)}{2}.
    \]
    Since the progenies $\sigma_i^*$ belong to the support of $\pi_i$ and the number of immigrants can take any non-negative value under $\mathbb P^z$, the sequence $(x_k)_{k\le k_1}$ is leafless and $\mathbb P^z(\mathbf{X}_{k_1} =\mathbf{x}_{k_1} )>0$. Since $k_1$ is a shifting time, we let
    \[
    x_{k_1}((0),*,i):=\lfloor x_{k_1}(*,i)/2\rfloor, \qquad x_{k_1}((1),*,i):=\lceil x_{k_1}(*,i)/2 \rceil, \qquad 0\le i\le i_0.
    \]
    Then we proceed by induction on $k\ge k_1$. We therefore suppose that the vectors $x_k(\ell,*)=(x_k(\ell,*,i))_{0\le i\le i_0}$, $\ell \in \mathcal L_k$ are defined and that
    \begin{equation}\label{eq:claim bis}
        \Big|r^{-k} x_k(\ell,*)\cdot h - \frac{\alpha r^{-M}}{\mathfrak{l}_{k+1}}\Big|\le D r^{-k}
    \end{equation}
    where $D:= \sum_{i=0}^{i_0} h(i)+\frac{h(0)}{2}$. Recall that $\mathfrak l_{k+1}=\#\mathcal L_k$. It is indeed true at $k=k_1$ since $\mathfrak l_{k_1+1}=2$, with the bound $\frac{h(0)}{4}+\frac12\sum_{i=0}^{i_0}h(i)\le D$. Given the vectors $x_k(\ell,*)$, $\ell \in \mathcal L_k$, we set for $0\le i\le i_0$,
    \begin{equation}\label{def induction x bis}
    x_{k+1}(\ell,i,\cdot):=x_k(\ell,*,i)\mu[x_k(\ell,*,i),i].
    \end{equation}
    Then $x_{k+1}(\ell,*,j)$, $j\ge 1$, is given by \eqref{not:V}. Write $ e_{k+1}(\ell,j)=x_{k+1}(\ell,*,j)-x_{k}(\ell,*)\cdot \Pi(j)$ i.e.
    \[
    e_{k+1}(\ell,j):=  \sum_{i=0}^{i_0} x_{k}(\ell,*,i)\sum_{\sigma\in \Sigma} \Big(\mu[x_{k}(\ell,*,i),i](\sigma)-\pi_i(\sigma)\Big)m_j(\sigma), \, 1\le j\le i_0.
    \]
By \eqref{eq:approx mu bis} and $m_j(\sigma)\le L$, $|e_{k+1}(\ell,j)|\le (i_0+1)|\Sigma|^2L$. Let $\hat e_{k+1}(\ell,j):=e_{k+1}(\ell,j)$ if $1\le j\le i_0$ and $\hat e_{k+1}(\ell,0)$ be such that the vector
\begin{equation}\label{def:hat x}
\hat x_{k+1}(\ell,*):=x_{k}(\ell,*)\cdot \Pi+ \hat e_{k+1}(\ell)
\end{equation}
solves $r^{-k-1} \hat x_{k+1}(\ell,*)\cdot h = \frac{\alpha r^{-M}}{\mathfrak{l}_{k+1}}$. Since $\Pi h=rh$, we have
\[
r^{-k-1}h(0)\hat e_{k+1}(\ell,0) =   \Big(\frac{\alpha r^{-M}}{\mathfrak{l}_{k+1}}-r^{-k}x_k(\ell,*)\cdot h   \Big) -r^{-k-1}\sum_{j=1}^{i_0} h(j)  e_{k+1}(\ell,j).
\]
By \eqref{eq:claim bis}, we get that  $|\hat e_{k+1}(\ell,0)|$ is smaller than a constant. We have already observed that $\Pi_{i0}\ge b_z$, hence by \eqref{eq:claim bis},
\[
x_k(\ell,*)\cdot \Pi(0) \ge b_z \sum_{i=0}^{i_0} x_k(\ell,*,i) \ge c\, x_k(\ell,*)\cdot h \ge c\Big(\frac{\alpha r^{k-M}}{\mathfrak l_{k+1}}-D\Big)
\]
which goes to infinity as $k\to\infty$ since $\mathfrak l_{k+1}\le k+1$. In view of \eqref{def:hat x}, $\hat x_{k+1}(\ell,*,0)>0$ if $K$ was chosen large enough. We then choose $x_{k+1}(\ell,*,0)$ as  the non-negative integer closest to
$\hat x_{k+1}(\ell,*,0)$. In particular,  $e_{k+1}(\ell,0):=x_{k+1}(\ell,*,0)-x_k(\ell,*)\cdot \Pi(0)$ is also bounded. Moreover
\[
\Big|r^{-k-1} x_{k+1}(\ell,*)\cdot h - \frac{\alpha r^{-M}}{\mathfrak{l}_{k+1}}\Big| = r^{-k-1}|x_{k+1}(\ell,*)\cdot h - \hat x_{k+1}(\ell,*)\cdot h|\le \frac{h(0)}{2}r^{-k-1}. \]
If $k+1$ is not a shifting time, $\mathcal L_{k+1}=\mathcal L_k$, $\mathfrak l_{k+2}=\mathfrak l_{k+1}$, and $x_{k+1}(\ell,*)$, $\ell\in \mathcal L_{k+1}$, are defined and satisfy \eqref{eq:claim bis}. If $k+1$ is a shifting time, we update the labels and let
    \[
    x_{k+1}((\ell,0),*,i):=\lfloor x_{k+1}(\ell,*,i) /2\rfloor, \qquad x_{k+1}((\ell,1),*,i):=\lceil x_{k+1}(\ell,*,i)/2 \rceil.
    \]
Since $\mathfrak l_{k+2}=2\mathfrak l_{k+1}$, we see that both $x=x_{k+1}((\ell,0),*)$ and $x=x_{k+1}((\ell,1),*)$ satisfy
\[
\Big|r^{-k-1}x\cdot h-\frac{\alpha r^{-M}}{\mathfrak{l}_{k+2}}\Big| \le \frac{1}{2} \Big|r^{-k-1}x_{k+1}(\ell,*)\cdot h -\frac{\alpha r^{-M}}{\mathfrak{l}_{k+1}}\Big|  +\frac{r^{-k-1}}2 \sum_{i=0}^{i_0} h(i)\le D r^{-k-1}
\]
hence \eqref{eq:claim bis} still holds. The induction is complete. Note that the sequence $\mathbf{x}^{\mathfrak l}$ is leafless since $\mu[N,i]$ is supported on $\Sigma$. Moreover the collection of vectors $e_k(\ell)=x_k(\ell,*)-x_{k-1}(\ell,*)\cdot \Pi$ is bounded.

\medskip
\noindent{\it Proof of (b).} The first inequality follows from \eqref{def induction x bis} and \eqref{eq:approx mu bis}. For the second one, observe that, by the first inequality,
\[
\big|x_{k}(\ell,*)\cdot \Pi(0)- b_z q_{k+1}(\ell,*)\big|\le b_z\sum_{i=0}^{i_0}\sum_{\sigma\in\Sigma}\big|x_k(\ell,*,i)\pi_i(\sigma)-x_{k+1}(\ell,i,\sigma)\big|m(\sigma)\le b_z(i_0+1)|\Sigma|^2L.
\]
Since $x_{k+1}(\ell,*,0)-x_{k}(\ell,*)\cdot \Pi(0)=e_{k+1}(\ell,0)$ is bounded, (b) follows.

\medskip
\noindent{\it Proof of (a).}
Write for a vector $x$, $w(x):=x-(x\cdot h)z(*,\cdot)$. Then $w(x)\cdot h=0$ and $w(x\cdot \Pi)=w(x)\cdot \Pi$ since $z(*,\cdot)\cdot \Pi=rz(*,\cdot)$. Recall that we have assumed that $\Pi$ is positive regular. The Perron--Frobenius theorem  implies that there exist $\varrho\in (1,r)$ and a constant $c_\Pi>0$ such that $|w(x)\cdot \Pi^k|\le c_\Pi \varrho^k|w(x)|$ for all vectors $x$ and all $k\ge 0$. Note that, since $x_{k+1}(\ell,*)=x_k(\ell,*)\cdot \Pi+e_{k+1}(\ell)$,
\[
    w(x_{k+1}(\ell,*))  = w(x_k(\ell,*))\cdot \Pi + w(e_{k+1}(\ell)).
\]
When $k+1$ is a shifting time, we have
\[
w(x_{k+1}((\ell,\varepsilon),*))=\frac12 w( x_{k+1}(\ell,*))+O(1)  = \frac12 w(x_k(\ell,*))\cdot \Pi + \frac12 w(e_{k+1}(\ell)) +O(1)
\]
where $O(1)$ is a vector with norm smaller than a constant and $\varepsilon\in \{0,1\}$. By induction, we get,
\[
w(x_{k}(\ell,*))= \Big(\prod_{i=k_1+1}^k c_i\Big)w(x_{k_1}(\ell_{k_1},*)) \Pi^{k-k_1} + \sum_{j=k_1+1}^k \Big(\prod_{i=j+1}^k c_i \Big)g_j \Pi^{k-j}
\]
where $c_i\in \{\frac12,1\}$, $\ell_j$ is the ancestor of label $\ell$ at generation $j$, and $g_j$ is a vector with $g_j\cdot h=0$ and norm smaller than a constant (it is $c_jw(e_j(\ell_{j-1}))$, plus a bounded term at shifting times).  We deduce that
\[
 | x_k(\ell,*) - (x_k(\ell,*) \cdot h)z(*,\cdot) |= |w(x_{k}(\ell,*))|\le  c r^{k_1}\varrho^{k-k_1}\le c \varrho^k
\]
where the constant $c$ may depend on $k_1$. Applying \eqref{eq:claim bis}, we get
\[
\Big|x_k(\ell,*) - \frac{\alpha r^{k-M}}{\mathfrak{l}_{k+1}} z(*,\cdot) \Big| \le c \varrho^{k}.
\]
We deduce (a) with $\theta_n:=c'\mathfrak l_{n+1} (\frac{\varrho}{r})^{n}$ for some constant $c'>0$, which goes to $0$ since $\mathfrak l_{n+1}\le n+1$ and $\varrho<r$.

\medskip
\noindent{\it Proof of (c).} Let $\ell\in\mathcal L_{n-1}$. Recall that $x_n(\ell,*,j)$ is the number of blocks of type $j$ at time $n$ whose parent has label $\ell$. If $n$ is not a shifting time, these are the blocks with label $\ell$ at time $n$, and $\mathfrak l_{n+1}=\mathfrak l_n$. If $n$ is a shifting time, these are the blocks with labels $(\ell,0)$ and $(\ell,1)$, and $\mathfrak l_{n+1}=2\mathfrak l_n$. In both cases, (a) implies that $x_n(\ell,*,j)\le (1+\theta_n)\frac{\alpha}{\mathfrak l_n}r^{n-M}z(*,j)$. By \eqref{def:crossing}, $\mathcal C(z)=\sum_{j}(\mathcal C(j)+1)z(*,j)\le Ar^M$, hence $\mathcal C(x_n(\ell,\cdot))\le (1+\theta_n)\frac{\alpha}{\mathfrak l_n}r^{n-M}\mathcal C(z)\le(1+\theta_n)\,\alpha A\,\frac{r^n}{\mathfrak l_n}$.

\medskip
\noindent{\it Proof of (d).} The labels at time $k+1$ are a function of the chronological order of the blocks at time $k+1$ and of the permutations $\tau_m^{\ell,i}$, which are independent of $T$. Hence, by the branching property, for $k\ge k_1$,
\begin{equation}\label{eq:transition labeled}
\mathbb P^z(\mathbf X_{k+1}^{\mathfrak l}=\mathbf x_{k+1}^{\mathfrak l}\mid \mathbf X_{k}^{\mathfrak l}=\mathbf x_{k}^{\mathfrak l})=\prod_{\ell\in \mathcal L_k}\Big[\prod_{i=0}^{i_0}{\mathbb P}^z(x_{k+1}(\ell,i,\cdot)| x_{k}(\ell,*,i))\Big]\,{\mathbb P}\Big(\sum_{i=1}^{q_{k+1}(\ell,*)} \mathbf G_i= x_{k+1}(\ell,*,0)\Big)
\end{equation}
where we wrote
\[
{\mathbb P}^z(x_{k+1}(\ell,i,\cdot)| x_{k}(\ell,*,i))={\mathbb P}^z(    X_{k+1}(\ell,i,\cdot)=x_{k+1}(\ell,i,\cdot)|    X_{k}(\ell,*,i)=x_{k}(\ell,*,i))
\]
for sake of concision, and $\mathbf G_i$ are i.i.d. geometric random variables with  success probability $p_z$ given in \eqref{def:pz}. By (a), $x_k(\ell,*,i)$ and $q_{k+1}(\ell,*)$ go to infinity uniformly in $\ell$ and are smaller than $cr^k$. By \cite[Lemma 2.1.9]{dembo2009large},
\[
{\mathbb P}^z(x_{k+1}(\ell,i,\cdot)| x_{k}(\ell,*,i)) \ge (x_{k}(\ell,*,i)+1)^{-|\Sigma|}e^{-x_{k}(\ell,*,i) H_{z,i}(\mu[x_k(\ell,*,i),i])}
\]
where $H_{z,i}$ is the entropy
\[
H_{z,i}(\mu):= \sum_{\sigma\in \Sigma} \mu(\sigma) \log \frac{\mu(\sigma)}{\pi_i(\sigma)}.
\]
Observe that, using $\log x\le x-1$,
\[
H_{z,i}(\mu) \le \sum_{\sigma\in \Sigma} \mu(\sigma) \Big( \frac{\mu(\sigma)}{\pi_i(\sigma)}-1\Big)=\sum_{\sigma\in \Sigma} \frac{\Big(\mu(\sigma)-\pi_i(\sigma)\Big)^2}{\pi_i(\sigma)}
\]
where the sums run over the support of $\pi_i$, which contains the support of $\mu[N,i]$. In view of \eqref{eq:approx mu bis}, $H_{z,i}(\mu[x_k(\ell,*,i),i])\le \frac{c}{x_{k}(\ell,*,i)^2}$ hence
\[
{\mathbb P}^z(x_{k+1}(\ell,i,\cdot)| x_{k}(\ell,*,i)) \ge (x_{k}(\ell,*,i)+1)^{-|\Sigma|}e^{-\frac{c}{x_k(\ell,*,i)}}.
\]
It remains to estimate the term coming from the immigration. Stirling's formula gives that   there exists $c>0$ such that for any $q\ge 1$ and $x\ge 0$,
\begin{equation}\label{bound geometric}
{\mathbb P}\Big(\sum_{i=1}^q \mathbf G_i= x\Big)=(1-p_z)^q p_z^x\binom{x+q-1}{q-1}\ge c\min\Big( \sqrt{\frac{q}{x(x+q)}},1\Big)e^{-qH_{\mathbf G,z}(\frac{x}{q})}
\end{equation}
where we used the expression of the rate function of the geometric distribution
\[
H_{\mathbf G,z}(b)= b\log b -(1+b)\log (1+b)-b\log p_{z} -\log(1-p_{z}) ,\, b\ge 0.
\]
Note that $b_z=\frac{p_z}{1-p_z}$ is indeed the mean of $\mathbf{G}$ under $\mathbb P^z$, and $H_{\mathbf G,z}(b_z)=H_{\mathbf G,z}'(b_z)=0$. Let $q=q_{k+1}(\ell,*)$ and $x=x_{k+1}(\ell,*,0)$. By (b), $|\frac{x}{q}-b_z|\le \frac{C_1}{q}$, hence $qH_{\mathbf G,z}(\frac{x}{q})=O(\frac{1}{q})$ and $\min( \sqrt{\frac{q}{x(x+q)}},1)\ge \frac{c}{\sqrt q}$.

Therefore, each label $\ell\in\mathcal L_k$ contributes to \eqref{eq:transition labeled} a factor greater than $c\,r^{-ck}$. Since there are $\mathfrak l_{k+1}\le k+1$ labels, we get by taking the product over $k_1\le k\le n-1$,
\[
\mathbb P^z(\mathbf X_{n}^{\mathfrak l}=\mathbf x_{n}^{\mathfrak l})\ge \mathbb P^z(\mathbf X_{k_1}^{\mathfrak l}=\mathbf x_{k_1}^{\mathfrak l})\, e^{-cn^3}
\]
which is \eqref{eq:lower Pz bis}.

\medskip
\noindent{\it Proof of (e).} We first compare $\mathbf X^{\mathfrak l}$ with its analog $\widehat{\mathbf X}^{\mathfrak l}$ for the tree $\widehat T$. Let $\nu_i$ be the offspring distribution of a block of type $i$ in $T$ under $\mathbb P^{\text{H}}$, so that $\nu_i(\sigma)=p(i,\sigma)\nu_i(m(\sigma)\ge 1)$ for $\sigma\in\Sigma$. As in \eqref{Prob_T} and \eqref{lower_prob_T}, since $\mathbf x^{\mathfrak l}$ is leafless,
\begin{equation}\label{eq:T That}
\mathbb P^{\text{H}}(\mathbf X_{n}^{\mathfrak l}=\mathbf x_{n}^{\mathfrak l})=\mathbb P^{\text{H}}(\widehat{\mathbf X}_{n}^{\mathfrak l}=\mathbf x_{n}^{\mathfrak l})\prod_{k=0}^{n-1}\prod_{i=0}^{i_0}\nu_i(m(\sigma)\ge 1)^{x_k(*,i)}
\end{equation}
where $x_k(*,i)=\sum_{\ell\in\mathcal L_k}x_k(\ell,*,i)$ is the number of blocks of type $i$ at time $k$. Recall that $\nu_i(m(\sigma)\ge 1)\ge \frac{1}{1+r}$.

Then we use the Radon--Nikodym derivative \eqref{eq:radon 3} computed in Section \ref{s:Pz}. It only depends on the numbers $x_j(i,\sigma)$, $x_j(*,0)$ and $q_j(*)$, which on the event $\{\widehat{\mathbf X}_{n}^{\mathfrak l}=\mathbf x_{n}^{\mathfrak l}\}$ are given by $x_j(i,\sigma)=\sum_{\ell\in\mathcal L_{j-1}}x_j(\ell,i,\sigma)$, $x_j(*,0)=\sum_{\ell\in\mathcal L_{j-1}} x_j(\ell,*,0)$ and $q_j(*)=\sum_{\ell\in\mathcal L_{j-1}} q_j(\ell,*)$. Hence the Radon--Nikodym derivative is constant on this event, equal to
\[
R_n=\prod_{j=1}^{n}\left[\prod_{i=0}^{i_0}\prod_{\sigma\in\Sigma}\left(\frac{\pi_i(\sigma)}{p(i,\sigma)}\right)^{x_j(i,\sigma)}\left(\frac{1-p_z}{1-p_{\mathbf G}}\right)^{q_j(*)}\left(\frac{p_z}{p_{\mathbf G}}\right)^{x_j(*,0)}\right],
\]
and
\begin{equation}\label{eq:Pz PH}
\mathbb P^{\text{H}}(\widehat{\mathbf X}_{n}^{\mathfrak l}=\mathbf x_{n}^{\mathfrak l})=R_n^{-1}\,\mathbb P^z(\mathbf X_{n}^{\mathfrak l}=\mathbf x_{n}^{\mathfrak l}).
\end{equation}
All the factors in \eqref{eq:radon 3} are finite and positive: if $x_j(i,\sigma)>0$ then $z(i,\sigma)>0$ by our choice of $\mathbf x^{\mathfrak l}$, hence $p(i,\sigma)>0$ since $I(z)<\infty$.

We now estimate $\log R_n$. The terms $j\le k_1$ contribute a constant. Let $j=k+1$ with $k\ge k_1$. Summing (a) and (b) over the $\mathfrak l_{k+1}\le k+1$ labels of $\mathcal L_k$, and using $z(*,i)\pi_i(\sigma)=rz(i,\sigma)$, we get
\begin{align*}
x_{k+1}(i,\sigma)&=\alpha r^{k+1-M}z(i,\sigma)+O(\theta_kr^k+k),\\
q_{k+1}(*)&=\alpha r^{k-M}q(*)+O(\theta_kr^k+k),\\
x_{k+1}(*,0)&=b_z\,\alpha r^{k-M}q(*)+O(\theta_kr^k+k).
\end{align*}
Hence the logarithm of the term $j=k+1$ in \eqref{eq:radon 3} is
\[
\alpha r^{k-M}\Big[\sum_{i=0}^{i_0}\sum_{\sigma\in\Sigma}rz(i,\sigma)\log\frac{\pi_i(\sigma)}{p(i,\sigma)}+q(*)\Big(\log\frac{1-p_z}{1-p_{\mathbf G}}+b_z\log\frac{p_z}{p_{\mathbf G}}\Big)\Big]+O(\theta_kr^k+k).
\]
By \eqref{def:compatibility} and \eqref{def:Hi}, $\sum_{\sigma}rz(i,\sigma)\log\frac{\pi_i(\sigma)}{p(i,\sigma)}=z(*,i)H_i(\frac{rz(i,\cdot)}{z(*,i)})$. By \eqref{def:HG}, $\log\frac{1-p_z}{1-p_{\mathbf G}}+b\log\frac{p_z}{p_{\mathbf G}}=H_{\mathbf G}(b)-H_{\mathbf G,z}(b)$ for any $b\ge 0$, which equals $H_{\mathbf G}(b_z)=H_{\mathbf G}(\frac{rz(*,0)}{q(*)})$ at $b=b_z$. By \eqref{def:H}, the bracket is therefore $H(rz\mid z)$. Since $\theta_k\to 0$, $\sum_{k<n}(\theta_kr^k+k)=o(r^n)$ and we get by \eqref{def:I}
\[
\log R_n=\alpha H(rz\mid z)\sum_{k=k_1}^{n-1}r^{k-M}+o(r^n)=\alpha I(z)r^n+o(r^n).
\]
Similarly, by (a) and since $\nu_i(m(\sigma)\ge 1)\ge \frac{1}{1+r}$, the product in \eqref{eq:T That} lies between $1$ and
\[
\exp\Big(-\log(1+r)\sum_{k=0}^{n-1}\sum_{i=0}^{i_0}x_k(*,i)\Big)= \exp\Big(-\log(1+r)\frac{\alpha r^{n-M}}{r-1}+o(r^n)\Big)\ge e^{-\frac{\alpha a}{2}r^n+o(r^n)}
\]
by \eqref{bound a'}.

We conclude by combining \eqref{eq:T That} and \eqref{eq:Pz PH}. For the upper bound, we use $\mathbb P^z(\mathbf X_{n}^{\mathfrak l}=\mathbf x_{n}^{\mathfrak l})\le 1$ and that the product in \eqref{eq:T That} is smaller than $1$. For the lower bound, we use \eqref{eq:lower Pz bis}. We get for $n$ large enough
\[
e^{-\alpha r^n(I(z)+a)}\le\mathbb P^{\rm H}(\mathbf X_n^{\mathfrak l}=\mathbf x_n^{\mathfrak l})\le e^{-\alpha r^n(I(z)-a)}.
\]
Since $\mathbb P^{\rm H}(\mathbf X_n^{\mathfrak l}=\mathbf x_n^{\mathfrak l})>0$ for all $n$ by \eqref{eq:T That} and \eqref{eq:Pz PH}, we deduce \eqref{bound construction x bis} for all $n\ge 0$ by choosing $c_1,c_2$ appropriately.
\end{proof}

\bigskip

We suppose that once an excursion of the block process reaches height $M$, it is associated  with some Bernoulli random variable $\varepsilon_e$. Recall that in leafless sequences, excursions of height at least $M$ cannot merge, hence such an excursion can keep the same random variable from then on without ambiguity.

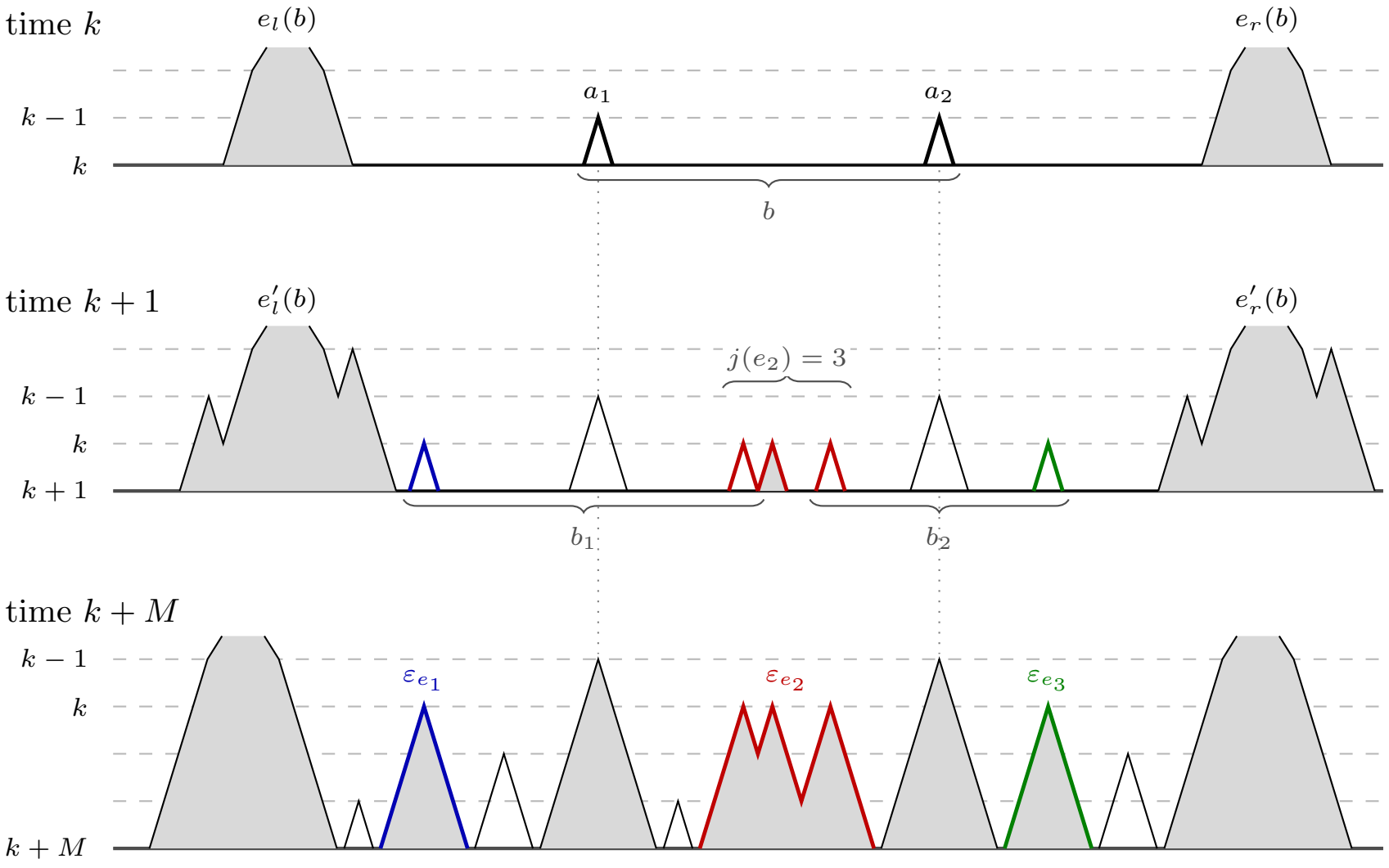
\begin{figure}[!htbp]
\centering
\begin{tikzpicture}[x=1.15cm,y=1cm, scale=0.85, every node/.style={transform shape}]
\draw[dashed, gray!55] (0,0.00) -- (10.5,0.00);
\draw[dashed, gray!55] (0,0.45) -- (10.5,0.45);
\draw[dashed, gray!55] (0,0.90) -- (10.5,0.90);
\draw[dashed, gray!55] (0,1.35) -- (10.5,1.35);
\draw[dashed, gray!55] (0,1.80) -- (10.5,1.80);
\draw[gray!60!black, thick] (0,0.00) -- (10.5,0.00);
\node[font=\scriptsize, left] at (-0.1,0.00) {$k+M$};
\node[font=\scriptsize, left] at (-0.1,1.35) {$k$};
\node[font=\scriptsize, left] at (-0.1,1.80) {$k-1$};
\node[font=\small, right] at (-1.0,2.25) {time $k+M$};
\fill[gray!30] (0.30,0.00) -- (0.42,0.45) -- (0.54,0.90) -- (0.66,1.35) -- (0.78,1.80) -- (0.90,2.02) -- (1.25,2.02) -- (1.37,1.80) -- (1.49,1.35) -- (1.61,0.90) -- (1.73,0.45) -- (1.85,0.00) -- cycle;
\draw[black,line width=0.4pt] (0.30,0.00) -- (0.42,0.45) -- (0.54,0.90) -- (0.66,1.35) -- (0.78,1.80) -- (0.90,2.02);
\draw[black,line width=0.4pt] (1.25,2.02) -- (1.37,1.80) -- (1.49,1.35) -- (1.61,0.90) -- (1.73,0.45) -- (1.85,0.00);
\draw[black, line width=0.4pt] (1.91,0.00) -- (2.03,0.45) -- (2.15,0.00);
\fill[gray!30] (2.21,0.00) -- (2.33,0.45) -- (2.45,0.90) -- (2.57,1.35) -- (2.69,0.90) -- (2.81,0.45) -- (2.93,0.00) -- cycle;
\draw[blue!70!black, line width=0.9pt] (2.21,0.00) -- (2.33,0.45) -- (2.45,0.90) -- (2.57,1.35) -- (2.69,0.90) -- (2.81,0.45) -- (2.93,0.00);
\node[font=\scriptsize, blue!70!black] at (2.57,1.60) {$\varepsilon_{e_1}$};
\draw[black, line width=0.4pt] (2.99,0.00) -- (3.11,0.45) -- (3.23,0.90) -- (3.35,0.45) -- (3.47,0.00);
\fill[gray!30] (3.53,0.00) -- (3.65,0.45) -- (3.77,0.90) -- (3.89,1.35) -- (4.01,1.80) -- (4.13,1.35) -- (4.25,0.90) -- (4.37,0.45) -- (4.49,0.00) -- cycle;
\draw[black, line width=0.4pt] (3.53,0.00) -- (3.65,0.45) -- (3.77,0.90) -- (3.89,1.35) -- (4.01,1.80) -- (4.13,1.35) -- (4.25,0.90) -- (4.37,0.45) -- (4.49,0.00);
\draw[black, line width=0.4pt] (4.55,0.00) -- (4.67,0.45) -- (4.79,0.00);
\fill[gray!30] (4.85,0.00) -- (4.97,0.45) -- (5.09,0.90) -- (5.21,1.35) -- (5.33,0.90) -- (5.45,1.35) -- (5.57,0.90) -- (5.69,0.45) -- (5.81,0.90) -- (5.93,1.35) -- (6.05,0.90) -- (6.17,0.45) -- (6.29,0.00) -- cycle;
\draw[red!75!black, line width=0.9pt] (4.85,0.00) -- (4.97,0.45) -- (5.09,0.90) -- (5.21,1.35) -- (5.33,0.90) -- (5.45,1.35) -- (5.57,0.90) -- (5.69,0.45) -- (5.81,0.90) -- (5.93,1.35) -- (6.05,0.90) -- (6.17,0.45) -- (6.29,0.00);
\node[font=\scriptsize, red!75!black] at (5.57,1.60) {$\varepsilon_{e_2}$};
\fill[gray!30] (6.35,0.00) -- (6.47,0.45) -- (6.59,0.90) -- (6.71,1.35) -- (6.83,1.80) -- (6.95,1.35) -- (7.07,0.90) -- (7.19,0.45) -- (7.31,0.00) -- cycle;
\draw[black, line width=0.4pt] (6.35,0.00) -- (6.47,0.45) -- (6.59,0.90) -- (6.71,1.35) -- (6.83,1.80) -- (6.95,1.35) -- (7.07,0.90) -- (7.19,0.45) -- (7.31,0.00);
\fill[gray!30] (7.37,0.00) -- (7.49,0.45) -- (7.61,0.90) -- (7.73,1.35) -- (7.85,0.90) -- (7.97,0.45) -- (8.09,0.00) -- cycle;
\draw[green!50!black, line width=0.9pt] (7.37,0.00) -- (7.49,0.45) -- (7.61,0.90) -- (7.73,1.35) -- (7.85,0.90) -- (7.97,0.45) -- (8.09,0.00);
\node[font=\scriptsize, green!50!black] at (7.73,1.60) {$\varepsilon_{e_3}$};
\draw[black, line width=0.4pt] (8.15,0.00) -- (8.27,0.45) -- (8.39,0.90) -- (8.51,0.45) -- (8.63,0.00);
\fill[gray!30] (8.69,0.00) -- (8.81,0.45) -- (8.93,0.90) -- (9.05,1.35) -- (9.17,1.80) -- (9.29,2.02) -- (9.64,2.02) -- (9.76,1.80) -- (9.88,1.35) -- (10.00,0.90) -- (10.12,0.45) -- (10.24,0.00) -- cycle;
\draw[black,line width=0.4pt] (8.69,0.00) -- (8.81,0.45) -- (8.93,0.90) -- (9.05,1.35) -- (9.17,1.80) -- (9.29,2.02);
\draw[black,line width=0.4pt] (9.64,2.02) -- (9.76,1.80) -- (9.88,1.35) -- (10.00,0.90) -- (10.12,0.45) -- (10.24,0.00);
\draw[dashed, gray!55] (0,3.40) -- (10.5,3.40);
\draw[dashed, gray!55] (0,3.85) -- (10.5,3.85);
\draw[dashed, gray!55] (0,4.30) -- (10.5,4.30);
\draw[dashed, gray!55] (0,4.75) -- (10.5,4.75);
\draw[gray!60!black, thick] (0,3.40) -- (10.5,3.40);
\node[font=\scriptsize, left] at (-0.1,3.40) {$k+1$};
\node[font=\scriptsize, left] at (-0.1,3.85) {$k$};
\node[font=\scriptsize, left] at (-0.1,4.30) {$k-1$};
\node[font=\small, right] at (-1.0,5.20) {time $k+1$};
\fill[gray!30] (0.55,3.40) -- (0.67,3.85) -- (0.79,4.30) -- (0.91,3.85) -- (1.03,4.30) -- (1.15,4.75) -- (1.27,4.97) -- (1.62,4.97) -- (1.74,4.75) -- (1.86,4.30) -- (1.98,4.75) -- (2.10,4.30) -- (2.22,3.85) -- (2.34,3.40) -- cycle;
\draw[black,line width=0.4pt] (0.55,3.40) -- (0.67,3.85) -- (0.79,4.30) -- (0.91,3.85) -- (1.03,4.30) -- (1.15,4.75) -- (1.27,4.97);
\draw[black,line width=0.4pt] (1.62,4.97) -- (1.74,4.75) -- (1.86,4.30) -- (1.98,4.75) -- (2.10,4.30) -- (2.22,3.85) -- (2.34,3.40);
\node[font=\scriptsize] at (1.44,5.22) {$e'_l(b)$};
\fill[gray!30] (8.64,3.40) -- (8.76,3.85) -- (8.88,4.30) -- (9.00,3.85) -- (9.12,4.30) -- (9.24,4.75) -- (9.36,4.97) -- (9.71,4.97) -- (9.83,4.75) -- (9.95,4.30) -- (10.07,4.75) -- (10.19,4.30) -- (10.31,3.85) -- (10.43,3.40) -- cycle;
\draw[black,line width=0.4pt] (8.64,3.40) -- (8.76,3.85) -- (8.88,4.30) -- (9.00,3.85) -- (9.12,4.30) -- (9.24,4.75) -- (9.36,4.97);
\draw[black,line width=0.4pt] (9.71,4.97) -- (9.83,4.75) -- (9.95,4.30) -- (10.07,4.75) -- (10.19,4.30) -- (10.31,3.85) -- (10.43,3.40);
\node[font=\scriptsize] at (9.54,5.22) {$e'_r(b)$};
\draw[black, line width=0.4pt] (2.34,3.4) -- (8.64,3.4);
\draw[blue!70!black, line width=0.9pt] (2.45,3.40) -- (2.57,3.85) -- (2.69,3.40);
\draw[black, line width=0.4pt] (3.77,3.40) -- (3.89,3.85) -- (4.01,4.30) -- (4.13,3.85) -- (4.25,3.40);
\draw[red!75!black, line width=0.9pt] (5.09,3.40) -- (5.21,3.85) -- (5.33,3.40);
\fill[gray!30] (5.33,3.40) -- (5.45,3.85) -- (5.57,3.40) -- cycle;
\draw[red!75!black, line width=0.9pt] (5.33,3.40) -- (5.45,3.85) -- (5.57,3.40);
\draw[red!75!black, line width=0.9pt] (5.81,3.40) -- (5.93,3.85) -- (6.05,3.40);
\draw[black, line width=0.4pt] (6.59,3.40) -- (6.71,3.85) -- (6.83,4.30) -- (6.95,3.85) -- (7.07,3.40);
\draw[green!50!black, line width=0.9pt] (7.61,3.40) -- (7.73,3.85) -- (7.85,3.40);
\draw[decorate, decoration={brace, amplitude=3pt, mirror,}, gray!60!black] (2.40,3.32) -- (5.38,3.32) node[midway, below=4pt, font=\scriptsize] {$b_1$};
\draw[decorate, decoration={brace, amplitude=3pt, mirror,}, gray!60!black] (5.76,3.32) -- (7.90,3.32) node[midway, below=4pt, font=\scriptsize] {$b_2$};
\draw[decorate, decoration={brace, amplitude=3pt, }, gray!60!black] (5.04,4.38) -- (6.10,4.38) node[midway, above=3pt, fill=white, inner sep=1pt, font=\scriptsize] {$j(e_2)=3$};
\draw[dashed, gray!55] (0,6.50) -- (10.5,6.50);
\draw[dashed, gray!55] (0,6.95) -- (10.5,6.95);
\draw[dashed, gray!55] (0,7.40) -- (10.5,7.40);
\draw[gray!60!black, thick] (0,6.50) -- (10.5,6.50);
\node[font=\scriptsize, left] at (-0.1,6.50) {$k$};
\node[font=\scriptsize, left] at (-0.1,6.95) {$k-1$};
\node[font=\small, right] at (-1.0,7.85) {time $k$};
\fill[gray!30] (0.91,6.50) -- (1.03,6.95) -- (1.15,7.40) -- (1.27,7.62) -- (1.62,7.62) -- (1.74,7.40) -- (1.86,6.95) -- (1.98,6.50) -- cycle;
\draw[black,line width=0.4pt] (0.91,6.50) -- (1.03,6.95) -- (1.15,7.40) -- (1.27,7.62);
\draw[black,line width=0.4pt] (1.62,7.62) -- (1.74,7.40) -- (1.86,6.95) -- (1.98,6.50);
\node[font=\scriptsize] at (1.44,7.88) {$e_l(b)$};
\fill[gray!30] (9.00,6.50) -- (9.12,6.95) -- (9.24,7.40) -- (9.36,7.62) -- (9.71,7.62) -- (9.83,7.40) -- (9.95,6.95) -- (10.07,6.50) -- cycle;
\draw[black,line width=0.4pt] (9.00,6.50) -- (9.12,6.95) -- (9.24,7.40) -- (9.36,7.62);
\draw[black,line width=0.4pt] (9.71,7.62) -- (9.83,7.40) -- (9.95,6.95) -- (10.07,6.50);
\node[font=\scriptsize] at (9.54,7.88) {$e_r(b)$};
\draw[black, line width=0.4pt] (1.98,6.5) -- (9.00,6.5);
\draw[black, line width=0.9pt] (3.89,6.50) -- (4.01,6.95) -- (4.13,6.50);
\draw[black, line width=0.9pt] (6.71,6.50) -- (6.83,6.95) -- (6.95,6.50);
\node[font=\scriptsize] at (4.01,7.17) {$a_1$};
\node[font=\scriptsize] at (6.83,7.17) {$a_2$};
\draw[decorate, decoration={brace, amplitude=3pt, mirror,}, gray!60!black] (3.84,6.42) -- (7.00,6.42) node[midway, below=4pt, font=\scriptsize] {$b$};
\draw[dotted, gray] (4.01,6.45) -- (4.01,4.35);
\draw[dotted, gray] (4.01,3.35) -- (4.01,1.85);
\draw[dotted, gray] (6.83,6.45) -- (6.83,4.35);
\draw[dotted, gray] (6.83,3.35) -- (6.83,1.85);\end{tikzpicture}
\caption{Excursions with minimum $k$ whose ancestor at time $k$ is the block $b=(a_1,a_2)$ (here $M=3$ and $L=4$); boundary excursions are shaded in grey. Top: the block $b$ at time $k$, between $e_l(b)$ and $e_r(b)$. Middle: at time $k+1$, the excursions $a_1$ and $a_2$ lie in excursions of height $2$, and the walker makes excursions of height $1$ in between. The boundary excursions $e'_l(b)$ and $e'_r(b)$ contain $e_l(b)$ and $e_r(b)$, hence have a minimum at most $k-1$. The fourth excursion becomes a boundary excursion since $b_1$ has length $L-1$, so that $b$ has two children $b_1$ and $b_2$. Bottom: at time $k+M$, the excursions with minimum $k$ and ancestor $b$ are $e_1$, $e_2$, $e_3$, each carrying a Bernoulli r.v.\ $\varepsilon_{e_i}$. They have height $M$, hence are boundary excursions; $e_2$ moreover contains the boundary excursion between $b_1$ and $b_2$. The excursions containing $a_1$ and $a_2$ have a minimum $k-1$. The pieces of $e_i$ at time $k+1$ are the excursions of height $1$ drawn with the same colour, so that $j(e_1)=1$, $j(e_2)=3$, $j(e_3)=1$. Since boundary excursions never merge, the pieces of an excursion $e$ contain at most one boundary excursion, hence lie in at most two adjacent blocks and $j(e)\le 2L-1$. If $b$ has type $i$, $\mu^i_z$ is the $\mathbb P^z$-mean of the number of such excursions $e$ (here there are $3$ of them), and $m^i_z$ is the $\mathbb P^z$-mean of $\sum_e\varepsilon_e$.}
\label{f:bernoulli}
\end{figure}

Let $e$ be such an excursion with minimum $k$ at time $n\ge k+M$. Recall the notation $e_l(b)$, $e_r(b)$, $e'_l(b)$, $e'_r(b)$ of Section \ref{s:construction}. For a block $b$ at time $k$, the boundary excursions $e'_l(b)$ and $e'_r(b)$ at time $k+1$ contain the excursions $e_l(b)$ and $e_r(b)$ below $k$, hence have a minimum at most $k-1$. Therefore they cannot be part of $e$, and the pieces of $e$ at time $k+1$ all lie between $e'_l(b)$ and $e'_r(b)$ for a single block $b$ at time $k$. We call $b$ the \emph{ancestor} of $e$ at time $k$, and we define the label $\ell(e)\in\mathcal L_k$ of $e$ as the label of $b$. Moreover, since the sequence is leafless, two boundary excursions never merge, so that the excursion $e$ contains at most one boundary excursion at time $k+1$. Hence the pieces of $e$ at time $k+1$ belong to at most two adjacent blocks and their common boundary excursion, and the number, denoted by $j(e)$, of steps $k\to k+1$ of $e$ satisfies $j(e)\le 2L-1$. See Figure \ref{f:bernoulli}.

For any $j\ge 1$, let $\underline{p}_{k,j}\le \overline{p}_{k,j}$ be two deterministic sequences   with limit $p_{\infty,j}\in [0,1]$ as $k\to\infty$. The r.v. $\varepsilon_e$ attached to different excursions $e$ may be correlated, but we suppose that the conditional distribution of $(\varepsilon_e)_e$ given the block process is stochastically bounded from above and from below by two collections of independent Bernoulli r.v. with parameter  respectively $\underline{p}_{k,j}$ and $\overline{p}_{k,j}$ where $k$ is the minimum of the excursion $e$ and $j$ is $j(e)$. Write it $Ber(\underline{p}_{k,j}) \le (\varepsilon_e)_e \le Ber(\overline{p}_{k,j})$ for short.  For $\ell \in \mathcal L_{k}$, let 
 \[
 M_{k}(\ell):=\sum_{e:\ell(e)=\ell} \varepsilon_e
 \]
 where the sum runs  over all excursions $e$ of minimum $k$ at time $n$ with label $\ell$. It does not depend on $n\ge k+M$.

Let $\mathbb P^z$ be as defined in Section \ref{s:Pz} and recall the notation $\mathbb E^z_{z(*,\cdot)}[\cdot]$ there. We suppose that under $\mathbb P^z$, the variables $\varepsilon_e$ are, given the labeled block process, independent with success probability $p_{\infty,j}$ where $j$ is as above. For $0\le i\le i_0$, let $m^i_z:=\mathbb E^z[\sum_e \varepsilon_e]$ where the sum runs over all excursions $e$ of minimum $k$ whose ancestor at time $k$ is a given block of type $i$. Since the block process under $\mathbb P^z$ is time-homogeneous, $m^i_z$ does not depend on $k$. Let
\begin{equation}\label{def:mz}
m_z:= \sum_{i=0}^{i_0} z(*,i)m^i_z.
\end{equation}
By the branching property, $m_z=\mathbb E^z_{z(*,\cdot)}[\sum_{e} \varepsilon_e]$ where the sum runs over the $N_Z(0)-N_Z(-1)$ excursions coming from infinity with minimum $0$ in the notation of Section \ref{s:Pz}. We denote by $\mu^i_z$ and $\mu_z$ the values of $m^i_z$ and $m_z$ when $\varepsilon_e=1$ for all $e$, i.e. $p_{\infty,j}=1$ for all $j$. In particular $m^i_z\le \mu^i_z$ and $\mu_z=\mathbb E^z_{z(*,\cdot)}[N_Z(0)-N_Z(-1)]$. In the next section, we will use the next lemma where $\varepsilon_e$ will indicate whether a big excursion has its top point beyond some given intermediate circle. Recall the sequence $\theta_n$ of Lemma \ref{l:construction_y bis}.
\begin{lemma}\label{control minima}
      Let $\mathbf{x}^{\mathfrak{l}}$ be as in Lemma \ref{l:construction_y bis}
     associated to some sequence $0<k_1<k_2<\ldots$.
      There exist constants $c,c'>0$ such that the following holds. Let
      \[
      \zeta_k:=2\Big(\theta_k+\max_{1\le j\le 2L-1}\big(|\underline{p}_{k,j}-p_{\infty,j}|+|\overline{p}_{k,j}-p_{\infty,j}|\big)\Big).
      \]
      For any $k$ large enough, any $n\ge k+M$, any $\eta\in(0,1)$ and any $Ber(\underline{p}_{k,j}) \le (\varepsilon_e)_e \le Ber(\overline{p}_{k,j})$,
    \[
      \mathbb P^{\text{H}}\Big( \max_{\ell \in \mathcal L_k} \Big|M_k(\ell)  - \frac{\alpha}{\mathfrak{l}_{k+1}}r^{k-M}m_z\Big| > (\eta+\zeta_k)\frac{\alpha}{\mathfrak{l}_{k+1}} r^{k-M}\mu_z \, \Big|\, \mathbf{X}_n^{\mathfrak l} =\mathbf{x}_n^{\mathfrak l} \Big)\le e^{-c\,\eta^2\frac {r^{k}}{\mathfrak{l}_{k+1}}+c'k^3}.
    \]
\end{lemma}

\begin{proof}
    The number of labels in $\mathcal L_k$  is $\mathfrak l_{k+1}\le k+1$. By the union bound, it is enough to prove that, for some $c,c'>0$,
\[
\max_{\ell\in \mathcal L_k}\mathbb P^{\text{H}}\Big( \Big|M_{k}(\ell)- \frac{\alpha}{\mathfrak{l}_{k+1}}r^{k-M}m_z\Big| > (\eta+\zeta_k)\frac{\alpha}{\mathfrak{l}_{k+1}} r^{k-M}\mu_z \, \Big|\, \mathbf{X}_n^{\mathfrak l} =\mathbf{x}_n^{\mathfrak l} \Big) \le e^{-c\,\eta^2\frac {r^{k}}{\mathfrak{l}_{k+1}}+c' k^3}.
\]
Recall \eqref{def:mz} and notice it also holds for $\mu$. By Lemma \ref{l:construction_y bis} (a) and since $m_z^i\le \mu_z^i$, for $k$ large enough and $\ell\in\mathcal L_k$,
\begin{align*}
\Big|\frac{\alpha}{\mathfrak{l}_{k+1}}r^{k-M}m_{z} - \sum_{i=0}^{i_0} x_k(\ell,*,i)m_{z}^i\Big|
&\le
\sum_{i=0}^{i_0} \Big| \frac{\alpha}{\mathfrak{l}_{k+1}}r^{k-M}z(*,i) -x_k(\ell,*,i)\Big| \mu_{z}^i \\
&\le
\theta_k \frac{\alpha}{\mathfrak{l}_{k+1}}r^{k-M} \mu_{z}.
\end{align*}
Let 
$M_k^i(\ell)=\sum_{e:m(e)=k,\ell(e)=\ell, t(e)=i} \varepsilon_e$
where the sum runs over excursions $e$ with minimum $m(e)=k$ and whose ancestor at time $k$ has type $t(e)=i$ and label $\ell(e)=\ell$.  Observe that $M_k(\ell)=\sum_{i=0}^{i_0} M_k^i(\ell)$. Since 
\[
\Big|M_{k}(\ell)- \frac{\alpha}{\mathfrak{l}_{k+1}}r^{k-M}m_z\Big|
 \le
  \Big|M_{k}(\ell)- \sum_{i=0}^{i_0} x_k(\ell,*,i)m_{z}^i\Big|+ \theta_k \frac{\alpha}{\mathfrak{l}_{k+1}}r^{k-M} \mu_{z}, 
\]
we have
\[
\Big\{ \Big|M_{k}(\ell)- \frac{\alpha}{\mathfrak{l}_{k+1}}r^{k-M}m_z\Big| > (\eta+\zeta_k)\frac{\alpha}{\mathfrak{l}_{k+1}} r^{k-M}\mu_z\Big\} \subset \Big\{\Big|M_{k}(\ell)-  \sum_{i=0}^{i_0} x_k(\ell,*,i)m_{z}^i\Big| > (\eta+2\zeta_k')\frac{\alpha}{\mathfrak{l}_{k+1}} r^{k-M}\mu_z \Big\}
\]
where $\zeta'_k:=\max_{j\le 2L-1}(|\underline{p}_{k,j}-p_{\infty,j}|+|\overline{p}_{k,j}-p_{\infty,j}|)$. By (a) again, 
\[
 \sum_i x_k(\ell,*,i)\mu_z^i \le (1+\theta_k)\frac{\alpha}{\mathfrak{l}_{k+1}}r^{k-M}\mu_z \le 2 \frac{\alpha}{\mathfrak{l}_{k+1}}r^{k-M}\mu_z 
\]
for $k$ large enough. Therefore,
\[
(\eta+2\zeta_k')\frac{\alpha}{\mathfrak{l}_{k+1}} r^{k-M}\mu_z \ge 
(\frac{\eta}{2}+\zeta'_k)\sum_i x_k(\ell,*,i)\mu_z^i.
\]
We deduce that it is enough to show that
\begin{equation}\label{eq:proof Mkl}
\max_{\ell\in \mathcal L_k,0\le i\le i_0} \mathbb P^{\text{H}}\Big( \Big|M_{k}^i(\ell)-  x_k(\ell,*,i)m_{z}^i\Big| >  (\eta+\zeta'_k) x_k(\ell,*,i)\mu_{z}^i\, \Big|\, \mathbf{X}_n^{\mathfrak l} =\mathbf{x}_n^{\mathfrak l} \Big)\le  e^{-c\,\eta^2\frac {r^{k}}{\mathfrak{l}_{k+1}}+c' k^3}
\end{equation}
applied with $\frac{\eta}{2}$ instead of $\eta$, which only changes the constant $c$.

We first prove 
\begin{equation}\label{eq:proof Mkl bis}
\max_{\ell\in \mathcal L_k,0\le i\le i_0} {\mathbb P}^{\text{H}} \Big( M_{k}^i(\ell) - x_k(\ell,*,i)m_{z}^i>  (\eta+\zeta'_k) x_k(\ell,*,i)\mu_{z}^i\, \Big|\, \mathbf{X}_n^{\mathfrak l} =\mathbf{x}_n^{\mathfrak l} \Big)\le   e^{-c\,\eta^2\frac {r^{k}}{\mathfrak{l}_{k+1}}+c'k^3}.
\end{equation}
By assumption, conditionally on the labeled block process, $M_k^i(\ell)$ is stochastically smaller than $\overline M_k^i(\ell)=\sum_e \overline \varepsilon_e$, which is the analog of $M_k^i(\ell)$ when the Bernoulli r.v. $(\overline\varepsilon_e)_e$ are independent with parameters  $(\overline p_{k,j(e)})_e$, where we recall that $j(e)\le 2L-1$ is the number of steps $k\to k+1$ of $e$. Hence it suffices to bound
\begin{equation}\label{eq:proof Mkl ter}
 {\mathbb P}^{\text{H}}\Big( \overline M_{k}^i(\ell)- x_k(\ell,*,i)m_{z}^i>  (\eta+\zeta'_k) x_k(\ell,*,i)\mu_{z}^i\, \Big|\, \mathbf{X}_n^{\mathfrak l} =\mathbf{x}_n^{\mathfrak l} \Big).
\end{equation}

 As in the proof of Lemma \ref{l:construction_y bis} (e), see \eqref{eq:T That} and \eqref{eq:Pz PH}, the Radon--Nikodym derivative between the distribution of the labeled block process under ${\mathbb P}_z$ and $\mathbb P^{\text{H}}$ is constant on the event  $\{\mathbf{X}_{n}^{\mathfrak l} =\mathbf{x}_{n}^{\mathfrak l}\}$. Therefore, $\mathbb P^{\text{H}}(A \mid \mathbf{X}_{n}^{\mathfrak l} =\mathbf{x}_{n}^{\mathfrak l})={\mathbb P}_z(A\mid  \mathbf{X}_{n}^{\mathfrak l} =\mathbf{x}_{n}^{\mathfrak l})$ for any event $A$ measurable w.r.t. the first $n$ generations.  Thus we can argue under ${\mathbb P}_z$. Since $\overline M_k^i(\ell)$ only depends on the process up to time $k+M$, the branching property says that this probability remains the same when conditioning on $\mathbf{X}_{k+M}^{\mathfrak l} =\mathbf{x}_{k+M}^{\mathfrak l}$ instead of $\mathbf{X}_{n}^{\mathfrak l} =\mathbf{x}_{n}^{\mathfrak l}$.

We use the branching property at time $k$. Note that the number of descendants of a block $|b|=k$ at time $k+M$  admits exponential moments\footnote{It is stochastically dominated by a Galton--Watson process  whose offspring distribution admits exponential moments.}.  Consider the blocks $b$ of type $i$ and label $\ell$ at time $k$. On the event $\{\mathbf{X}_{k}^{\mathfrak l} =\mathbf{x}_{k}^{\mathfrak l}\}$, there are $x_{k}(\ell,*,i)$ of them. 
Under ${\mathbb P}_z$ and conditionally on $\{\mathbf{X}_{k}^{\mathfrak l} =\mathbf{x}_{k}^{\mathfrak l}\}$, the contributions of the different blocks $b$ to $\overline M_k^i(\ell)$ are i.i.d.,   bounded by the number of excursions with minimum $k$ descending from $b$, and their mean $\overline m^i_k$ satisfies $ |\overline m^i_k-m_z^i|\le\zeta_k'\mu_z^i$. The last inequality comes from
\[
\overline m^i_k-m_z^i=\mathbb E^{z}\Big[\sum_{e}\overline{\varepsilon}_e-\varepsilon_e\Big]=
\mathbb E^{z}\Big[\sum_{e}  (\overline p_{k,j(e)}-p_{\infty,j(e)})\Big]
\]
where the sum runs over excursions $e$ at generation $k+M$ with minimum $k$ which share a common ancestor $b$ of type $i$. Recall that $j(e)\le 2L-1$ and note that the number of terms in the sum has mean $\mu_z^i$ under $\mathbb P^z$ by definition. The probability in \eqref{eq:proof Mkl ter} is 
\begin{align*}
 & {\mathbb P}_z\Big( \overline M_{k}^i(\ell)- x_k(\ell,*,i)m_{z}^i>  (\eta+\zeta'_k) x_k(\ell,*,i)\mu_{z}^i\, \Big|\, \mathbf{X}_{k+M}^{\mathfrak l} =\mathbf{x}_{k+M}^{\mathfrak l} \Big) \\
& \le
 {\mathbb P}_z\Big( \overline M_{k}^i(\ell)- x_k(\ell,*,i)\overline m_{k}^i>  \eta \,x_k(\ell,*,i)\mu_{z}^i\, \Big|\, \mathbf{X}_{k+M}^{\mathfrak l} =\mathbf{x}_{k+M}^{\mathfrak l} \Big).
\end{align*}
The Chernoff bound\footnote{Let $U_1,\ldots,U_N$ be i.i.d.\ with mean $\overline{m}$ and $|U_b|\le S_b$, where $\mathbb E[e^{\lambda_0 S_b}]\le K$ for some $\lambda_0>0$. Using $e^x\le 1+x+\frac{x^2}{2}e^{|x|}$ and $\mathbb E[U_b-\overline m]=0$, we get $\mathbb E[e^{\lambda(U_b-\overline m)}]\le 1+C_0\lambda^2\le e^{C_0\lambda^2}$ for $0<\lambda\le \frac{\lambda_0}{2}$, where $C_0$ only depends on $(\lambda_0,K)$. By the Markov inequality and independence, $\mathbb P(\sum_{b=1}^N (U_b-\overline m)>tN)\le e^{-\lambda tN}\prod_{b=1}^N\mathbb E[e^{\lambda(U_b-\overline m)}]\le e^{-\lambda tN+C_0\lambda^2N}$. Taking $\lambda=\frac{t}{2C_0}$ gives $e^{-\frac{t^2}{4C_0}N}$ when $t\le \lambda_0C_0$. We apply it with $N=x_k(\ell,*,i)$, $t=\eta\mu^i_z$, $U_b$ the contribution of the block $b$ and $S_b$ the number of excursions with minimum $k$ descending from $b$.}  
shows that 
    \[
     {\mathbb P}_z\Big(\overline M_k^i(\ell) - x_{k}(\ell,*,i)\overline m_{k}^i> \eta x_{k}(\ell,*,i)\mu_{z}^i, \, \mathbf{X}_{k}^{\mathfrak l} =\mathbf{x}_{k}^{\mathfrak l} \Big) \le e^{-c\eta^2 x_k(\ell,*,i)}
    \]
    for some constant $c>0$. Write
    \[
     {\mathbb P}_z\Big( \overline M_{k}^i(\ell)- x_k(\ell,*,i)\overline m_{k}^i>  \eta \,x_k(\ell,*,i)\mu_{z}^i\, \Big|\, \mathbf{X}_{k+M}^{\mathfrak l} =\mathbf{x}_{k+M}^{\mathfrak l} \Big)\le \frac{e^{-c\eta^2 x_k(\ell,*,i)}}{\mathbb P^z(\mathbf{X}_{k+M}^{\mathfrak l} =\mathbf{x}_{k+M}^{\mathfrak l})}.
    \]
    Note that $\mathbb P^z(\mathbf{X}_{k+M}^{\mathfrak l} =\mathbf{x}_{k+M}^{\mathfrak l})\ge \mathbb P^z(\mathbf{X}_{k_1}^{\mathfrak l} =\mathbf{x}_{k_1}^{\mathfrak l})e^{-c'(k+M)^3}$ by \eqref{eq:lower Pz bis}. 
     Then \eqref{eq:proof Mkl bis} follows from Lemma \ref{l:construction_y bis} (a), which gives $x_k(\ell,*,i)\ge \frac{\alpha}{2\mathfrak l_{k+1}} r^{k-M}z(*,i)$ for $k$ large. We can similarly bound 
     \[
     \max_{\ell\in \mathcal L_k,0\le i\le i_0} {\mathbb P}^{\text{H}} \Big( M_{k}^i(\ell) - x_k(\ell,*,i)m_{z}^i< -  (\eta+\zeta'_k) x_k(\ell,*,i)\mu_{z}^i\, \Big|\, \mathbf{X}_n^{\mathfrak l} =\mathbf{x}_n^{\mathfrak l} \Big)
     \]
which then implies \eqref{eq:proof Mkl} and the lemma.
\end{proof}

\subsection{Second moment argument}
\label{s:second moment true}

We go back to the setting (BM). Recall the setting of Section \ref{s:setting} and that $r_n=r^n$ for $n$ large enough. Let for $n\ge -1$ and label $\ell=(\ell_1,\ldots,\ell_m)$ 
\[
r_{n,\ell}:= r_n +(r_{n+1}-r_n)\sum_{i=1}^m \ell_i 2^{-i}.
\]
If $\ell=\emptyset$, $r_{n,\ell}=r_n$. Note that $r_{n,\ell}\in[r_n,r_{n+1})$ and $r_{n,(\ell,0)}=r_{n,\ell}$. We order the pairs $(n,\ell)$, $n\ge -1$, $\ell\in\mathcal L_n$, by the value of $r_{n,\ell}$. We let $s_{n,\ell}=\frac12 e^{-r_{n,\ell}}$, $a_{n,\ell}$ be the integer such that $\frac{s_{n,\ell}}{100} \le 2^{-a_{n,\ell}} <\frac{s_{n,\ell}}{50}$ and $B_{v,n,\ell}=[v_1,v_1+2^{-a_{n,\ell}})\times [v_2,v_2+2^{-a_{n,\ell}})$, $v=(v_1,v_2) \in 2^{-a_{n,\ell}}\mathbb Z^2$.  We define $U_{-1,\emptyset}=U_{0,\emptyset}$ consisting of the origin and for each $n\ge 1$ and $\ell\in \mathcal L_n$, we  let $U_{n,\ell}$ be the points $u\in 2^{-a_{n,\ell}+100}\mathbb Z^2$ such that
 the  rectangles $B_{u,n,\ell}$ are included in $\bigcup_{v\in U_{n',\ell'}} B_{v,n',\ell'}$ where $(n',\ell')$ is the predecessor of $(n,\ell)$ for this order. We suppose that the sequence $k_1<k_2<\ldots$ is chosen sparse enough so that $s_{n,\ell}< \frac{s_{n',\ell'}}{2}$ hence $(n,\ell) \to a_{n,\ell}$ is increasing. As usual for a point $u\in B_{0,0,\emptyset}$, we let $u_{n,\ell}$ be the point $v$ such that $u\in B_{v,n,\ell}$. We let $(U_n,s_n)=(U_{n,\emptyset},s_{n,\emptyset})$ when $n<k_1$ and $(U_n,s_n):=(U_{n,(0,\ldots,0)},s_{n,(0,\ldots,0)})$ if $n\ge k_1$.  If $k$ is a shifting time and $\ell\in\mathcal L_{k-1}$, we also let $u_{k,\ell}:=u_{k,(\ell,0)}$, $U_{k,\ell}:=U_{k,(\ell,0)}$, which is consistent with $r_{k,(\ell,0)}=r_{k,\ell}$.
   Let $(\tau_w^{\ell,i})$ be independent random variables, independent of $W$, indexed by $m\ge 1$, $\ell\in\mathcal L_{k_m-1}$, $w\in U_{k_m,\ell}$ and $0\le i\le i_0$, such that $\tau_w^{\ell,i}$ is a uniform permutation of $\{1,\ldots,x_{k_m}(\ell,*,i)\}$. For $u\in U_n$ and a shifting time $k_m\le n$, the labels of the blocks of $u$ at time $k_m$ of type $i$ whose parents have label $\ell$ are assigned as in Section \ref{s:label} with the permutation $\tau^{\ell,i}_{u_{k_m,\ell}}$. In particular, for fixed $u$, the family $(\tau^{\ell,i}_{u_{k_m,\ell}})_{m,\ell,i}$ has the same law as the family $(\tau^{\ell,i}_m)_{m,\ell,i}$ used to define $\mathbf X^{\mathfrak l}$.
   
Fix $u\in U_n$. We introduce the collection of balls indexed by $k\le n$ and the labels $\ell \in \mathcal L_k$, 
\[
 D_{k,\ell} := \mathcal D(u_{k,\ell},s_{k,\ell}).
\]
If $k$ is a shifting time and $\ell\in\mathcal L_{k-1}$, we also let $D_{k,\ell}:=D_{k,(\ell,0)}$, which is consistent with $r_{k,(\ell,0)}=r_{k,\ell}$. Note that for $(k',\ell')>(k,\ell)$,
\begin{equation}\label{balls rkl}
    \mathcal D(u_{k',\ell'},\frac{1}{2}s_{k,\ell}) \subset  D_{k,\ell} \subset \mathcal D(u_{k',\ell'},2s_{k,\ell}).
\end{equation}

\medskip

Consider a labeled block process until time $n$. Recall that the immigrant, type-$0$ blocks also have parents. The (unlabeled) block process is associated to some trajectory $Z_n$ on $\{-1,0,\ldots,n\}$ as in Section \ref{s:construction}. Let $s$ be a step of the walker starting at level $j$, i.e.\ $s:j\to j-1$ or $s:j\to j+1$, and let $j'$ be its higher level, i.e.\ $j'=j$ if $s:j\to j-1$ and $j'=j+1$ if $s:j\to j+1$. The step $s$ belongs to an excursion at level $j'$ which is in a block at time $j'$, or which is either the left boundary excursion of a block if $s:j\to j+1$ or the right boundary excursion of a block if $s:j\to j-1$. We call $b(s)$ this block, and for $i\le j'$, we let $\ell_i(s)\in\mathcal L_i$ be the label of the ancestor of $b(s)$ at time $i$. Note that $\ell_i(s)=\ell_{i-1}(s)$ unless $i$ is a shifting time.

\begin{figure}[!htbp]
\centering
\begin{tikzpicture}[scale=0.92, every node/.style={transform shape}]
\draw[dashed,gray!55] (-0.2,2.00) -- (8.50,2.00);
\node[font=\scriptsize,anchor=east] at (-0.25,2.00) {$\partial D_{n-1,\ell}$};
\draw[dashed,gray!55] (-0.2,1.00) -- (8.50,1.00);
\node[font=\scriptsize,anchor=east] at (-0.25,1.00) {$\partial D_{n,\ell}$};
\draw[dashed,gray!55] (-0.2,0.00) -- (8.50,0.00);
\node[font=\scriptsize,anchor=east] at (-0.25,0.00) {$\partial D_{n+1,\ell}$};
\fill[gray!30] (0.00,0.00) -- (0.26,1.00) -- (0.52,2.00) -- (0.78,2.65) -- (1.03,2.65) -- (1.29,2.00) -- (1.55,1.00) -- (1.81,0.00) -- cycle;
\draw[line width=0.6pt] (0.00,0.00) -- (0.26,1.00) -- (0.52,2.00) -- (0.78,2.65);
\draw[line width=0.6pt] (1.03,2.65) -- (1.29,2.00) -- (1.55,1.00) -- (1.81,0.00);
\draw[line width=0.8pt] (1.81,0.00) -- (2.07,1.00) -- (2.33,0.00);
\draw[line width=0.8pt] (2.33,0.00) -- (2.59,1.00) -- (2.85,2.00) -- (3.11,1.00) -- (3.37,0.00);
\draw[line width=0.8pt] (3.37,0.00) -- (3.63,1.00) -- (3.89,0.00);
\fill[gray!30] (3.89,0.00) -- (4.15,1.00) -- (4.41,0.00) -- cycle;
\draw[line width=0.6pt] (3.89,0.00) -- (4.15,1.00) -- (4.41,0.00);
\draw[line width=0.8pt] (4.41,0.00) -- (4.67,1.00) -- (4.93,0.00);
\draw[line width=0.8pt] (4.93,0.00) -- (5.19,1.00) -- (5.45,2.00) -- (5.71,1.00) -- (5.97,0.00);
\draw[line width=0.8pt] (5.97,0.00) -- (6.23,1.00) -- (6.49,0.00);
\fill[gray!30] (6.49,0.00) -- (6.75,1.00) -- (7.01,2.00) -- (7.27,2.65) -- (7.52,2.65) -- (7.78,2.00) -- (8.04,1.00) -- (8.30,0.00) -- cycle;
\draw[line width=0.6pt] (6.49,0.00) -- (6.75,1.00) -- (7.01,2.00) -- (7.27,2.65);
\draw[line width=0.6pt] (7.52,2.65) -- (7.78,2.00) -- (8.04,1.00) -- (8.30,0.00);
\draw[decorate,decoration={brace,amplitude=3pt,},gray!60!black] (2.59,2.12) -- (5.71,2.12) node[midway,above=3pt,font=\scriptsize] {block $b$ at time $n$};
\draw[decorate,decoration={brace,amplitude=3pt,mirror,},gray!60!black] (1.81,-0.12) -- (3.89,-0.12) node[midway,below=3pt,font=\scriptsize] {$b_1$};
\draw[decorate,decoration={brace,amplitude=3pt,mirror,},gray!60!black] (4.41,-0.12) -- (6.49,-0.12) node[midway,below=3pt,font=\scriptsize] {$b_2$};
\node[font=\scriptsize] at (4.15,1.25) {$f$};
\node[font=\scriptsize,anchor=west] at (2.90,1.90) {$e_1$};
\node[font=\scriptsize,anchor=west] at (5.50,1.90) {$e_2$};
\node[font=\scriptsize] at (0.71,3.00) {$e'_l(b)$};
\node[font=\scriptsize] at (7.19,3.00) {$e'_r(b)$};
\draw[dashed,gray!55] (-0.2,-2.60) -- (9.54,-2.60);
\node[font=\scriptsize,anchor=east] at (-0.25,-2.60) {$\partial D_{n-1,\ell}$};
\draw[dashed,gray!55] (-0.2,-3.60) -- (9.54,-3.60);
\node[font=\scriptsize,anchor=east] at (-0.25,-3.60) {$\partial D_{n,\ell}$};
\draw[dashed,gray!55] (-0.2,-4.60) -- (9.54,-4.60);
\node[font=\scriptsize,anchor=east] at (-0.25,-4.60) {$\partial D_{n+1,\ell}$};
\draw[dashed,gray!55] (-0.2,-5.20) -- (9.54,-5.20);
\node[font=\scriptsize,anchor=east] at (-0.25,-5.20) {$\partial D_{n+1,(\ell,1)}$};
\fill[gray!30] (0.00,-4.60) -- (0.26,-3.60) -- (0.52,-2.60) -- (0.78,-1.95) -- (1.03,-1.95) -- (1.29,-2.60) -- (1.55,-3.60) -- (1.81,-4.60) -- cycle;
\draw[line width=0.6pt] (0.00,-4.60) -- (0.26,-3.60) -- (0.52,-2.60) -- (0.78,-1.95);
\draw[line width=0.6pt] (1.03,-1.95) -- (1.29,-2.60) -- (1.55,-3.60) -- (1.81,-4.60);
\draw[line width=0.8pt] (1.81,-4.60) -- (2.07,-3.60) -- (2.33,-4.60);
\draw[line width=0.8pt] (2.33,-4.60) -- (2.59,-3.60) -- (2.85,-2.60) -- (3.11,-3.60) -- (3.37,-4.60);
\draw[line width=0.8pt] (3.37,-4.60) -- (3.63,-3.60) -- (3.89,-4.60);
\fill[gray!30] (3.89,-4.60) -- (4.15,-3.60) -- (4.41,-4.60) -- (4.67,-5.20) -- cycle;
\draw[line width=0.6pt] (3.89,-4.60) -- (4.15,-3.60) -- (4.41,-4.60);
\draw[densely dotted,line width=0.9pt] (4.41,-4.60) -- (4.67,-5.20);
\draw[line width=0.8pt] (4.67,-5.20) -- (4.93,-3.60) -- (5.19,-4.60);
\draw[densely dotted,line width=0.9pt] (5.19,-4.60) -- (5.45,-5.20);
\draw[line width=0.8pt] (5.45,-5.20) -- (5.71,-3.60) -- (5.97,-2.60) -- (6.23,-3.60) -- (6.49,-4.60);
\draw[densely dotted,line width=0.9pt] (6.49,-4.60) -- (6.75,-5.20);
\draw[line width=0.8pt] (6.75,-5.20) -- (7.01,-3.60) -- (7.27,-4.60);
\draw[densely dotted,line width=0.9pt] (7.27,-4.60) -- (7.53,-5.20);
\fill[gray!30] (7.53,-5.20) -- (7.79,-3.60) -- (8.05,-2.60) -- (8.31,-1.95) -- (8.56,-1.95) -- (8.82,-2.60) -- (9.08,-3.60) -- (9.34,-4.60) -- cycle;
\draw[line width=0.6pt] (7.53,-5.20) -- (7.79,-3.60) -- (8.05,-2.60) -- (8.31,-1.95);
\draw[line width=0.6pt] (8.56,-1.95) -- (8.82,-2.60) -- (9.08,-3.60) -- (9.34,-4.60);
\draw[decorate,decoration={brace,amplitude=3pt,},gray!60!black] (2.59,-2.48) -- (6.23,-2.48) node[midway,above=3pt,font=\scriptsize] {block $b$ at time $n$};
\draw[decorate,decoration={brace,amplitude=3pt,mirror,},gray!60!black] (1.81,-5.32) -- (3.89,-5.32) node[midway,below=3pt,font=\scriptsize] {$b_1$};
\draw[decorate,decoration={brace,amplitude=3pt,mirror,},gray!60!black] (4.67,-5.32) -- (7.53,-5.32) node[midway,below=3pt,font=\scriptsize] {$b_2$};
\node[font=\scriptsize] at (4.15,-3.35) {$f$};
\node[font=\scriptsize,anchor=west] at (2.90,-2.70) {$e_1$};
\node[font=\scriptsize,anchor=west] at (6.02,-2.70) {$e_2$};
\node[font=\scriptsize] at (0.71,-1.60) {$e'_l(b)$};
\node[font=\scriptsize] at (8.23,-1.60) {$e'_r(b)$};
\node[font=\scriptsize,draw,rounded corners,inner sep=2pt] (b) at (12.89,2.10) {$b$, label $\ell$};
\node[font=\scriptsize,draw,rounded corners,inner sep=2pt] (b1) at (11.74,0.20) {$b_1$, label $\ell$};
\node[font=\scriptsize,draw,rounded corners,inner sep=2pt] (b2) at (14.04,0.20) {$b_2$, label $\ell$};
\draw[->] (b) -- (b1); \draw[->] (b) -- (b2);
\node[font=\scriptsize,anchor=west] at (11.14,2.75) {$n+1$ is not a shifting time};
\node[font=\scriptsize,anchor=east,gray!60!black] at (10.84,2.10) {time $n$};
\node[font=\scriptsize,anchor=east,gray!60!black] at (10.84,0.20) {time $n+1$};
\node[font=\scriptsize,draw,rounded corners,inner sep=2pt] (b) at (12.89,-2.50) {$b$, label $\ell$};
\node[font=\scriptsize,draw,rounded corners,inner sep=2pt] (b1) at (11.74,-4.40) {$b_1$, label $(\ell,0)$};
\node[font=\scriptsize,draw,rounded corners,inner sep=2pt] (b2) at (14.04,-4.40) {$b_2$, label $(\ell,1)$};
\draw[->] (b) -- (b1); \draw[->] (b) -- (b2);
\node[font=\scriptsize,anchor=west] at (11.14,-1.85) {$n+1=k_m$ is a shifting time};
\node[font=\scriptsize,anchor=east,gray!60!black] at (10.84,-2.50) {time $n$};
\node[font=\scriptsize,anchor=east,gray!60!black] at (10.84,-4.40) {time $n+1$};
\end{tikzpicture}
\caption{A block and its children, seen schematically on the Brownian path (left) and in the labeled block process (right), with $L=4$. On the left, each horizontal line represents a circle, and the distance to the centre increases upwards; boundary excursions are shaded in grey. At time $n$, the block $b$ with label $\ell$ consists of the excursions $e_1$, $e_2$ of $W$ from $\partial D_{n,\ell}$  between the boundary excursions $e_l(b)$ and $e_r(b)$, which are contained in $e'_l(b)$ and $e'_r(b)$. The children $b_1$ and $b_2$ of $b$ at time $n+1$ are separated by the boundary excursion $f$, which became a boundary excursion because $b_1$ has length $L-1$; the excursions $e_1$ and $e_2$ belong to $b_1$ and $b_2$ respectively at time $n+1$. Top: $n+1$ is not a shifting time, and all visits to level $n+1$ are visits to $\partial D_{n+1,\ell}$. Bottom: $n+1=k_m$ is a shifting time, $b_1$ gets the label, say, $(\ell,0)$, so that $\partial D_{n+1,(\ell,0)}=\partial D_{n+1,\ell}$, and $b_2$ the label, say, $(\ell,1)$. Each step $n\to n+1$ which belongs to an excursion of $b_2$, or to its left boundary excursion $f$, first hits $\partial D_{n+1,\ell}$, then is shifted to $\partial D_{n+1,(\ell,1)}$ (dotted), from where the next step $n+1\to n$ starts. The two ends of a boundary excursion may lie on circles with different labels: here $f$ starts from $\partial D_{n+1,\ell}$ and ends on $\partial D_{n+1,(\ell,1)}$, and $e'_r(b)$ starts from $\partial D_{n+1,(\ell,1)}$ and ends on the circle of the next block, here $\partial D_{n+1,\ell}$.}
\label{f:correspondence}
\end{figure}
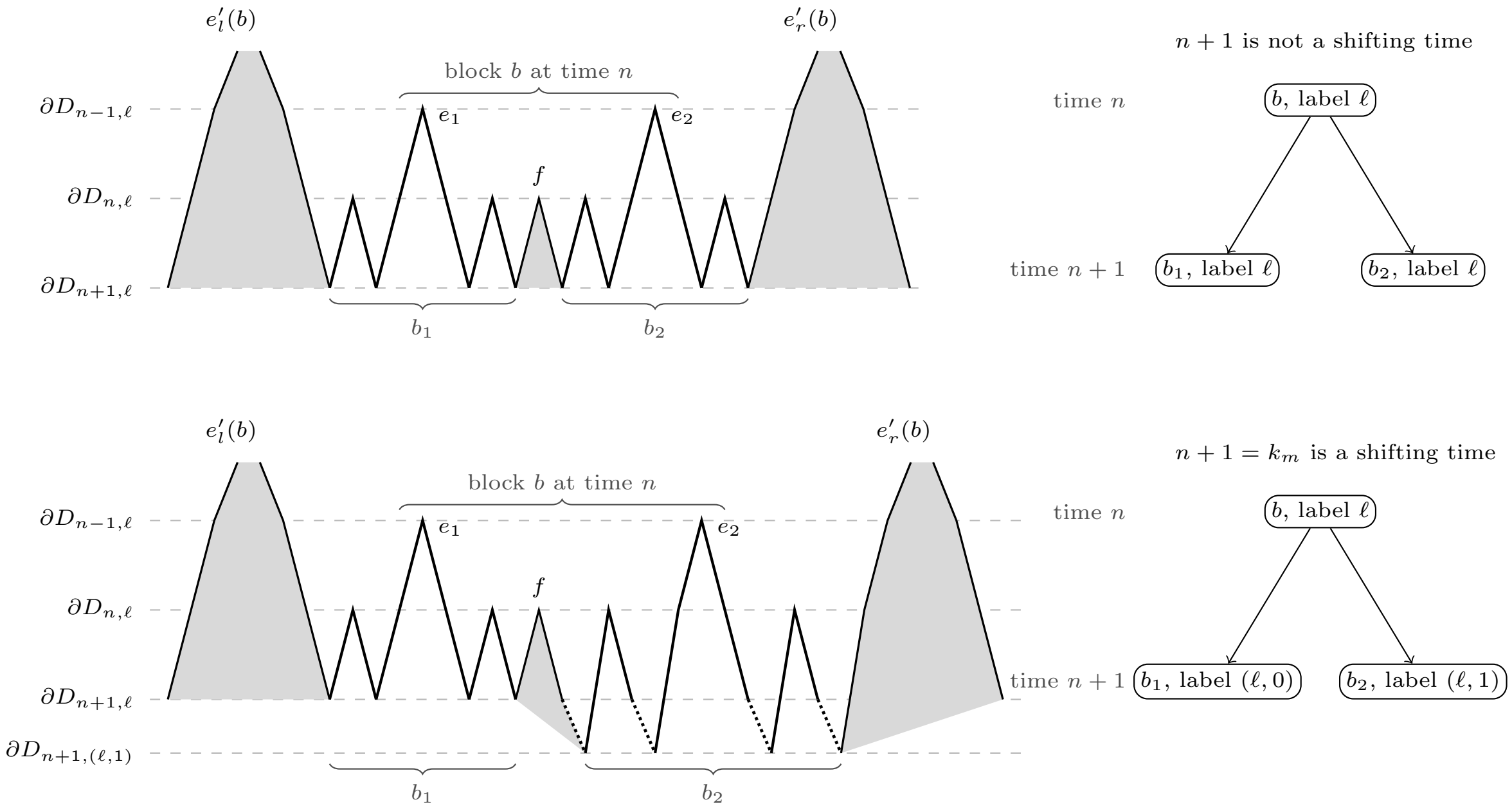

We use the notation $\partial  D_1 \overset{(k,\ell)}{\to} \partial  D_2$  to denote a crossing of the Brownian motion $W$ starting from $\partial D_1$, ending when hitting $\partial D_2$, which it does without touching $\partial D_{k,\ell}$. Consider some labeled block process $\mathbf{x}^{\mathfrak{l}}$ until time $n$. We say that the labeled block process of $u$ is $\mathbf{x}^{\mathfrak{l}}$ if each step $s$ of the walker $Z_n$ in $\mathbf{x}^{\mathfrak{l}}$, starting at level $j$, corresponds to a crossing of $W$ as follows, where we write $\ell_i=\ell_i(s)$. See Figures \ref{f:crossings} and \ref{f:correspondence}  for an illustration.

If $s: j\to j-1$, the Brownian motion makes a crossing
\[
\partial  D_{j,\ell_j}\overset{(j+1,\ell_j)}\to \partial  D_{j-1,\ell_{j-1}}.
\]

If $s: j\to j+1$, the Brownian motion makes a crossing
\[
\partial  D_{j,\ell_j}\overset{(j-1,\ell_{j-1})}\to \partial  D_{j+1,\ell_{j+1}}.
\]
If moreover $j+1=k_m$ is a shifting time, we require that this crossing first hits $\partial D_{j+1,\ell_{j}}$, i.e.\ it is made of two successive crossings
\[
\partial D_{j,\ell_j} \overset{(j-1,\ell_{j-1})}{\to} \partial D_{j+1,\ell_{j}} \overset{(j,\ell_{j})}{\to}\partial D_{j+1,\ell_{j+1}},
\]
the second one being empty if $\ell_{j+1}=(\ell_j,0)$.

\begin{figure}[!htbp]
\centering
\begin{tikzpicture}[scale=0.98, every node/.style={transform shape}]
\node[font=\small,anchor=west] at (-4.3,2.25) {(a) $s:j\to j-1$};
\draw[line width=0.7pt] (3.332,0.831) arc[start angle=64,end angle=116,radius=7.6];
\node[font=\scriptsize,anchor=west] at (3.382,0.831) {$\partial D_{j-1,\ell_{j-1}}$};
\draw[line width=0.7pt] (2.981,0.112) arc[start angle=64,end angle=116,radius=6.8];
\node[font=\scriptsize,anchor=west] at (3.031,0.112) {$\partial D_{j,\ell_j}$};
\draw[gray!60,dashed,line width=0.7pt] (2.630,-0.607) arc[start angle=64,end angle=116,radius=6.0];
\node[font=\scriptsize,anchor=west] at (2.680,-0.607) {$\partial D_{j+1,\ell_j}$};
\fill (-1.181,0.697) circle (1.5pt);
\fill (1.058,1.526) circle (1.5pt);
\draw[->,>=stealth,line width=1pt] (-1.181,0.697) .. controls (-0.881,0.197) and (-0.142,1.326) .. (1.058,1.526);
\draw[dashed,gray!55] (7.60,1.60) -- (9.40,1.60);
\node[font=\scriptsize,anchor=east] at (7.55,1.60) {$j-1$};
\draw[dashed,gray!55] (7.60,0.80) -- (9.40,0.80);
\node[font=\scriptsize,anchor=east] at (7.55,0.80) {$j$};
\draw[dashed,gray!55] (7.60,0.00) -- (9.40,0.00);
\node[font=\scriptsize,anchor=east] at (7.55,0.00) {$j+1$};
\draw[,line width=1pt] (8.10,0.80) -- (8.90,1.60);
\fill (8.10,0.80) circle (1.5pt); \fill (8.90,1.60) circle (1.5pt);
\node[font=\small,anchor=west] at (-4.3,-1.25) {(b) $s:j\to j+1$, $j+1\notin\{k_1,k_2,\ldots\}$};
\draw[gray!60,dashed,line width=0.7pt] (3.332,-2.669) arc[start angle=64,end angle=116,radius=7.6];
\node[font=\scriptsize,anchor=west] at (3.382,-2.669) {$\partial D_{j-1,\ell_{j-1}}$};
\draw[line width=0.7pt] (2.981,-3.388) arc[start angle=64,end angle=116,radius=6.8];
\node[font=\scriptsize,anchor=west] at (3.031,-3.388) {$\partial D_{j,\ell_j}$};
\draw[line width=0.7pt] (2.630,-4.107) arc[start angle=64,end angle=116,radius=6.0];
\node[font=\scriptsize,anchor=west] at (2.680,-4.107) {$\partial D_{j+1,\ell_{j+1}}$};
\fill (-1.181,-2.803) circle (1.5pt);
\fill (0.835,-3.558) circle (1.5pt);
\draw[->,>=stealth,line width=1pt] (-1.181,-2.803) .. controls (-0.981,-2.303) and (-0.165,-3.258) .. (0.835,-3.558);
\draw[dashed,gray!55] (7.60,-1.90) -- (9.40,-1.90);
\node[font=\scriptsize,anchor=east] at (7.55,-1.90) {$j-1$};
\draw[dashed,gray!55] (7.60,-2.70) -- (9.40,-2.70);
\node[font=\scriptsize,anchor=east] at (7.55,-2.70) {$j$};
\draw[dashed,gray!55] (7.60,-3.50) -- (9.40,-3.50);
\node[font=\scriptsize,anchor=east] at (7.55,-3.50) {$j+1$};
\draw[,line width=1pt] (8.10,-2.70) -- (8.90,-3.50);
\fill (8.10,-2.70) circle (1.5pt); \fill (8.90,-3.50) circle (1.5pt);
\node[font=\small,anchor=west] at (-4.3,-4.95) {(c) $s:j\to j+1$, $j+1=k_m$};
\draw[gray!60,dashed,line width=0.7pt] (3.332,-6.369) arc[start angle=64,end angle=116,radius=7.6];
\node[font=\scriptsize,anchor=west] at (3.382,-6.369) {$\partial D_{j-1,\ell_{j-1}}$};
\draw[line width=0.7pt] (2.981,-7.088) arc[start angle=64,end angle=116,radius=6.8];
\node[font=\scriptsize,anchor=west] at (3.031,-7.088) {$\partial D_{j,\ell_j}$};
\draw[line width=0.7pt] (2.630,-7.807) arc[start angle=64,end angle=116,radius=6.0];
\node[font=\scriptsize,anchor=west] at (2.680,-7.807) {$\partial D_{j+1,\ell_j}$};
\draw[line width=0.7pt] (2.433,-8.212) arc[start angle=64,end angle=116,radius=5.55];
\node[font=\scriptsize,anchor=west] at (2.483,-8.212) {$\partial D_{j+1,\ell_{j+1}}$};
\fill (-1.645,-6.602) circle (1.5pt);
\fill (-0.209,-7.204) circle (1.5pt);
\fill (1.154,-7.771) circle (1.5pt);
\draw[line width=1pt] (-1.645,-6.602) .. controls (-1.445,-6.152) and (-0.809,-6.904) .. (-0.209,-7.204);
\draw[->,>=stealth,line width=1pt,densely dotted] (-0.209,-7.204) .. controls (0.291,-6.854) and (0.654,-7.471) .. (1.154,-7.771);
\draw[dashed,gray!55] (7.60,-5.60) -- (9.40,-5.60);
\node[font=\scriptsize,anchor=east] at (7.55,-5.60) {$j-1$};
\draw[dashed,gray!55] (7.60,-6.40) -- (9.40,-6.40);
\node[font=\scriptsize,anchor=east] at (7.55,-6.40) {$j$};
\draw[dashed,gray!55] (7.60,-7.20) -- (9.40,-7.20);
\node[font=\scriptsize,anchor=east] at (7.55,-7.20) {$j+1$};
\draw[,line width=1pt] (8.10,-6.40) -- (8.90,-7.20);
\fill (8.10,-6.40) circle (1.5pt); \fill (8.90,-7.20) circle (1.5pt);
\node[font=\scriptsize,anchor=west,align=left] at (9.6,-7.45) {$\ell_{j+1}=(\ell_j,1)$};
\end{tikzpicture}
\caption{The crossings of the Brownian motion (left) corresponding to a step $s$ of the walker starting at level $j$ (right), where $\ell_i=\ell_i(s)$. The circles are represented by arcs, the distance to the centre increases upwards, and the dashed circle is not touched by the crossing. (a) $s:j\to j-1$: a crossing from $\partial D_{j,\ell_j}$ to $\partial D_{j-1,\ell_{j-1}}$ which does not touch $\partial D_{j+1,\ell_j}$. (b) $s:j\to j+1$ when $j+1$ is not a shifting time: a crossing from $\partial D_{j,\ell_j}$ to $\partial D_{j+1,\ell_{j+1}}$ which does not touch $\partial D_{j-1,\ell_{j-1}}$. (c) $s:j\to j+1$ when $j+1=k_m$ and $\ell_{j+1}=(\ell_j,1)$: the Brownian motion first goes from $\partial D_{j,\ell_j}$ to $\partial D_{j+1,\ell_j}$ without touching $\partial D_{j-1,\ell_{j-1}}$, then from $\partial D_{j+1,\ell_j}$ to $\partial D_{j+1,\ell_{j+1}}$ (dotted) without touching $\partial D_{j,\ell_j}$.}
\label{f:crossings}
\end{figure}
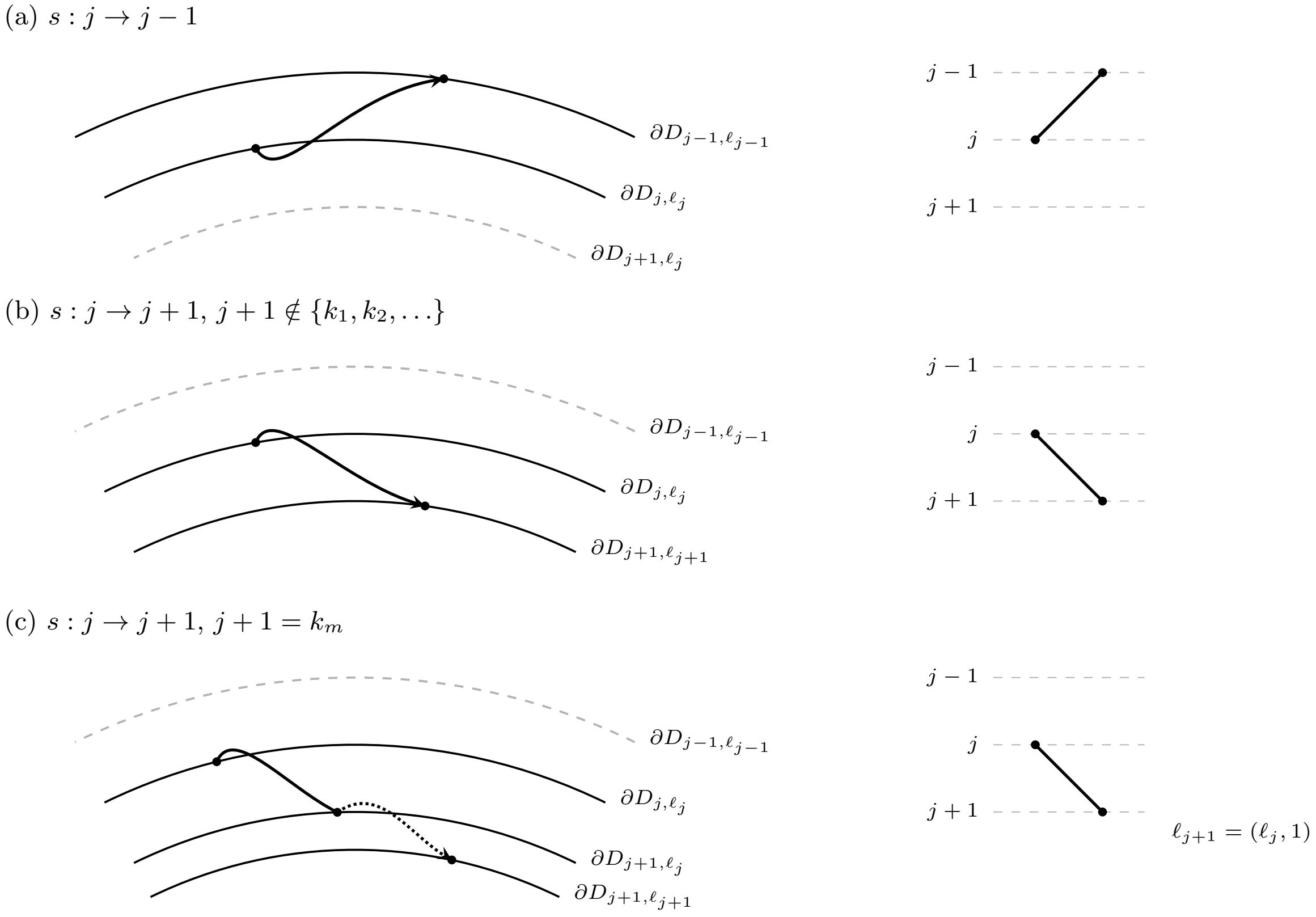

We have the following analog of Lemma \ref{l:uniform kernel}.  We omit the proof. Since we chose $\mathfrak{l}_n\le n$ in Lemma \ref{l:construction_y bis} and $\mathfrak{l}_{k_m+1}=2^m$, then $r^{-k_m}=o(2^{-m})$. In particular, for $j\in \{k_m-1,k_m\}$, the error $O(r^{-j})$ coming from the fact that the discs are not concentric is $o(2^{-m})$, while the shift of the radii at the shifting times produces an error of order $2^{-m}$.

\begin{lemma}\label{l:uniform kernel bis}
    Recall that $\mathbb P_{x}$ is the law of the Brownian motion starting at $x$. In the notation above, we have as $j\to\infty$, for steps $s$ starting at level $j$,
\begin{align*}
\mathbb P_x(\partial D_{j,\ell_j}\overset{(j+1,\ell_j)}\to \partial  D_{j-1,\ell_{j-1}},\, W_{T_{\partial D_{j-1,\ell_{j-1}}}} \in \mathrm{d} z) & = \frac{r}{r+1}(1+\varepsilon_j)\mathcal H_{D_{j-1,\ell_{j-1}}}(x,\mathrm{d}z), \\
\mathbb P_x(\partial  D_{j,\ell_j}\overset{(j-1,\ell_{j-1})}\to \partial D_{j+1,\ell_{j+1}},\, W_{T_{\partial D_{j+1,\ell_{j+1}}}} \in \mathrm{d} y) & = \frac{1}{r+1}(1+\varepsilon_j) \mu_{j+1,\ell_{j+1}}(\mathrm{d} y),
\end{align*}
uniformly in $u\in B_{0,0,\emptyset}$, steps $s$, points $x\in  \partial D_{j,\ell_j}$, $z\in \partial D_{j-1,\ell_{j-1}}$, $y\in \partial D_{j+1,\ell_{j+1}}$, where, if $j+1$ is a shifting time, the crossing in the second line stands for the two successive crossings $\partial D_{j,\ell_j} \overset{(j-1,\ell_{j-1})}{\to} \partial D_{j+1,\ell_{j}} \overset{(j,\ell_{j})}{\to}\partial D_{j+1,\ell_{j+1}}$ of the correspondence above. Here $\mu_{j+1,\ell_{j+1}}$ is the uniform probability measure on $\partial D_{j+1,\ell_{j+1}}$, $\mathcal H_{D_{j-1,\ell_{j-1}}}(x,\cdot)$ is the harmonic measure on $\partial D_{j-1,\ell_{j-1}}$ from $x$, and $\varepsilon_j=O(r^{-j})$, except when  $j\in \{k_m-1,k_m\}$ for some $m$, in which case $\varepsilon_j=O(2^{-m})$.
\end{lemma}

\begin{remark} \label{r:kernel shifting} The proof of Lemma \ref{l:uniform kernel bis} would show more precisely that $1+\varepsilon_j=c(s)(1+O(r^{-j}))$, where $c(s)$ is the ratio between the probability of the corresponding crossing for concentric circles with the same radii, and the probability $\frac{r}{r+1}$ or $\frac{1}{r+1}$ of the corresponding step of the walker.  The number $c(s)$ is a deterministic function of $j$, the direction of the step $s$, and the label $\ell_{j'}(s)$.
For example, if $j$ is large enough to have $r_{j-1}=r^{j-1}$, $c(s)=1$  unless $j\in\{k_m-1,k_m\}$ for some $m$. It is  $1+O(2^{-m})$ when $j\in\{k_m-1,k_m\}$. 
\end{remark}
\medskip

We observe that a point $u$ is in correspondence with at most one labeled block process given the permutations.
We give a few details on how to recover the labeled block process. We first consider the usual block process until time $k_1$ constructed from the Brownian motion $W$ outside $D_{k_1,\emptyset}$. The labels at time $k_1$ are determined by the chronological order of the blocks and by the permutations $\tau^{\emptyset,i}_{u_{k_1}}$.
Consider a block $b$ at time $k_1$. In the case it has label $1$, it will have to "shift" to $D_{k_1,1}$. Specifically, its left boundary excursion, ending at $\partial D_{k_1,\emptyset}$, needs to reach $\partial D_{k_1,1}$ before starting the next excursion of the block $b$. The same should hold for  any excursion of the block until one reaches its right boundary excursion. Then we can continue constructing the block process until time $k_2$, identify the labels using $\tau^{\ell,i}_{u_{k_2,\ell}}$, shift the blocks which get an extra $1$ in their labels and so on.

\bigskip

Let $\mathbf{x}^{\mathfrak{l}}$ be as in Lemma \ref{l:construction_y bis}.  
\begin{definition}\label{def:perfect(1)}
    We say that a vertex $u\in U_n$ is perfect(1) if the labeled block process associated to $u$ until $n-1$ exists and is  equal to $\mathbf{x}_{n-1}^{\mathfrak{l}}$. 
\end{definition}
Note that $\{u\text{ perfect(1)}\}$ is an event which depends on $W$ and on the permutations $\tau^{\ell,i}_{u_{k_m,\ell}}$.
\begin{lemma}\label{l:second moment true}
    There exist positive constants $c_3<c_4$ which may depend on all parameters except $n$ such that for any $n\ge 0$ and any $u\in U_n$,
    \begin{equation}\label{perfect(1)}
    c_3e^{- \alpha(I(z)+2a) r^{n-1} }\le \mathbb P(u \textrm{  perfect(1)}) \le c_4e^{-\alpha(I(z)-2a) r^{n-1}}.
    \end{equation}
    For any $n\ge 0$ and  any $u,v\in U_n$, with  most recent common ancestor in $U_{k,\ell}$,
    \begin{equation}\label{perfect(1) second moment}
    \mathbb P(u,v \textrm{  perfect(1)}) \le c e^{\alpha(I(z)+2a ) r^{k+2}}\mathbb P(u \textrm{  perfect(1)})\mathbb P(v \textrm{  perfect(1)})
    \end{equation}
    where $c>0$ does not depend on $(n,k,u,v)$.
\end{lemma}
\begin{proof}
Equation \eqref{perfect(1)} is the analogue of \eqref{prob perfect}. By our choice of $\mathbf{x}^{\mathfrak l}$, in the setting (H), \eqref{bound construction x bis} holds, which implies 
\[
c_1 e^{- \alpha(I(z)+a) r^{n-1}}\le \mathbb P^{\text{H}}(\mathbf{X}_{n-1}^{\mathfrak{l}}=\mathbf{x}_{n-1}^{\mathfrak{l}} )\le c_2e^{- \alpha(I(z)-a) r^{n-1}}.
\]
Summing Lemma \ref{l:construction_y bis}(c) over $\ell\in\mathcal L_{k-1}$, the total number of steps $k\to k-1$ is bounded by $(1+\theta_k)\alpha Ar^k$, so the total number of steps $k-1\to k$ and $k\to k-1$ is bounded by $4\alpha Ar^{k}$ for $k$ large enough. It remains to  apply, conditionally on the permutations $\tau^{\ell,i}_{u_{k_m,\ell}}$, the strong Markov property for each step and use Lemma \ref{l:uniform kernel bis}. The contribution of level $k$   yields a factor $(1+O(r^{-k}))^{4\alpha Ar^{k}}$ multiplied by a factor  $(1+O(2^{-m}))^{4\alpha Ar^{k_m+1}}$ for the levels $k$ with  $k\in \{k_m-1,k_m\}$. The product over $k\le n-1$ is $e^{O(n)}$ times $e^{O( \sum_{m:k_m\le n}2^{-m}r^{k_m})}=e^{o(r^n)}$. It yields \eqref{perfect(1)}. 

We now prove \eqref{perfect(1) second moment}. We can suppose that $k+2\le n-1$ since \eqref{perfect(1) second moment} holds by \eqref{perfect(1)} otherwise.  We follow the proof of Lemma \ref{l:second moment} and only indicate the changes. Let $(k',\ell')$ be the successor of $(k,\ell)$. Since $u_{k',\ell'}$ and $v_{k',\ell'}$ are distinct points of $2^{-a_{k',\ell'}+100}\mathbb Z^2$, we have $|u_{k',\ell'}-v_{k',\ell'}|\ge 2^{100}\, 2^{-a_{k',\ell'}} > 4s_{k',\ell'}$, hence by \eqref{balls rkl} the discs of $u$ and of $v$ indexed by pairs $\ge (k',\ell')$ are disjoint. In the definition of the stopping times $g_i,d_i$, we replace $\partial D_{k+1}$ and $\partial D_{k+2}$ by $\partial D_{k+1,\ell_{k+1}}$ and $\partial D_{k+2,\ell_{k+2}}$, where $\ell_{k+1}$ and $\ell_{k+2}$ are the labels at times $k+1$ and $k+2$ of the corresponding step $s:k+2\to k+1$ of the block process. We call configuration a realization of $W$ on $[0,g_1], [d_1,g_2],\ldots,[d_p,T_{\partial D(0,16)}]$ together with all the permutations except $\tau_{u_{k_m,\ell}}^{\ell,i}$, $k_m>k+2$. A configuration determines the labeled block process of $u$ until time $k+2$ and, by the disjointness of the discs, the event $\{v \text{ perfect(1)}\}$. Conditionally on the configuration, the pieces $\Xi_{[k+1,n-1]}(i)$ are independent, and independent of the permutations $\tau^{\ell',i}_{u_{k_m,\ell'}}$, $k_m>k+2$, which are uniform. For $\Gamma$ and $\Gamma'$  two configurations under which the labeled block process of $u$ until time $k+2$ is $\mathbf x^{\mathfrak l}_{k+2}$,  we choose the bijection $\psi$ between the blocks at time $k+2$ of $\Gamma$ and $\Gamma'$ so that it preserves both labels and types.  Observe that after composing with $\psi$, the permutations $\tau_{u_{k_m,\ell}}^{\ell,i}$, $k_m>k+2$, are still uniform. Trajectories and permutations which make $u$ perfect(1) under $\Gamma$ are  the ones that make $u$ perfect(1) under $\Gamma'$ when applied to their image. Lemma \ref{l:uniform kernel bis} gives \eqref{eq_compare_different_points} with an error $1+O(r^{-k})$, or $1+O(2^{-m})$ when  $k+2\in \{k_m-1,k_m\}$, so that
\[
\mathbb P(u,v \textrm{ perfect(1)}) \le e^{o(r^{k+2})}\, \frac{\mathbb P(u\textrm{ perfect(1)})\,\mathbb P(v\textrm{ perfect(1)})}{\mathbb P(\mathbf X^{\mathfrak l}_{k+2}(u)=\mathbf x^{\mathfrak l}_{k+2})}
\]
where $\mathbf X^{\mathfrak l}_{k+2}(u)$ is the labeled block process of $u$ until time $k+2$. The proof of \eqref{perfect(1)} shows that $\mathbb P(\mathbf X^{\mathfrak l}_{k+2}(u)=\mathbf x^{\mathfrak l}_{k+2})\ge c\, e^{-\alpha(I(z)+a)r^{k+2}-o(r^{k+2})}$, which concludes the proof.
\end{proof}

\subsection{Intermediate levels}
\label{s:intermediate levels}

Recall the notion of perfect(1) points in Definition \ref{def:perfect(1)}. We introduce another notion of perfect point, so as to control the number of excursions hitting intermediate levels between $s_{k-1}$ and $s_{k}$. Recall that $r_k=r^k$ for $k$ large enough, say $k\ge k_1-1$ without loss of generality. Hence, for $k\ge k_1$ and $\ell=(\ell_1,\ldots,\ell_m)\in \mathcal L_k$,
\begin{equation}\label{def:rkl}
r_{k,\ell}=\lambda_\ell r^k, \qquad \lambda_\ell:=1+a_\ell(r-1),\qquad a_\ell:=\sum_{i=1}^m \ell_i 2^{-i}.
\end{equation}
Note that the numbers $a_\ell$, $\ell\in \mathcal L_k$, are exactly the points $i\,\mathfrak l_{k+1}^{-1}$, $0\le i<\mathfrak l_{k+1}$.

\begin{figure}[!htbp]
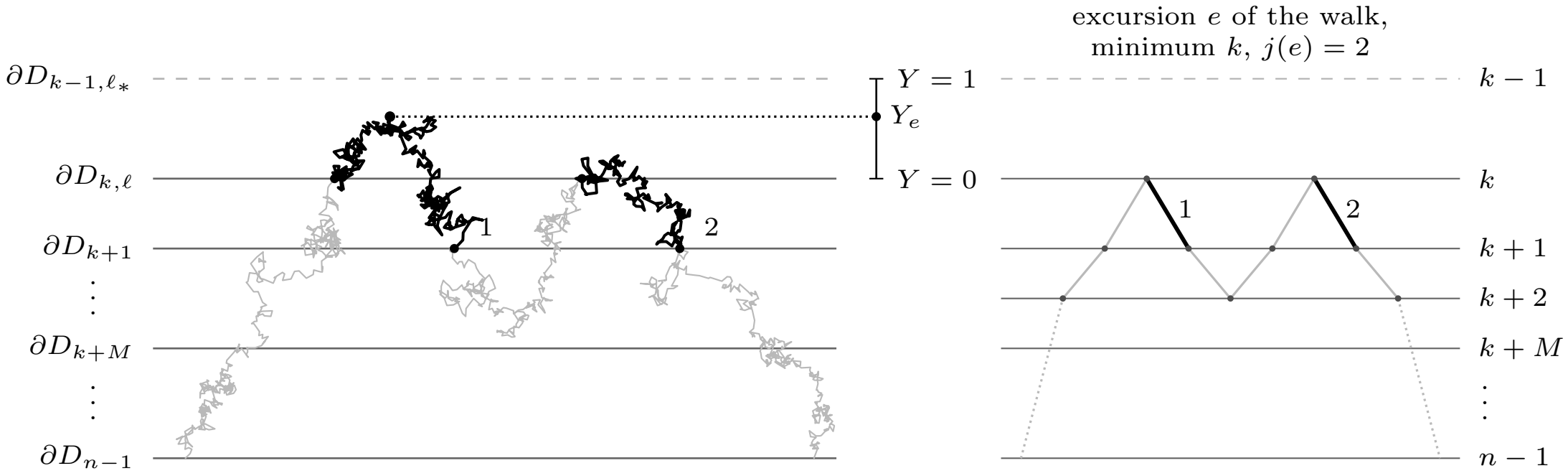

\centering

\caption{Left: schematic picture of the Brownian excursion corresponding to an excursion $e$ with minimum $k$ and label $\ell$, where $\ell_*$ is the label of its ancestor at time $k-1$. Each horizontal line represents a circle, and the distance to the centre increases upwards. We omit the labels  at levels larger than $k$. The excursion starts and ends on $\partial D_{n-1}$. It visits $\partial D_{k,\ell}$ $j(e)=2$ times; after each visit, it makes a crossing from $\partial D_{k,\ell}$ to $\partial D_{k+1}$ which does not touch $\partial D_{k-1,\ell_*}$ (black, numbered). Outside these crossings, the excursion stays below $\partial D_{k,\ell}$ (grey). Since the lines are placed according to the logarithm of the radius, $Y_e$ is the relative height of the highest point of the excursion, which is reached during one of the crossings, roughly between $\partial D_{k,\ell}$ ($Y=0$) and $\partial D_{k-1,\ell_*}$ ($Y\approx 1$). Right: the corresponding excursion of the walk, whose $j(e)$ steps $k\to k+1$ are drawn in black.}
\label{f:tops}
\end{figure}

Consider a  perfect(1) point $u\in U_n$. It is associated with the labeled block process $\mathbf x^{\mathfrak l}_{n-1}$. Let $e$ be an excursion of this block process with minimum $k$, and $\ell=\ell(e)\in\mathcal L_k$ be its label as introduced before Lemma \ref{control minima}. Suppose that $n\ge k+M+1$. Let $u_{k+M}\in U_{k+M}$ be the ancestor of $u$ at level $k+M$, and let $R_e$ be the maximal distance from $u_{k+M}$ of the Brownian excursion corresponding to $e$. Let
\begin{equation}\label{W-u}
Y_e:=\frac{1}{\lambda_\ell(r^k-r^{k-1})}\log\Big(\frac{R_e}{s_{k,\ell}}\Big).
\end{equation}
Since $u_{k+M}$ is close to $u$,  $ Y_e$ indicates how far the excursion really goes from $u$. Measuring the distance from $u_{k+M}$ will be helpful below. The renormalization is chosen to get a number roughly between $0$ and $1$. See Figure \ref{f:tops} for an illustration.

\begin{lemma}
In the notation above, if $k_m\le k<k_{m+1}$,
\begin{equation}\label{eq:range Y}
 - \frac{\log 2}{(r-1)r^{k-1}} \le Y_e \le 1+  \frac{\log 2}{(r-1)r^{k-1}} +2^{-m}.
\end{equation}
\end{lemma}
\begin{proof}
 Let $\lambda=\lambda_\ell$, so that $s_{k,\ell}=\frac12e^{-\lambda r^k}$. By definition of $\ell(e)$,  $\ell_k(s)=\ell$ for each step $s:k\to k+1$ of $e$ in the notation of Section \ref{s:second moment true}. Hence these steps start from the circle $\partial D_{k,\ell}$ by the correspondence of that section. By \eqref{balls rkl}, $\mathcal D(u_{k+M},\frac12 s_{k,\ell})\subset D_{k,\ell}$, hence $R_e\ge \frac12 s_{k,\ell}$ and $Y_e\ge -\frac{\log 2}{\lambda(r^k-r^{k-1})}$. On the other hand, let $\ell_*:=\ell_{k-1}(s)\in\mathcal L_{k-1}$ for a step $s:k\to k+1$ of $e$. It is the label of the ancestor of $e$ at time $k-1$, hence does not depend on $s$. The steps $k\to k+1$ of $e$ are crossings which do not touch $\partial D_{k-1,\ell_*}$, and the other steps of $e$ are between levels greater than or equal to $k$, hence do not touch the circle of level $k-1$ either. Hence the Brownian excursion stays in $D_{k-1,\ell_*}$, which is included in $\mathcal D(u_{k+M},2s_{k-1,\ell_*})$ by \eqref{balls rkl}. With $\lambda_*:=\lambda_{\ell_*}$, it yields
\[
 Y_e\le \frac{\log 2+\lambda r^k-\lambda_* r^{k-1}}{\lambda(r^k-r^{k-1})}=1+\frac{(\lambda-\lambda_*)r^{k-1}}{\lambda(r^k-r^{k-1})}+\frac{\log 2}{\lambda(r^k-r^{k-1})}.
\]
If $k$ is not a shifting time, then $\ell_*=\ell$ and the middle term vanishes. If $k=k_m$, then $\ell=(\ell_*,\varepsilon)$ with $\varepsilon\in\{0,1\}$, so that $\lambda-\lambda_*=\varepsilon 2^{-m}(r-1)$ and the middle term is $\frac{\varepsilon 2^{-m}}{\lambda}\le 2^{-m}$. It completes the proof.
\end{proof}

Our aim is to compute the number of excursions $e$ with a given value of $Y_e$. For $y\in [0,1]$, we attach to $e$ the Bernoulli r.v. 
\begin{equation}
    \varepsilon_e(y):= {\bf 1}_{\{\max(0,Y_e)\ge 1-y\}}.
\end{equation}
 We are therefore in a setting analogous to Lemma \ref{control minima} if we show that conditionally on the labeled block process,
 $Ber(\underline{p}_{k,j}(y)) \le (\varepsilon_e)_e \le Ber(\overline{p}_{k,j}(y))$ in the notation of that lemma. Let us define the numbers $p_{\infty,j}(y)$. Look at concentric circles of radii $e^{-1}, e^{-r}, e^{-r^2}$ around the origin and a planar Brownian motion starting at radius $e^{-r}$ conditioned on hitting radius $e^{-r^2}$ before $e^{-1}$, and stopped upon hitting radius $e^{-r^2}$. Let $R$ be the maximal distance from the origin of this trajectory and $Y^\infty:=\frac{r+\log R}{r-1}\in (0,1)$. For $j\ge 1$ and $y\in [0,1]$, we let
\[
p_{\infty,j}(y):=\mathbb P\big(\max(Y^\infty_1,\ldots,Y^\infty_j)\ge 1-y\big)
\]
where $Y^\infty_1,\ldots,Y^\infty_j$ are independent copies of $Y^\infty$. The function $y\mapsto p_{\infty,j}(y)$ is continuous, non-decreasing, with $p_{\infty,j}(0)=0$ and $p_{\infty,j}(1)=1$.

\begin{lemma}\label{l:tops}
    Conditionally on the labeled block process of $u$ until time  $n-1$, on the event that $u$ is perfect(1), $Ber(\underline{p}_{k,j}(y)) \le (\varepsilon_e(y))_e \le Ber(\overline{p}_{k,j}(y))$ for some $\underline{p}_{k,j}(y)\le \overline{p}_{k,j}(y)$ which do not depend on $u,n$ such that
    \[
    \lim_{k\to\infty}\sup_{y\in [0,1]} \max_{1\le j\le 2L-1}\big(|\underline{p}_{k,j}(y)-p_{\infty,j}(y)|+|\overline{p}_{k,j}(y)-p_{\infty,j}(y)|\big)=0.
    \]
\end{lemma}
\begin{proof}
Let $e$ be an excursion of the block process at time $n-1$ with minimum $k$ such that $n\ge k+M+1$. Each of the $j(e)$ steps $s:k\to k+1$ of $e$ corresponds to a crossing of $W$ starting from $\partial D_{k,\ell}$. Outside these crossings, the Brownian excursion stays in $D_{k,\ell}\subset\mathcal D(u_{k+M},2s_{k,\ell})$ by \eqref{balls rkl}, since the other steps of $e$ are between levels greater than or equal to $k$. Let $Y'_e$ be defined as $Y_e$, with $R_e$ replaced by the maximal distance from $u_{k+M}$ of $W$ during these $j(e)$ crossings. Then
\begin{equation}\label{Y Y'}
Y'_e\le  Y_e, \textrm{ with equality unless }Y_e\le \delta_k:=\frac{\log 2}{(r-1)r^{k-1}}.
\end{equation}
    If $y=1$, then $\varepsilon_e(y)=1$ and there is nothing to prove since $p_{\infty,j}(1)=1$. Let $y\in[0,1)$, so that $\varepsilon_e(y)={\bf 1}_{\{ Y_e\ge 1-y\}}$, and let $\varepsilon'_e(y):={\bf 1}_{\{Y'_e\ge 1-y\}}$. By \eqref{Y Y'}, $\varepsilon'_e(y)\le \varepsilon_e(y)$, with equality if $1-y>\delta_k$. Write $j$ for $j(e)$. Each of the $j$ steps $s:k\to k+1$ corresponds to a visit of the Brownian excursion to $\partial D_{k,\ell_k(s)}$, followed by a crossing to $\partial D_{k+1,\ell_{k+1}(s)}$ which does not hit $\partial D_{k-1,\ell_{k-1}(s)}$, and $Y'_e$ is the maximum of the normalized tops of these $j$ crossings. By the strong Markov property and Lemma \ref{l:uniform kernel bis}, conditionally on the labeled block process, these crossings are independent and distributed as Brownian crossings between concentric circles centered at $u_{k+M}$, up to a factor $1+O(r^{-k}+2^{-m})$. 
   Recall that $\log |W-u|$ is a time-change of a linear Brownian motion. The circles $\partial D_{t,\ell_{t}(s)}$, $t\in \{k-1,k,k+1\}$, correspond, up to $O(1)$, to the log-radii $-\lambda_{\ell_t(s)} r^{t}$.  Observe that $|\lambda_{\ell_t(s)}-\lambda_{\ell_{t+1}(s)}|\le 2^{-m}(r-1)$.  We get the stochastic bounds $Ber(\underline{p}_{k,j}(y)) \le (\varepsilon'_e(y))_e \le Ber(\overline{p}_{k,j}(y))$ with $\underline{p}_{k,j}(y)$ and $\overline{p}_{k,j}(y)$ converging to $p_{\infty,j}(y)$ for each $y$. The convergence is uniform in $y$ since the functions are non-decreasing in $y$ and the limit is continuous. If $1-y>\delta_k$, then $\varepsilon_e(y)=\varepsilon'_e(y)$ and we are done. If $1-y\le \delta_k$, then $\varepsilon'_e(y)\le\varepsilon_e(y)\le 1$, so that the lower bound still holds and the upper bound holds with $\overline{p}_{k,j}(y)$ replaced by $1$. It remains to observe that $\sup_{y\ge 1-\delta_k}|1-p_{\infty,j}(y)|=1-p_{\infty,j}(1-\delta_k)\to 0$.
\end{proof}

For $y\in[0,1]$, we let $m_z(y)$ be the quantity $m_z$ of \eqref{def:mz} associated to the success probabilities $p_{\infty,j}(y)$. The function $y\mapsto m_z(y)$ is non-decreasing, $m_z(0)=0$ and $m_z(1)=\mu_z$. It is also continuous by dominated convergence, since the number of excursions with minimum $k$ descending from a block has finite mean. For $\ell\in \mathcal L_k$, we let $M_k(\ell,y)$ be the quantity $M_k(\ell)$ associated to $\varepsilon_e(y)$, i.e. the number of excursions with minimum $k$, label $\ell$ and whose normalized top has positive part greater than $1-y$.

By Lemma \ref{l:tops}, the sequence $\zeta_k$ of Lemma \ref{control minima} associated to $\underline{p}_{k,j}(y)$, $\overline{p}_{k,j}(y)$ is bounded by some sequence $\zeta_k$ which does not depend on $y$ and goes to $0$. The next lemma is the analog of Lemma \ref{control minima} in the setting (BM).

\begin{lemma}\label{control minima BM}
There exist constants $c,c'>0$ such that for any $k$ large enough, any $n\ge k+M+4$, any $u\in U_n$, any $\eta\in(0,1)$ and any $y\in[0,1]$,
\[
\mathbb P\Big( \max_{\ell \in \mathcal L_k} \Big|M_k(\ell,y)  - \frac{\alpha}{\mathfrak{l}_{k+1}}r^{k-M}m_z(y)\Big| > (\eta+\zeta_k)\frac{\alpha}{\mathfrak{l}_{k+1}} r^{k-M}\mu_z \, \Big|\, u \text{ perfect(1)} \Big)\le e^{-c\,\eta^2\frac {r^{k}}{\mathfrak{l}_{k+1}}+c'k^3}.
\]
\end{lemma}

\begin{proof}
Call $A$ the event in the probability. Let   $K\in\{k+M+1,k+M+2,k+M+3\}$ such that $K\notin\{k_m-1,k_m\}$ for all $m$. Let $\mathbf X^{\mathfrak l}_K(u)$ be the profile of the labeled block process of $u$ until time $K$.
We define configurations as in the proof of \eqref{perfect(1) second moment}, with $k+2$ replaced by $K$. The event $A$ is measurable with respect to the configuration. Indeed, it depends on the labeled block process until time $k+M< K$ and on the variables $R_e$ for excursions $e$ with minimum $k$. These do not depend on the pieces $\Xi_{[K-1,n-1]}(i)$, since the pieces stay in $D_{K-1,\ell'}$ for some $\ell'$, and $D_{K-1,\ell'}\subset\mathcal D(u_{k+M},2s_{k+M})$  while $R_e\ge \frac12 s_{k,\ell}> 2s_{k+M}$.  As in the proof of \eqref{perfect(1) second moment}, for any configurations $\Gamma,\Gamma'$ under which $\mathbf X^{\mathfrak l}_{K}(u)=\mathbf x^{\mathfrak l}_{K}$,
\[
\mathbb P(u \text{ perfect(1)}\mid \Gamma)=(1+O(r^{-K}))^p\,\mathbb P(u \text{ perfect(1)}\mid \Gamma'),
\]
where we used that $K\notin\{k_m-1,k_m\}$ so that we do not have the term $2^{-m}$. Since $p\le 4\alpha A r^{K+1}$, the factor $(1+O(r^{-K}))^p$ is bounded by a constant. Integrating over $\Gamma$, we get
\[
\mathbb P(A\mid u\text{ perfect(1)})\le c\,\mathbb P(A\mid \mathbf X^{\mathfrak l}_{K}(u)=\mathbf x^{\mathfrak l}_{K})=c\,\mathbb P(A\mid u_{K+1}\text{ perfect(1)}),
\]
since $u$ and $u_{K+1}$ have the same discs and permutations until time $K$, and the event $A$ is the same for $u$ and $u_{K+1}$. 
We can replace in the right-hand side $\mathbb P$ by $\mathbb P^{\text{H}}$ up to some $e^{O(K)}$ factor. Indeed, by the strong Markov property and Remark \ref{r:kernel shifting}, applied conditionally on the permutations, for any event $A'$ of the labeled block process up to time $K$,
$\mathbb P(A', u_{K+1}\text{ perfect(1)})=Q_K\, e^{O(K)}\,\mathbb P^{\rm H}(A', u_{K+1}\text{ perfect(1)})$ where $Q_K$ is the product of the factors $c(s)$ over the steps $s$. Observe that $Q_K$ is indeed non-random: the number of steps $j\to j+1$ with $\ell_{j+1}(s)=\ell$ is determined by the number of blocks of label $\ell$ of each type $i$ at time $j+1$, and the number of steps $j\to j-1$ with $\ell_{j}(s)=\ell$ is determined by the number of blocks of label $\ell$ of each type $i$ at time $j$. The factor $e^{O(K)}$ comes from $(1+O(r^{-j}))^{4\alpha A r^{j+1}}=e^{O(1)}$ for each level $j\le K$.

Finally, by Lemma \ref{l:tops} applied to $u_{K+1}$, conditionally on its labeled block process until time $K$, $Ber(\underline{p}_{k,j}(y)) \le (\varepsilon_e(y))_e \le Ber(\overline{p}_{k,j}(y))$. We conclude with Lemma \ref{control minima} under $\mathbb P^{\text{H}}$.
\end{proof}

Let $\eta_k:=\max(2\zeta_k,\frac{1}{k})$.
\begin{definition}\label{def:perfect(2)}
    We say that $u\in U_n$ is perfect(2) if $u$ is perfect(1) and for all $K_0\le k\le n-M-4$, all $\ell\in\mathcal L_k$ and all $y\in \{\frac{i}{k},\,0\le i\le k\}$,
\[
\Big|M_k(\ell,y)-\frac{\alpha}{\mathfrak l_{k+1}}r^{k-M}m_z(y)\Big|\le \eta_k\frac{\alpha}{\mathfrak l_{k+1}}r^{k-M}\mu_z.
\]
\end{definition}

\begin{proposition}\label{p:perfect(2)}
    One can choose $K_0$ such that for all $n\ge 1$ and all $u\in U_n$,
  \begin{equation}\label{perfect(2)}
\mathbb P( u \text{ perfect(2)} \mid u \text{ perfect(1)} ) \ge \frac12.
\end{equation}
\end{proposition}
\begin{proof}
Let $y\in \{\frac{i}{k},\,0\le i\le k\}$. We apply Lemma \ref{control minima BM}  with $\eta=\eta_k-\zeta_k\ge \frac{\eta_k}{2}\ge \frac{1}{2k}$. Using $\mathfrak l_{k+1}\le k+1\le 2k$, we get for all $k$ large enough (which does not depend on $u$ nor $y$) and $n\ge k+M+4$,
    \[
     \mathbb P\Big( \max_{\ell\in \mathcal L_k} \Big|M_k(\ell,y)-\frac{\alpha}{\mathfrak l_{k+1}}r^{k-M}m_z(y)\Big|> \eta_k\frac{\alpha}{\mathfrak l_{k+1}}r^{k-M}\mu_z \, \Big|\, u \text{ perfect(1)}\Big)\le e^{-c\frac {r^{k}}{8k^3}+c'k^3} .
    \]
There are $k+1$ points in $\{\frac{i}{k},\,0\le i\le k\}$. By the union bound,
\[
\mathbb P( u \text{ is not perfect(2)} \mid u \text{ perfect(1)} ) \le \sum_{k\ge K_0}(k+1)e^{-c\frac {r^{k}}{8k^3}+c'k^3}
\]
which is smaller than $\frac12$ if $K_0$ is large enough.
\end{proof}

\subsection{Exact thickness of perfect points}
\label{s:exact thickness}

Recall the definition of a perfect(2) point in Definition \ref{def:perfect(2)}. We show in this section that perfect(2) points have an exact thickness. For $s>0$, let
\begin{equation}\label{def:Phi}
\Phi(s):=\sum_{k\in\mathbb Z}r^k\,m_z\big(y_k(s)\big),\qquad y_k(s):=\min\Big(1,\max\Big(0,\frac{s-r^{k-1}}{r^k-r^{k-1}}\Big)\Big).
\end{equation}
The terms with $r^{k-1}\ge s$ vanish since $m_z(0)=0$, and the terms with $r^k\le s$ are equal to $r^k\mu_z$, so that the series converges. Changing $k$ into $k+1$ gives
\begin{equation}\label{eq:Phi selfsim}
\Phi(rs)=r\,\Phi(s).
\end{equation}

\begin{lemma}\label{l:linear}
The function $G(t):=\int_1^r\Phi(t/\lambda)\,\mathrm d\lambda$ satisfies $G(t)=t\,G(1)$ for all $t>0$.
\end{lemma}
\begin{proof}
Let $s\in[1,r]$. The change of variables $\lambda=s\mu$ gives
\[
G(st)=s\int_{1/s}^{r/s}\Phi(t/\mu)\,\mathrm d\mu.
\]
On $[1/s,1]$, we change $\mu$ into $\nu/r$ and use \eqref{eq:Phi selfsim} to get
\[
\int_{1/s}^1\Phi(t/\mu)\,\mathrm d\mu=\frac1r\int_{r/s}^{r}\Phi(rt/\nu)\,\mathrm d\nu=\int_{r/s}^r\Phi(t/\nu)\,\mathrm d\nu.
\]
Therefore $G(st)=s\int_1^r\Phi(t/\mu)\,\mathrm d\mu=sG(t)$ for $s\in[1,r]$. Together with $G(rt)=rG(t)$, which follows from \eqref{eq:Phi selfsim}, it gives $G(st)=sG(t)$ for all $s>0$.
\end{proof}

Let
\begin{equation}\label{def:Cstar}
C_*:=\frac{1}{r-1}\int_1^r\Phi(1/\lambda)\,\mathrm d\lambda ,\qquad \kappa:=r^{-M}C_*.
\end{equation}
Let $s\in[1,r]$. In \eqref{def:Phi}, we have $y_k(s)=1$ for $k\le 0$, $y_1(s)=\frac{s-1}{r-1}$, and $y_k(s)=0$ for $k\ge 2$. Since $\sum_{k\le 0}r^k=\frac{r}{r-1}$, it gives
\begin{equation}\label{eq:Phi on 1 r}
\Phi(s)=\frac{r}{r-1}\,\mu_z+r\,m_z\Big(\frac{s-1}{r-1}\Big),\qquad s\in[1,r].
\end{equation}
For $\lambda\in [1,r]$, we have $r/\lambda\in[1,r]$, hence by \eqref{eq:Phi selfsim} and \eqref{eq:Phi on 1 r}, $\Phi(1/\lambda)=\frac1r\Phi(r/\lambda)=\frac{1}{r-1}\mu_z+m_z(y)$ with $y=\frac{(r/\lambda)-1}{r-1}$. Changing variables, we get
\[
C_*=\int_0^1\frac{\frac{r}{r-1}\mu_z+r\,m_z(y)}{\big(1+y(r-1)\big)^2}\,\mathrm dy .
\]
Since $0\le m_z(y)\le \mu_z$ and $\int_0^1(1+y(r-1))^{-2}\mathrm dy=\frac1r$, we deduce that $\frac{1}{r-1}\mu_z\le C_*\le \frac{r}{r-1}\mu_z$. Recall that $\mu_z=\mathbb E^z_{z(*,\cdot)}[N_Z(0)-N_Z(-1)]$ in the notation of Section \ref{s:Pz}. By Lemma \ref{l:bound nz} and \eqref{bound L}, it yields that
\begin{equation}\label{eq:kappa}
\frac{1-a}{r}\le \kappa\le 1.
\end{equation}
We stress that $\kappa$ only depends on $(r,M,L,z)$, and not on $\alpha$. 

\begin{proposition}\label{p:exact thickness}
Let $\xi\in B_{0,0,\emptyset}$ and let $u_n\in U_n$, $n\ge 1$, be perfect(2) vertices such that $u_n$ is the parent of $u_{n+1}$ and $\xi\in \overline B_{u_n,n}$ for all $n$. Then
\[
\lim_{t\to\infty}\frac1t N(\xi,e^{-t})=\kappa\alpha.
\]
\end{proposition}

\begin{proof}
For a disk $D$ containing $\xi$ and $\varrho>0$ such that $D\subset \mathcal D(\xi,\varrho)$, let $N(D,\varrho)$ be the number of excursions of $W$ away from $D$ which hit $\partial \mathcal D(\xi,\varrho)$. Recall that $N(\xi,\varrho)$ is the number of excursions of $W$ at $\xi$ which hit $\partial \mathcal D(\xi,\varrho)$. It is the limit as $\delta\to0$ of the non-decreasing function $\delta\mapsto N(\mathcal D(\xi,\delta),\varrho)$.

Let $n\ge 1$. Since $u_{n+1}$ is perfect(1), its labeled block process until time $n$ has profile $\mathbf x^{\mathfrak l}_n$, and is associated to a walk $Z_n$ on $\{-1,\ldots,n\}$. Recall that the steps of $Z_n$ correspond to crossings of $W$ between the labeled circles $\partial D_{k,\ell}$, $k\le n$, $\ell\in\mathcal L_k$. For $\varrho>0$, let $N^\xi_n(\varrho)$ be the number of excursions of $Z_n$ below $n$ whose corresponding Brownian path hits $\partial\mathcal D(\xi,\varrho)$.

We compare $N^\xi_n(\varrho)$ with $N(D,\varrho)$ for disks $D$ centered at $\xi$. Recall that $r_n\le r_{n,\ell}<r_{n+1}$, hence $s_{n+1}<s_{n,\ell}\le s_n$ for $\ell\in\mathcal L_n$. For $\ell\in\mathcal L_n$, the pair $(n,\ell)$ precedes $(n+1,(0,\ldots,0))$, so that the center $u_{n,\ell}$ of $D_{n,\ell}$ is an ancestor of $u_{n+1}$. Hence $\xi\in \overline B_{u_{n+1},n+1}\subset\overline B_{u_{n,\ell},n,\ell}$ and, as in \eqref{balls rkl}, $\mathcal D(\xi,\frac12 s_{n,\ell})\subset D_{n,\ell}\subset \mathcal D(\xi,2s_{n,\ell})$.  We deduce that for $\varrho>2s_{n-1}$,
\[
N(\mathcal D(\xi,\tfrac12 s_{n+1}),\varrho)\le N^\xi_n(\varrho)\le N(\mathcal D(\xi,2s_n),\varrho).
\]
 It is therefore enough to show that, for some $n(t)$ function of $t$, 
 \begin{equation}\label{asymp N_n}
\limsup_{t\to\infty}\ \sup_{n\ge n(t) } \Big|\frac1t N^\xi_n(e^{-t})-\kappa\alpha\Big|=0.
 \end{equation}

Fix $\delta\in(0,\frac18)$, $t$ large and $n$ such that $r^{n-M-4}>2t$. Recall \eqref{eq:range Y} and let 
\[
\varepsilon_k:= \frac{\log 2}{(r-1)r^{k-1}}+2^{-m},\, k_m\le k<k_{m+1}.
\]
Recall the notation $K_0$ in Definition \ref{def:perfect(2)}. Let $k_\delta\ge \max(K_0,\frac1\delta)$ be such that $\varepsilon_k<\delta$ for $k\ge k_\delta$. The  number of excursions with minimum $k<k_\delta$ is a constant $C_\delta$ which only depends on $\mathbf x^{\mathfrak l}$ and $\delta$. Let $c_k(\ell)$ be the number of excursions $e$ at level $n$ with minimum $k$ and label $\ell$ whose Brownian path hits $\partial\mathcal D(\xi,e^{-t})$. Discussing all possible levels $k$ and labels $\ell\in \mathcal L_k$, we have
\begin{equation}\label{exact ckl}
    0\le N_n^\xi(e^{-t})-\sum_{k\ge k_\delta,\,\ell\in \mathcal L_k} c_k(\ell)\le C_\delta.
\end{equation}
Let $e$ be an excursion of $Z_n$ with minimum $k\ge k_\delta$ and label $\ell$, let $\lambda=\lambda_\ell$ as in \eqref{def:rkl}, and let $\ell_*\in\mathcal L_{k-1}$ be the label of its ancestor at time $k-1$, i.e.\ $\ell_*=\ell_{k-1}(s)$ for any step $s:k\to k+1$ of $e$. Write $t':=t-\log 2$ and
\[
\widetilde y:=\frac{t'/\lambda-r^{k-1}}{r^k-r^{k-1}},
\]
so that $y_k(t'/\lambda)=\min(1,\max(0,\widetilde y))$, where $y_k$ is defined in \eqref{def:Phi}. 
As in Figure \ref{f:tops}, the Brownian path corresponding to $e$ hits $\partial D_{k,\ell}$ and stays in $D_{k-1,\ell_*}$. As in \eqref{balls rkl}, $\partial D_{k,\ell}$ does not intersect $\mathcal D(\xi,\frac12 s_{k,\ell})$, and $D_{k-1,\ell_*}\subset \mathcal D(\xi,2s_{k-1,\ell_*})\subset\mathcal D(\xi,e^{-r^{k-1}})$. For $y\in\mathbb R$, let
\[
\overline M_k(\ell,y):=\#\{e: Y_e\ge 1-y\},
\]
where $e$ runs over the excursions with minimum $k$ and label $\ell$. The function $y\mapsto \overline M_k(\ell,y)$ is non-decreasing. Recall from Section \ref{s:intermediate levels} that $M_k(\ell,y)=\overline M_k(\ell,y)$ for $y\in[0,1)$, and that $M_k(\ell,1)$ is the number of all the excursions with minimum $k$ and label $\ell$. By \eqref{eq:range Y}, $Y_e\in(-\delta,1+\delta)$ since $k\ge k_\delta$, hence $\overline M_k(\ell,y)=0$ for $y\le -\delta$ and $\overline M_k(\ell,y)=M_k(\ell,1)$ for $y\ge 1+\delta$. We claim that
\begin{equation}\label{eq:ckl sandwich}
\overline M_k(\ell,\widetilde y-\delta)\le c_k(\ell)\le \overline M_k(\ell,\widetilde y+\delta).
\end{equation}
We distinguish three ranges of $k$. See Figure \ref{f:exact} for an illustration.
\begin{itemize}
    \item If $r^{k-1}>t$, then $e$ does not hit $\partial\mathcal D(\xi,e^{-t})$, so that $c_k(\ell)=0$. Moreover $t'/\lambda<r^{k-1}$, hence $\widetilde y<0$ and $\overline M_k(\ell,\widetilde y-\delta)=0$. In particular, the excursions with minimum $k>n-M$ do not contribute.
    \item If $r^{k+1}<t-\log 4$, then $\frac12 s_{k,\ell}=\frac14 e^{-\lambda r^k}> e^{-t}$, hence every excursion with minimum $k$ hits $\partial\mathcal D(\xi,e^{-t})$, and $c_k(\ell)=M_k(\ell,1)$. Moreover $t'/\lambda>r^{k+1}/\lambda\ge r^k$, hence $\widetilde y>1$ and $\overline M_k(\ell,\widetilde y+\delta)=M_k(\ell,1)$.
    \item Otherwise, $r^{k-1}\le t\le r^{k+1}+\log 4$, which happens for at most three values of $k$ when $t$ is large. Recall that $Y_e$ is defined with respect to the ancestor $u_{k+M}$ of $u_{n+1}$, and that $|\xi-u_{k+M}|\le\sqrt2\,2^{-a_{k+M}}<s_{k+M}$ since $\xi\in\overline B_{u_{k+M},k+M}$. Since $r^{k+M}\ge r^{M-1}(t-\log 4)$, we have $s_{k+M}\le h_t e^{-t}$ with $h_t:=\frac12 e^{t-r^{M-1}(t-\log 4)}\to 0$. The Brownian excursion corresponding to $e$ starts on a circle of level $n$, hence inside $\mathcal D(\xi,e^{-t})$. If $R_e\ge e^{-t}(1+h_t)$, then it hits $\partial\mathcal D(\xi,e^{-t})$. Conversely, if it hits $\partial\mathcal D(\xi,e^{-t})$, then $R_e\ge e^{-t}(1-h_t)$. By \eqref{W-u}, these two conditions read $Y_e\ge 1-\widetilde y_\pm$ with
    \[
    \widetilde y_\pm:=\frac{t_\pm/\lambda-r^{k-1}}{r^k-r^{k-1}},\qquad t_\pm:=t-\log 2-\log(1\pm h_t).
    \]
   Hence $\overline M_k(\ell,\widetilde y_+)\le c_k(\ell) \le \overline M_k(\ell,\widetilde y_-)$. For $t$ large, $|\widetilde y_\pm-\widetilde y|< \delta$, and \eqref{eq:ckl sandwich} follows by monotonicity.
\end{itemize}

\begin{figure}[!htbp]
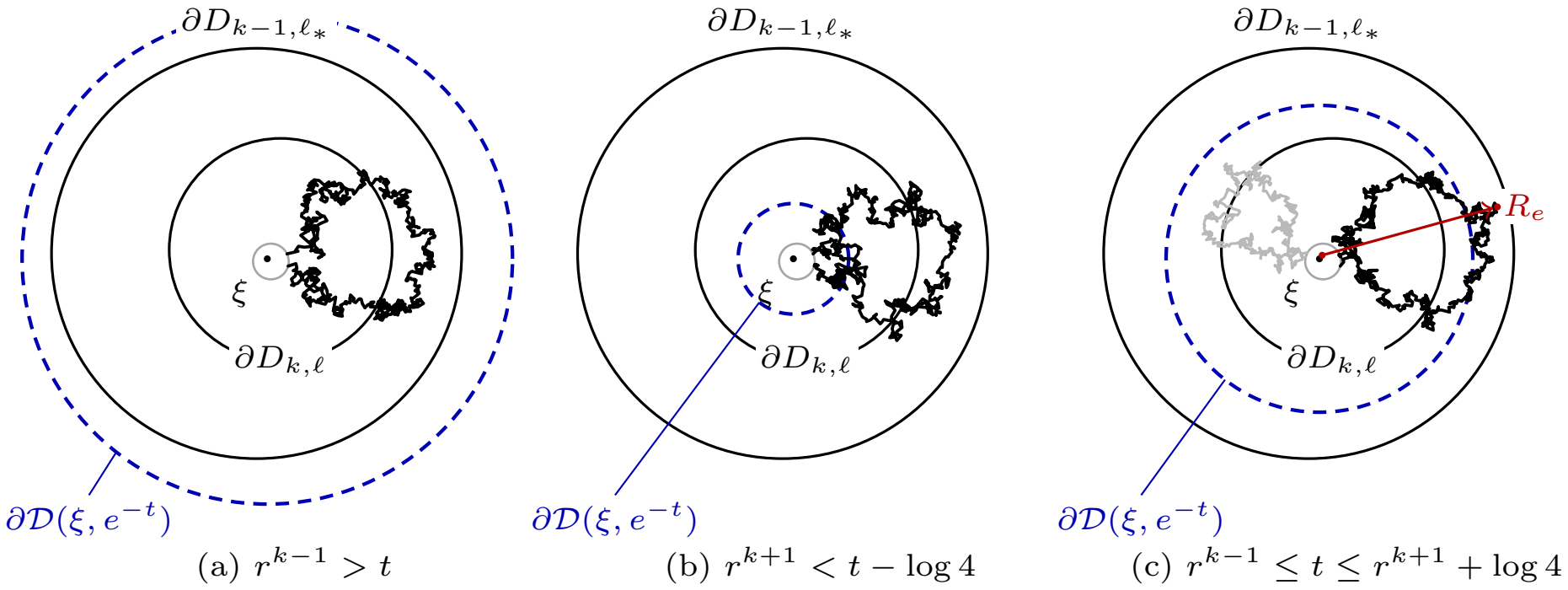

\centering

\caption{The three ranges of $k$. The black curve is the Brownian path corresponding to an excursion $e$ of $Z_n$ with minimum $k$ and label $\ell$: it starts and ends on a circle of level $n$ (gray, around $\xi$), hits $\partial D_{k,\ell}$ and stays in $D_{k-1,\ell_*}$. (a) The excursion does not hit $\partial\mathcal D(\xi,e^{-t})$. (b) Every such excursion hits it. (c) The excursion hits it if and only if, up to a factor $1\pm h_t$, its maximal distance $R_e$ from $u_{k+M}$ (red dot, close to $\xi$) exceeds $e^{-t}$: the black excursion hits it, the gray one does not.}
\label{f:exact}
\end{figure}

Note that $\widetilde y> 0$ if and only if $y_k(t'/\lambda)>0$. The number $M_k(\ell,y_k(t'/\lambda)){\bf 1}_{\{\widetilde y>0\}}$ equals $\overline M_k(\ell,\widetilde y)$ if $\widetilde y\in(0,1)$, $M_k(\ell,1)$ if $\widetilde y\ge 1$, and $0$ if $\widetilde y\le 0$. In all cases, it also lies in $[\overline M_k(\ell,\widetilde y-\delta),\overline M_k(\ell,\widetilde y+\delta)]$. In the first two ranges of $k$, we proved that $c_k(\ell)=M_k(\ell,y_k(t'/\lambda)){\bf 1}_{\{\widetilde y>0\}}$. In the third range, recalling \eqref{eq:ckl sandwich}, we get
\[
\big|c_k(\ell)-M_k(\ell,y_k(t'/\lambda)){\bf 1}_{\{\widetilde y>0\}}\big|\le \overline M_k(\ell,\widetilde y+\delta)-\overline M_k(\ell,\widetilde y-\delta)\le b_k(\ell),
\]
where
\[
b_k(\ell):=M_k(\ell,3\delta)+M_k(\ell,1)-M_k(\ell,1-3\delta)+\sup_{y\in[2\delta,1-2\delta]}\big(M_k(\ell,y+\delta)-M_k(\ell,y-\delta)\big).
\]
Indeed, if $\widetilde y\in[2\delta,1-2\delta]$, then $\widetilde y\pm\delta\in(0,1)$, and the difference is bounded by the supremum. If $\widetilde y<2\delta$, it is bounded by $\overline M_k(\ell,3\delta)=M_k(\ell,3\delta)$. If $\widetilde y>1-2\delta$, it is bounded by $M_k(\ell,1)-\overline M_k(\ell,1-3\delta)=M_k(\ell,1)-M_k(\ell,1-3\delta)$. With \eqref{exact ckl}, we proved that
\begin{equation}\label{eq:Nn tilde}
\Big|N^\xi_n(e^{-t})-\sum_{k\ge k_\delta}\ \sum_{\ell\in \mathcal L_k:\, y_k(t'/\lambda_\ell)>0}M_k\big(\ell,y_k(t'/\lambda_\ell)\big)\Big|\le C_\delta+\sum_{k:\, r^{k-1}\le t\le r^{k+1}+\log 4}\ \sum_{\ell\in\mathcal L_k}b_k(\ell).
\end{equation}

Let $\omega$ be a modulus of continuity of $m_z$. For $y\notin \{\frac{i}{k},\,0\le i\le k\}$, we bound $M_k(\ell,y)$ from above and from below by $M_k(\ell,y^+)$ and $M_k(\ell,y^-)$ where $y^-\le y\le y^+$ are the neighbouring points in $\{\frac{i}{k},\,0\le i\le k\}$, so that $y^+-y^-\le \frac1k$. Since $u_{n+1}$ is perfect(2), Definition \ref{def:perfect(2)} implies that, for $k_\delta\le k\le n-M-4$ and $\ell\in\mathcal L_k$,
\begin{equation}\label{eq:perfect2 y}
\Big|M_k(\ell,y)-\frac{\alpha}{\mathfrak l_{k+1}}r^{k-M}m_z(y)\Big|\le \frac{\alpha}{\mathfrak l_{k+1}}r^{k-M}\Big(\eta_k\mu_z+\omega\big(\tfrac1k\big)\Big),\qquad y\in[0,1].
\end{equation}
It yields that $b_k(\ell)\le \frac{\alpha}{\mathfrak l_{k+1}}r^{k-M}\big(3 \omega(3\delta)+5\eta_k\mu_z+5\omega(\frac1k)\big)$. The values of $k$ in the sum of \eqref{eq:Nn tilde} satisfy $r^k\le rt$ and $r^{k+1}\ge t-\log 4$, hence
\[
\sum_{k:\, r^{k-1}\le t\le r^{k+1}+\log 4}\ \sum_{\ell\in\mathcal L_k}b_k(\ell)\le 3r\alpha r^{-M}\, t\,\Big(  3 \omega(3\delta)+5 \sup_{k\colon r^{k+1}\ge t-\log 4 }\big(\eta_k\mu_z+\omega(\tfrac1k)\big)\Big).
\]
From \eqref{eq:Nn tilde}, since $\eta_k\to0$ and $\omega(\frac1k)\to0$, we get, for $t$ large enough,
\begin{equation}\label{eq:Nn tilde bis}
\Big|N^\xi_n(e^{-t})-\sum_{k\ge k_\delta}\ \sum_{\ell\in \mathcal L_k:\, y_k(t'/\lambda_\ell)>0}M_k\big(\ell,y_k(t'/\lambda_\ell)\big)\Big|\le 9\alpha r^{1-M}\omega(3\delta)\,t+o(t).
\end{equation}
On the other hand, by \eqref{eq:perfect2 y},
\begin{equation}\label{eq:Nn tilde E}
\sum_{k\ge k_\delta}\ \sum_{\ell\in \mathcal L_k:\, y_k(t'/\lambda_\ell)>0}M_k\big(\ell,y_k(t'/\lambda_\ell)\big)=\alpha r^{-M}\sum_{k\ge k_\delta}r^k\,\frac1{\mathfrak l_{k+1}}\sum_{\ell\in\mathcal L_k}m_z\big(y_k(t'/\lambda_\ell)\big)+E
\end{equation}
where we used that $m_z(0)=0$ to sum over all $\ell\in\mathcal L_k$, and
\begin{equation}\label{eq:Nn tilde E bis}
|E|\le\alpha r^{-M}\sum_{k:\,r^{k-1}<t}r^k\Big(\eta_k\mu_z+\omega\big(\tfrac1k\big)\Big)=o(t).
\end{equation}
The numbers $\lambda_\ell=1+a_\ell(r-1)$, $\ell\in\mathcal L_k$, are the $\mathfrak l_{k+1}$ points $1+\frac i{\mathfrak l_{k+1}}(r-1)$, $0\le i<\mathfrak l_{k+1}$. The function $\lambda\mapsto m_z(y_k(t'/\lambda))$ is non-increasing on $[1,r]$ and takes values in $[0,\mu_z]$. Hence the sum over $\ell$ is a Riemann sum which satisfies
\[
\Big|\frac1{\mathfrak l_{k+1}}\sum_{\ell\in\mathcal L_k}m_z\big(y_k(t'/\lambda_\ell)\big)-\frac{1}{r-1}\int_1^rm_z\big(y_k(t'/\lambda)\big)\,\mathrm d\lambda\Big|\le\frac{\mu_z}{\mathfrak l_{k+1}}=o(1).
\]
The left-hand side is zero unless $y_k(t'/\lambda)\notin\{0,1\}$ for some $\lambda\in[1,r]$, which only happens for the at most two values of $k$ such that $r^{k-1}<t'< r^{k+1}$.  Extending the sum to $k\in\mathbb Z$ at a cost $C'_\delta$ which does not depend on $t$, we get by \eqref{def:Phi}, Lemma \ref{l:linear} and \eqref{def:Cstar},
\[
\alpha r^{-M}\sum_{k\ge k_\delta}r^k\,\frac1{\mathfrak l_{k+1}}\sum_{\ell\in\mathcal L_k}m_z\big(y_k(t'/\lambda_\ell)\big)=\frac{\alpha r^{-M}}{r-1}\int_1^r\Phi(t'/\lambda)\,\mathrm d\lambda+o(t)=\kappa\alpha t+o(t).
\]
By \eqref{eq:Nn tilde bis}, \eqref{eq:Nn tilde E}, \eqref{eq:Nn tilde E bis} we get that for any $\delta\in(0,\frac18)$,
\[
\limsup_{t\to\infty}\ \sup_{n:\, r^{n-M-4}>2t}\ \Big|\frac1t N^\xi_n(e^{-t})-\kappa\alpha\Big|\le 9\alpha r^{-M+1}\omega(3\delta).
\]
Since $\delta$ is arbitrary and $\omega(3\delta)\to 0$, the left-hand side is $0$, which completes the proof of \eqref{asymp N_n}.
\end{proof}

We finally complete the proof of Theorems \ref{t:main} and \ref{t:main2}.
\begin{proof}[Proof of Theorems \ref{t:main} and \ref{t:main2}]
    By Theorem \ref{t:strong}, the sets $\text{Thick}_\alpha$ and $\underline{\text{Thick}}_\alpha$ are empty if $\alpha>\frac{\gamma}{c^*}$ and have Hausdorff dimension smaller than $\gamma-c^*\alpha$ if $\alpha \in (0,\frac{\gamma}{c^*})$. It remains to prove the lower bound, which we carry out for the setting (BM), the setting (T) being similar.

    We mimic the proof of Proposition \ref{prop_haus_lower}. We define
    for any Borel set $D\subset \mathbb R^2$,
    \begin{align*}
   \nu_n(D)=  \frac{1}{d_n|U_n|}\sum_{u\in U_n} \text{Leb}(D\cap B_{u,n}) \frac{\textbf{1}_{\{u \text{ is perfect(2)}\}}}{\mathbb P(u \text{ is perfect(2)})}
    \end{align*}
 where $d_n=\text{Leb}(B_{u,n})$. By Proposition \ref{p:perfect(2)}, $\frac12\mathbb P(u\text{ perfect(1)})\le\mathbb P(u\text{ perfect(2)})\le\mathbb P(u\text{ perfect(1)})$. Since a perfect(2) vertex is also perfect(1), \eqref{perfect(1) second moment} implies that for any $u,v\in U_n$ with most recent common ancestor in $U_{k,\ell}$ for some $\ell\in\mathcal L_k$, i.e.\ such that $u_k=v_k$ and $u_{k+1}\neq v_{k+1}$, 
\[
\mathbb P(u,v\text{ perfect(2)})\le4c\,e^{\alpha(I(z)+2a)r^{k+2}}\,\mathbb P(u\text{ perfect(2)})\,\mathbb P(v\text{ perfect(2)}).
\]
Let $\gamma'<\gamma$. As in the proof of Proposition \ref{prop_haus_lower}, $\mathbb E[\nu_n(\mathbb R^2)^2]$  is bounded in $n$ if $\alpha(I(z)+2a) r^2<\gamma'$, and for $h< \frac{1}{r}(\gamma' - \alpha(I(z) +2a)r^2)$, the $h$-energy of $\nu_n$ has bounded expectation in $n$. If $u\in U_n$ is perfect(2), then its ancestors $u_p\in U_p$, $p\le n$, are perfect(2). Hence $F_n:=\bigcup_{u\in U_n\text{ perfect(2)}}\overline B_{u,n}$ is non-increasing in $n$, and $\nu_n$ is supported on the closed set $F_p$ for all $p\le n$. With positive probability, a subsequential limit $\rho$ of $\nu_n$ is a non-zero measure with finite $h$-energy, supported on $F:=\bigcap_n F_n$. Let $\xi\in F$. 
By Proposition \ref{p:exact thickness}, $\xi\in \text{Thick}_{\kappa\alpha}$. Hence $F\subset \text{Thick}_{\kappa\alpha}$. We deduce that with positive probability, hence almost surely conditionally on $\mathcal A$ by Lemma \ref{l:01 comparison2} , the Hausdorff dimension of $\text{Thick}_{\kappa\alpha}$ is greater than $ \frac{1}{r}(\gamma' - \alpha(I(z)+ 2a)r^2)$.

Let $\beta \in (0,\frac{\gamma}{c^*})$. Since $\kappa$ does not depend on $\alpha$, we can take $\alpha:=\frac{\beta}{\kappa}$. By \eqref{eq:kappa}, $\alpha\le \frac{\beta r}{1-a}$. Recall that $I(z)\le c^*+a$. We get that the Hausdorff dimension of $\text{Thick}_\beta$ is greater than
\[
\frac{1}{r}\Big(\gamma' - \beta\,\frac{(c^*+3a)r^3}{1-a}\Big).
\]
Recall that $r\le 1+a$. It suffices to let $a\to 0$ then $\gamma'\to \gamma$.
\end{proof}

\section{Proof of Theorem \ref{t:explicit}}

\label{s:explicit}

In this section, we consider the toy model (T)  on the binary tree $\mathbb T$.  In Theorem \ref{t:main2}, we showed that $\text{Thick}_{\alpha}$ has Hausdorff dimension $\gamma-c^* \alpha$ when $\alpha\in [0,\gamma/c^*]$ and is empty when $\alpha>\gamma/c^*$ where $\gamma=\log(2)$. Sections \ref{s:explicit lower} and \ref{s:explicit upper} prove  respectively the  bounds $c^*\le \sqrt{5}-1+\log \frac{\sqrt{5}-1}{2}$ and  $c^*\ge 2\log \frac{e}{2}$.  It improves the bounds $\frac{1}{e}\le c^*\le 1$ obtained in \cite[Theorem 1.1]{BBK}. Importantly, the fact that $c^*<1$ shows that $\text{Thick}_{\alpha}$ is different from the set of thick points in the sense of \eqref{def:alpha-thick dprz}. Indeed the latter has Hausdorff dimension $2-\alpha$ by \cite[Theorem 1.3]{DPRZ01}. Note that throughout the section, we use the true generations of $\mathbb T$, rather than the generations $r_n$ used in the previous sections. 

\subsection{Explicit lower bound on the Hausdorff dimension}

\label{s:explicit lower}

Recall the walks $\mathbf{S}^n$ of the introduction and fix a ray of the tree $\mathbb T$. The restriction of the walks to this ray leads to a simple random walk along the ray, starting from the root and stopped when hitting the parent of the root.  Record the generation of the walk. It gives a simple random walk $S$ on $\{-1,0,1,\ldots\}$ starting from $0$ and stopped when hitting $-1$. Throughout the section, we let $P$ denote the law of $S$. We will construct a probability measure $Q_\alpha$ on consistent
families of finite paths, using a Poisson point process of
excursions coming from infinity. Let us now make the measure $Q_\alpha$ precise.

\bigskip

We first introduce an infinite measure for excursions entering from infinity. Let $\widehat S$ denote the Doob transform of the simple random walk on $\{-1,0,1,\ldots\}$ with $h(x)=x+1$. It is the simple random walk conditioned on staying nonnegative, see \cite{BD94}. Starting from $0$, the walk $\widehat S$ tends to infinity almost surely. If $\widehat{P}_n$ denotes the law of $\widehat{S}$ started from $n$, we define a measure $\nu$ on the space of excursions coming from $\infty$ as
\begin{equation}\label{def:nu}
\nu(\cdot) := \lim_{n\to\infty} n \widehat { P}_n(\cdot).
\end{equation}
\begin{lemma}\label{l:crossings}
\begin{enumerate}[(i)]
\item Under $\widehat P_0$, for $n\ge 1$, let $\widehat C_n\ge 1$ denote the number of steps $n-1\to n$ completed by $\widehat{S}$ and write $\widehat C_0:=1$ by convention.  The process $(\widehat C_n,\, n\ge 0)$ is a Galton--Watson process  with Geo($\frac12$) offspring distribution and one immigrant at each generation, starting from $\widehat C_0=1$. Moreover $\widehat C_n-1$ follows a geometric distribution with parameter $\frac{n}{n+1}$. 
\item For any $n\ge 0$, the $\nu$-measure of excursions with minimum $n$ is equal to $1$. 
\item For an excursion $e$ and $n\ge 0$, let $C_n(e)$ denote the number of steps $n-1\to n$ completed by $e$. Under $\nu$, conditionally on the minimum of $e$ being $m\ge 0$, the process $(C_n(e),\, n\ge m)$ is a Galton--Watson process  with Geo($\frac12$) offspring distribution and $1+\text{Geo}(\frac12)$ immigrants at each generation, starting from $C_m(e)=0$.
\end{enumerate}
\end{lemma}
\begin{proof}
    In the proof, we let $P_n$ be a probability measure under which $S$ starts at $n$.
    We will repeatedly use that, by definition of $\widehat S$, for any stopping time $\tau$,
    \begin{equation}\label{h-transform}
    \widehat E_n[F(\widehat S_0,\ldots,\widehat S_\tau){\bf 1}_{\{\tau<\infty\}}]=  E_n\Big[F(S_0,\ldots,S_\tau)\frac{h(S_\tau)}{h(n)}{\bf 1}_{\{\min_{0\le i\le \tau} S_i \ge 0\}}{\bf 1}_{\{\tau<\infty\}}\Big].
    \end{equation}
    For example, if $\tau_m$ is the hitting time of $m\le n$, we find
    \begin{equation}\label{hitting}
    \widehat P_n(\tau_m<\infty)=\frac{h(m)}{h(n)}.
    \end{equation}
    
    (i) Let $n\ge 1$. By \eqref{h-transform} applied to $n=0$ and $\tau$ the time of the $\ell$-th crossing $n-1\to n$, 
    \[
    \widehat{P}_0(\widehat C_n\ge \ell) = \frac{h(n)}{h(0)}P_0(C_n\ge \ell),\qquad \,\ell\ge 1
    \]
    where $C_n$ is the number of steps $n-1\to n$ completed by $S$ before hitting $-1$. Since $S$ is a simple random walk, $P_0(C_n\ge \ell)= \frac{1}{n+1}(\frac{n}{n+1})^{\ell-1}$, which readily gives the distribution of $\widehat C_n$.  Note that $\widehat C_1-1$ has Geo($\frac12$) distribution. Let us turn to the distribution of the process $(\widehat C_n,\, n\ge 0)$. By the Markov property, it is enough to prove the following two statements.
    \begin{itemize}
        \item Under $\widehat P_n$, conditionally on $\widehat S$ hitting $n-1$, the number of steps $n\to n+1$ before hitting $n-1$ has Geo($\frac12$) distribution.
        \item Under $\widehat P_n$, conditionally on $\widehat S$ not hitting $n-1$, the number of steps $n\to n+1$ has the $\widehat{P}_0$-distribution of $\widehat{C}_1$.
    \end{itemize}
    We can check that the  $\widehat P_n$-law of $\widehat{S}$ stopped when hitting $n-1$ conditionally on this hitting time being finite is the $P_n$-law of $S$ stopped when hitting $n-1$. Indeed by \eqref{h-transform}, with $\tau_j$ denoting the hitting time of $j$,
    \[
    \widehat E_n[F(\widehat{S}_0,\ldots,\widehat{S}_{\tau_{n-1}}){\bf 1}_{\{\tau_{n-1}<\infty\}}]
    =
    \frac{h(n-1)}{h(n)}E_n[F({S}_0,\ldots,{S}_{\tau_{n-1}})].
    \]
    It yields the first statement. By the Markov property at time $k$ and \eqref{hitting},
    \begin{align*}
    \widehat E_n[F(\widehat{S}_0,\ldots,\widehat{S}_k){\bf 1}_{\{ \min_{i\ge 0} \widehat{S}_i \ge n\}}]
    & =
    \widehat E_n\Big[F(\widehat{S}_0,\ldots,\widehat{S}_k){\bf 1}_{\{ \min_{0\le i\le k} {\widehat S}_i \ge n\}} \Big(1-\frac{h(n-1)}{h(\widehat S_k)}\Big)\Big]\\
    & =
    \frac{1}{h(n)}E_n[F({S}_0,\ldots,{S}_k){\bf 1}_{\{\min_{0\le i\le k} {S}_i \ge n\}}(h(S_k)-h(n-1))] \\
    &= 
    \frac{1}{h(n)}E_0[F(n+{S}_0,\ldots,n+{S}_k){\bf 1}_{\{\min_{0\le i\le k} {S}_i \ge 0\}}h(S_k)]\\
    &= 
    \frac{1}{h(n)}\widehat E_0[F(n+\widehat {S}_0,\ldots,n+\widehat {S}_k)]
    \end{align*}
    where we used in the third equality that $h(x)=x+1$. Therefore the $\widehat P_n$-law of $\widehat S$ conditionally on not hitting $n-1$ is the $\widehat P_0$-law of $n+\widehat S$. It yields the second statement.
    
    (ii) It is a consequence of \eqref{def:nu} and \eqref{hitting}. 

    (iii) The Markov property implies that, conditionally on the minimum being $m$, the path of the excursion $e$ after the hitting time of $m$ has the $\widehat P_m$-distribution of $\widehat S$ conditioned on not hitting $m-1$. Its contribution to $(C_n(e),\,n\ge m)$ is the Galton--Watson process with immigration described in (i). We claim that the time-reversed path of $e$ strictly before hitting the minimum $m$ is the $\widehat P_{m+1}$-distribution of $\widehat S$ conditioned on not hitting $m$. Since the number of steps $n-1\to n$ of this piece of $e$ is the number of steps $n-1\to n$ of its time-reversed path minus $1$, the contribution to $C_n(e)$ of this first piece of trajectory is a Galton--Watson process with Geo($\frac12$) offspring distribution and Geo($\frac12$) immigrants. Summing the two contributions yields statement (iii). It remains to show the claim. For $k\ge 1$, let $\widehat S^k_i:=\widehat S_{k-1-i}$. Let $m,j\ge 0$, $n\ge m+j+1$, and $k\ge j+1$. As before $\tau_m$ is the hitting time of $m$. The Markov property at time $k$ and \eqref{hitting} imply
    \begin{align*}
         \widehat E_n[F(\widehat{S}^k_0,\ldots,\widehat{S}^k_j){\bf 1}_{\{\tau_m=k,\, \min_{i\ge 0} \widehat S_i=m\}}]
     =& \widehat E_n\Big[F(\widehat{S}^k_0,\ldots,\widehat{S}^k_j){\bf 1}_{\{ \tau_m=k\}} \Big(1 - \frac{h(m-1)}{h(m)}\Big)\Big]\\
    =&\frac{1}{h(m)}\widehat E_n[F(\widehat{S}^k_0,\ldots,\widehat{S}^k_j){\bf 1}_{\{ \tau_m=k\}} ].
    \end{align*}
    Applying \eqref{h-transform},
    \[
    \frac{1}{h(m)}\widehat E_n[F(\widehat{S}^k_0,\ldots,\widehat{S}^k_j){\bf 1}_{\{ \tau_m=k\}} ]
    =
    \frac{1}{h(n)} E_n[F({S}^k_0,\ldots,{S}^k_j){\bf 1}_{\{ \tau_m=k\}} ]
    \]
    where $S^k_i:=S_{k-1-i}$. By time-reversing $S$ at time $k$, we have
    \[
    E_n[F({S}^k_0,\ldots,{S}^k_j){\bf 1}_{\{ \tau_m=k\}} ]
    =
    E_{m}[F({S}_1,\ldots,{S}_{j+1}){\bf 1}_{\{ \min_{1\le i\le k} {S}_i \ge m+1,\, S_k=n\}}],
    \]
    which is also, in view of \eqref{h-transform} then by the Markov property at time $1$,
    \begin{align*}
    & \frac{h(m)}{h(n)}\widehat E_m[F(\widehat{S}_1,\ldots,\widehat{S}_{j+1}){\bf 1}_{\{ \min_{1\le i\le k} \widehat{S}_i \ge m+1,\, \widehat S_k=n\}}]\\
    =& \frac{h(m+1)}{2h(n)}\widehat E_{m+1}[F(\widehat{S}_0,\ldots,\widehat{S}_{j}){\bf 1}_{\{ \min_{0\le i\le k-1} \widehat{S}_i \ge m+1,\, \widehat S_{k-1}=n\}}].
    \end{align*}
    We notice that, applying \eqref{hitting},
    \begin{align*}
    & \widehat E_{m+1}[F(\widehat{S}_0,\ldots,\widehat{S}_j){\bf 1}_{\{ \min_{0\le i\le k-1} \widehat{S}_i \ge m+1,\, \widehat S_{k-1}=n<\min_{i\ge k} \widehat S_i\}}]\\
    =&\frac{1}{2h(n)}\widehat E_{m+1}[F(\widehat{S}_0,\ldots,\widehat{S}_j){\bf 1}_{\{ \min_{0\le i\le k-1} \widehat{S}_i \ge m+1,\, \widehat S_{k-1}=n\}}].
    \end{align*}
    Combining all these equalities, we end up with
    \begin{align*}
     & \widehat E_n[F(\widehat{S}^k_0,\ldots,\widehat{S}^k_j){\bf 1}_{\{\tau_m=k,\, \min_{i\ge 0} \widehat S_i=m\}}] \\
     = & 
     \frac{h(m+1)}{h(n)}\widehat E_{m+1}[F(\widehat{S}_0,\ldots,\widehat{S}_j){\bf 1}_{\{ \min_{0\le i\le k-1} \widehat{S}_i \ge m+1,\, \widehat S_{k-1}=n<\min_{i\ge k} \widehat S_i\}}].
    \end{align*}
    Note that under $\widehat P_n$, $\tau_m \ge n-m \ge j+1$. Hence summing over $k\ge j+1$ the above equality,
    \[ \widehat E_n[F(\widehat{S}^{\tau_m}_0,\ldots,\widehat{S}^{\tau_m}_j){\bf 1}_{\{ \min_{i\ge 0} \widehat S_i=m\}}] \\
     =
     \frac{h(m+1)}{h(n)}\widehat E_{m+1}[F(\widehat{S}_0,\ldots,\widehat{S}_j){\bf 1}_{\{ \min_{i\ge 0} \widehat{S}_i \ge m+1\}}].
    \]
    Finally, we let $n\to \infty$ and use \eqref{def:nu} to deduce the claim.  
\end{proof}

\bigskip

We now define $Q_\alpha$. Take two independent copies $\widehat S$ and $\widehat S'$ starting from $0$, and independently a Poisson point process on $(0,1)\times\mathcal E$ with intensity $\alpha\dd t\,\nu(\dd e)$, where $\mathcal E$ is the space of excursions coming from infinity. For each $n\ge1$, there are only finitely many Poisson excursions whose minima are strictly smaller than $n$. We order them by their first coordinates. Then we concatenate their traces on $\{-1,0,\ldots,n\}$ in this order,
between the trace of $\widehat S$ and the time reversal of the trace of $\widehat S'$. The first piece goes from $0$ to $n$, each Poisson excursion goes from $n$ to $n$, and the last piece goes from $n$ to $0$. Adding a final step from $0$ to $-1$ gives a finite path $\widehat S^{\alpha,n}$.

These paths are consistent as $n$ varies. When taking the trace at a lower level $m<n$, the Poisson excursions whose minima are at least $m$ disappear, while the order of the remaining excursions does not change. We denote by $Q_\alpha$ the law of the resulting consistent family $\widehat S^\alpha=(\widehat S^{\alpha,n})_{n\ge0}$, with $\widehat S^{\alpha,0}=(0,-1)$. 

   We denote by $0\to \infty$ the first piece of $\widehat{S}^\alpha$ from $0$ to $\infty$, and by $\infty\to -1$ the last piece from $\infty$ to $-1$. We denote by $k\to \ell$ for $\ell \in \{k-1,k+1\}$ a step from $k$ to $\ell$. By trace of a walk on $\{-1,0,\ldots,n\}$, we mean the nearest-neighbor walk obtained by concatenating the steps $k\to \ell$ of the walk  where  $\max(k,\ell) \le n$.

\bigskip

For $n\ge 1$, we let $L_n$ be the number of steps $n\to n-1$ in $\widehat S^{\alpha,n}$, and $\mathbf{j}_n$ be the number of $\nu$-excursions which hit $n-1$. Observe that  $\mathbf{j}_n$ is a Poisson r.v. with parameter $\alpha n$. We denote by $\widehat{S}^n_0,\widehat{S}^n_1,\ldots, \widehat{S}^n_{\mathbf{j}_n}, \widehat{S}^n_{\mathbf{j}_n+1}$ the respective traces on $\{-1,0, 1,2,\ldots,n\}$ of the path $0\to\infty$, of the Poisson excursions which hit $n-1$, ordered by their first coordinate, and of the path $\infty\to -1$. Write $0\le \widehat{\ell}_0^n< \widehat{\ell}_1^n < \ldots <\widehat{\ell}_{\mathbf{j}_n}^n$ for the cumulative sum of the number of steps $n\to n-1$ of each component of $\widehat{S}^\alpha$, except the last one from $\infty$ to $-1$. In words, $\widehat{\ell}^n_0$ is the number of steps  $n\to n-1$ of the path $0\to\infty$, and $\widehat{\ell}^n_{i}-\widehat{\ell}^n_{i-1}$ is the number of steps $n\to n-1$ of the $i$-th $\nu$-excursion reaching $n-1$.  The number $L_n-\widehat{\ell}_{\mathbf{j}_n}^n$ is the number of steps $n\to n-1$ of the path $\infty\to -1$. 

\bigskip

 The next lemma gives the distribution of $(\widehat{S}^n_0,\widehat{S}^n_1,\ldots, \widehat{S}^n_{\mathbf{j}_n}, \widehat{S}^n_{\mathbf{j}_n+1})$. We first need to introduce some notation. Under $P$, let $S^n$ be the trace of the random walk $S$ on $\{-1,0, 1,2,\ldots,n\}$. We still let $L_n$ be the number of steps $n\to n-1$. We have $P(L_n=0)=\frac{n}{n+1}$ and for $\ell\ge 1$,
 \begin{equation}\label{distribution Ln}
     P(L_n=\ell) = \Big(\frac{1}{n+1}\Big)^2 \Big(\frac{n}{n+1}\Big)^{\ell-1}.
 \end{equation}
  On the event that $L_n\ge 1$, the walk $S^n$ goes from $0$ to $n$, then is reflected below $n$ before going back to $-1$. We enumerate the excursions below $n$ in chronological order, with the last excursion ending at $-1$. Call $0$-th excursion the path from $0$ up to the hitting of $n$. We let $S^n_{[-1,i]}$ for $0\le i< L_n$ be the part of $S^n$ up to the end of the $i$-th excursion. For $0\le i\le i'<L_n$, we let $S^n_{[i,i']}$ be the part of $S^n$ between the end of the $i$-th excursion and the end of the $i'$-th excursion. Finally for $0\le i<L_n$, $S^n_{[i,L_n]}$ is the part of $S^n$ after the end of the $i$-th excursion.

\begin{lemma}\label{l:deriv_Qalpha} Let $n\ge 1$. For any bounded functional $F$,
 \begin{equation}\label{deriv_Qalpha}
E_{Q_\alpha}\Big[F(\widehat{S}^n_0,\widehat{S}^n_1,\ldots, \widehat{S}^n_{\mathbf{j}_n+1}) \Big] =e^{-\alpha n}\sum_{j=0}^\infty \frac{\alpha^j}{j!} E_P\Big[\sum_{0\le \ell_0<\ldots<\ell_{j}<L_n} F(S^n_{[-1,\ell_0]},S^n_{[\ell_0,\ell_1]},\ldots, S^n_{[\ell_{j},L_n]}) \Big] 
\end{equation}
where the sum runs over integers $0\le \ell_0<\ldots<\ell_{j}$ strictly smaller than $L_n$.
\end{lemma}
\begin{proof}
Write \eqref{deriv_Qalpha} as 
\[
E_{Q_\alpha}[F_n(\widehat{S}^\alpha)]=e^{-\alpha n}\sum_{j=0}^\infty \frac{\alpha^j}{j!} E_P\Big[\sum_{0\le \ell_0<\ldots<\ell_{j}<L_n} F_n(S,\ell_i,i\le j) \Big].
\]
We condition on the event $\{\mathbf{j}_n=j\}$ under $Q_\alpha$. Consider the number of steps from $n$ to $n-1$ of each $\nu$-excursion, as well as the first and last component of $\widehat{S}^\alpha$, i.e the paths $0\to \infty$ and $\infty\to -1$.   They are  geometric random variables with parameter $\frac{n}{n+1}$ to which we add $1$ for the $\nu$-excursions and the path $\infty\to -1$. Recall the notation $\widehat{\ell}_i^n$ before the statement of the lemma.  We deduce that
\[
Q_\alpha(\widehat{\ell}^n_0=\ell_0,\ldots,\widehat{\ell}^n_{j}=\ell_{j},L_n=\ell \mid\mathbf{j}_n=j) = \Big(\frac{n}{n+1}\Big)^{\ell-j-1}\Big(\frac{1}{n+1}\Big)^{j+2} = P(L_n=\ell)n^{-j}
\]
where we used \eqref{distribution Ln}. Conditionally on the event inside the probability on the left side of the last display, the trajectories below $n$  are i.i.d. excursions of a simple random walk (conditioned on not hitting $-1$) to which we need to add a first piece from $0$ to $n$ and a last piece from $n$ to $-1$.  On the other hand, under $P$  conditioned on $L_n=\ell$, the first excursion up to $n$ and the next $\ell-1$ subsequent excursions 
below $n$ are independent excursions conditioned not to hit $-1$, and therefore
\[
E_{Q_\alpha}[F_n(\widehat{S}^\alpha) \mid \widehat{\ell}^n_0=\ell_0,\ldots,\widehat{\ell}^n_{j}=\ell_{j},L_n=\ell, \mathbf{j}_n=j ] = E[F_n(S,\ell_i,i\le j)\mid L_n=\ell].
\]
Recalling that $Q_\alpha(\mathbf{j}_n=j)=e^{-\alpha n}\frac{(\alpha n)^j }{j!}$, it gives \eqref{deriv_Qalpha}.
\end{proof}

\bigskip

Finally, for $\beta>0$, we define a probability measure $Q_{\alpha,\beta}$ as follows. Set for $k\ge 1$, $\beta_k:=- \frac{ \beta}{k}$. For $k\ge 0$, let $\mathcal F_k$ be the $\sigma$-field of the collection of traces on $\{-1,0,1,\ldots,k\}$ of the paths $0\to\infty$, $\infty\to -1$, and of each of the $\nu$-excursions  which hit $k-1$, together with the number of $\nu$-excursions with minimum $k$. In particular,   $\mathcal F_0$ is generated by the number of $\nu$-excursions with minimum $0$.  Employing the usual convention that a product over an empty set is equal to $1$, we define for $n\geq 0$ the probability measure $Q_{\alpha,\beta}^{(n)}$ 
on ${\mathcal{F}_n}$ by
\begin{equation}\label{def:Qalphabeta}
 \frac{\dd Q_{\alpha,\beta}^{(n)}}{\dd Q_\alpha}
=\prod_{k=1}^n \frac{e^{\beta_k L_k}}{E_{Q_\alpha}[e^{\beta_k L_k}\mid \mathcal F_{k-1}]}. 
\end{equation}
Note that the right hand side of \eqref{def:Qalphabeta} is a martingale, which ensures that $Q_{\alpha,\beta}^{(n)}$ is indeed a probability measure. By the martingale property, the sequence of measures
$Q_{\alpha,\beta}^{(n)}$ extends to a probability measure $Q_{\alpha,\beta}$ on $\sigma(\bigcup_n \mathcal F_n)$, whose marginal on ${\mathcal{F}_n}$ is $Q^{(n)}_{\alpha,\beta}$.
 This change of measure will modify the asymptotics of $L_n$, see Lemma \ref{l:Qalphabeta}.
 
 Let $\varphi(q):=-\log (2-e^q)$ be the log-Laplace of the geometric distribution with parameter $1/2$. Then,
 \begin{equation}\label{taylor phi}
     \varphi(q)= q + q^2+O(q^3), \qquad q\to 0.
 \end{equation}
  For $0\le k\le n-1$, define 
    \begin{equation}\label{def:h}
h(k,n):=\prod_{q=k+1}^{n} e^{-\beta_q-\varphi(\beta_q)}.
\end{equation}
We use the notation of the previous lemma.

\begin{lemma}\label{l:RN derivative alphabeta}
Let $n\ge 1$.  For any bounded functional $F$,
 \begin{align}\label{deriv_Qalphabeta}
& E_{Q_{\alpha,\beta}}\Big[F(\widehat{S}^n_0,\widehat{S}^n_1,\ldots, \widehat{S}^n_{\mathbf{j}_n+1}) \Big] \\ &=e^{-\alpha n}\sum_{j=0}^\infty \frac{\alpha^j}{j!} E_P\Big[\sum_{0\le \ell_0<\ldots<\ell_{j}<L_n}  A_n(\ell_0,\ldots,\ell_j) F(S^n_{[-1,\ell_0]},S^n_{[\ell_0,\ell_1]},\ldots, S^n_{[\ell_{j},L_n]}) \Big] \nonumber
\end{align}
where 
\[
A_n(\ell_0,\ldots,\ell_j):=e^{\beta_n L_n-\varphi(\beta_1)}\prod_{k=1}^{n-1} e^{(\beta_k-\varphi(\beta_{k+1})) L_{k}} \prod_{i=0}^jh(m_{i},n)
\]
where $m_0=0$ and for $i\ge 1$, $m_i$  is the minimum of $S^n_{[\ell_{i-1},\ell_i]}$. We write
\[
M_n:=e^{-\alpha n}\sum_{j=0}^\infty \frac{\alpha^j}{j!}\sum_{0\le \ell_0<\ldots<\ell_{j}<L_n}  A_n(\ell_0,\ldots,\ell_j) 
\]
which defines a $P$-martingale with respect to the filtration $(\sigma(S^n),\, n\ge 1)$.
\end{lemma}
\begin{proof}
 Consider under $Q_{\alpha}$ a $\nu$-excursion $e_i$ with minimum $\mathbf{m}_i$.  
Denote by $C_k=C_k(e_i)$, $k\geq \mathbf{m}_{i}+1$, the number of steps  $k-1 \to k$  of the excursion $e_i$. By Lemma \ref{l:crossings} (iii), conditioned on $\mathbf{m}_i=m_i$, the transition law of $C(e_i)$ is given by
\begin{equation}\label{transition Ck}
    C_{k+1}=1+\sum_{\ell=1}^{C_k+1} \xi_{k+1,\ell}
\end{equation}
with the convention $C_{{m}_i}(e_i)=0$. For ease of presentation, we concatenate 
the first path $0\to\infty$ and the last path $\infty\to 0$ (removing the last step  $0\to -1$) to form an excursion $e_0$ with minimum $\mathbf{m}_0:=0$.  By Lemma \ref{l:crossings} (i),  $C_k(e_0)$ has the same transition law as \eqref{transition Ck} with the convention $C_0(e_0)=1$.

\bigskip

Note that $L_k=\sum_{i\colon \mathbf{m}_i<k} C_k(e_i)$ for any $k\ge 1$. Setting $L_0:=1$ for the step $0\to -1$, our conventions give $\sum_{i\colon\mathbf{m}_i<k} C_{k-1}(e_i)=L_{k-1}$ for all $k\ge 1$. Moreover, 
\[
E_{Q_\alpha}[e^{\beta_k C_{k}}\mid C_{k-1}=\ell] = e^{(\ell+1)\varphi(\beta_k)}e^{\beta_k}.
\]
It yields that 
\[
E_{Q_\alpha}[e^{\beta_k L_k}\mid \mathcal F_{k-1}] =  \prod_{i:\mathbf{m}_i<k}  e^{(C_{k-1}(e_i)+1)\varphi(\beta_k)+\beta_k}
= e^{\varphi(\beta_k) L_{k-1}} \prod_{i:\mathbf{m}_i<k} e^{\varphi(\beta_k)+\beta_k}. \]
 We can then rewrite \eqref{def:Qalphabeta} as
\begin{align*}
\frac{\dd Q_{\alpha,\beta}}{\dd Q_\alpha}\Big|_{{\mathcal{F}_n}}
= e^{\beta_n L_n-\varphi(\beta_1)} \prod_{k=1}^{n-1} e^{(\beta_k-\varphi(\beta_{k+1})) L_k} \prod_{i:\mathbf{m}_i<n} h(\mathbf{m}_i,n).
\end{align*}
Combining this display with \eqref{deriv_Qalpha} completes the proof.
\end{proof}

\bigskip

For a $\nu$-excursion $e$, we keep the notation $C_k(e)$ for the number of steps  $k-1\to k$ of $e$.
\begin{lemma}\label{l:moment Qalphabeta}
    For $0\le m< k$, denote by $C^{(m)}_k$ a random variable which has the $Q_{\alpha,\beta}$-distribution of $C_k(e)$ where $e$ is a $\nu$-excursion with minimum $m$. 
    
    (i) There exists a constant $c>0$ such that for any $0\le m < k$,
    \[
    E[(C_k^{(m)})^4] \le ck^4.
    \]

    (ii) Let $\varepsilon\in (0,1)$. Uniformly in $ m\in [\varepsilon k,k-1]$, we have
    \[
    E[C^{(m)}_k] = \frac{2k}{2\beta+1}(1-(m/k)^{2\beta+1}) +o(k).
    \]    
\end{lemma}
\begin{proof}
     As in the proof of Lemma \ref{l:crossings} (iii), the path $m\to\infty$ of $e$ after its hitting time of $m$ has the law of $m+\widehat S$ under $\widehat P_0$. Let $(\widehat{C}_{k})_{k\ge m+1}$ be its number of steps $k-1\to k$, and set $\widehat C_m=1$ by convention. By Lemma \ref{l:crossings} (i), under $Q_\alpha$, $\widehat{C}_{k+1}=1+\sum_{\ell=1}^{\widehat{C}_k} \xi_{k+1,\ell}$ where the variables $\xi_{k+1,\ell}$ are independent Geo$(1/2)$.   Write $\widehat{C}^{(m)}$ to recall that the minimum is $m$. 
     Note that we can rewrite \eqref{def:Qalphabeta} as 
     \[
     \frac{\dd Q_{\alpha,\beta}}{\dd Q_\alpha}\Big|_{{\mathcal{F}_n}}=
      \prod_{i:\mathbf{m}_i<n}  \prod_{k=\mathbf{m}_i+1}^n \frac{e^{\beta_k C_k(e_i)}}{E_{Q_\alpha}[e^{\beta_k C_k(e_i)} \mid \mathcal F_{k-1}]}
     \]
     from which we see that under $Q_{\alpha,\beta}$, $\widehat{C}_{k+1}^{(m)}$ is distributed as $1+\sum_{\ell=1}^{\widehat{C}_{k}^{(m)}}\tilde \xi_{k+1,\ell}$ where $\tilde \xi_{k+1,\ell}$ are i.i.d geometric random variables obtained by tilting the law of $\xi_{k+1,\ell}$  by $e^{\beta_{k+1} \xi_{k+1,\ell} }$. Note that $\widetilde \xi_{k+1,\ell}$ is stochastically dominated by $\xi_{k+1,\ell}$ since $\beta_{k+1}\le 0$, hence the law of $\widehat{C}^{(m)}_k$ under $Q_{\alpha,\beta}$ is stochastically dominated by its law under $Q_\alpha$, which is $1$ plus a geometric distribution with parameter $\frac{k-m}{k-m+1}$. Recall that $C^{(m)}$ can be written as $\widehat{C}^{(m)}+\widehat{C}^{(m+1)}-1$ where  $\widehat{C}^{(m)}$ and $\widehat{C}^{(m+1)}$ are independent.  It already gives (i).  We turn to the proof of (ii).
     Recall \eqref{taylor phi}. Since $\beta_{k+1}=-\frac{ \beta}{k+1}$, we see that 
\begin{equation}\label{taylor mu}
 \widetilde \mu_{k+1}:= E[\tilde \xi_{k+1,\ell}]= E[e^{\beta_{k+1}\xi_{k+1,\ell}-\varphi(\beta_{k+1}) }  \xi_{k+1,\ell}]=1-\frac{2\beta}{k+1}+O(k^{-2})
\end{equation}
and $ 0\le \widetilde \mu_{k+1}\le 1$ since $\beta_{k+1}<0$. Then we have the difference equation
\begin{align}\label{eq: A diff}
   &   E_{Q_{\alpha,\beta}}[\widehat{C}_{k+1}^{(m)}]-  E_{Q_{\alpha,\beta}}[\widehat{C}_{k}^{(m)}]  =  1+ (\widetilde \mu_{k+1}-1) E_{Q_{\alpha,\beta}}[\widehat{C}_{k}^{(m)}]\le 1.
\end{align}
We recover that  $E_{Q_{\alpha,\beta}}[\widehat{C}_{m+k}^{(m)}]\le k+1$ which also comes from the stochastic domination of $\widehat{C}_{m+k}^{(m)}$ by its law under $Q_\alpha$. Fix $\varepsilon \in (0,1)$.
For $t\in [0,1-\frac{m}{k}]$, we define
\begin{align*}
    a_k^{m}(t):=(\lfloor tk \rfloor+1-tk) \frac1k E_{Q_{\alpha,\beta}}[\widehat{C}_{m+\lfloor  kt\rfloor}^{(m)}]+(tk-\lfloor tk\rfloor) \frac1k E_{Q_{\alpha,\beta}}[\widehat{C}_{m+\lfloor kt\rfloor+1}^{(m)}].
\end{align*}
When $kt$ is an integer, $a^m_k(t)=\frac1k E_{Q_{\alpha,\beta}}[\widehat{C}_{m+kt}^{(m)}]$. Then $a_k^m(0)=\frac{1}{k}$ and it follows from \eqref{taylor mu} and \eqref{eq: A diff} that when $m\ge\varepsilon k $
\begin{align*}
\frac{\dd}{\dd t}     a_k^{m}(t) = E_{Q_{\alpha,\beta}}[\widehat{C}_{m+\lfloor kt\rfloor+1}^{(m)}]- E_{Q_{\alpha,\beta}}[\widehat{C}_{m+\lfloor kt\rfloor}^{(m)}] & =1-\Big(\frac{2\beta }{m+\lfloor kt\rfloor}+O(k^{-2})\Big)E_{Q_{\alpha,\beta}}[\widehat{C}_{m+\lfloor kt\rfloor}^{(m)}]\\
&= 
1-\frac{2\beta }{m+\lfloor kt\rfloor}E_{Q_{\alpha,\beta}}[\widehat{C}_{m+\lfloor kt\rfloor}^{(m)}] + O(k^{-1}).
\end{align*}
Therefore
\[
\frac{\dd}{\dd t}    a_k^{m}(t)-\Big(1-\frac{2\beta k}{m+kt} a_k^{m}(t) \Big)= \frac{2\beta }{m+\lfloor kt\rfloor}\Big( k a_k^{m}(t) -E_{Q_{\alpha,\beta}}[\widehat{C}_{m+\lfloor kt\rfloor}^{(m)}]\Big) +O(k^{-1}).
\]
On the other hand
\[
\Big| k a_k^{m}(t) -E_{Q_{\alpha,\beta}}[\widehat{C}_{m+\lfloor kt\rfloor}^{(m)}] \Big| \le \Big| E_{Q_{\alpha,\beta}}[\widehat{C}_{m+\lfloor kt\rfloor+1}^{(m)}]-E_{Q_{\alpha,\beta}}[\widehat{C}_{m+\lfloor kt\rfloor}^{(m)}]\Big|
\]
which is bounded.  It follows that there exists a constant $c>0$ such that  
\begin{align}\label{eq: ode for a^m}
    \Big|\frac{\dd}{\dd t}    a_k^{m}(t)-\Big(1-\frac{2\beta k}{m+kt} a_k^{m}(t)\Big)\Big| \le \frac{c}{k}. 
\end{align}
For $u\ge \varepsilon>0$, let $a^{(u)}(t)$ be the solution to the equation    
\begin{align}\label{eq: ode for a^(u)}
        \frac{\dd}{\dd t}a^{(u)}(t)
        =
        1-\frac{2\beta}{u+t}a^{(u)}(t),
        \qquad
        a^{(u)}(0)=0,
\end{align}
i.e.
\begin{align*}
       a^{(u)}(t)=  \frac{(u+t)-u^{2\beta+1}(u+t)^{-2\beta}}
        {2\beta+1}.
\end{align*}
We see from \eqref{eq: ode for a^(u)} and \eqref{eq: ode for a^m} that
\begin{align*}
    | a_k^{m}(t)-a^{(m/k)}(t)|\le \frac{ct+1}{k}+\int_{0}^t\frac{2\beta k}{m+ks}    | a_k^{m}(s)-a^{(m/k)}(s)|\dd s.
\end{align*}
The Gronwall's inequality says that if $u(t)\le a(t)+\int_{0}^t b(s)u(s)\dd s$ for $b(s)>0$, then $u(t)\le a(t)+\int_{0}^ta(s)b(s)e^{\int_{s}^t b(r)\dd r} \dd s$. It implies that when $m\ge\varepsilon k $,
\begin{align*}
    \Big|a^m_k\Big(1-\frac{m}{k}\Big)-a^{(m/k)}\Big(1-\frac{m}{k}\Big)\Big|\le \frac{c'}{k}+\frac{c'}{k} \int_{0}^{1-m/k}  \frac{2\beta }{\frac{m}{k}+s}e^{\int_{r=s}^{1-\frac{m}{k}}\frac{2\beta }{\frac{m}{k}+r}\dd r} \dd s\le \frac{c''}{k},
\end{align*}
for some positive constant $c''$. It follows that uniformly in $m\ge \varepsilon k$, 
\begin{align*}
          E_{Q_{\alpha,\beta}}[\widehat C_k^{(m)}]= ka^m_k\Big(1-\frac{m}{k}\Big)  =      \frac{k}{2\beta+1}
        \left(1-(m/k)^{2\beta+1}\right)+o(k).
\end{align*}
Then we write 
\begin{align}\label{eq: expectation tilde Z}
          E[C_k^{(m)}]=     E_{Q_{\alpha,\beta}}[\widehat C_k^{(m)}]+ E_{Q_{\alpha,\beta}}[\widehat C_k^{(m+1)}]-1=    \frac{2k}{2\beta+1}
        \left(1-(m/k)^{2\beta+1}\right)+o(k).
\end{align}
The proof is complete.
\end{proof}

\bigskip

Under $Q_{\alpha,\beta}$, denote by  $\mathbf{m}_i,\, i\ge 1$ the minima  of the $\nu$-excursions $e_i$, ranked in increasing order of their values. Recall the notation $\widehat{\ell}^n_i$ introduced before Lemma \ref{l:deriv_Qalpha} and $A_n$ introduced in Lemma \ref{l:RN derivative alphabeta}.
\begin{lemma}\label{l:Qalphabeta}
    Under $Q_{\alpha,\beta}$, the following convergences hold a.s. as $n\to \infty$ :
    \begin{itemize}
        \item[(i)]  $\frac{1}{n}\mathbf{j}_n \to \alpha $,
        \item[(ii)] $ \frac{L_n}{n^2} \to \frac{\alpha}{1+\beta}$, 
        \item[(iii)]   $\frac{1}{n}\log A_n(\widehat{\ell}_0^n,\widehat{\ell}_1^n, \ldots ,\widehat{\ell}^n_{\mathbf{j}_n}) \to \frac{\alpha \beta^2}{1+\beta}$.  
    \end{itemize}
\end{lemma}
\begin{proof} 
    The minima  $\mathbf{m}_i,\, i\ge 1$ of the $\nu$-excursions form a Poisson point process on $\mathbb N$ with intensity $\alpha \sum_{x=0}^{\infty} \delta_{\{x\}}$. The first statement is then a consequence of  the law of large numbers.  It remains to prove  (ii) and (iii). 
    We let again $C_k(e)$ be the number of steps $k-1\to k$ of the $\nu$-excursion $e$. We let $e_0$ be the loop obtained by concatenating the paths $0\to \infty$ and $\infty\to -1$, deleting the last step $0\to -1$, and we regard it as an excursion with minimum $\mathbf{m}_0:=0$.  Note that Lemma \ref{l:moment Qalphabeta} (i) holds also for $C(e_0)$ since it is  the sum of two independent copies of $\widehat C^{(0)}$ minus $1$, in the notation of the proof. Since $L_k=\sum_{i=0}^{\mathbf{j}_{k}} C_k(e_i)$, and $\mathbf{m}_i$, $1\le i\le \mathbf{j}_k$ forms a Poisson point process with intensity $\alpha \sum_{x=0}^{k-1} \delta_{\{x\}}$, we get in the notation of Lemma \ref{l:moment Qalphabeta} 
    \begin{align}\label{eq: L sum of Z}
        E_{Q_{\alpha,\beta}}[L_k]=\alpha\sum_{m=0}^{k-1} E[C_{k}^{(m)}]+  E[ C_{k}(e_0)].
    \end{align}
Let $\varepsilon \in (0,1)$.  By Lemma \ref{l:moment Qalphabeta} (i), $E[C_k^{(m)}]\le ck$ for any $0\le m<k$. This is also true for $E[C_k(e_0)]$. Therefore, for $k\ge 1$,
\[
\Big|E_{Q_{\alpha,\beta}}[L_k] - \alpha \sum_{m=\lceil \varepsilon k\rceil}^{k-1} E[C_k^{(m)}] \Big| \le c(\varepsilon k^2+k) 
\]
where the constant $c>0$ does not depend on $\varepsilon$ nor $k$. By Lemma \ref{l:moment Qalphabeta} (ii),
\begin{align*}
       \lim_{k\to\infty} \frac{1}{k^2}\sum_{m=\lceil\varepsilon k\rceil}^{k-1} E[C_k^{(m)}]=\int_{\varepsilon}^{1}\frac{2}{2\beta+1}
        \left(1-u^{2\beta+1}\right)\dd u.
\end{align*}
We deduce that 
\[
\lim_{k\to\infty}\frac{1}{k^2} E_{Q_{\alpha,\beta}}[L_k] = \alpha\int_{0}^{1}\frac{2}{2\beta+1}
        \left(1-u^{2\beta+1}\right)\dd u=\frac{\alpha}{1+\beta}.
\]
We want to show that $\frac{1}{k^2}L_k$ is concentrated around its mean. We will use that if $X_m$ are independent centered r.v.  
\begin{align}\label{moment 4}
    E\Big[ \Big( \sum_{m=0}^{k-1} X_m\Big)^4  \Big]
    =
    \sum_{m=0}^{k-1}E[   X_m^4   ] + 3 \sum_{0
    \le m\ne m'\le k-1}E[   X_m^2]E[X_{m'}^2 ]
\end{align}
and if $N$ is a Poisson random variable with parameter $\alpha$ and $(Y_i,\,i\ge 1)$ are i.i.d. centered random variables independent of $N$,
\begin{align}\label{moment 4 bis}
    E\Big[ \Big( \sum_{i=1}^{N} Y_i\Big)^4  \Big]
    =
    \alpha E[  Y_1^4 ] + 3 \alpha^2E[Y_1^2]^2.
\end{align}
Let $N_m:=\#\{i\ge 1:\mathbf{m}_i=m\}$. The variables $(N_m)_{m\ge 0}$ are independent Poisson random variables with mean $\alpha$. Write $L_k-E_{Q_{\alpha,\beta}}[L_k]= \sum_{m=0}^{k-1} X_m$ where $X_m$ is the sum of $Y_i=C_k(e_i)-E[C_k^{(m)}]$ over all $e_i$, $1\le i\le \mathbf{j}_k$ such that $\mathbf{m}_i=m$, to which we add $C_k(e_0)-E[C_k(e_0)]$ when $m=0$, and the term $(N_m-\alpha)E[C_k^{(m)}]$ which accounts for the fluctuations of the number of excursions with minimum $m$. By \eqref{moment 4 bis}, Lemma \ref{l:moment Qalphabeta} (i), the bound $E[C_k^{(m)}]\le ck$ and the fact that $N_m-\alpha$ has bounded fourth moment, $E_{Q_{\alpha,\beta}}[X_m^4]\le  ck^4$. By \eqref{moment 4}, $E_{Q_{\alpha,\beta}}[(L_k-E_{Q_{\alpha,\beta}}[L_k])^4]\le c k^6$. By the Borel--Cantelli lemma, we get (ii).  We turn to the proof of (iii). Recall that
\begin{equation}\label{log A}
\log A_n(\widehat{\ell}_0^n,\widehat{\ell}_1^n, \ldots ,\widehat{\ell}^n_{\mathbf{j}_n})
=\beta_{n} L_n -\varphi(\beta_1)+ \sum_{k=1}^{n-1} (\beta_k-\varphi(\beta_{k+1})) L_k+ \sum_{i=0}^{\mathbf{j}_{n}} \log h(\mathbf{m}_i,n)
\end{equation}
and $\beta_{k}=-\frac{ \beta}{k}$. By \eqref{taylor phi}, we have $\varphi(\beta_k)=\beta_k+\beta_k^2+O(\beta_k^3)$ and $\beta_k-\varphi(\beta_{k+1})=-\frac{\beta(1+\beta)}{k^2}+O(k^{-3})$. We already know that $\frac{L_n}{n^2}$ converges a.s. to   $\frac{\alpha}{1+\beta}$. By C\'esaro
lemma, we have the a.s. convergence
\[
\lim_{n\to\infty} \frac{1}{n}\Big(\beta_{n} L_n + \sum_{k=1}^{n-1} (\beta_k-\varphi(\beta_{k+1})) L_k\Big)= -\frac{\alpha\beta}{1+\beta} -\alpha\beta.
\]
It remains to deal with the last term of \eqref{log A}. Recall the definition of $h$ in \eqref{def:h}. We compute that  
\begin{align*}
   E_{Q_{\alpha,\beta}}\Big[\sum_{i=0}^{\mathbf{j}_n} \log h(\mathbf{m}_i,n)\Big]&=
   \alpha \sum_{m=0}^{n-1} \log h(m,n)+\log h(0,n)\\
   &=
   -\sum_{m=1}^{n}(\alpha m+1)(\beta_m+\varphi(\beta_m))\\
   &=2\alpha\beta n+o(n).
\end{align*}
Finally we write 
\[
\sum_{i=0}^{\mathbf{j}_n} \log h(\mathbf{m}_i,n)-E_{Q_{\alpha,\beta}}\Big[\sum_{i=0}^{\mathbf{j}_n} \log h(\mathbf{m}_i,n)\Big] = \sum_{m=0}^{n-1} (N_m-\alpha) \log h(m,n).
\]
Since  $|\log(h(m,n))|= |\sum_{\ell=m+1}^{n} (-\beta_{\ell}-\varphi(\beta_{\ell}))|\le c(1+\log (n/(m+1)))$, equation \eqref{moment 4} implies that
\[
E_{Q_{\alpha,\beta}}\Big[ \Big(  \sum_{i=0}^{\mathbf{j}_n} \log h(\mathbf{m}_i,n)-E_{Q_{\alpha,\beta}}\Big[\sum_{i=0}^{\mathbf{j}_n} \log h(\mathbf{m}_i,n)\Big]  \Big)^4   \Big] \le c n^2.
\]
It follows from the Borel--Cantelli lemma that $\frac{1}{n} \sum_{i=0}^{\mathbf{j}_n} \log h(\mathbf{m}_i,n) \to 2\alpha\beta$ a.s.  It yields that 
\begin{align*}
    \lim_{n\to \infty}\frac{1}{n}\log A_n(\widehat{\ell}_0^n,\widehat{\ell}_1^n, \ldots ,\widehat{\ell}^n_{\mathbf{j}_n}) = -\frac{\alpha\beta}{1+\beta}-\alpha\beta+2\alpha\beta=\frac{\alpha\beta^2}{1+\beta}
\end{align*}
which is (iii).
\end{proof}

\bigskip

We now change the probability measure on the whole tree. Recall from the introduction that $\mathbb T$ is a binary tree with an added parent to the root,  $\mathbb T_n$ is the tree cut at level $n$, and $\mathbf{S}^n$ is a simple random walk on $\mathbb{T}_n$ starting at the root and stopped when reaching the parent of the root. By the Kolmogorov extension theorem, we defined the walks $\mathbf{S}^n$ on some common probability space $(\Omega,\mathbb P)$.

For a vertex $u\in \mathbb T$ at generation $n$, we let $S^n(u)$ be the trace of the random walk $\mathbf{S}^n$ on the ray from the root to $u$. We then define $M_n(u)$ as the quantity $M_n$ in Lemma \ref{l:RN derivative alphabeta} associated to $S^n=S^n(u)$. Then for each fixed ray $\xi\in \partial \mathbb T$, $(M_n(\xi_n),\, n\ge 1)$ defines a martingale. Moreover, for every bounded functional $F$ measurable with the sigma-field $\sigma(S^n(u))$, we have
\begin{align*}
    \mathbb E[M_{n}(u) F]=E_{Q_{\alpha,\beta}}[F].
\end{align*}

Let $\lambda$ be the uniform measure on $\partial \mathbb T$, so that $\lambda([u])=2^{-n}$ for every vertex at height $n$, where $[u]$ is the set of rays passing through $u$. We define the measure $\widehat{\mathbb{P}}:=\mathbb P  \otimes \lambda$ on the marked space $\widehat{\Omega}=\Omega\times \partial\mathbb T$. For each ray $\xi$, define $D_n(\omega,\xi):=M_n(\xi_n)(\omega)$. 
Then $(D_n)_n$ is a $\widehat{\mathbb{P}}$-martingale. Thus we can define a measure $\mathbf{Q}_{\alpha,\beta}$ on $\widehat{\Omega}$ by letting
\begin{align*}
    \frac{\dd\mathbf{Q}_{\alpha,\beta}}{\dd\widehat{\mathbb{P}}}\Big|_{\sigma(\mathbf{S}^n,\xi_n)}=D_n.
\end{align*}
Moreover $\frac{\dd\mathbf{Q}_{\alpha,\beta}}{\dd\mathbb P}\Big|_{\sigma(\mathbf{S}^n)}=M_n(\mathbb T)$
where
\[
M_n(\mathbb T):=2^{-n}\sum_{|u|=n}M_n(u).
\]
Equivalently, $M_n (\mathbb T)=\widehat{\mathbb E}[D_n| \sigma(\mathbf{S}^n)]$. 
\medskip

When $(M_n(\mathbb T))_{n\ge 1}$ is uniformly integrable, $\mathbf{Q}_{\alpha,\beta}$ is absolutely continuous with the original measure $\mathbb P$ on $\sigma(\mathbf{S}^n,\,n\ge 1)$. Under $\mathbf{Q}_{\alpha,\beta}$ the trace of $(\mathbf{S}^n,\,n\ge 1)$ along the marked ray has the law $Q_{\alpha,\beta}$. By Lemma \ref{l:Qalphabeta},  under $Q_{\alpha,\beta}$, $\frac{\mathbf{j}_{n}}{n}\to \alpha$ and thus the marked ray belongs to $\mathrm{Thick}_\alpha$. It follows that $\mathbf{Q}_{\alpha,\beta}(\mathrm{Thick}_\alpha\neq \emptyset)=1$ which implies that $\mathbb P(\mathrm{Thick}_\alpha\neq \emptyset)>0$ by  absolute continuity. 

\begin{proposition}\label{p:explicit lower}
     Suppose that $\alpha>0$ and $\beta>0$ verify
    \[
    \alpha \Big(1+\frac{\beta^2}{1+\beta} + \log \frac{1}{1+\beta}\Big)< \gamma. 
    \]
Then the martingale $(M_n(\mathbb T))_{n\ge 1}$ is uniformly integrable. Consequently, $\mathbb P(\mathrm{Thick}_\alpha\neq \emptyset)>0$  for each $\alpha$ such that
    \[
    \alpha\Big[
        \sqrt5-1+\log\Big(\frac{\sqrt5-1}{2}\Big)
        \Big]<\gamma.
    \]
\end{proposition}
\begin{remark}
Since we know that $\mathbb P(\mathrm{Thick}_\alpha\neq \emptyset)=0$ for $\alpha c^*>\gamma$ by Theorem \ref{t:main2},  we get an upper bound 
\begin{align*}
    \overline{c}=\sqrt5-1+\log\Big(\frac{\sqrt5-1}{2}\Big)=0.754\dots
\end{align*}
on $c^*$ and hence a lower bound on the Hausdorff dimension $\gamma-c^*\alpha$. The second inequality of Theorem \ref{t:explicit} follows.
\end{remark}
\begin{proof}
Let $\varepsilon\in (0,1)$ and $\gamma_0>0$ such that 
\begin{equation}\label{choice d epsilon}
\frac{(1+\varepsilon)^2}{1+\beta}<1, \qquad \alpha\Big(1+\frac{\beta^2}{1+\beta}(1+\varepsilon)^2+(1-\varepsilon)^2\log \frac{(1+\varepsilon)^2}{1+\beta}  \Big)<\gamma_0<\gamma
\end{equation}
 where we recall that $\gamma=\log(2)$ in the setting (T). We consider the simple random walk $S$ on $\{-1,0,\ldots\}$ of the beginning of the section and the martingale $M_n$ of Lemma \ref{l:RN derivative alphabeta}. Recall the notation $A_n(\ell_0,\ldots,\ell_j)$ there. Under $P$, for  $0\le \ell_0<\ell_1<\ldots<\ell_{j}<L_n$, let $S^n_{[-1,\ell_0]}, S^n_{[\ell_0,\ell_1]},\ldots, S^n_{[\ell_j,L_n]}$  be as in Lemma \ref{l:deriv_Qalpha}. For $1\le k\le n$, we let $j_k$ be the number of $1\le i\le j$ such that $S^n_{[\ell_{i-1},\ell_i]}$ hits $k-1$.  Write $i_1<\ldots<i_{j_k}$ for these indices. For $0\le i\le j$, we write $\ell_i^k$  for the total number of steps $k\to k-1$ made by $S^n_{[-1,\ell_0]}, S^n_{[\ell_0,\ell_1]},\ldots, S^n_{[\ell_{i-1},\ell_i]}$ with the convention $\ell_{-1}=-1$, and we set
 \[
\boldsymbol{\ell}^k:=\big(\ell^k_0,\ell^k_{i_1},\ldots,\ell^k_{i_{j_k}}\big).
 \]
 Since the pieces which do not hit $k-1$ make no step $k\to k-1$, the entries of $\boldsymbol{\ell}^k$ are the distinct values of $(\ell_0^k,\ldots,\ell^k_{j})$.  Notice that  $j_n=j$ and $\boldsymbol{\ell}^n=(\ell_0,\ldots,\ell_j)$. Fix some constant $d>0$ and let $\mathcal J_{n}$ be the set of vectors $(\ell_0,\ell_1,\ldots,\ell_j)$ of integers such that $0\le \ell_0<\ell_1<\ldots<\ell_{j}<L_n$ and which verify for any $1\le k\le n$,
\[
   j_k \ge \alpha (1-\varepsilon) k-d,\qquad  \log A_k(\boldsymbol{\ell}^k)\le  d+\frac{\alpha \beta^2}{1+\beta}(1+\varepsilon)k.
\]
Let $\mathcal E_n:=\bigcap_{k=1}^n \{L_k<\frac{\alpha}{1+\beta}(1+\varepsilon)k^2+d\}$. We define
\[
\widetilde {M}_n:= {\bf 1}_{\mathcal E_n}e^{-\alpha n}  \sum_{j=0}^{\infty} \frac{\alpha^j}{j!} \sum_{(\ell_0,\ldots,\ell_j)\in \mathcal J_{n}}   A_n(\ell_0,\ldots,\ell_j).
\]

\noindent Observe that $\widetilde{M}_n\le M_n$. Note also that the terms in the sum over $j$ are zero when $j<\alpha(1-\varepsilon) n -d$ by definition of $\mathcal J_n$. By \eqref{deriv_Qalphabeta},
\[
E_P[\widetilde M_n]=Q_{\alpha,\beta}\Big(\bigcap_{k=1}^n\Big\{L_k< \frac{\alpha}{1+\beta}(1+\varepsilon)k^2+d\Big\},(\widehat{\ell}_0^n,\widehat{\ell}_1^n,\ldots,\widehat{\ell}^n_{\mathbf{j}_n}) \in \mathcal J_n\Big).
\]
Note that $(\widehat{\ell}_0,\widehat{\ell}_1,\ldots,\widehat{\ell}_{\mathbf{j}_n}) \in \mathcal J_n$ means that $\mathbf{j}_k\ge \alpha (1-\varepsilon)  k-d$ and $\log A_k(\widehat{\ell}_0^k,\ldots,\widehat{\ell}^k_{\mathbf{j}_k})\le  d+\frac{\alpha \beta^2}{1+\beta}(1+\varepsilon)k$ for all $1\le k\le n$. We conclude that $E_P[\widetilde M_n]$ is non-increasing in $n$ with limit
\[
\inf_{n\ge 1} E_P[\widetilde M_n]=Q_{\alpha,\beta}\Big(\bigcap_{k=1}^\infty\Big\{L_k< \frac{\alpha}{1+\beta}(1+\varepsilon)k^2+d,(\widehat{\ell}_0^k,\widehat{\ell}_1^k,\ldots,\widehat{\ell}^k_{\mathbf{j}_k}) \in \mathcal J_k\Big\}\Big).
\]
By the previous lemma, we deduce that $\inf_{n\ge 1}E_P[\widetilde M_n]$ goes to $1$ as $d\to\infty$ hence, since $E_P[M_n]=1$,
\begin{equation}\label{approx M Mtilde}
    \lim_{d\to\infty}\sup_{n\ge 1}E_P[M_n-\widetilde M_n] =0.
\end{equation}
On the other hand, by definition of $\mathcal J_n$,
\begin{align*}
\widetilde M_n &\le e^{-\alpha n}  \sum_{j=\lceil \alpha (1-\varepsilon) n-d\rceil}^{\infty} \frac{\alpha^j}{j!}
\sum_{0\le \ell_0<\ldots<\ell_j<\frac{\alpha}{1+\beta}(1+\varepsilon)n^2+d} e^{\frac{\alpha \beta^2}{1+\beta}(1+\varepsilon)n+d}\\
&\le
e^{-\alpha n+\frac{\alpha \beta^2}{1+\beta}(1+\varepsilon)n+d}   \sum_{j=\lceil \alpha (1-\varepsilon)  n-d\rceil}^{\infty} \frac{\alpha^j}{j!(j+1)!} \Big(\frac{\alpha}{1+\beta}(1+\varepsilon)n^2+d+1\Big)^{j+1} 
\end{align*}
Then there exists $n_0$ which depends on $\varepsilon$ and $d$ such that for all $n\ge n_0$
\begin{align*}
\widetilde M_n &\le e^{-\alpha n+\frac{\alpha \beta^2}{1+\beta}(1+\varepsilon)^2n}   \sum_{j=\lceil \alpha (1-\varepsilon)^2  n\rceil}^{\infty} \frac{\alpha^j}{j!(j+1)!} \Big(\frac{\alpha}{1+\beta}(1+\varepsilon)^2n^2\Big)^{j+1}\\
&\le 
n e^{-\alpha n+\frac{\alpha \beta^2}{1+\beta}(1+\varepsilon)^2n}  \Big(\frac{(1+\varepsilon)^2}{1+\beta}\Big)^{\lceil \alpha (1-\varepsilon)^2  n\rceil} \sum_{j=0}^{\infty} \frac{(\alpha n )^{2j+1}}{j!(j+1)!}
\end{align*}
where we used that $\frac{(1+\varepsilon)^2}{1+\beta}<1$ by \eqref{choice d epsilon}. With the elementary bound $\sum_{j\ge 0}\frac{x^{2j+1}}{j!(j+1)!}\le e^{2 x}$ applied to $x=\alpha n$ and our choice of $\varepsilon$ in \eqref{choice d epsilon}, we get that $\widetilde M_n\le ce^{\gamma_0 n}$ where $c$ depends on all the parameters but not on $n$. Thus $E_P[\widetilde M_n^2] \le c e^{\gamma_0 n} E_P[\widetilde M_n]\le  c e^{\gamma_0 n} $ since $E_P[\widetilde M_n]\le E_P[M_n]=1$.

Let us go back to the tree $\mathbb T$. For $u\in \mathbb T$ at generation $n$, let $\widetilde M_n(u)$ be the quantity $\widetilde{M_n}$ associated to the random walk $S^n(u)$. We have for $0\le k\le n$,
\[
\mathbb E[\widetilde M_n(u) \mid \mathbf{S}^k] \le \widetilde M_k(u_k)
\]
where $u_k$ is the ancestor of $u$ at generation $k$. Indeed, by the branching property on $\mathbb T$, $\mathbb E[\widetilde M_n(u) \mid \mathbf{S}^k]=\mathbb E[\widetilde M_n(u) \mid S^k(u)]$ and, under $P$, for any $A\in \sigma(S^k)$, 
\begin{align*}
E_P[\widetilde M_n {\bf 1}_A] &=Q_{\alpha,\beta}\Big(A,\bigcap_{q=1}^n\Big\{L_q< \frac{\alpha}{1+\beta}(1+\varepsilon)q^2+d\Big\},(\widehat{\ell}_0^n,\widehat{\ell}_1^n,\ldots,\widehat{\ell}^n_{\mathbf{j}_n}) \in \mathcal J_n\Big) \\
& \le Q_{\alpha,\beta}\Big(A,\bigcap_{q=1}^k\Big\{L_q< \frac{\alpha}{1+\beta}(1+\varepsilon)q^2+d\Big\},(\widehat{\ell}_0^k,\widehat{\ell}_1^k,\ldots,\widehat{\ell}^k_{\mathbf{j}_k}) \in \mathcal J_k\Big)=E_P[\widetilde M_k {\bf 1}_A].
\end{align*}
Let 
\[
\widetilde{M}_n(\mathbb T)= 2^{-n}\sum_{|u|=n}\widetilde M_n(u).
\]
Let $|u|=|v|=n$ with most recent common ancestor $w$ at level $k<n$, and let $u'\neq v'$ be their ancestors at level $k+1$. By the branching property, conditionally on $\mathbf{S}^{k+1}$, the pieces of trajectories in the subtrees rooted at $u'$ and $v'$ are independent. Hence, using also $\widetilde{M}_{k+1}\le c e^{\gamma_0 (k+1)}$,
\[
\mathbb E[\widetilde M_n(u)\widetilde M_n(v)\mid \mathbf{S}^{k+1}]\le  \widetilde M_{k+1}(u') \widetilde M_{k+1}(v')\le c e^{\gamma_0 (k+1)} M_{k+1}(v')
\]
so that $\mathbb E[\widetilde M_n(u)\widetilde M_n(v)]\le  c e^{\gamma_0 (k+1)}  $. For $u=v$, we have $\mathbb E[\widetilde M_n(u)^2]\le  c e^{\gamma_0 n}$. Since there are at most $2^{2n-k}$ pairs $(u,v)$  whose most recent common ancestor is at level $k$, we get $\mathbb E[\widetilde{M}_n(\mathbb T)^2]\le  c\sum_{k=0}^n 2^{-k} e^{\gamma_0 (k+1)}\le c'<\infty$. We deduce the uniform integrability of $M(\mathbb T)$. Indeed, let $\eta>0$. Choose $d>0$ such that $\sup_{n\ge 1}E_P[M_n-\widetilde{M}_n]\le \eta$ by \eqref{approx M Mtilde}.  By uniform integrability of $\widetilde M(\mathbb T)$, we can then choose $\delta>0$ such that $\mathbb E[\widetilde{M}_n(\mathbb T){\bf 1}_A]\le \eta$ for all $\mathbb P(A)<\delta$ and $n\ge 1$.  We deduce that $\mathbb E[M_n(\mathbb T){\bf 1}_A]\le 2\eta$ for all $\mathbb P(A)\le \delta$ and $n\ge 1$. Finally, we can check that $\inf_{\beta>0} \Big(1+\frac{\beta^2}{1+\beta} + \log \frac{1}{1+\beta}\Big)=\sqrt{5}-1+\log \Big(\frac{\sqrt{5}-1}{2}\Big)$. We deduce the proposition. \end{proof}

\subsection{Explicit upper bound on the Hausdorff dimension}
\label{s:explicit upper}

This subsection gives an explicit upper bound for the dimension of $\text{Thick}_\alpha$, hence proving the first inequality of Theorem \ref{t:explicit}. We work in the setting (T). 
Recall from the introduction that for $n\ge 0$, we defined a simple random walk $\mathbf{S}^n$ on $\mathbb T_n$. We can regard $\mathbf{S}^n$ as the trace of some Brownian motion living on the tree $\mathbb T_n$, seen as a metric graph, starting from the root until it hits the parent of the root. For a ray $\xi$ and $t\ge 0$, we let $L(\xi,t)$ be the total local time accumulated by the Brownian motion along the ray $\xi$ at level $t$.

Let us first make some observations. By It\^o's excursion theory,
\begin{equation}\label{explicit_upper1}
\mathbb P(  L(\xi,t)\ge x)\le e^{- \frac{x}{2(t+1)}}.
\end{equation}
We deduce from the Borel--Cantelli lemma that $\sup_{n\ge1} \frac{1}{n^2} \sup_{\xi \in \partial \mathbb T} L(\xi,n)<\infty$ a.s.  Conditionally on the local time at the root being equal to $a>0$, $( L(\xi,t),\,t\ge 0)$ is a squared Bessel process of dimension $0$ starting from $a$. Moreover, since a squared Bessel process is stochastically monotone in its dimension, for all $0\le x\le y$,
\[
\mathbb P\Big(\sup_{t\in [n,n+1]}  L(\xi,t) >y \mid  L(\xi,n)=x\Big)\le \mathbb P\Big(\sup_{t\in [n,n+1]} B_t^2>y\mid B_n^2=x\Big)
\]
where $B$ is a standard linear Brownian motion, hence $B^2$ is a squared Bessel process of dimension $1$. Note that
\[
    \mathbb P\Big(\sup_{t\in [n,n+1]} B_t^2>y\mid B_n^2=x\Big)
    =
    \mathbb P\Big(\sup_{t\in [0,1]} |\sqrt{x}+B_t|>\sqrt{y}\Big)\le \mathbb P\Big(\sup_{t\in [0,1]} |B_t|>\sqrt{y}-\sqrt{x}\Big). 
\]
Applying it to $x\le cn^2$ and $y\ge x+\varepsilon n^2$ for  $\varepsilon>0$, the Borel--Cantelli lemma implies that a.s. 
\begin{equation}\label{control BESQ0}
\lim_{n\to\infty} \frac{1}{n^2}\sup_{\xi \in \partial \mathbb T} \sup_{t\in [n,n+1]} (L(\xi,t)- L(\xi,n))=0.
\end{equation}

\bigskip
Let $0<\alpha_1<\alpha$ and $0< \beta_1<\beta<\beta_2$. Fix a vertex $u\in \mathbb T$ at generation $n$ with $n\ge 10$. For $t\le n$, let $N_t=N(u,t)$ be the number of Brownian excursions at $u$ in $\mathbb T_n$ which hit level $t$, and $L_t= L(u,t)$ be the total local time accumulated by these excursions at level $t$. Note that $ L(u,t)\le  L(\xi,t)$ when $u$ is on the ray $\xi$. 
Consider a Brownian excursion at $u$ with minimum $m\le n$. Let $(L_t^{(m)},\, m\le t\le n)$ be its local time process.  It is a squared Bessel bridge of dimension $4$ from $0$ to $0$ of duration $n-m$, i.e it is solution of, see \cite[Exercise XI.3.11]{RY}, \[
\dd L_t^{(m)}= 2\sqrt{L_t^{(m)}} \dd B_t + \Big(4- \frac{2L_t^{(m)}}{n-t}\Big)\dd t,\, m\le t\le n
\]
where $B$ is a standard linear Brownian motion. We condition on $(N_t,\, 0\le t\le n)$ (hence also on $L_n$). Summing the above equation over all excursions at $u$, a computation shows that
\[
\dd L_t = 2\sqrt{L_t} \dd B'_t + \Big(4N_t- \frac{2L_t}{n-t}\Big)\dd t,\, t\ge 0
\]
where $B'$ is a standard linear Brownian motion. Let $Y_t=\sqrt{L_t}$.  It\^o's formula yields that
\[
\dd Y_t = \dd B'_t + \Big(\frac{2N_t-\frac{1}{2}}{Y_t}- \frac{Y_t}{n-t}\Big)\dd t. 
\]
On a ray which satisfies $2N_t-\frac{1}{2}\ge 2 \alpha_1  t$ and $L_t\le 2 \beta_2 t^2$ for $t\ge n_0$, we get that $Y_t$ is stochastically greater than 
\[
Y'_t:=\int_{n_0}^t  \dd B'_s + \int_{n_0}^t\sqrt{2}\Big(\frac{ \alpha_1 }{\sqrt{\beta_2}}- \sqrt{\beta_2}\frac{s}{n-s}\Big)\dd s, \qquad t\in [n_0,n].
\]
Let $b:=\inf\{s\in [0,1]\colon \frac{ \alpha_1 }{\sqrt{\beta_2}}- \sqrt{\beta_2}\frac{s}{1-s}\le \sqrt{\beta_2}\}=\max(1-\frac{\beta_2}{\alpha_1},0)$. It implies that 
\[
\mathbb P\Big( \sup_{t\in [n_0,n]}t^{-2} L_t\le 2\beta_2, \inf_{t\in [n_0,n]} t^{-1}\Big( N_t-\frac14 \Big)\ge \alpha_1 \Big| L_n\Big)
\le 
\mathbb P(Y'_{t} \le t\sqrt{2\beta_2}, t\in[n_0,bn])=:p_n.
\]
By Girsanov theorem,  
\[
\lim_{n\to\infty}\frac{1}{n} \log p_n =-\int_{0}^{b} \Big(\frac{ \alpha_1 }{\sqrt{\beta_2}}- \sqrt{\beta_2}\frac{s}{1-s}- \sqrt{\beta_2}\Big)^2 \dd s=-\frac{\alpha_1^2}{\beta_2}b - \beta_2 \frac{b}{1-b}- 2 \alpha_1 \log (1-b).
\]
We get
\begin{equation}\label{explicit_upper2}
\lim_{n\to\infty} \frac{1}{n} \log p_n = 
\begin{cases}
    \beta_2  -\frac{\alpha_1^2}{\beta_2}
-2\alpha_1 \log \frac{\beta_2}{\alpha_1} & \textrm{if } \beta_2\le \alpha_1, \\
0 & \textrm{if } \beta_2 \ge \alpha_1.
\end{cases}
\end{equation}
 For any integer $n_0\ge 10$, let $R_{n_0}$ be the set of rays $\xi$ such that $\limsup_{t\to\infty} \frac{1}{2t^2} L(\xi,t)>\beta_1$ and, for all $n>n_0$,
\[
\sup_{t\in [n_0,n]} t^{-2}L(\xi_n,t) \le 2\beta_2, \qquad \inf_{t\in [n_0,n]} t^{-1}\Big( N(\xi_n,t)-\frac14\Big)\ge \alpha_1.
\]
The set of rays such that 
\[
\liminf_{j\to\infty} \frac{1}{j}  N(\xi,j) \ge \alpha,\, \limsup_{t\to\infty} \frac{1}{2t^2}  L(\xi,t) \in (\beta_1, \beta_2)
\]
is contained in $\bigcup_{n_0\ge 10} R_{n_0}$. Fix $n_0\ge 10$. By \eqref{control BESQ0}, any ray $\xi\in R_{n_0}$ satisfies $L(\xi,n)\ge 2\beta_1 n^2$ for infinitely many integers $n$. Hence, for any integer $N>n_0$, the set
\[
\bigcup_{n=N}^\infty  \Big\{|u|=n \colon  L(u,n) \ge 2\beta_1 n^2,\, \sup_{t\in [n_0,n]}t^{-2}L(u,t)\le 2\beta_2, \inf_{t\in [n_0,n]} t^{-1}\Big( N(u,t)-\frac14\Big)\ge \alpha_1\Big\}
\]
is a cover of $R_{n_0}$.  From \eqref{explicit_upper1} with $x=2\beta_1n^2$ and \eqref{explicit_upper2}, we deduce that the Hausdorff dimension of $R_{n_0}$ is smaller than 
\[
\gamma -  \begin{cases}
    \beta_1- \beta_2  +\frac{\alpha_1^2}{\beta_2}
+2\alpha_1 \log \frac{\beta_2}{\alpha_1} & \textrm{if } \beta_2\le \alpha_1, \\
\beta_1 & \textrm{if } \beta_2 \ge \alpha_1.
\end{cases}
\]
Observe that $\inf_{\beta\in [0,\alpha]} \frac{\alpha^2}{\beta}
+2\alpha \log \frac{\beta}{\alpha}=2\alpha \log \frac{e}2$, attained for $\beta=\frac{\alpha}{2}$. We deduce that $c^*\ge 2\log\frac{e}{2}$ indeed.

\appendix

\section{Appendix}

\begin{lemma}\label{l:01}
Let $W$ be a planar Brownian motion starting at the origin and stopped at $T_{\partial\mathcal D(0,1)}$. Let $\alpha>0$, and let $\Theta$ be one of the sets  defined in \eqref{def:alpha-thick}, \eqref{def:thick_lower}, \eqref{Ualpha}.  Then  $\dim_{\text{H}}\Theta$ is almost surely constant.
\end{lemma}

\begin{proof}
Let $\delta\in(0,\frac14)$. Let $\sigma_0:=0$ and define recursively $\sigma_{i+1}\ge \sigma_i$ as the exit time of $\mathcal D(W_{\sigma_i},\delta)$ after $\sigma_i$. Let $W^{(i)}$ be the pieces of $W$ on $[\sigma_i,\sigma_{i+1}]$. Observe that they are all contained in $\mathcal D(0,\frac12)$ up to $i_0=\lfloor \frac{1}{4\delta}\rfloor$.  Let $\Theta^{(i)}$ be the set defined as $\Theta$ for the piece $W^{(i)}$, restricted to $\mathcal D(W_{\sigma_i},\delta)$. By the strong Markov property and the scaling invariance of the Brownian motion, $\mathbb P(\dim_{\text{H}}\Theta^{(i)}\ge s)=p:=\mathbb P(\dim_{\text{H}}\Theta\ge s)$, and the events $\{\dim_{\text{H}}\Theta^{(i)}\ge s\}$  are independent. We claim that a.s. $\dim_{\text{H}}\Theta\ge\dim_{\text{H}}\Theta^{(i)}$ for any  $i\le i_0$. Indeed suppose $\dim_{\text{H}}\Theta^{(i)}>0$ without loss of generality and let $s' \in (0,\dim_{\text{H}}\Theta^{(i)})$. The set $\Theta^{(i)}$ is Borel and Frostman's lemma gives a probability measure $\mu$ on $\Theta^{(i)}$, measurable with respect to $W^{(i)}$, with finite $s'$-energy. In particular $\mu$ has no atom.  Since points are polar for the planar Brownian motion, Fubini's theorem shows that a.s., $\mu$-a.e.\ point $x$ is not visited by $W$ outside $[\sigma_i,\sigma_{i+1}]$. For such $x$, the excursions of $W$ at $x$ are those of $W^{(i)}$, hence $x\in\Theta$. It shows that $\mu(\Theta)=1$, hence $\dim_{\text{H}}\Theta\ge s'$, which proves the claim. From there,
\[
\mathbb P(\dim_{\text{H}}\Theta< s)\le (1-p)^{\lfloor 1/(4\delta)\rfloor},
\]
which goes to $0$ as $\delta\to0$ if $p>0$. 
\end{proof}

The same holds in the setting (T).

\begin{lemma}\label{l:01 tree}
In the setting (T), let $\alpha>0$ and let $\Theta$ be one of the sets $\text{Thick}_\alpha$, $\underline{\text{Thick}}_\alpha$, $\underline{\text{Thick}}_\alpha^*$. Then $\dim_{\text{H}}\Theta$ is almost surely constant on $\mathcal A$.
\end{lemma}

\begin{proof}
The proof is similar to that of the previous lemma. We prove that for any $s\ge0$, if $p:=\mathbb P(\dim_{\text{H}}\Theta\ge s)>0$ then $\dim_{\text{H}}\Theta\ge s$ a.s.\ on $\mathcal A$.

Let $m\ge 1$. For a vertex $v$ at generation $m$ with parent $v^-$, consider the excursions of the walk from $v^-$ into the subtree $\mathbb T_v$ rooted at $v$, i.e.\ the pieces of trajectory between a step $v^-\to v$ and the next return to $v^-$. Let $K_m$ be the total number of such excursions over all vertices $v$ at generation $m$. For the $i$-th excursion, let $\Theta^{(i)}$ be the set of rays of $\mathbb T_v$ defined as $\Theta$, with the excursions of this piece only. We claim that $\dim_{\text{H}}\Theta\ge\dim_{\text{H}}\Theta^{(i)}$ a.s. Indeed, suppose  that $\dim_{\text{H}}\Theta^{(i)}>0$ and let $s'\in(0,\dim_{\text{H}}\Theta^{(i)})$. Let $\mu$ be a probability measure on the Borel set $\Theta^{(i)}$ with finite $s'$-energy, given by Frostman's lemma.  By Fubini's theorem, a.s., for $\mu$-a.e.\ ray $\xi$, there exists $d(\xi)$ such that for $n\ge d(\xi)$ the vertex $\xi_n$ is only visited during the $i$-th excursion. Therefore $\mu(\Theta)=1$ and $\dim_{\text{H}}\Theta\ge s'$, which proves the claim. We deduce that
\[
\mathbb P(\mathcal A,\ \dim_{\text{H}}\Theta<s)\le \mathbb P(\mathcal A,\ K_m<K)+(1-p)^K.
\]
On $\mathcal A$, the number of crossings from generation $m-1$ to generation $m$ is a supercritical Galton--Watson process which survives, hence $K_m\to\infty$ as $m\to\infty$. Letting $m\to\infty$ then $K\to\infty$ concludes the proof.
\end{proof}

\begin{lemma}\label{l:01 comparison1}
Let $\alpha>0$, let $\Theta$ be one of the sets defined in \eqref{def:alpha-thick}, \eqref{def:thick_lower} and let $s_0$ be the almost sure value of $\dim_{\text{H}}\Theta$ given by Lemma \ref{l:01}. Let $W$ be a planar Brownian motion starting at the origin, not stopped, and let $\Theta^\infty$ be the set defined as $\Theta$ where $N(x,\varrho)$ is replaced by the number of excursions of $W$ at $x$ during $[0,\infty)$ which hit $\partial\mathcal D(x,\varrho)$. Then $\dim_{\text{H}}\Theta^\infty=s_0$ almost surely.
\end{lemma}

\begin{proof}
By the scaling invariance, it is enough to consider the points of $\mathcal D(0,1)$, the case of $\mathbb R^2$ following by countable stability of the Hausdorff dimension. For $k\ge1$, let $\Theta^{(k)}$ be the set of points of $\mathcal D(0,1)$ defined as $\Theta$ for the Brownian motion $W$ stopped at $T_{\partial\mathcal D(0,k)}$. By the scaling invariance, $\Theta^{(k)}$ is a scaled copy of a subset of the set $\Theta$ of Lemma \ref{l:01}, hence $\dim_{\text{H}}\Theta^{(k)}\le s_0$ a.s., and $\dim_{\text{H}}\Theta^{(1)}=s_0$ a.s.

Let $x\in\Theta^\infty$. Then $N(x,1)<\infty$ hence there exists $k$ such that $x$ is not visited after $T_{\partial\mathcal D(0,k)}$. Then the excursions at $x$ of $W$ on $[0,\infty)$ and on $[0,T_{\partial\mathcal D(0,k)}]$ coincide, so that $x\in\Theta^{(k)}$. We get $\Theta^\infty\subset\bigcup_k\Theta^{(k)}$, hence $\dim_{\text{H}}\Theta^\infty\le s_0$ a.s. Conversely, the argument in the proof of Lemma \ref{l:01} applied to $[0,T_{\partial \mathcal D(0,1)}]$ instead of $[\sigma_i,\sigma_{i+1}]$ gives $\dim_{\text{H}}\Theta^\infty\ge\dim_{\text{H}}\Theta^{(1)}=s_0$ a.s.
\end{proof}

\begin{lemma}\label{l:01 comparison2}
Let $\alpha>0$, let $\Theta$ be one of the sets defined in \eqref{def:alpha-thick}, \eqref{def:thick_lower}, \eqref{Ualpha} and let $s_0$ be the almost sure value of $\dim_{\text{H}}\Theta$ given by Lemma \ref{l:01}. In the setting (BM), let $\Theta^{\rm BM}$ be the set of points of $(-1,1)^2$ defined as $\Theta$. Then $\dim_{\text{H}}\Theta^{\rm BM}=s_0$ almost surely on $\mathcal A$.
\end{lemma}

\begin{proof}
We first show that $\dim_{\text{H}}\Theta^{\rm BM}\ge s_0$ a.s.\ on $\mathcal A$. Let $\sigma_j$ be the hitting time of $[-1+2^{-j},1-2^{-j}]^2$, which is attained before $T_{\partial \mathcal D(0,16)}$ for $j$ large enough on $\mathcal A$. On that event, we consider the path $W^{(j)}$ between $\sigma_j$ and $\sigma'_j\ge \sigma_j$ the exit time of $\mathcal D(W_{\sigma_j},2^{-j})$ after $\sigma_j$. By scaling invariance, the corresponding set $\Theta^{(j)}$ has dimension $s_0$. Applying the argument in the proof of Lemma \ref{l:01} to $W^{(j)}$, we get that $\dim_{\text{H}}\Theta^{\rm BM}\ge s_0$ a.s.\ on $\mathcal A$.

Conversely, suppose that $\mathbb P(\dim_{\text{H}}\Theta^{\rm BM}\ge s\mid\mathcal A)>0$ for some $s$. Consider the Brownian motion $W$ of Lemma \ref{l:01}, and its piece $\widetilde W$ on $[T_{\partial\mathcal D(0,\frac14)},T_{\partial\mathcal D(0,1)}]$. By the rotation and scaling invariance, conditionally on $W_{T_{\partial\mathcal D(0,1/4)}}$, the piece $\widetilde W$ is a copy of the setting (BM) scaled by $\frac1{16}$. Let $\widetilde \Theta^{\text{BM}}$ be the set $\Theta^{\text{BM}}$ corresponding to $\widetilde W$. By the argument  in the proof of Lemma \ref{l:01} applied to $\widetilde W$, we have $\dim_{\text{H}} \Theta \ge \dim_{\text{H}} \widetilde \Theta^{\text{BM}}$ a.s. It gives $\mathbb P(\dim_{\text{H}}\Theta\ge s)\ge \mathbb P(\mathcal A)\,\mathbb P(\dim_{\text{H}}\Theta^{\rm BM}\ge s\mid\mathcal A)>0$, hence $s\le s_0$. It shows that $\mathbb P(\dim_{\text{H}}\Theta^{\rm BM}>s_0\mid\mathcal A)=0$.

\end{proof}

\end{document}